\documentclass[12pt,a4paper]{article}
\usepackage[T1]{fontenc}
\usepackage[utf8]{inputenc}
\usepackage{amsmath,amssymb,amsthm}
\usepackage{txfonts}
\usepackage[left=22.5mm,right=22.5mm,top=30mm,bottom=30mm]{geometry}
\usepackage{microtype}
\usepackage[hidelinks]{hyperref}

\newtheorem{theorem}{Theorem}[section]
\newtheorem{lemma}[theorem]{Lemma}
\newtheorem{corollary}[theorem]{Corollary}

  {\begin{proof}[#1]}%
  {\end{proof}}
\newtheorem{proposition}[theorem]{Proposition}

\hypersetup{
  pdftitle={Forbidden cycle lengths in graphs},
  pdfauthor={Zhen Liu, Chenglong Yu and Qinghou Zeng},
  pdfsubject={Average degree, chromatic number and Tur\'an numbers},
  pdfkeywords={Forbidden cycle lengths, average degree, chromatic number, Tur\'an numbers, multicolour Ramsey numbers},
  bookmarksnumbered=true,bookmarksopen=true,bookmarksopenlevel=1
}
\newcommand{\ex}{\operatorname{ex}}
\newcommand{\Cyc}{\mathcal C}
\newcommand{\dist}{\operatorname{dist}}
\newcommand{\diam}{\operatorname{diam}}
\newcommand{\len}{\operatorname{len}}
\newcommand{\fc}{\operatorname{fc}}
\newcommand{\RR}{\mathrm R}
\newcommand{\go}{g_{\mathrm o}}
\newcommand{\OddCyc}{\Cyc_{\mathrm{odd}}}

\newcommand{\rank}{\operatorname{rank}}
\newcommand{\thresh}{\frac{\log x}{\log\log x}}
\numberwithin{equation}{section}
\allowdisplaybreaks[1]
\begin{document}
\thispagestyle{plain}
\newcommand{\Tsub}{\mathrm{TK}^{(2)}}
\newcommand{\EvenCyc}{\Cyc_{\mathrm{even}}}
\begin{center}
{\LARGE\bfseries Forbidden cycle lengths in graphs\par}
\vspace{.45em}
{\Large Average degree, chromatic number and Tur\'an numbers\par}
\vspace{.8em}
{\large Zhen Liu\qquad Chenglong Yu\qquad Qinghou Zeng\textsuperscript{*}\textsuperscript{\(\dagger\)}\par}
\medskip
{\small Center for Discrete Mathematics, Fuzhou University, Fuzhou, Fujian 350003, China\par}
\smallskip
{\small\href{mailto:1552580575@qq.com}{\texttt{1552580575@qq.com}}\quad
        \href{mailto:2500320004@fzu.edu.cn}{\texttt{2500320004@fzu.edu.cn}}\quad
        \href{mailto:zengqh@fzu.edu.cn}{\texttt{zengqh@fzu.edu.cn}}\par}
\medskip
{\small\itshape Preprint, December 2026\par}
\end{center}
\begingroup
\renewcommand{\thefootnote}{\fnsymbol{footnote}}
\footnotetext[1]{Corresponding author.}
\footnotetext[2]{Research supported by the National Key R\&D Program of China (Grant No.~2023YFA1010202) and the National Natural Science Foundation of China (Grant No.~12371342).}
\endgroup

\begin{abstract}
Erd\H os and Mih\'ok asked which sequences of integers meet the cycle
lengths of every graph of sufficiently large average degree, and
which do so for sufficiently large chromatic number. We answer both
questions. For average degree, the even terms must form an infinite
sequence $e_1<e_2<\cdots$ with $\log e_{i+1}=O(e_i)$, and this
condition suffices. For chromatic number, let $a_i$ be the largest
even term among the first $i$ terms of $3\le\sigma_1<\sigma_2<\cdots$,
or zero if none exists. The exact condition is
\[
          \log\sigma_{i+1}=O(a_i+\log\sigma_i).
\]
Thus sequences of odd integers may grow polynomially, while sequences
of even integers may grow exponentially. The average degree criterion answers
Montgomery's question on exponential gaps.

We use short cycles to adjust path lengths with fixed ends and
random partitions to control edge deletions across several length
scales. We prove that in every graph of infinite chromatic number
the odd cycle lengths have upper logarithmic density $1/2$ and all
cycle lengths together have upper logarithmic density $1$, answering
two questions of Erd\H os. For finite graphs of chromatic number $k$
we obtain the lower bound $\tfrac12\log k-O(1)$ for the sum of the
reciprocals of the distinct odd cycle lengths, answering a question
of Sudakov and Verstra\"ete.

We also prove $\ex(n,C_{2k})\le Cn\max\{k,n^{2/k}\}$ for
$2\le k\le n/2$. Up to constant factors, the transition to order
$kn$ occurs at $k=\log n/\log\log n$. For the multicolour Ramsey
number $\RR_r(C_{2k})$, the corresponding transition to order $kr$
occurs at $k=\log r/\log\log r$, again up to constant factors.
\end{abstract}
\medskip
\begin{center}
\begin{minipage}{.88\linewidth}
\small
\noindent\textit{Keywords.} Forbidden cycle lengths, average degree, chromatic number,
Tur\'an numbers, multicolour Ramsey numbers.\par
\smallskip
\noindent\textit{2020 Mathematics Subject Classification.}
Primary 05C35, 05C38. Secondary 05C15, 05C55.
\end{minipage}
\end{center}

\clearpage
\markboth{Contents}{}
\begingroup
\setlength{\parskip}{0pt}
\makeatletter
\renewcommand*\l@section[2]{\vskip 5pt plus .3pt\@dottedtocline{1}{0em}{2.4em}{#1}{#2}}
\makeatother
\tableofcontents
\endgroup
\clearpage

\section{Introduction}\label{sec:introduction}

Forbidding every odd cycle bounds the chromatic number of a graph
by two but puts no bound on its average degree. Forbidding cycles
whose lengths are powers of two bounds both parameters. The distinction
between these examples persists for much sparser sets of lengths.

Erd\H os~\cite[p.~121]{E84} recorded the two problems of characterising
the sequences of forbidden cycle lengths that bound average degree
or chromatic number. Erd\H os and Hajnal~\cite[p.~283]{EH85} attribute
both to Erd\H os and Mih\'ok. Jensen and Toft~\cite[Problem~16.11]{JT}
trace the discussion to Prague in 1982 and give the formulation for
graphs of infinite chromatic number. We give a characterisation in
each case.

\subsection{Two criteria for sequences of integers}

Graphs are simple and finite unless stated otherwise. Write
$\Cyc(G)$ for the set of lengths of cycles in $G$, with even and
odd parts $\EvenCyc(G)$ and $\OddCyc(G)$. We identify a strictly
increasing sequence of integers at least three with its set $S$
of terms. A graph $G$ \emph{avoids} $S$ if
$\Cyc(G)\cap S=\varnothing$. Following Liu and Montgomery~\cite{LM},
we call $S$ \emph{unavoidable with high average degree} if some
constant bounds the average degree $d(G)=2e(G)/|G|$ of every
nonempty graph avoiding $S$. We define \emph{unavoidable with high
chromatic number} in the same way, with $\chi(G)$ in place of $d(G)$.

\begin{theorem}\label{th:criteria}
Let $S=\{\sigma_1<\sigma_2<\cdots\}$ be an infinite sequence of
integers with $\sigma_1\ge3$.
\begin{enumerate}
\item The sequence is unavoidable with high average degree if and
only if its even terms form an infinite sequence $e_1<e_2<\cdots$
and there is a constant $A\ge1$ such that
$\log e_{i+1}\le A e_i$ for every $i$.
\item For each $i$ put
$a_i=\max(\{0\}\cup\{\sigma_j:j\le i,\ \sigma_j\text{ even}\})$.
The sequence is unavoidable with high chromatic number if and only
if there is a constant $A\ge1$ such that
\begin{equation}\label{eq:successor}
        \sigma_{i+1}\le\max\{\sigma_i^A,\exp(Aa_i)\}
                         \qquad(i\ge1).
\end{equation}
\end{enumerate}
\end{theorem}

A maximum cut retains at least half the edges and removes every
odd cycle. This explains why the odd terms play no role in (1).
For (2), the most recent even term can allow an exponential jump
even after a string of odd terms. In the absence of even terms,
the bound reduces to $\sigma_{i+1}\le\sigma_i^A$. For example,
$3,9,81,6561,\ldots$ is unavoidable with high chromatic number.
For sequences of even integers the two criteria agree.

By compactness~\cite{dBE} and disjoint unions, unavoidability with
high chromatic number is equivalent to the assertion that every graph
of infinite chromatic number contains a cycle of length in $S$. We prove (1) in
Section~\ref{sec:deductions} using Theorem~\ref{th:seq}.
In Section~\ref{sec:oddintro} we deduce (2) from the finite
criterion in Theorem~\ref{full}, proved in Section~\ref{sec:uniform}.

\subsection{Intervals of cycle lengths}

The two growth conditions correspond to two ways in which an interval
of lengths can be forced. For average degree we locate the first even
length in the interval on the scale of the girth bound.

\begin{theorem}\label{th:main}
There are absolute constants $c,C>0$ and $d_0$ such that, for every real
$d\ge d_0$ and every graph $G$ with $d(G)\ge d$, some even integer
$L\ge cd$ satisfies
\[
 \left[C\frac{\log L}{\log d},\, L\right]\cap 2\mathbb Z\ \subseteq\ \Cyc(G).
\]
\end{theorem}

For high chromatic number we find intervals of both parities
with a common right endpoint. The left endpoints reflect precisely
the two terms in \eqref{eq:successor}.

\begin{corollary}\label{joint}
Given $P\ge2$, $A\ge1$ and $b_0\ge4$, every graph $G$ of
sufficiently large chromatic number contains, for some integer
$b_0\le b\le |G|+1$, a cycle of each odd length in $[b^{1/P},b)$
and a cycle of each even length in $[(\log b)/A,b)$.
\end{corollary}

A separate argument yields an interval of odd cycle lengths whose
endpoint ratio grows linearly with the chromatic number.
It gives the absolute additive error sought by Sudakov and
Verstra\"ete~\cite[p.~101]{SV11}.

For a nonempty finite graph
$G$ put
\[
 \tau(G)=\min_{B\subseteq G,\ B\ {\rm bipartite}}\,
              \max_{\varnothing\ne Y\subseteq G-E(B)}d(Y).
\]
Thus $\tau(G)$ is the least possible maximum average degree of the
remainder after removing the edges of a bipartite subgraph. We retain
all vertices. A greedy colouring of the remainder combined with a
two-colouring of the removed graph gives
$\chi(G)\le2(\lfloor\tau(G)\rfloor+1)$.

\begin{theorem}\label{th:odd}
For every sufficiently large even integer $d$ and every nonempty finite graph $G$ with $\tau(G)\ge8d$ there is
an integer $L\ge3$ with
\[
      [L,3dL/200]\cap(2\mathbb Z+1)\subseteq\OddCyc(G).
\]
In particular for $k=\chi(G)$ sufficiently large one may replace
the right endpoint by $ckL$ with $c=1/1200$. For every nonempty finite graph with $k=\chi(G)$,
\[
           \sum_{\ell\in\OddCyc(G)}\frac1\ell
                     \ge \tfrac12\log k-O(1).
\]
Moreover, for any infinite increasing sequence of odd integers
$3\le s_1<s_2<\cdots$ with $s_{i+1}\le K s_i$ for all $i$, the
condition $\chi(G)\ge C\max\{s_1,K\}$ forces a cycle of length in the
sequence, for an absolute constant $C$.
\end{theorem}

For infinite chromatic number the logarithms of the endpoints
become decisive. We count each length only once.

For $U\subseteq\{3,4,\ldots\}$ define
\[
 H_U(x)=\sum_{\substack{\ell\in U\\\ell<x}}\frac1\ell,\qquad
 \overline\delta_{\log}(U)=\limsup_{x\to\infty}\frac{H_U(x)}{\log x}.
\]
Liu and Montgomery~\cite{LM} proved the conjecture of Erd\H os and
Hajnal that every graph of infinite chromatic number satisfies
$\sum_{\ell\in\OddCyc(G)}1/\ell=\infty$.
Erd\H os~\cite[Section~9, p.~65]{E95} considered the stronger
conclusion that the odd cycle lengths have upper logarithmic
density $1/2$. Jensen and Toft~\cite[Problem~16.10]{JT} record
this problem and its analogue for all cycle lengths.

\begin{theorem}\label{densityE}
If $\chi(G)=\infty$, then for every $U\subseteq\{3,4,\ldots\}$,
\[
 \overline\delta_{\log}(U\cap\Cyc(G))
      =\overline\delta_{\log}(U)
 \quad\text{whenever }H_U(x)/\log x\text{ has a limit}.
\]
In particular
\[
 \limsup_{x\to\infty}\frac1{\log x}
      \sum_{\substack{\ell\in\OddCyc(G)\\ \ell<x}}\frac1\ell
       =\frac12,\qquad
 \overline\delta_{\log}(\Cyc(G))=1 .
\]
\end{theorem}

This answers both logarithmic density questions of Erd\H os.
We prove the more general assertion by intersecting $U$ with
intervals on which the logarithm of the lower endpoint is an
arbitrarily small fraction of the logarithm of the upper endpoint.

\subsection{The Tur\'an and Ramsey transitions}

Write $C_j$ for the cycle of length $j$ and $\ex(n,C_j)$ for the
maximum number of edges in an $n$-vertex graph containing no $C_j$.
For $x>\mathrm e$ put $f_0(x)=\thresh$. When the forbidden length
$2k$ grows, disjoint cliques of order $2k-1$ and isolated vertices
give a lower bound of order $kn$ for $2\le k\le n/2$.

\begin{theorem}\label{cor:turan}
For $2\le k\le n/2$,
\[
 ckn\max\left\{1,\left(\frac{n}{k^k}\right)^{1/(2k-1)}\right\}
 \ \le\ \ex(n,C_{2k})\ \le\
 Cn\max\{k,n^{2/k}\}.
\]
In particular, for every fixed $\varepsilon>0$ and all sufficiently
large $n$ depending on $\varepsilon$,
\[
 \ex(n,C_{2k})=\Theta(kn)\qquad
 \big((2+\varepsilon) f_0(n)\le k\le n/2\big).
\]
For $2\le k\le f_0(n)$ the ratio $\ex(n,C_{2k})/(kn)$ tends uniformly
to infinity.
\end{theorem}

The linear range for bipartite graphs with part sizes $m\le n$
has a different dependence on $m$. For $2\le k\le m$ the
corresponding scale, up to absolute factors, is
$\log n/\log((n/m)\log n)$, as made precise in
Theorem~\ref{th:rect}. A related transition occurs for Ramsey numbers.

Let $\RR_r(C_{2k})$ be the least $n$ such that every colouring of
the edges of $K_n$ with at most $r$ colours contains a monochromatic
cycle of length $2k$.

The problem of Erd\H os and Graham concerns the dependence of
$\RR_r(C_{2k})$ on both $r$ and $k$~\cite{CG,E81}.

Erd\H os and Graham~\cite{EG} obtained an upper bound of order
$kr$ when $k$ is at least a sufficiently large multiple of $\log r$.
We determine, up to a constant factor, how large $k$ must be for
this order of growth.

\begin{theorem}\label{th:ramsey}
For all integers $r,k\ge2$,
\[
 \RR_r(C_{2k})\ge c r\max\{k,\sqrt{k}\,r^{1/(2k-2)}\}.
\]
For every fixed $\varepsilon>0$ and all sufficiently large $r$
depending on $\varepsilon$, we have, with absolute implicit constants,
\[
 \RR_r(C_{2k})=\Theta(kr)\qquad\big(k\ge(2+\varepsilon)f_0(r)\big).
\]
For $2\le k\le f_0(r)$ the ratio $\RR_r(C_{2k})/(kr)$ tends uniformly
to infinity.
\end{theorem}

This determines the transition scale for the linear range of
the Erd\H os--Graham problem. Theorem~\ref{th:ramsey} does not
determine the exact values or the order of growth for general
fixed $k$. The upper bound comes from a largest colour class.
For the lower bound we colour the entire complete graph.

\subsection{Further results and organisation}

Part~\ref{part:even} gives a quantitative bound for sequences of
even integers. It also treats finite lists, where the size of the
largest gap controls extremal and Ramsey estimates
(Theorem~\ref{th:gaps}). For instance, for each sufficiently large
fixed $M$, the shortest list of forbidden even lengths ending at $2k$
that ensures at most $Mn^{1+1/k}$ edges for every $n$ has
$\log^* k+O_M(1)$ terms (Corollary~\ref{cor:logstar}).
Here $\log^* k$ is the number of iterations of the natural logarithm
needed to reach a value at most one. Theorem~\ref{th:patterns}
treats entire patterns of cycle lengths in one colour.

Part~\ref{part:odd} handles sequences of integers of either parity.
The proof for odd integers uses a single choice of a part at each
vertex across all length scales. For mixed sequences we also need
the supergraph theorem, Theorem~\ref{th:ambient}, from
Part~\ref{part:even}. Theorem~\ref{weighted} computes the limiting
infimum of the weight of the set of cycle lengths in finite graphs
as the required chromatic number tends to infinity. It also
characterises the weights for which every graph of infinite
chromatic number has infinite weight on its cycle lengths.
Corollary~\ref{prime} treats prime lengths in
arithmetic progressions.

Part~\ref{part:turan} proves the upper bound with exponent $2/k$
in Theorem~\ref{cor:turan}. We first find short and long alternative
paths between the ends of an edge. On a shortest cycle through two
given edges these paths allow us to prescribe the length of the
resulting cycle. A separate counting lemma, Lemma~\ref{lem:classcount},
bounds the number of edges of a graph in terms of the degeneracy of
its short-cycle classes. It applies even when many classes share
vertices. The lower bounds use the same bipartite colouring as the
Ramsey construction. The only input here from Part~\ref{part:odd}
is the elementary sampling argument of Lemma~\ref{peel}, which
does not use any chromatic number bound.

\subsection{Notation}

We follow Liu and Montgomery~\cite[Section~2.1]{LM}. Write $V(G)$
and $E(G)$ for the vertex and edge sets of $G$, $|G|=|V(G)|$ and
$e(G)=|E(G)|$. Write $\delta(G)$, $d(G)=2e(G)/|G|$ and $\Delta(G)$
for the minimum, average and maximum degrees when $|G|>0$. We use
$\chi(G)$ for the chromatic number and $K_j$ for the complete graph
on $j$ vertices. A graph is $2$-connected if it has at least three
vertices and remains connected on deletion of any one vertex.

For $v\in V(G)$ and $X\subseteq V(G)$ write $N_G(v)$ for the
neighbourhood of $v$, $d_G(v)=|N_G(v)|$ and
$N_G(X)=(\bigcup_{v\in X}N_G(v))\setminus X$ for the external
neighbourhood of $X$. Let $G[X]$ be the subgraph induced by $X$.
We use $G-X$ for deletion of vertices or edges, according to the
type of $X$. We omit the subscript when the graph is clear.
For disjoint vertex sets $X,Y$, let $e_G(X,Y)$ count the edges
between them. A uniformly random bipartition cuts each edge with
probability $1/2$. Thus a maximum cut gives a spanning bipartite
subgraph retaining at least half the edges (cf.~\cite[Proposition~2.4]{LM}).

Paths and cycles are simple. The length $\len(P)$ of a path $P$ is
its number of edges, and its interior consists of the vertices other
than its ends. We allow paths of length zero and write $P[x,y]$ for
the subpath between $x$ and $y$. We write $\dist_G(x,y)$ for graph
distance, with value $\infty$ in different components, and $\diam(G)$
for the maximum distance. A geodesic is a shortest path.
For a set $X$ let $B_G^i(X)$ be the set of vertices at distance at
most $i$ from $X$. We write $B_G^i(v)$ for $B_G^i(\{v\})$ and
take the induced graph on a ball when referring to its edges.
We write $C_j$ for a cycle of length $j$.
All logarithms are natural. Constants denoted by $c,C$ may change
from one occurrence to the next and are absolute unless indicated otherwise.

In a bipartite graph with specified sides the prescribed parity
for a path is even for ends on the same side and odd for ends on
opposite sides. A graph is $k$-degenerate if every nonempty subgraph
has minimum degree at most $k$. Equivalently, its vertices have an
ordering in which each has at most $k$ later neighbours. One obtains
such an ordering by successively removing vertices of degree at most
$k$. The girth of a graph is the length of a shortest cycle, with
value $\infty$ in a forest.

We write $K_{a,b}$ for the complete bipartite graph with parts of
orders $a,b$ and $\go(G)$ for the length of a shortest odd cycle,
with $\go(G)=\infty$ for bipartite $G$. Following~\cite{LM}, when
$F$ is bipartite with specified sides we put $\pi(u,v,F)=0$ if
$u=v$, $\pi(u,v,F)=1$ if $u,v$ lie on opposite sides and
$\pi(u,v,F)=2$ otherwise. Its residue modulo two is the prescribed
parity of a $u,v$-path. Constants used in a particular proof are
local unless explicitly carried over to a later argument.

\clearpage
\phantomsection
\addcontentsline{toc}{section}{Guide to the proofs}
\markboth{Guide to the proofs}{}
\noindent\begin{minipage}{\linewidth}
{\Large\bfseries Guide to the proofs}\par\medskip
Each result links to its statement. The subject and page number link to the proof.\par\medskip
\renewcommand{\arraystretch}{1.35}
\begin{tabular*}{\linewidth}{@{}l@{\extracolsep{\fill}}lr@{}}
\textit{Result} & \textit{Subject} & \textit{Page}\\[3pt]
\multicolumn{3}{@{}l}{\textit{Average degree and extremal applications}}\\
\hyperref[th:criteria]{Theorem~\ref*{th:criteria}(1)} & \hyperref[pf:criteriaA]{The average degree criterion} & \pageref{pf:criteriaA}\\
\hyperref[th:main]{Theorem~\ref*{th:main}} & \hyperref[pf:th:main]{The interval of even lengths} & \pageref{pf:th:main}\\
\hyperref[th:seq]{Theorem~\ref*{th:seq}} & \hyperref[pf:th:seq]{The growth condition for sequences} & \pageref{pf:th:seq}\\
\hyperref[lem:close-geometry]{Theorem~\ref*{lem:close-geometry}} & \hyperref[pf:blocks]{A common block and prescribed ends} & \pageref{pf:blocks}\\
\hyperref[th:ambient]{Theorem~\ref*{th:ambient}} & \hyperref[pf:th:ambient]{Odd cycles in supergraphs} & \pageref{pf:th:ambient}\\
\hyperref[th:gaps]{Theorem~\ref*{th:gaps}} & \hyperref[pf:th:gaps]{Extremal estimates for finite sets} & \pageref{pf:th:gaps}\\
\hyperref[th:ramsey]{Theorem~\ref*{th:ramsey}} & \hyperref[pf:th:ramsey]{The multicolour Ramsey transition} & \pageref{pf:th:ramsey}\\
\hyperref[th:patterns]{Theorem~\ref*{th:patterns}} & \hyperref[pf:th:patterns]{Patterns of lengths in one colour} & \pageref{pf:th:patterns}\\
\hyperref[cor:logstar]{Corollary~\ref*{cor:logstar}} & \hyperref[pf:cor:logstar]{Minimum size of a forbidden list} & \pageref{pf:cor:logstar}\\[4pt]
\multicolumn{3}{@{}l}{\textit{Chromatic number}}\\
\hyperref[th:criteria]{Theorem~\ref*{th:criteria}(2)} & \hyperref[pf:criteriaB]{The chromatic number criterion} & \pageref{pf:criteriaB}\\
\hyperref[full]{Theorem~\ref*{full}} & \hyperref[pf:full]{The characterisation for arbitrary sets} & \pageref{pf:full}\\
\hyperref[main]{Theorem~\ref*{main}} & \hyperref[pf:main]{Polynomial gaps and both parities} & \pageref{pf:main}\\
\hyperref[finitejump]{Theorem~\ref*{finitejump}} & \hyperref[pf:finitejump]{The extension to marked even lengths} & \pageref{pf:finitejump}\\
\hyperref[acceptable]{Theorem~\ref*{acceptable}} & \hyperref[pf:acceptable]{Acceptable supports in the original graph} & \pageref{pf:acceptable}\\
\hyperref[joint]{Corollary~\ref*{joint}} & \hyperref[pf:joint]{Intervals with a common endpoint} & \pageref{pf:joint}\\
\hyperref[th:odd]{Theorem~\ref*{th:odd}} & \hyperref[pf:th:odd]{A linear ratio for odd intervals} & \pageref{pf:th:odd}\\
\hyperref[spectrum]{Corollary~\ref*{spectrum}} & \hyperref[pf:spectrum]{Spectra at infinite chromatic number} & \pageref{pf:spectrum}\\
\hyperref[weighted]{Theorem~\ref*{weighted}} & \hyperref[pf:weighted]{Minimum weight of a cycle spectrum} & \pageref{pf:weighted}\\
\hyperref[densityE]{Theorem~\ref*{densityE}} & \hyperref[pf:densityE]{Upper logarithmic density} & \pageref{pf:densityE}\\[4pt]
\multicolumn{3}{@{}l}{\textit{A single forbidden even length}}\\
\hyperref[prop:upper]{Proposition~\ref*{prop:upper}} & \hyperref[pf:upper]{Finding the prescribed cycle} & \pageref{pf:upper}\\
\hyperref[cor:turan]{Theorem~\ref*{cor:turan}} & \hyperref[pf:turan]{The Tur\'an transition} & \pageref{pf:turan}\\
\hyperref[th:rect]{Theorem~\ref*{th:rect}} & \hyperref[pf:rect]{Unequal part sizes} & \pageref{pf:rect}\\
\end{tabular*}
\end{minipage}

\clearpage
\part{Even cycle lengths and average degree}\label{part:even}
\section{The quantitative growth condition and its applications}\label{sec:evenintro}

We now prove the average degree criterion in
Theorem~\ref{th:criteria}(1) and develop its quantitative consequences.
In this part, unless a different parameter is specified, we use
\emph{unavoidable} to mean unavoidable with high average degree.
\subsection{Sequences of even integers and intervals of cycle lengths}

The sequence obtained by starting at $4$ and repeatedly replacing
$a$ by $2^a$ is unavoidable. Thus every graph of sufficiently large
average degree contains a cycle of one of the lengths
\[
             4,\quad 16,\quad 65536,\quad 2^{65536},\quad\ldots\,.
\]
Starting at $4$ and replacing $a$ by $2^{a^2}$ instead gives a
sequence that graphs of arbitrarily large average degree can avoid.

\paragraph{Intervals.}

No finite set of integers is unavoidable, by the existence of graphs
of arbitrarily large girth and chromatic number~\cite{E59}. On the
other hand, a graph of large average degree must contain cycles of
many consecutive even lengths. The location of such an interval can
depend on the graph.

Liu and Montgomery \cite[Theorem~1.1]{LM} proved that if $G$ has
sufficiently large average degree $d$, then for some $L$,
\[
 L\ge\frac{d}{10(\log d)^{12}}
 \qquad\text{and}\qquad
 [(\log L)^8,L]\cap2\mathbb Z\subseteq\Cyc(G).
\]
Theorem~\ref{th:main} gives a linear lower bound on the right
endpoint and brings the left endpoint down to the scale of the
girth bound.

For example, if the endpoint $L$ in Theorem~\ref{th:main} is at most
$d^a$ for some fixed $a$, then every even length between $Ca$ and $L$
occurs. Conversely, if $2k\le cd$ and $2k\notin\Cyc(G)$, then the
interval must extend beyond $d^{2k/C}$. We return to this observation
in Section~\ref{sec:missing}.

The complete graph $K_{d+1}$ shows that the guarantee $L\ge cd$ has the
correct order. Graphs of large girth show that the factor
$\log L/\log d$ is also necessary. We give the details in
Section~\ref{sec:deductions}.

\paragraph{Sequences.}

Bollob\'as~\cite{B77} proved a conjecture of Burr and Erd\H os by
showing that every infinite increasing arithmetic progression of
integers at least three containing an even integer is unavoidable
with high average degree.

In 2005 Verstra\"ete~\cite{V05} proved that there exists
an unavoidable set of density zero. For a prescribed sequence
$\sigma_1<\sigma_2<\cdots$ of even integers with
$\sup_i\sigma_{i+1}/\sigma_i<\infty$, Sudakov and Verstra\"ete
\cite[Corollary~1.4]{SV08} showed that every $n$-vertex graph avoiding
$\sigma$ has average degree at most $\exp(O_\sigma(\log^*n))$. Here
$\log^*n$ is the least number of iterations of the logarithm needed to
reach a value at most one.

Liu and Montgomery~\cite[Corollary~1.3]{LM} answered the bounded-ratio
question of Sudakov and Verstra\"ete~\cite{SV08} by proving
unavoidability under a weaker growth restriction. They proved that if
$\log\sigma_{i+1}\le\sigma_i^{1/10}$ for all $i$, then average degree
at least $\max\{d_0,\sigma_1^2\}$ suffices, for an absolute $d_0$.
This applies to a tail of the powers of two. They suggested that the
exponent $1/10$ might be replaced by $1-o_i(1)$.

Montgomery~\cite[slide~21]{Mont} sought a fixed $\varepsilon>0$ for
which the condition $\log\sigma_{i+1}\le\varepsilon\sigma_i$ for all
$i$ guarantees unavoidability. We prove this for \emph{every} fixed
$\varepsilon>0$, which also gives the strengthening suggested by
Liu and Montgomery.

To see the connection with intervals, let $a$ be the last term at most
$L$ and let $b$ be its successor. For instance, if
$\log b\le a^{1/8}$, then $a>(\log L)^8$. Thus the interval theorem
of Liu and Montgomery already gives the exponent $1/8$ once
$d/(10(\log d)^{12})\ge\sigma_1$. This requires only a degree threshold
of order $\sigma_1(\log(2\sigma_1))^{12}$. We allow $\log b$ to be
any bounded multiple of $a$ and obtain a threshold linear in $\sigma_1$
for each fixed bound on this multiple.

\begin{theorem}\label{th:seq}
Set $C_0=10^9$. There is an absolute constant $B>0$ with the following property.
Let $\sigma$ be an infinite strictly increasing sequence of even integers
with first term $t\ge 12$, and let $A\ge1$ satisfy
\begin{equation}\label{eq:growth}
 \log \sigma_{i+1}\le A\sigma_i \qquad(i\ge1).
\end{equation}
Every nonempty graph $G$ avoiding $\sigma$ satisfies
\[
 d(G)<\max\{C_0 t,\exp(BA)\}.
\]
\end{theorem}

By increasing $B$ we can allow $t\ge4$. Indeed, if $t<12$, the first
term at least $12$ is at most $e^{10A}$. For a finite list the same
bound holds for graphs of order at most the last term, as one may
append all larger even integers.

This proves the sufficiency in Theorem~\ref{th:criteria}(1),
once we apply Theorem~\ref{th:seq} to the subsequence of even terms.
The necessity follows from graphs of large girth, as we show in
Section~\ref{sec:deductions}.

In the example at the start of this section the ratio
$(\log\sigma_{i+1})/\sigma_i$ equals $\log 2$ at every step, whereas
the modified sequence has ratios $\sigma_i\log 2$. An unbounded
subsequence of these ratios suffices for avoidability, regardless
of the intervening terms. For a sequence of even integers the same
criterion applies to the chromatic number, and even to the list
chromatic number (Corollary~\ref{cor:chrom}).

For completeness, the same criterion answers the original
infinite-density question of~\cite[p.~283]{EH85}. Write $e_n(G)$ for
the maximum number of edges spanned by $n$ vertices of an infinite
graph $G$. If the criterion holds, it also holds for every tail, so
unbounded $e_n(G)/n$ forces infinitely many lengths of the sequence.
If it fails, take countably many disjoint copies of each of a sequence
of finite avoiding graphs of unbounded average degree. For each
such finite graph $H$ the resulting union $G$ satisfies
\[
 e_n(G)\ge\lfloor n/|H|\rfloor e(H)\qquad(n\ge |H|).
\]
Thus $\liminf_n e_n(G)/n\ge d(H)/2$ for every $H$ in the sequence,
so $e_n(G)/n\to\infty$ even though $G$ avoids the prescribed lengths.

For powers of two our result applies at sufficiently large average
degree. It gives no conclusion at minimum degree three, the threshold
in the Erd\H os--Gy\'arf\'as conjecture~\cite{SV08,Mont}.

\subsection{An interval theorem for supergraphs}

An average-degree condition is compatible with bipartiteness. To force
an odd cycle we therefore allow extra edges and vertices. The following
theorem specifies where a short odd cycle must meet the original graph.
The graph $\Tsub_k$ is obtained by subdividing each edge of $K_k$
exactly once, using distinct new vertices. Containment throughout
means subgraph containment, with no inducedness requirement.
Write $\delta(H)$ for the minimum degree of $H$.

\begin{theorem}\label{th:ambient}
Fix $A\ge1$, integers $k,d\ge3$ and $Z_0\ge2$. If $J$ is $\Tsub_k$-free
and $d(J)$ is sufficiently large in terms of these parameters, then there
is an integer $Z_0\le Z\le |J|$ with the following properties.
\begin{enumerate}
\item $J$ contains a cycle of each even length in $[(\log Z)/A,Z^{1/20}]$.
\item For every odd integer $s\in[(\log Z)^7,Z^{1/20}]$ there is a
$2$-connected bipartite $H_s\subseteq J$ with
$\delta(H_s)\ge d$ and $|H_s|\le Z$ such that the following holds
for every graph $G\supseteq J$. If an odd cycle in $G$ of length at most
$s/100$ meets $H_s$ in at least two distinct vertices, then $G$ contains $C_s$.
\end{enumerate}
\end{theorem}

The same $Z$ works for all targets. Once $s$ is specified, $H_s$
can be chosen inside $J$ before the supergraph is given. In particular,
if $G$ avoids $C_s$, every odd cycle in $G$ meeting $H_s$ in at least
two vertices has length greater than $s/100$. This is the form used
in Section~\ref{sec:uniform} for sequences containing both parities.
There is no requirement that the graphs for different $s$ coincide.

\subsection{Applications to Ramsey numbers and residue classes}

We give two applications and prove them in Section~\ref{sec:apps}.
Both upper bounds follow from the single-length estimate of
Part~\ref{part:turan}. For residue classes we also use the
comparison theorem of Sudakov and Verstra\"ete~\cite{SV17}.
Unless otherwise indicated the implicit constants are absolute.

\paragraph{The multicolour problem of Erd\H os and Graham.}
Theorem~\ref{th:ramsey} locates the transition to order $kr$
for $\RR_r(C_{2k})$. A largest colour class connects the upper
bound to the exponent $2/k$ in Theorem~\ref{cor:turan}.
For the lower bound we colour a complete graph so that every
colour class avoids the prescribed length.

\paragraph{Forcing an even residue.}
For $4\le2k\le m$ let $b_m(2k)$ be the supremum of the average
degrees of graphs with no cycle of length congruent to $2k$
modulo $m$. Sudakov and Verstra\"ete~\cite{SV17} proved that this
quantity has order $k$ for $k=\Omega(\log m)$. We locate the
transition on the same scale as in Theorem~\ref{th:ramsey}.

\begin{corollary}\label{cor:mod}
For $2\le k\le m/2$ we have
\[
       \frac{2\ex(m,C_{2k})}{m}\le b_m(2k)
               \le C\max\{k,m^{2/k}\}
\]
for an absolute constant $C$. For every fixed $\varepsilon>0$,
as $m\to\infty$ we have $b_m(2k)=\Theta(k)$ uniformly for
$(2+\varepsilon)f_0(m)\le k\le m/2$.
For $2\le k\le f_0(m)$ we have $b_m(2k)/k\to\infty$ uniformly.
\end{corollary}

\subsection{Extremal bounds in terms of successive gaps}\label{sec:applists}

For a set $S$ of integers at least three, let $\ex(n,S)$ be the
maximum number of edges of an $n$-vertex graph avoiding $S$.
Let $p_S(n)$ be the minimum number of colours in an edge-colouring
of $K_n$ in which each colour class avoids $S$. We first take
$S$ to consist of even integers. Suppose $S\cap[4,n]$ is nonempty
and write
\[
  S\cap[4,n]=\{s_1<\cdots<s_m\},\qquad
  s_i=2h_i,\quad h_1=k,\quad s_{m+1}=2\lfloor n/2\rfloor+2 .
\]
Appending the first even integer above $n$ records the final gap.
Put
\[
 A_n=\max_{1\le i\le m}\frac{\log s_{i+1}}{s_i},\qquad
 D_n=\max\left\{k,\max_{1\le i\le m}
             (k^{h_i-1}s_{i+1})^{1/(2h_i-1)}\right\}.
\]

\begin{theorem}\label{th:gaps}
With absolute constants $c,C>0$,
\[
 cD_n\ \le\ \frac{n-1}{p_S(n)}
 \ \le\ \frac{2\ex(n,S)}n
 \ \le\ C\max\{k,\exp(C A_n)\}.
\]
In particular $D_n\ge c\sqrt{k}\exp(A_n)$.
\end{theorem}

The middle inequality alone does not give the lower bound on
$(n-1)/p_S(n)$. An extremal graph need not be part of an efficient
colouring of $K_n$. Our construction starts from a gap attaining
the maximum and colours an auxiliary bipartite graph with classes
of large girth. In Part~\ref{part:turan} we return to the case of a
single length and also treat unequal bipartite part sizes.

\paragraph{Vertex colourings.}
Write $\alpha(G)$, $\chi(G)$ and $\chi_\ell(G)$ for the independence
number, the chromatic number and the list chromatic number.
In the next corollary the maxima are over all nonempty graphs of
order at most $n$ avoiding $S$. The girth is the length of a shortest
cycle, with value infinity for forests.

\begin{corollary}\label{cor:chrom}
For a set $S$ of even integers with first term $2k\le n$,
\[
 c\max\{k,e^{A_n}/(1+A_n)\}
 \ \le\ \max_G\frac{|G|}{\alpha(G)}
 \ \le\ \max_G\chi(G)
 \ \le\ \max_G\chi_\ell(G)
 \ \le\ C\max\{k,e^{C A_n}\}.
\]
Thus for an infinite increasing sequence of even integers the three quantities are bounded
as $n\to\infty$ precisely under the condition in Theorem~\ref{th:criteria}(1).
If the condition fails, all three can tend to infinity on avoiding
graphs whose girth tends to infinity.

More generally, for integers $a\ge4$ and $N\ge1$ put $D=N^{1/a}/4$.
Whenever $D$ is sufficiently large, there exists a graph $H$ of
order at most $N$ and girth greater than $a$ with
\begin{equation}\label{eq:independent-girth}
                      \frac{|H|}{\alpha(H)}\ge \frac{D}{10\log D}.
\end{equation}
\end{corollary}

\paragraph{The minimum size of a forbidden list.}
We now use $2k$ for the \emph{last} term of a finite list
$S=\{s_1<\cdots<s_j=2k\}$ of even integers at least four.
Naor and Verstra\"ete~\cite[Corollary~3]{NV} obtained a bound
of order $n^{1+1/k}$ by forbidding $2k$ together with all short
cycles up to a suitable multiple of $\log k$. We characterise the
lists giving a uniform bound and determine the minimum list size.
Define
\[
 D(S)=\max_{1\le v\le 2k}\frac{\ex(v,S)}v,\qquad
 a(S)=\max_{0\le i<j}\frac{\log s_{i+1}}{s_i},\quad s_0=2 .
\]
The term $s_0$ accounts for the initial length. For $m\le n$ write
$z(m,n,S)$ for the largest number of edges in an $S$-avoiding bipartite
graph with parts of sizes $m,n$, and put
\[
 \Psi_k(m,n)=
 \begin{cases}
 (mn)^{(k+1)/(2k)}&\text{if $k$ is odd},\\
 m^{1/2+1/k}n^{1/2}&\text{if $k$ is even}.
 \end{cases}
\]

\begin{theorem}\label{th:transfer}
With absolute implied constants,
\[
 \sup_{n\ge1}\frac{\ex(n,S)}{n^{1+1/k}}
 \ \asymp\
 \sup_{1\le m\le n}\frac{z(m,n,S)}{m+n+\Psi_k(m,n)}
 \ \asymp\ D(S).
\]
Moreover, $c\exp(a(S))\le D(S)\le C\exp(Ca(S))$ for absolute
$c,C>0$. In particular either supremum is uniformly bounded over a
collection of lists if and only if $a(S)$ is uniformly bounded.
\end{theorem}

Thus it suffices to test graphs of order at most $2k$. The next
consequence counts the final term $2k$ as part of the list.

\begin{corollary}\label{cor:logstar}
For each fixed sufficiently large $M$, the minimum size of a list $S$
ending at $2k$ for which $\ex(n,S)\le M n^{1+1/k}$ for every $n$ is
$\log^* k+O_M(1)$. The same assertion holds for the bipartite bound
$M(m+n+\Psi_k(m,n))$.
\end{corollary}

\subsection{Several lengths in one colour}

For a nonempty set $S$ of integers at least three, let $\RR_r(S)$
be the least $n$ for which every $r$-edge-colouring of $K_n$ has
a monochromatic cycle of some length in $S$. Put
$d_S=\sup\{d(G): |G|\ge1,\ G\text{ avoids }S\}$. The limit identity
below follows from decomposition theorems of Wilson~\cite{W}
and Alon and Yuster~\cite{AY}. The growth criterion determines
exactly when the limit is finite.

\begin{theorem}\label{th:slope}
For every nonempty set $S$ of integers at least three,
\[
 \lim_{r\to\infty}\frac{\RR_r(S)}r=d_S
\]
in the extended real numbers. The limit is finite if and only if
the even terms of $S$ form an infinite sequence $\sigma$ with
$\sup_i(\log\sigma_{i+1})/\sigma_i<\infty$.
\end{theorem}

\paragraph{Patterns of lengths.}
Chen, Liu, Wang, Wei and Yang~\cite[Problem~7.1]{CLWWY} discuss the
role of the shortest forbidden lengths in determining the leading
coefficient of $\ex(n,S)$ and the structure of extremal and
near-extremal graphs. They also suggest studying constructions
from clique blocks and complete bipartite graphs when entire
patterns of lengths are forbidden~\cite[p.~37]{CLWWY}.
We first determine precisely when the extremal number grows linearly.

Let $\mathcal P$ be a nonempty family of nonempty finite subsets of
$\{3,4,\ldots\}$. A graph realises a pattern if $P\subseteq\Cyc(G)$
for some $P\in\mathcal P$. No disjointness of the cycles is imposed.
Let $d_{\mathcal P}$ be the supremum of average degrees of nonempty
graphs realising no pattern, and $\RR_r(\mathcal P)$ the least $n$
such that in every $r$-edge-colouring of $K_n$ some colour class
realises a pattern. This number is finite by the ordinary Ramsey
theorem applied to a clique of order $\max P$ for any fixed
$P\in\mathcal P$. Write $\ex(n,\mathcal P)$ for the largest number
of edges of an $n$-vertex graph realising no pattern. For even $a\ge2$ put
\[
 b(a)=\min\{\max P:P\in\mathcal P,\ P\subseteq 2\mathbb Z,\ \min P>a\},
 \qquad \min\varnothing=\infty .
\]

\begin{theorem}\label{th:patterns}
For every such family,
\[
 \lim_{r\to\infty}\frac{\RR_r(\mathcal P)}r
 =\lim_{n\to\infty}\frac{2\ex(n,\mathcal P)}n
 =d_{\mathcal P}
 =\sup_H\frac{2e(H)}{|H|-1},
\]
where $H$ ranges over graphs of order at least two realising no pattern,
and infinity is allowed. Moreover,
\[
 d_{\mathcal P}<\infty
 \quad\Longleftrightarrow\quad
 \sup_{a\ge2,\ a\ {\rm even}}\frac{\log b(a)}a<\infty .
\]
If every pattern consists of even lengths, the same criterion
characterises bounded chromatic number on graphs realising no pattern.
\end{theorem}

The criterion concerns linear growth and does not classify the
extremal graphs. Even among cofinite sets of forbidden lengths,
fixing the least forbidden length of each parity need not control
the leading coefficient within any constant factor.

\begin{corollary}\label{cor:cofinite}
For each integer $B\ge6$ let $S_B=\{4,5\}\cup\{B,B+1,\ldots\}$.
Then
\[
  \lim_{n\to\infty}\frac{2\ex(n,S_B)}n
     =\lim_{r\to\infty}\frac{\RR_r(S_B)}r
     =\Theta(\sqrt B)
\]
with absolute implied constants.
\end{corollary}

Here the least forbidden even and odd lengths are always four
and five. In the next example a single colour must contain several
specified lengths, starting at a power of two that is not fixed
in advance.

\begin{corollary}\label{cor:runs}
For the family of runs of $q$ consecutive powers of two starting at
any power at least four, $\RR_r(\mathcal P)=\Theta(r2^q)$ with absolute
constants, for all $q,r\ge1$.
\end{corollary}

\subsection{Packing cycles and summing their reciprocals}

\paragraph{Powers of two.}
Liu and Montgomery~\cite{LM} imply that edge-disjoint cycles whose
lengths are powers of two can cover all but $O(n)$ edges. We can
also prescribe a lower cutoff and control the largest length used.

\begin{corollary}\label{cor:powers}
Let $G$ have $n\ge1$ vertices.
\begin{enumerate}
\item For every real $T\ge4$ there are edge-disjoint cycles of power-of-two
length in
\[
 [T,\ C\max\{T,\log n/\log T\}]
\]
leaving at most $CnT$ edges uncovered, for an absolute $C$.
\item If $d=d(G)>1$, then for every $\varepsilon>0$ there are edge-disjoint
cycles of power-of-two length at most $(4+\varepsilon)\log n/\log d$
leaving $O(e(G)d^{-\varepsilon/(4+\varepsilon)})$ edges uncovered.
\end{enumerate}
\end{corollary}

\paragraph{One missing length.}
Erd\H os and Hajnal~\cite{EH} proposed measuring the abundance of
cycle lengths by the sum of their reciprocals. Gy\'arf\'as, Koml\'os
and Szemer\'edi~\cite{GKS} proved a lower bound of order $\log d$ for
graphs of average degree $d$. Liu and Montgomery~\cite{LM} obtained
the optimal leading constant $1/2$. For an exact extremal result on
this sum see Milojevi\'c, Montgomery, Pokrovskiy and Sudakov~\cite{MM}.
Write $H_{\rm ev}(G)=\sum_{\ell\in\EvenCyc(G)}1/\ell$.
As $k$ grows, the absence of a prescribed length $2k$ increases
the order of the least possible sum by a factor of $k$ in the
following range of average degrees.

\begin{corollary}\label{cor:harmonic}
For all $k\ge2$ and $d\ge C'k$, with $C'$ an absolute constant,
\[
 \inf_{\substack{d(G)\ge d\\C_{2k}\not\subseteq G}} H_{\rm ev}(G)
 =\Theta(k\log d).
\]
In fact every such graph has the interval in Theorem~\ref{th:main}
with $L>d^{c' k}$ for some absolute $c'>0$.
\end{corollary}

The lower bound comes from one interval, and graphs of large
girth give the upper bound.

\subsection{Organisation of the average degree argument}

We first derive the interval and the necessity of the growth condition.
Sections~\ref{sec:walk}--\ref{sec:end} prove Theorem~\ref{th:seq}
by induction. Section~\ref{sec:ambient} then uses the interval theorem
and the local estimates from that proof to establish
Theorem~\ref{th:ambient}. The extremal and Ramsey applications in
Section~\ref{sec:apps} use the statements in this section.
For the explicit upper range in Theorem~\ref{th:ramsey} we also
use the upper bound in Theorem~\ref{cor:turan}.

\subsection{Deductions and sharpness}\label{sec:deductions}

We prove the quantitative sequence theorem in Section~\ref{sec:end}.
Before outlining its proof, we explain why it gives precisely the
interval in Theorem~\ref{th:main}. The idea is to apply it to the
sequence of lengths \emph{missing} from a given graph.

\begin{proof}[Proof of Theorem~\ref{th:main} assuming Theorem~\ref{th:seq}]
\leavevmode\phantomsection\label{pf:th:main}%
Fix $C>\max\{4B,32\}$. Let $X$ be the largest even integer at most
$d/C_0$. For large $d$ we have $X\ge d/(2C_0)$ and
$\log X\ge(\log d)/2$. Suppose the asserted inclusion fails for every
even $L\ge X$. Failure at $X$ gives a missing even length between
$C\log X/\log d$ and $X$. Let $t$ be the largest such length, so $t\ge12$.

List all missing even lengths from $t$ onwards. The list is infinite
since $G$ is finite. For any two consecutive terms $a<b$, maximality
of $t$ gives $b-2\ge X$. Applying the assumed failure at $L=b-2$,
and using that $a$ is the last missing length before $b$, we get
\[
 a\ge C\frac{\log(b-2)}{\log d},\qquad
 \log b\le 2\log(b-2)\le\frac{2\log d}{C}\,a .
\]
Apply Theorem~\ref{th:seq} with $A=2\log d/C\ge1$ to this sequence.
As $C_0t\le d$ and $e^{BA}<d$, we obtain $d(G)<d$, a contradiction.
Thus $c=1/(2C_0)$ suffices.
\end{proof}

Conversely, Theorem~\ref{th:main} gives Theorem~\ref{th:seq} up to the
choice of absolute constants. Take $d\ge d_0$ with $cd\ge t$ and
$\log d\ge CA$. The last term $a\le L$ of the sequence exists. Its
successor exceeds $L$, so $a>\log L/A\ge C\log L/\log d$.

\begin{proof}[Proof of Theorem~\ref{th:criteria}(1) and sharpness]
\leavevmode\phantomsection\label{pf:criteriaA}%
Sufficiency follows by applying Theorem~\ref{th:seq} to the even
terms, using the extension to first terms below twelve.
For necessity we first construct graphs of arbitrarily large average
degree avoiding the even terms. A maximum cut then removes all odd
cycles at a cost of at most half the average degree. We use the
Erd\H os--Sachs theorem in the form given by
Reiher~\cite[Theorem~2.13]{Reiher}. For integers $d,g\ge4$ there
is a $d$-regular graph of girth greater than $g$ and order
\[
              n\le 4\sum_{i=0}^{g-1}(d-1)^i\le 4d^g .
\]
Here we apply the theorem with girth parameter $g+1$.
If the even part is finite, fix $g\ge4$ above all its terms and
let $d$ grow. Otherwise, for consecutive even terms $a<b$ with
$(\log b)/a$ sufficiently large, take $g=a$ and
$d=\lfloor b^{1/(2a)}\rfloor$. Then $n\le4\sqrt b<b$. Every cycle
length is strictly between $a$ and $b$, so no even term occurs.
Unbounded ratios give the required graphs in this case too.

We can see more precisely how large the exponential term must be
when the first term is allowed to be four. Let $A$ be large, let $b$
be the largest even integer at most $e^{4A}$, and take the sequence
$4,b,b+2,b+4,\ldots$. It satisfies \eqref{eq:growth}. Choose the
largest power of two $q$ for which $2q^2<b$. Let $\mathbb F_q$ denote the field of $q$ elements.
Form a bipartite graph
on the $q^2$ points of $\mathbb F_q^2$ and the $q^2$ lines of the
form $y=mx+c$, joining a point to a line when it lies on that line.
Every vertex has degree $q$. Two distinct points lie on at most one
common line, so there is no $C_4$. The order is less than $b$, and
thus the graph avoids the entire sequence. By maximality $8q^2\ge b$,
giving average degree at least $\sqrt{b/8}=\Omega(e^{2A})$.
Separately, $K_{t-1}$ shows that linear dependence on $t$ is necessary.

Finally let $d,g\to\infty$ with $g=o(d)$ in the Erd\H os--Sachs
construction. Every possible endpoint $cd\le L\le n$ satisfies
$\log L/\log d\le 2g$. A uniform left endpoint $o(\log L/\log d)$
would therefore require a cycle of length at most $g$, since $L>g$
and $g$ tends to infinity. This proves sharpness at the left endpoint
of Theorem~\ref{th:main}.
\end{proof}

\subsection{Outline of the proof}

The main difficulty is to find a specified length in a graph whose
order may be arbitrarily large compared with its average degree. If the
order $m$ is large enough in terms of $t$ and $A$, the first term $s$
of the sequence at least $(\log m)/(20A)$ satisfies
\[
             \frac{\log m}{20A}\le s\le m^{1/20}.
\]
The classical bound for $C_s$-free graphs then gives average degree
$O(s e^{40A})$. The factor $s$ can be arbitrarily large. To remove it we repeatedly
pass to smaller graphs, controlling the \emph{sum} of the losses in
density independently of the initial order.

Liu and Montgomery~\cite{LM} control the length of a path by finding
alternative routes whose lengths differ by two. We first obtain such
a choice locally, at every edge of a suitable subgraph. The difficulty
is to keep enough choices after the vertices used in earlier routes
have been excluded.

\paragraph{Short detours.}
Section~\ref{sec:walk} gives an edge deletion procedure. An edge survives
only if, even after deleting certain vertex sets, it admits two detours
of short odd lengths differing by two. A random walk estimate controls
the cost of all the deletions, including those that become possible
only after earlier deletions. For sufficiently large $d$,
Corollary~\ref{cor:robust} gives a spanning subgraph retaining all but $O(nd^{3/4})$ edges of
an $n$-vertex graph of average degree $d$. Each remaining edge lies
on two cycles of consecutive even lengths $O(\log n/\log d)$, even
after the deletion of up to $\lfloor\sqrt d\rfloor$ shortest paths
and up to $\lfloor\sqrt d\rfloor$ additional vertices, all avoiding
its endpoints.

\paragraph{From short cycles to prescribed lengths.}
Theorem~\ref{lem:close-geometry} explains how the local choices can
be used when the endpoints must stay fixed. The input is a family of
connected subgraphs that meet pairwise and cannot all be hit by a
small vertex set. After deleting vertices, the surviving members
share edges with one common block of their union. The block-cutvertex
tree shows that these blocks are nested. When short cycles link the
edges of a common block, we can change the suffix of a path without
disturbing a prescribed initial segment. Fixing one more edge at
each step allows us to approach a target length with a deficit of
at most $L-3$, where $L$ bounds the lengths of the short cycles.
An interval of alternative lengths on a disjoint part of the path
then removes the deficit.

For example, suppose that deleting any set of fewer than $s$
vertices leaves a connected subgraph of diameter at most $h$
containing more than half the original vertices. For $s\ge2$ and
every integer $4h+1\le t\le s+4h-1$ the original graph has a cycle
of length in $[t-4h+2,t]$. We prove this after
Theorem~\ref{lem:close-geometry}.

\paragraph{Reducing the order.}
In Section~\ref{sec:rank} we maximise a ratio with two factors
in its denominator. A function of graph distances controls the
sum over parts of an edge partition that keeps each short cycle
in one part. A second factor depends only on the total vertex
weight. Together they force all edges of the maximiser into one
class generated by short cycles. Even after deleting a small set of
vertices, one class still contains a majority of the original edges
under a maximum degree bound. In Section~\ref{sec:geometry}
we use detours inside such classes to change the length of a path by every
even amount in a long interval. This bounds the order of an extremal
subgraph in terms of the radius of the detours. Sections~\ref{sec:large}
and~\ref{sec:reduce} compare two radii, chosen so that the density loss
is summable. At the last step we treat a missing length above
$m^{1/20}$ separately, keeping the coefficient of $t$ independent
of $A$.

\paragraph{High degrees.}
The previous reduction needs a bound on the maximum degree. When most
edges meet vertices of very high degree, Section~\ref{sec:end} constructs
smaller graphs on these vertices. In one case every projected cycle
lifts to cycles of two lengths differing by two. In the other case the
incidence graph of a linear hypergraph appears. Separating the vertex
degrees there allows us to replace a projected edge by paths of three
lengths. We first choose the interiors of these paths, leaving
two choices at each end. Of the four possible pairs we use
one that has not yet been chosen. We skip a configuration only
if all four pairs have been used. Linearity bounds the number
of skipped configurations unless the resulting graph has a dense
subgraph.
We apply induction on the order of the graph simultaneously
over all sequences, since each projection changes the sequence.

\section{Short detours and local density}\label{sec:walk}

Sections~\ref{sec:walk}--\ref{sec:end} prove the theorem on sequences of even integers and give the estimates needed in Section~\ref{sec:ambient}.
In this section $s$ denotes a forbidden even cycle length, and $A$
controls the growth of a sequence of even integers or the order of
a graph missing $s$. In later sections we specify the parity of each
target when introducing it. In particular, a prescribed path length
in Section~\ref{sec:large} may be odd.

An edge on a short cycle can be replaced by the rest of that cycle.
For controlling lengths we need two such replacements, with lengths
differing by two. Moreover, after the first few replacements an entire
path may have to be avoided. We measure the cost of avoiding a set by
how many of its vertices can be reached at each distance.

\subsection{Deleting edges without two detours}

Fix $b\ge2$ and an integer $r\ge2$. For $v\notin W\subseteq V(J)$ let
$\fc_J(v,W,i)$ consist of the vertices of $W$ reachable from $v$ by a path
of length at most $i$ meeting $W$ only at its last vertex. We call these
vertices the first contacts with $W$. We impose the bound
\begin{equation}\label{eq:contact}
 |\fc_J(v,W,i)|\le b(i+1)\qquad(v\notin W,\ 1\le i\le r).
\end{equation}
For fixed $v$ the set on the left is $N_J(B_{J-W}^{i-1}(v))\cap W$.
Thus \eqref{eq:contact} is a finite-radius variant of the limited
contact condition of Liu and Montgomery~\cite[Definition~3.1]{LM}.
Write $\mathcal D_r(J)$ if, for every $xy\in E(J)$ and every $W$ missing
$x,y$ and satisfying \eqref{eq:contact} in $J$, the graph $J-W-xy$
has $x,y$-paths of lengths $2k-1,2k+1$ for some $2\le k<r$.
The two paths need not be internally disjoint.

In a current graph $X$ a deletion of $e=xy$ is \emph{free} if, for one
choice of end $x$, the induced ball $U_e=X[B_X^r(x)]$ contains a witness
$W_e\subseteq V(U_e)$ missing $x,y$ and satisfying
\eqref{eq:contact} in $U_e$, such that
$X-W_e$ has no pair of cycles through $e$ of lengths $2k,2k+2$ with
$2\le k<r$. All vertices of a cycle of length at most $2r$ through $e$
are within distance $r$ of $x$. Thus a witness to the failure of
$\mathcal D_r(X)$ can be intersected with the ball to give a free deletion.
More generally a free deletion remains free in any subgraph containing
$e$, even if we decrease $r$. Intersect $W_e$ with the new ball. Every
first-contact path in this ball is a first-contact path for $W_e$ in $U_e$,
and a pair of qualifying cycles in the new ball would also avoid $W_e$.
We allow arbitrary other edge deletions in a sequence when counting the
free ones.

\begin{lemma}\label{lem:walk}
In a graph of order $n\ge1$, the freely deleted edges of any sequence
form a graph of degeneracy at most $C b n^{32/r}$ for an absolute
constant $C$. In particular, this is at most $C'b$ when $n\le e^r$.
Here degeneracy is the maximum of the minimum degrees of nonempty subgraphs.
\end{lemma}
\begin{proof}
Put
\[
 \lambda=\min\{e^{-3},\tfrac12 n^{-1/r}\},\quad
 \alpha=10^{-10}\lambda^{16}/b,\quad
 D_*=16^4\lambda^{-16}/\alpha .
\]
Then $n\lambda^r\le 2^{-r}$ and $D_*\le Cb n^{32/r}$.
Suppose the free edges contain a nonempty subgraph $U$ with
$\delta(U)\ge D_*$. Rank its edges by deletion time, earlier edges first,
and fix the centre and the witness $W_e$ for each edge $e$ in the
graph just before its deletion. In particular, any collection of
edges of $U$ is still present at the first of their deletion times.
The walk itself will always run on the fixed graph $U$.

Call a walk in $U$ \emph{good} if it is a simple path, each
positive-length segment avoids the witness of its earliest edge,
and no $16$ consecutive edge ranks are strictly increasing or
strictly decreasing. A walk of length zero is good. Goodness
is preserved by reversal and by taking contiguous segments.
We use the simple random walk $(X_i)_{i\ge0}$ on $U$, which at
each step chooses a neighbour uniformly. Write $\Pr_v$ and
$\mathbb E_v$ for probability and expectation when $X_0=v$.

\paragraph{An upper bound with prescribed endpoints.}
Put
\[
 T_j=\max_{v,w\in V(U)}\Pr_v(\text{the first $j$ steps are good and end at $w$}).
\]
We claim
\begin{equation}\label{eq:walkupper}
 T_j\le\alpha\lambda^j/j^4\qquad(1\le j\le r).
\end{equation}
For $1\le j\le16$ the probability of reaching any prescribed
vertex in the last step is at most $1/D_*$, regardless of the
penultimate vertex. Thus $T_j\le1/D_*\le\alpha\lambda^j/j^4$.
For $17\le j\le r$ assume the claim for all shorter walks.
We first bound a family of paths for which one particular cycle
length is missing. We will then show that every good $j$-step
walk has a suffix in one of these families.

For $j-15\le t\le j$ and ordered ends $v,w$, take all good paths of
length $t$ from $v$ to $w$ whose earliest edge $e$ was on no $2t$-cycle
avoiding $W_e$ at its deletion. Write $\xi$ for their total walk
probability from $v$. Consider ordered pairs of these paths with product
weights. If their interiors are disjoint, they share no edge, and at
the earlier of the two earliest deletions both paths are present.
Their union is a $2t$-cycle through that edge. Since $t\le r$, the entire
cycle is in the ball used to test that deletion. The path with the earlier
edge avoids its witness by goodness. Thus the other path meets that
witness at an internal vertex.

We describe how to order each pair for counting. Write
$h_c=\min\{c,t-c\}$ for the distance of position $c$ to the
nearer end. If the paths have a common internal vertex, choose
one such vertex. Order the paths so that its positions $a,c$
on the first and second paths satisfy $h_a\le h_c$. For a fixed
first path and a fixed $c$, the common vertex must then occur
among its first or last $h_c$ internal vertices. This gives at
most $2h_c$ possibilities, including when the two paths coincide.
For pairs with disjoint interiors put the earlier path first. On the
second path take a first witness contact from the nearer end, by
choosing a hit closest to either end (use the start at a midpoint).
At position $c$ there are at most
$b(h_c+1)$ possibilities by \eqref{eq:contact}: the path is in the test
ball as part of the cycle. In either case, for a specified vertex
at position $c$ the total probability of all good second paths
through it is at most $T_cT_{t-c}$. Indeed we may require only
that the portions on either side be good and use the Markov
property at time $c$. This counts a larger family, without
conditioning on the order chosen for the two paths. Allowing
both orders, we obtain
\[
 \xi^2\le 2\xi\sum_{c=1}^{t-1}(2h_c+b(h_c+1))T_cT_{t-c}
 \le\frac{1000b\xi\alpha^2\lambda^t}{t^4},
\]
since $\max(c,t-c)\ge t/2$ and each $h_c$ occurs at most twice.
More explicitly, $2h+b(h+1)\le3bh$ for $h\ge1$ and $b\ge2$,
so the coefficient after division by $b\xi\alpha^2\lambda^t/t^4$
when $\xi>0$ is at most $192\sum_{h\ge1}h^{-3}<1000$.
The bound for $\xi=0$ is immediate.

\paragraph{Finding a suitable suffix.}
Consider the $16$ suffixes obtained by removing $0,\ldots,15$
initial edges of a good $j$-step path. The shortest has length
at least two. At least one suffix belongs to the family just
bounded for its own endpoints and length.
Otherwise adjacent suffixes of lengths $t,t-1$ cannot have the same
earliest edge, since at its deletion it would have cycles of lengths
$2t,2t-2$ avoiding the same witness, and $2\le t-1<r$.
Hence each of the first $15$ suffixes starts with its earliest edge,
forcing the first $16$ ranks to increase. Indeed, at each of the
first $15$ positions its edge precedes every edge to its right in
deletion order, in particular its immediate successor.

For each $i\in\{0,\ldots,15\}$ put $t=j-i$. For fixed initial
vertex $v$ and terminal vertex $w$, condition only on $X_i$.
The suffix bound holds for every value of $X_i$. Multiplying
it by $\Pr_v(X_i=u)$ and summing over $u$ introduces no loss,
since these probabilities sum to one. Summing over the $16$
choices of $i$ and using $j/t\le16$ gives \eqref{eq:walkupper},
since
\[
 T_j\le 16^5\cdot1000b\alpha^2\lambda^{j-15}/j^4
 \le\alpha\lambda^j/j^4 .
\]

\paragraph{A lower bound for good walks.}
The upper bound gives $nT_r\le n\alpha\lambda^r/r^4$ for the
probability of a good $r$-step walk from any vertex. We show that
some starting vertex has probability at least $z^{-r}$, where
$z=21/20$.

For now start the walk in the stationary distribution
$\pi(v)=d_U(v)/(2e(U))$. Write $\Pr$ and $\mathbb E$ for this law.
Each oriented edge is equally likely at the first step, and the
law of a walk of any fixed length is invariant under reversal.
For $2\le j\le r$ let $E_j$ be the event that the first $j$ steps
fail goodness but every proper contiguous segment is good. We claim
\[
 \Pr(E_j)\le(1+2bj)T_{j-1}+\mathbf1_{\{j=16\}}2^{-13/2}.
\]
If a vertex repeats, minimality forces $X_j=X_0$. Conditional
on the first step the remaining $j-1$ steps must form a good
walk back to $X_0$, an event of probability at most $T_{j-1}$.

Otherwise the walk is simple. If a witness condition fails, the
offending segment must be the whole path. The segment spanned by
its earliest edge and a visit to that edge's witness is itself bad.
Thus, up to reversal, the first edge is earliest and the last
vertex is the first visit to its witness. All path edges were
present at this deletion. As the test centre is one of $X_0,X_1$
and $j\le r$, the whole path lies in its test ball. Given the
first step, the first-contact bound from $X_1$ at radius $j-1$
allows at most $bj$ last vertices. The remaining segment must
be good, giving at most $bjT_{j-1}$ for this order. Reversal
gives the same bound for the other order.

Finally a monotone run can be a minimal obstruction only for
$j=16$. Let $a_i(uv)$ be the probability, having just
traversed $uv$, that the next $i$ steps continue to increase in rank.
Thus $a_0=1$. Writing $d_v=d_U(v)$ and comparing edges by rank,
\[
 a_i(uv)=d_v^{-1}\sum_{w:\,vw>uv} a_{i-1}(vw),\qquad
 \sum_{u\sim v}a_i(uv)^2\le
 \frac{\binom{d_v}{2}}{d_v^2}\sum_{w\sim v}a_{i-1}(vw)^2 .
\]
Indeed apply Cauchy--Schwarz to each sum, enlarge the sum of squares
to all neighbours, and count increasing pairs at $v$. Summing over $v$
bounds each mean square by half the preceding one. The probability of $16$ increasing
ranks is the mean of $a_{15}$, at most $2^{-15/2}$. Reversal doubles
this bound, proving the claim.

By \eqref{eq:walkupper} and $j/(j-1)^4\le2$,
\[
 \sum_{j=2}^r z^j\Pr(E_j)
 \le 5zb\alpha\,\frac{z\lambda}{1-z\lambda}
       +z^{16}2^{-13/2}<0.03.
\]
\paragraph{Counting extensions of good walks.}
For real functions on $V(U)$ define
\[
 A(g,h)=\mathbb E\left[g(X_0)\left(h(X_0)-zh(X_1)
       +\sum_{j=2}^r z^j\mathbf1_{E_j}h(X_j)\right)\right].
\]
The form is symmetric since the events $E_j$ are invariant under
reversal. The preceding estimate gives $A(1,1)<1-z+0.03<0$.
Choose $g$ minimising $A(g,g)$ on the compact cube $0\le g\le1$.
Then $S=\{v:g(v)>0\}$ is nonempty. For any nonnegative $h$
supported on $S$, the vector $g-\epsilon h$ is in the cube for
all sufficiently small $\epsilon>0$. Expanding
$A(g-\epsilon h,g-\epsilon h)\ge A(g,g)$ and using symmetry gives
$A(g,h)\le0$.

Let $G_i$ be the event that the walk through time $i$ is good
and stays entirely in $S$, including its starting vertex. Take
\[
                   h(v)=\sum_{i=0}^{r-1}z^i\Pr_v(G_i).
\]
This function is nonnegative and supported on $S$. Fix $v\in S$.
The quantity $z\mathbb E_v h(X_1)$ counts walks of lengths
$1,\ldots,r$ whose suffix after the first step is good and stays
in $S$, each weighted by its probability times $z$ to its length.
Those good on the whole walk contribute exactly
\[
                     h(v)-1+z^r\Pr_v(G_r).
\]
Here the missing length-zero term is one because $v\in S$.

For any remaining walk let $j$ be the length of its shortest
bad prefix. Every proper segment of this prefix is good, either
by minimality or because it lies in the good suffix. Thus $E_j$
occurs. The portion after time $j$ is good, stays in $S$ and
has length at most $r-j$. Counting every such continuation,
even if it would spoil the suffix starting at time one, gives
an upper bound. By the Markov property at the fixed time $j$,
this bound is $z^j\mathbb E_v[\mathbf1_{E_j}h(X_j)]$, since
$h$ allows all continuation lengths through $r-1$. Hence
\[
 z\mathbb E_v h(X_1)
 \le h(v)-1+z^r\Pr_v(G_r)
      +\sum_{j=2}^r z^j\mathbb E_v[\mathbf1_{E_j}h(X_j)] .
\]
Multiply by $\pi(v)g(v)$ and sum over $v\in S$. We obtain
\[
 0\ge A(g,h)\ge
 \sum_{v\in S}\pi(v)g(v)\big(1-z^r\Pr_v(G_r)\big).
\]
All the weights on this nonempty set are positive. Thus
$\Pr_v(G_r)\ge z^{-r}$ for some $v$. This is impossible since
\[
 z^r\Pr_v(G_r)\le z^r nT_r
       \le \alpha (z/2)^r/r^4<1 .
\]
\end{proof}

Here is a consequence in which the same subgraph works for every remaining
edge. The paths that may be deleted can be arbitrarily long.

\begin{corollary}\label{cor:robust}
Let $G$ have order $n$ and sufficiently large average degree $d$. There
is a spanning subgraph $H$ with $e(G)-e(H)=O(nd^{3/4})$ such that the
following holds. For each $xy\in E(H)$, delete the union of at most
$\lfloor\sqrt d\rfloor$ geodesics of $H$ and at most
$\lfloor\sqrt d\rfloor$ further vertices, missing $x,y$. In the resulting
graph there are two cycles through $xy$ of consecutive even lengths at most
$2\lceil128\log n/\log d\rceil$.
\end{corollary}
\begin{proof}
Take $r=\lceil128\log n/\log d\rceil$ and $b=3\sqrt d$. Delete free
edges until no further deletion is possible. The loss is at most
$Cb n^{1+32/r}=O(nd^{3/4})$ by Lemma~\ref{lem:walk}. Two vertices of a
geodesic in a ball of radius $i$ have distance at most $2i$ along it.
Thus the indicated union meets every such ball in at most
$(2i+2)\sqrt d$ vertices and satisfies \eqref{eq:contact}. Failure at
an edge would make it free.
\end{proof}

\subsection{From small subgraphs to the whole graph}
The key input about breadth-first search (BFS) levels is due to
Pikhurko~\cite[Claim~3.1]{Pik}. Let $s=2h\ge4$. In a $C_s$-free graph
take BFS levels $L_i$ from any root. For $0\le i<h$ the bipartite
graph formed by the edges between $L_i$ and $L_{i+1}$ contains no
cycle of length at least $s$ with a chord. The assertion at $i=0$
is immediate. For $s=4$ each vertex of $L_2$ has at most one
predecessor, which also gives the assertion directly. The proof of
the two-level assertion uses the BFS tree and exclusion of $C_s$,
so it applies anew inside any subgraph, with its own BFS levels.

Here is how a bound between levels gives a bound for the whole graph.
Let $F$ be bipartite and give each vertex weight at least one. Write
$\mu(X)$ for the sum of the weights on a set $X$, and $\mu(F)$ for
$\mu(V(F))$. Suppose that in every subgraph, for every choice of
BFS root and all $0\le i<h$, we have
\[
                 e(L_i,L_{i+1})\le a\mu(L_i\cup L_{i+1}).
\]
Then
\begin{equation}\label{eq:weightedlayers}
                 e(F)\le 2a(1+\mu(F)^{1/h})\mu(F).
\end{equation}
Indeed, if $F$ has an edge, repeatedly remove vertices of current
degree less than $e(F)/\mu(F)$ times their weight. Summing over the
removed vertices shows that some edges remain. In the remaining
graph fix a root and write $b_j$ for the mass of its radius-$j$ ball.
Every edge in the component joins consecutive levels by bipartiteness.
Thus for $1\le j\le h$,
\[
 \frac{e(F)}{\mu(F)}b_{j-1}
 \le 2\sum_{i=0}^{j-1}e(L_i,L_{i+1})
 \le 2a(b_{j-1}+b_j).
\]
Failure of \eqref{eq:weightedlayers} would give
$b_j/b_{j-1}>\mu(F)^{1/h}$ at every step, contradicting $b_h\le\mu(F)$
and $b_0\ge1$.

For any graph $Q$ with at least one vertex and integer $s\ge4$ put
\[
             D_s(Q)=\max_{\substack{Y\subseteq Q\\1\le |Y|\le s}}
                          \frac{e(Y)}{|Y|}.
\]
The first assertion below applies to both parities of $s$.

\begin{lemma}\label{lem:local}
\leavevmode
\begin{enumerate}
\item If $Q$ is nonempty and contains no cycle of length at least $s$ with a chord,
then $e(Q)\le4D_s(Q)|Q|$.
\item Every bipartite $C_s$-free graph $F$ of order $m\ge1$, for
even $s\ge4$, satisfies
\begin{equation}\label{eq:local}
                 d(F)\le16(1+m^{2/s})D_s(F).
\end{equation}
\end{enumerate}
\end{lemma}
\begin{proof}
For (1) suppose $Q$ has an edge, so $D_s(Q)\ge1/2$. We remove
nonempty sets of vertices, losing at most $4D_s(Q)$ edges per
removed vertex on average. In the current graph $H$ we may delete
a vertex of degree at most two whenever one exists.

Otherwise take a longest path in $H$ and fix one end. Write $R$ for
all possible other ends obtained by P\'osa rotations, including the
original end. A rotation joins the moving end to a nonconsecutive
vertex of the path and reverses the intervening tail, deleting the
old edge from that vertex towards the moving end. By
Pokrovskiy and Sudakov~\cite[Lemma~2.1]{PS},
\[
   |N_H(R)|\le2|R|,\qquad
   R\cup N_H(R)\ \text{is contained in the vertex set of a cycle }C.
\]
In their notation we use the full set of ending vertices, which is
connected under rotations by definition. Every neighbour of each
vertex of $R$ lies on $C$. Since $\delta(H)\ge3$, at least one of
the incident edges at such a vertex is a chord of $C$. Thus $|C|<s$.
All edges lost on removing $R$ lie in $H[R\cup N_H(R)]$, so their
number is at most $3D_s(Q)|R|$. Summing the deletion costs proves (1).

For (2), Pikhurko's result and (1) give, in every subgraph of $F$,
\begin{equation}\label{eq:layer}
        e(L_i,L_{i+1})\le4D_s(F)(|L_i|+|L_{i+1}|)
                     \qquad(0\le i<s/2).
\end{equation}
This also holds for empty levels. Apply \eqref{eq:weightedlayers}
with unit weights and $a=4D_s(F)$, and multiply by $2/m$.
\end{proof}

\begin{lemma}\label{lem:asym}
Let $s\ge4$ be even and $A\ge1$. If $F$ is bipartite with parts $U,Y$,
misses $C_s$ and $C_4$, and has order $m\le e^{20As}$, then
\[
 e(F)\le8(1+e^{40A})(|U|+s|Y|).
\]
\end{lemma}
\begin{proof}
Give each vertex in $U$ weight one and each vertex in $Y$ weight $s$.
We show that the graph between consecutive levels in the range
$i<s/2$ has at most twice its total vertex weight in edges. The
argument applies in every subgraph of $F$.

In this graph repeatedly remove a vertex in $U$ of degree at most
two or a vertex in $Y$ of degree less than $s$. Suppose some graph
$H$ remains. Among paths in $H$ with both ends in $Y$, choose
one of maximum length and call it $P$. Fix an end $y$. There are
at most $s/2$ neighbours of $y$ on
$P$. Indeed, if there were more, the edge to the farthest one would
close a cycle of length at least $s$, with another edge from $y$ as
a chord, contrary to Pikhurko's result.

Now consider a neighbour $u$ of $y$ outside $P$. Its at least two
other neighbours all belong to $P$, since otherwise we could extend
$P$ by two edges. They are at distance less than $s-2$ along $P$
from $y$. Otherwise closing the segment to the farthest of them
through $u$ would give a cycle of length at least $s$ with a chord
from $u$ to another such neighbour. There are fewer than $s/2$
vertices of $Y$ at positive distance less than $s-2$ from $y$ on
$P$. Different choices of $u$ cannot share one of them, since that
would give a $C_4$. Hence $d_H(y)<s$, a contradiction.

Each deletion costs at most twice the weight of its vertex. Apply
\eqref{eq:weightedlayers} with $a=2$ and use
$\mu(F)^{2/s}\le(sm)^{2/s}\le2e^{40A}$.
\end{proof}

\begin{lemma}\label{lem:deletion}
Let $s\ge4$ be even, $A>0$ and $r\ge\lceil\log s\rceil$.
In any deletion sequence in a bipartite $C_s$-free graph of order
$m\le e^{20As}$ at most $C_A bm$ edges are deleted for free, where
$C_A=64C'(1+e^{80A})$, with $C'$ as in Lemma~\ref{lem:walk}. They
form a graph of degeneracy at most
$\lceil2C_A b\rceil$. If no free deletion is possible in the current
graph $J$, then $\mathcal D_r(J)$ holds.
\end{lemma}
\begin{proof}
In any subgraph of the freely deleted edges the same chronological
deletions are free by restriction. Those subgraphs of order at most $s$
have at most $C'b$ edges per vertex by Lemma~\ref{lem:walk}.
Apply \eqref{eq:local} to every subgraph, using $m^{2/s}\le e^{40A}\le e^{80A}$.
This gives both bounds. The last assertion follows by restricting any
global witness to the test ball.
\end{proof}

\subsection{Deletion costs}
Let $\varphi_r(X)$ denote the maximum number of successive free deletions
starting from $X$, with no other deletions allowed. Thus
$\varphi_{r'}(X)\le\varphi_r(X)$ for $r'\ge r$, with the same contact
constant $b$ throughout. Define
\[
 c_r(X)=e(X)-\max_{Z\subseteq E(X)}
 \big(\varphi_r(X-Z)-|Z|\big).
\]
This is the minimum cost of paying two for each edge of an initial deleted
set, performing a sequence of free deletions, and paying one for each
remaining edge. In particular
\begin{equation}\label{eq:cost}
 c_r(X)\le2|Z|+c_r(X-Z),\qquad
 c_r(X)\le c_r(X-e)\quad\text{if $e$ is free in $X$}.
\end{equation}
The first bound includes $Z$ among the initial payments. For the second,
pay first for the optimal initial set in $X-e$, delete $e$ for free by
restriction and continue as in $X-e$. For every subgraph $X$ of a graph
as in Lemma~\ref{lem:deletion} we have
\begin{equation}\label{eq:costbound}
 e(X)-C_A b|X|\le c_r(X)\le e(X).
\end{equation}

\begin{lemma}\label{lem:parts}
If the edges of $X$ are partitioned into parts $B$ and each cycle of
length at most $4r$ lies in one part, then $c_r(X)\le\sum_B c_r(B)$.
\end{lemma}
\begin{proof}
Unite the optimal initial paid sets and perform the free sequences of the
parts successively, deferring the unit payments. At a free deletion in a
part $B$ write $X,B$ for the graphs still present. Let $x$ be the specified
endpoint, $W$ the witness and $U=B_B^r(x)$, $U'=B_X^r(x)$. All cycles
of length at most $2r$ through the edge lie in $B$. We verify
\eqref{eq:contact} for $W$ in $X[U']$.

Any simple ambient path of length at most $2r$ between vertices of $W$
lies in $B$. Its ends have a route of length at most $2r$ in $B$ via $x$,
and any outside edge of the path would be on a mixed cycle of length at
most $4r$ in the union. Indeed removing that edge still leaves its ends
connected, and the path alone is acyclic.

For $v\in U'\setminus W$ and $i\le r$, grow a BFS tree from $v$ outside
$W$ in $X[U']$ and attach all first contacts within $i$ steps as leaves
at their shortest first-contact distances. If there are at least two,
trim to the minimal subtree spanning them. Each remaining edge lies on a
path between contacts of length at most $2i$, hence belongs to $B$. Each
remaining vertex has a route in $B$ to $x$ of length at most $3r$ via a
contact. Its ambient shortest path to $x$ has length at most $r$, so
the same mixed-cycle argument puts that path in $B$. Thus the subtree
lies in $B[U]$. The lowest common ancestor of the contacts in the original
tree belongs to the subtree, lies outside $W$ and sees them all within
$i$ steps in $B[U]$. This gives the required bound, which is immediate
for at most one contact. Each proposed free deletion in a part is
therefore free in the whole graph, proving the cost inequality.
\end{proof}

\section{Weighted extremal subgraphs}\label{sec:rank}

Fix $A\ge1$. For the extremal arguments of this part we put
\begin{equation}\label{eq:rankconstants}
 \begin{gathered}
  \Lambda=10^9(A+1),\qquad q=\exp(-\Lambda),\qquad
  f(t)=2-\frac{1}{\sqrt{\log(\mathrm e t)}}\quad(t\ge1),\\
  b=256,\qquad w=\max\{2,4C_A b\} .
 \end{gathered}
\end{equation}
Here $\mathrm e$ denotes the base of the natural logarithm and $C_A$
is the constant of Lemma~\ref{lem:deletion}. In particular $q^{-1}$,
$w$ and $C_A b$ are at most $\exp(O(A))$.

Our aim is to extract a dense subgraph whose edges can be joined to
one another by chains of short cycles. We will also need such chains
after we delete a small set of vertices. The difficulty is that
different classes of edges may use many of the same vertices.

To handle this overlap, we replace the order of a graph by a function
of the distances between its vertices. On graphs of large minimum
degree the two quantities are close. The advantage of the distance
function is that we can sum it over the classes with very little
loss, even when their vertex sets overlap. We also use a factor
depending on the total weight of the vertices. This ensures that
any class close to attaining the maximum must carry nearly all the
vertex weight.

\subsection{A distance function and edge partitions}

The definitions and the partition estimate in this subsection
are valid for every $0<q<1$. We return to the particular choice in
\eqref{eq:rankconstants} when selecting an extremal subgraph.
Define the symmetric matrix $K_F$ and the numbers $M(F),\rho(F)$ by
\[
 K_F(x,y)=q^{\dist_F(x,y)},\qquad q^\infty=0,
\]
\[
 M(F)=\max_{z\in[0,\infty)^{V(F)}}
       \left(2\sum_{v\in V(F)}z_v-z^\top K_Fz\right),
 \qquad \rho(F)=|F|-M(F).
\]
On a connected graph, $M(F)$ is the maximum diversity of the metric
space with distance $(-\log q)\dist_F$ in the terminology of
Leinster and Meckes~\cite[Equation~(3.7)]{LMec}. Indeed, writing
$z=t p$ with $p$ a probability vector and maximising over $t\ge0$
gives $1/(p^\top K_Fp)$. On a disconnected graph the expression
splits over the components. We use the complementary quantity
$\rho(F)$ and call it the rank of $F$ in this proof.

For a nonnegative
vector $z$ the quadratic term is at least $\sum_v z_v^2$, so a
maximiser exists. At a maximiser, increasing any one coordinate
cannot give a positive directional derivative. At a positive
coordinate we can vary the coordinate in both directions. Thus
\[
 (K_Fz)_v\ge1,\qquad (K_Fz)_v=1\quad\text{if }z_v>0.
\]
In particular $0\le z_v\le1$, and multiplying the equality by $z_v$
and summing gives $z^\top K_Fz=\sum_v z_v$. Hence
$M(F)=\sum_v z_v$ and $0\le\rho(F)\le|F|$.
Adding edges can only increase $K_F$ entrywise, so $\rho$ is
monotone under edge addition. Adding an isolated vertex increases
$M$ by precisely one and leaves $\rho$ unchanged. For the graph
with one edge, direct maximisation at $z_1=z_2=1/(1+q)$ gives
$\rho(K_2)=2q/(1+q)\ge q$.

Every closed neighbourhood has total $z$-mass at most $q^{-2}$.
Indeed, if it contains a vertex $v$ of positive mass, all its vertices
are within distance two of $v$ and $(K_Fz)_v=1$. Summing the bound
over the centres of the neighbourhoods counts each vertex $v$ exactly
$d_F(v)+1$ times. Thus for every nonempty $F$,
\begin{equation}\label{eq:massrank}
 M(F)\le\frac{|F|}{q^2(\delta(F)+1)} .
\end{equation}
For $J\subseteq F$ the quadratic form of $K_J$ on the restriction of $z$
to $V(J)$ is at most $\sum_{v\in V(J)}z_v(K_Fz)_v=\sum_{v\in V(J)}z_v$.
Testing this restriction in the definition of $M(J)$ gives
\begin{equation}\label{eq:restRank}
 \rho(J)\le \sum_{v\in V(J)}(1-z_v).
\end{equation}

\begin{lemma}\label{lem:rankparts}
Partition the edges of an $m$-vertex graph $F$ into nonempty parts $B$,
each viewed as a graph on its endpoints. If every cycle of length at most
$2R$ lies in a single part, where $R\ge1$ is an integer, then
\[
 \sum_B \rho(B)\le \rho(F)+2e(F)m^2q^{R+1}
                 \le \rho(F)+m^4q^{R+1}.
\]
When every cycle lies in a single part the error can be omitted.
\end{lemma}

\begin{proof}
Let $z$ be a maximiser for $F$ and $s_v=(K_Fz)_v$, so $s_v\ge1$
and $z_v/s_v=z_v$. For each target $t$ choose one breadth-first tree of
its component rooted at $t$, common to all parts. Call a vertex of $B$
in that component an exit for $t$ if it is $t$ or its parent edge lies
outside $B$. Put
\[
 y^B_v=\sum_{t:\ v\text{ is an exit for }t\text{ in }B}
                 q^{\dist_F(v,t)}z_t\qquad(v\in V(B)).
\]
For fixed $v$ each target $t\ne v$ in its component is omitted in exactly
one incident part, the one containing the parent edge. The target $v$
itself contributes to all incident parts. Thus
\begin{equation}\label{eq:rankexit}
 \sum_{B:\,v\in V(B)}(s_v-y^B_v)=s_v-z_v .
\end{equation}

Fix $B$, $v\in V(B)$ and a target $t$ in the same component of $F$.
Follow the tree path from $v$ to $t$ until its first exit $a$.
The segment up to $a$ lies in $B$, so
$\dist_B(v,a)+\dist_F(a,t)=\dist_F(v,t)$.
Every other exit $a'$ for $t$ in $B$ satisfies
\[
 \dist_B(v,a')+\dist_F(a',t)\ge R+1 .
\]
Otherwise both sums are at most $R$, by the triangle inequality.
Join $a,a'$ in $B$ using a simple
path in the union of the two shortest routes to $v$ in $B$, and also by
their path in the tree rooted at $t$. The sum of the path lengths is at
most $2R$. The tree path uses a parent edge outside $B$ at an endpoint
different from the lowest common ancestor. This edge belongs to a cycle
in the union, since its ends remain joined after its removal. The cycle
also uses an edge of $B$ since the tree is acyclic, a contradiction.

For fixed $B,v$, expand $(K_B y^B)_v$ by targets and exits. First exits
contribute $s_v$ in total. Each of the at most $m^2$ remaining terms
is at most $q^{R+1}$, including the zero terms from other components.
Write $y=y^B$ and put
\[
             t_v=(K_By)_v=s_v+E_v,\qquad a_v=\frac{y_v}{t_v}.
\]
Here $E_v$ is the contribution from exits other than the first
and satisfies $0\le E_v\le m^2q^{R+1}$. In particular
$t_v\ge s_v\ge1$ and $0\le a_v\le1$, since $y_v\le s_v$.
We use the full row sum $t_v$ in the denominator. Symmetry and
$2/(t_vt_j)\le t_v^{-2}+t_j^{-2}$ give
\[
 \begin{aligned}
 a^\top K_B a
   &\le \sum_{v\in V(B)}\frac{y_v}{t_v^2}(K_By)_v
    =\sum_{v\in V(B)}a_v .
 \end{aligned}
\]
Testing $a$ in the definition of $M(B)$ yields $M(B)\ge\sum_v a_v$.
To compare different parts at $v$ we now return to the common
denominator $s_v$. Since $y_v/s_v-a_v=a_vE_v/s_v$, we obtain
\[
 \rho(B)\le\sum_{v\in V(B)}(1-y_v/s_v)+\delta_B,\qquad
 \delta_B=\sum_{v\in V(B)}\frac{a_v E_v}{s_v}.
\]
By \eqref{eq:rankexit} the main terms at $v$ sum to
$1-z_v/s_v=1-z_v$, including the case of an isolate. Hence
their total is $\rho(F)$. The bound on $E_v$ gives
$\delta_B\le |B|m^2q^{R+1}$. Each vertex of $B$ is incident with
an edge of $B$, so $\sum_B |B|\le 2\sum_B e(B)=2e(F)\le m^2$.
This gives both inequalities. For the final assertion take
$R\to\infty$.
\end{proof}

\paragraph{Summing the errors before taking a maximum.}\phantomsection\label{par:exitbound}
Under the hypotheses of Lemma~\ref{lem:rankparts} we also have
\begin{equation}\label{eq:exitbound}
 \sum_B\rho(B)\le\rho(F)+M(F)q^R\sum_B |B|^{3/2}
              \le\rho(F)+2e(F)m^{3/2}q^R .
\end{equation}
This estimate is useful for $q\sqrt m>1$. It requires no bound
on the maximum degree. We keep the trees, vectors and notation
of the proof above and estimate $\delta_B$ after summing over
all starting vertices of $B$.

Consider a nonzero term of $E_v$ with target $t$ and exit $w$.
Write $h=\dist_F(w,t)$ and $j=\dist_B(v,w)$, so $j+h>R$.
If $h\le R$, follow a fixed shortest $B$-path from $w$ towards $v$
for $R-h$ steps and denote the resulting vertex by $u$.
If $h>R$, take $u=w$. In both cases
\[
                        q^{j+h}z_t\le q^R K_B(v,u)z_t.
\]
For fixed $v$ the pair $(u,t)$ determines $w$. Indeed, in the
first case $\dist_B(u,w)+\dist_F(w,t)=R$. By the first-exit
property with starting vertex $u$, the only possible $w$ is the
first exit on the fixed tree path from $u$ to $t$. We also have
$\dist_F(u,t)\le R$, whereas in the
second case $\dist_F(u,t)>R$ and $w=u$. These two cases therefore
cannot produce the same pair.

Summing over targets for each $u$ and using $\sum_t z_t=M(F)$
now gives
\[
                E_v\le M(F)q^R\sum_{u\in V(B)}K_B(v,u).
\]
To sum against $a_v$ we only need a bound on $(K_Ba)_u$.
The triangle inequality for distances in $B$ gives
$K_B(i,u)K_B(u,j)\le K_B(i,j)$, also when some distances
are infinite. Therefore
\[
 \big((K_Ba)_u\big)^2
   =\sum_{i,j\in V(B)}a_i a_j K_B(i,u)K_B(u,j)
   \le a^\top K_Ba\le\sum_{v\in V(B)}a_v\le |B|.
\]
Since $s_v\ge1$, it follows by symmetry that
\[
 \delta_B\le\sum_{v\in V(B)}a_v E_v
        \le M(F)q^R\sum_{u\in V(B)}(K_Ba)_u
        \le M(F)q^R |B|^{3/2}.
\]
This proves the first inequality in \eqref{eq:exitbound}. For
the second use $M(F)\le m$, $|B|\le m$ and
$\sum_B |B|\le 2e(F)$.

The distinction between counting vertices and counting edges is
useful here. The estimate \eqref{eq:exitbound} controls the sum of
the values of $\rho$ over the parts. If instead each part has bounded
degeneracy and we only seek a bound on $e(F)$, we can use the first
edge of each tree path directly. We do this in
Section~\ref{sec:classes} without using \eqref{eq:exitbound}.

\paragraph{Deleting a vertex.}
Restoring a nonisolated vertex first with just one incident edge adds
a bridge. Applying the exact bound to this edge and the rest, then
restoring the other edges, shows that deleting a vertex of positive
degree lowers $\rho$ by at least $q$. Applying the exact bound to the
individual edges of a spanning forest gives $\rho(F)\ge q|F|/2$ if $F$
has no isolated vertices. Indeed, such a spanning forest has at least
$|F|/2$ edges, as each of its components has at least two vertices.

\subsection{Two vertex weights}

Let $F$ be bipartite with a fixed bipartition into sets $U,Y$ and let
$W\ge1$. All subgraphs inherit these sides and the same value of $W$.
We require $F$ to be $C_4$-free when $W>1$. Here $N_F(v)$ denotes
the set of neighbours of a vertex $v$. For a vertex set $X$ write
\[
 \mu(X)=|X\cap U|+W|X\cap Y|,\qquad \nu(X)=\mu(X)/W.
\]
The notation $\mu(F),\nu(F)$ means $\mu(V(F)),\nu(V(F))$. We refer to
$\nu(X)$ as the mass of $X$, so that each vertex of $U$ has mass $1/W$
and a vertex of $Y$ has mass one. The shadow $P_Y(F)$ is the simple
graph on $V(F)\cap Y$ in which two distinct vertices are adjacent
if they have a common neighbour in $F$. Set
\[
 r_W(F)=\rho(F)+(W-1)\rho(P_Y(F)).
\]
When $e(F)>0$ define
\begin{equation}\label{eq:factor}
 p(F)=f(\nu(F)),\qquad h_W(F)=r_W(F)p(F).
\end{equation}
For an edgeless graph set $h_W(F)=0$. The factor $p(F)$ is needed
only when $F$ has an edge, in which case $\nu(F)\ge1$ and
$1\le p(F)<2$. Both $r_W$ and $h_W$ are monotone under inclusion.
We have $r_W(F)\le h_W(F)\le 2\mu(F)$, and when $F$ has no isolated
vertices, $r_W(F)\ge q|F|/2$.

If the edges are partitioned into parts $B$ and all cycles of length at
most $4R$ lie in individual parts, then
\begin{equation}\label{eq:weightrankparts}
 \sum_B r_W(B)\le r_W(F)+W|F|^4q^{R+1}.
\end{equation}
Indeed, Lemma~\ref{lem:rankparts} handles the first term. For $W>1$
the ends of each edge in $P_Y(F)$ have a unique common neighbour in
$F$, which we use as the edge label. Thus the graphs $P_Y(B)$ are
edge-disjoint. They may omit shadow edges whose underlying two-edge
paths meet different parts. Every cycle of length at most $2R$ in
their union lies in one of them. To see this, consecutive edges of equal
label come from the same part since the underlying two-edge paths share
an edge. Unless all labels are equal, replace each maximal cyclic run
of equal labels by the two-edge path through its label between the ends
of the run. This gives a closed trail of length at most $4R$. Indeed, although
labels may repeat, each retained vertex of $Y$ occurs just once and
has distinct adjacent labels, so no edge repeats.
Decompose the trail into simple cycles. Each cycle is confined to one
part and at every retained vertex in $Y$ both incident edges are in the
same cycle of the decomposition. Thus successive runs are in the same
part. Apply Lemma~\ref{lem:rankparts} to this union, ignoring isolates,
and use monotonicity in $P_Y(F)$.

\subsection{Maximisation and recovery}

In a bipartite input graph let $P$ be a specified star forest, that is,
a subgraph whose nontrivial components are stars. Its edges are called
special and all other edges ordinary. We allow $P$ to be empty.
For every subgraph $F$ write $J=F-E(P)$ for its ordinary graph,
with the same vertex set as $F$. As the score $\pi(F)$ we take one of
\[
 e(F),\qquad e(J)+w|E(P)\cap E(F)|,\qquad
 c_r(J)+w|E(P)\cap E(F)|.
\]
We call the first two additive scores and the third the cost score.
For the latter we fix $s,r$ for which the input satisfies the hypotheses
of Lemma~\ref{lem:deletion}. By the deletion inequalities, for any edge set
$Z\subseteq E(F)$,
\begin{equation}\label{eq:scorecontrol}
 \pi(F)-\pi(F-Z)\le w|Z|.
\end{equation}
For the cost score this follows by applying the deletion inequalities
to the ordinary edges and counting the deleted special edges with
weight $w$. For the additive scores each edge has weight at most $w$.
Deleting vertices costs at most $w$ times the number of incident edges,
since isolates do not affect the numerator. In addition, for all three
scores we have
\begin{equation}\label{eq:score_edges}
                   |\pi(F)-e(F)|\le w|F|.
\end{equation}
Indeed, the special edges form a forest, so their extra contribution
is at most $(w-1)|F|$. For the cost score the saving on the ordinary
edges is at most $C_A b|F|$ by \eqref{eq:costbound}. These two changes
have opposite signs and $C_A b\le w$.

Maximise $\pi(F)/h_W(F)$ over subgraphs with an edge, choosing a maximiser
$H$ with fewest edges. We consider positive maxima, so $H$ has no
isolated vertex. Indeed, removing an isolate preserves the score
and the rank but strictly decreases $p(H)$. Put
\[
 m=|H|,\qquad T=\log m,\qquad
 \lambda=\frac{\pi(H)}{r_W(H)}
 =p(H)\frac{\pi(H)}{h_W(H)},\qquad
 L_0=4\left\lceil\frac{10\log m}{\Lambda}\right\rceil .
\]
Take $L=L_0$ for additive scores and $L=\max\{L_0,4r\}$ for the cost
score. The $L$-classes of edges are the equivalence classes generated by
lying on a common cycle of length at most $L$. Keep $L$ fixed when
passing to subgraphs, and view each class as a graph on its endpoints.

\begin{proposition}\label{prop:recovery}
For a sufficiently large absolute $c_0$, if $\lambda\ge\exp(c_0A)$, then
\begin{equation}\label{eq:ranksides}
 \delta_U(H)\ge\frac{\lambda q}{w},\quad
 \delta_Y(H)\ge\frac{W\lambda q}{w},\quad
 \nu(H)\ge\sqrt m,\quad r_W(H)\ge0.99\mu(H).
\end{equation}
Here $\delta_U,\delta_Y$ denote minimum degrees on the respective sides.
There is just one $L$-class in $H$. For the cost score the ordinary
graph of $H$ satisfies $\mathcal D_r$.

If $\Delta(H)\le M\le m^{1/10}$ and $|X|\le m^{2/5}$, there is a unique
$L$-class $K_X$ of $H-X$ containing more than half the edges of $H$.
Moreover $K_{X'}\subseteq K_X$ when $X\subseteq X'$ in this range.
For the chosen score, let $G$ maximise
\[
                \frac{\pi(F)}{r_W(F)\big((1+p(F))/2\big)}
\]
over the subgraphs of $H-X$ with an edge, using the same tie rule.
Then $G$ has a single $L$-class and
\[
 \frac{\pi(G)}{r_W(G)}\ge\lambda/2,\qquad e(G)>e(H)/2,\qquad
 m-|G|\le5M|X|\log^2(\mathrm e m).
\]
For the cost score its ordinary graph also satisfies $\mathcal D_r$.
\end{proposition}

\begin{proof}
\textit{Subgraphs close to the maximum.}
We first prove the assertions concerning $H$ itself. This argument
will be used again after deleting $X$, so we allow either
\[
        g(F)=p(F)\qquad\text{or}\qquad g(F)=\frac{1+p(F)}2
\]
in the denominator $r_W(F)g(F)$, with the same tie rule. For this
part it suffices that $\lambda=\pi(H)/r_W(H)\ge\exp(c_0A)/2$.
By \eqref{eq:rankconstants} we may make $\lambda q^4/w$ larger
than any given absolute constant by increasing $c_0$.

For $B\subseteq H$ put $\xi(B)=r_W(B)-\pi(B)/\lambda$. By
optimality, if $B$ has an edge, then
\begin{equation}\label{eq:gaprank}
 \xi(B)\ge r_W(B)\left(1-\frac{g(B)}{g(H)}\right)\ge0.
\end{equation}
For edgeless $B$ we have $\xi(B)=0$. In particular
$\pi(B)\le\lambda r_W(B)$ in all cases. For each $v\in V(B)$,
comparison with $B-v$ gives
\begin{equation}\label{eq:rank_vertex_drop}
 \begin{aligned}
 w d_B(v)&\ge\pi(B)-\pi(B-v)\\
         &\ge\lambda\big(r_W(B)-r_W(B-v)-\xi(B)\big).
 \end{aligned}
\end{equation}
We will use these estimates for $H$, where $\xi(H)=0$, and
for the individual classes, where $\xi$ will be very small.

Suppose that $B$ has an edge, no isolated vertices and $\xi(B)\le q/2$.
Deleting any vertex lowers $\rho(B)$ by at least $q$ and cannot
increase the shadow term. Thus
$\delta(B)\ge\lambda(q-\xi(B))/w\ge\lambda q/(2w)>4$.
If $W>1$, then for each $y\in V(B)\cap Y$ we have
\[
 d_{P_Y(B)}(y)=\sum_{x\in N_B(y)}(d_B(x)-1)\ge d_B(y).
\]
The equality holds because two neighbours of $y$ cannot have another
common neighbour in the absence of a $C_4$. Since
$P_Y(B-y)=P_Y(B)-y$, deleting $y$ lowers the shadow rank by at
least $q$ as well. Consequently $d_B(y)\ge\lambda(Wq-\xi(B))/w$,
which also holds for $W=1$. Applying \eqref{eq:massrank} to $B$
and, when $W>1$, to $P_Y(B)$, we obtain
\begin{equation}\label{eq:prunedrank}
        r_W(B)\ge\left(1-\frac{2w}{\lambda q^3}\right)\mu(B)
                    \ge0.99\mu(B).
\end{equation}

Taking $B=H$ gives the degree and rank bounds in \eqref{eq:ranksides}.
For $W>1$, a vertex $y\in V(H)\cap Y$ has at least $W$ neighbours
in the shadow, so $\nu(H)\ge W$. The same inequality is immediate
when $W=1$. Since $\nu(H)\ge m/W$ as well, it follows that
$\nu(H)\ge\sqrt m$ and $W\le m$. We also have
$m\ge\lambda q/w\ge q^{-3}$.
For the cost score, deleting an ordinary edge free in the ordinary
graph would not decrease $\pi$ by \eqref{eq:cost} and would not
increase the denominator. The remaining graph would have an edge
since $\pi(H)>0$. This contradicts optimality or the tie rule.
Hence the ordinary graph satisfies $\mathcal D_r$.

\paragraph{A single class.}
For the $L$-classes $B$ of $H$ we have
\begin{equation}\label{eq:sumrank}
 \sum_B\pi(B)\ge\pi(H),\qquad
 \sum_B r_W(B)\le r_W(H)+m^{-5},\qquad
 \sum_B\xi(B)\le m^{-5}.
\end{equation}
For additive scores the first inequality is equality. For the cost
score every ordinary cycle of length at most $4r\le L$ lies in a
single class. Apply Lemma~\ref{lem:parts} to the ordinary edges
partitioned by their classes and add the special-edge contributions.
The second inequality follows from \eqref{eq:weightrankparts} with
$R=L_0/4$, since $Wm^4q^{R+1}\le m^{-5}$. Subtracting the first
inequality divided by $\lambda$ from the second gives the third.

Each class therefore has $0\le\xi(B)\le m^{-5}<q/2$ and satisfies
\eqref{eq:prunedrank}. To see how much vertex weight it must carry,
note that for $1\le a\le t\le m$,
\begin{equation}\label{eq:mass_gap}
 f(t)-f(a)=\int_a^t\frac{du}{2u\log^{3/2}(\mathrm e u)}
       \ge\frac{1-a/t}{2\log^2(\mathrm e m)}.
\end{equation}
For either choice of $g$ we have
$1-g(B)/g(H)\ge(p(H)-p(B))/4$. We claim that every class
has $\mu(B)>3\mu(H)/4$. Otherwise $\nu(B)/\nu(H)\le3/4$, and
\eqref{eq:gaprank} and \eqref{eq:mass_gap} give
\[
 \xi(B)\ge\frac{r_W(B)}4\big(p(H)-p(B)\big)
       \ge\frac{q}{32\log^2(\mathrm e m)}>m^{-5},
\]
since $r_W(B)\ge q\ge m^{-1/3}$. This contradicts \eqref{eq:sumrank}.
Now \eqref{eq:prunedrank} gives $r_W(B)\ge0.99\mu(B)$ for every
class. Two classes would contribute more than
$2\cdot0.99\cdot(3/4)\mu(H)>\mu(H)+m^{-5}$ in total, contradicting
\eqref{eq:sumrank} and $r_W(H)\le\mu(H)$.

\paragraph{Recovery after deletions.}
Return to the original maximiser with $g=p$ and let $X,M$ satisfy
the hypotheses. Put $\epsilon=wM|X|/\pi(H)$. Since
$\pi(H)\ge0.99\lambda\mu(H)$, $M|X|\le m^{1/2}$ and
$\lambda\ge100w$, we have $\epsilon=O(m^{-1/2})$. By
\eqref{eq:scorecontrol}, $\pi(H-X)\ge(1-\epsilon)\pi(H)>0$.

For $G$ we use the factor $(1+p)/2$. This reduces the incentive
to pass to a smaller graph and allows us to bound the loss in
vertex weight. Write $\lambda_G=\pi(G)/r_W(G)$. Comparing $G$
with $H-X$, and then comparing $H$ with $G$ for the original
factor, gives
\[
 (1-\epsilon)\frac{\lambda}{1+p(H)}
 \le \frac{\pi(H-X)}{r_W(H-X)(1+p(H-X))}
 \le \frac{\lambda_G}{1+p(G)}
 \le \frac{\lambda p(G)}{p(H)(1+p(G))}.
\]
The first inequality uses monotonicity of $r_W$ and $p$. Put
$a=\lambda_G/\lambda$. The last inequality gives
$a\le p(G)/p(H)\le1$. The first two inequalities now yield
\[
 (1-\epsilon)(1+a p(H))\le (1-\epsilon)(1+p(G))
                 \le a(1+p(H)).
\]
Cancelling $a p(H)$ gives $1-a\le\epsilon(1+a p(H))\le3\epsilon$.
Thus $\lambda_G\ge(1-3\epsilon)\lambda\ge\lambda/2$ and
$p(H)-p(G)\le p(H)(1-a)\le6\epsilon$. By \eqref{eq:mass_gap},
\[
 \begin{aligned}
 m-|G|&\le\mu(H)-\mu(G)\\
      &\le12\epsilon\mu(H)\log^2(\mathrm e m)
       \le5M|X|\log^2(\mathrm e m).
 \end{aligned}
\]
It follows also that $\mu(G)=(1-o(1))\mu(H)$.

The first part of the proof applies to $G$. It gives the required
detours for the cost score and $r_W(G)\ge0.99\mu(G)$. All edges of
$G$ lie in a single class at the cutoff computed from $|G|$.
Increasing that cutoff to $L$ preserves this property. The edge count now follows from the
rank estimate and \eqref{eq:score_edges}. Indeed, for large $m$,
\[
 e(G)\ge(0.99\lambda_G-w)\mu(G)\ge0.9\lambda\mu(H),\qquad
 e(H)\le(\lambda+w)\mu(H).
\]
Thus $e(G)>e(H)/2$. The $L$-class of $H-X$ containing $G$
is the unique majority class. For $X\subseteq X'$ the classes in
$H-X'$ refine those in $H-X$ on the remaining edges. The two
majorities intersect, proving nesting.
\end{proof}

\subsection{Expansion for the additive scores}

\begin{lemma}\label{lem:expand}
Let $H$ maximise an additive score divided by $r_W(F)g(F)$ over
subgraphs $F$ with an edge, where $g(F)=p(F)$ or $g(F)=(1+p(F))/2$.
Suppose $\lambda\ge\exp(c_0A)/2$ and use the same tie rule.
Use $m=|H|$ and $T=\log m$. There
are absolute constants $0<\gamma\le1$ and $C$ such that
\begin{equation}\label{eq:rankexpansion}
 \nu(N_H(X))\ge\frac{\gamma x}{\log^{3/2}(ex)}
 \qquad(1\le x=\nu(X)\le\nu(H)/2).
\end{equation}
The following consequences will be useful.
\begin{enumerate}
\item Suppose $Z$ satisfies \eqref{eq:contact} in $H$ at an integer radius
$r\ge T^7$ and $H_1=H-Z$ is nonempty. Then $\nu(H_1)>\nu(H)/2$ and
$H_1$ is connected with diameter at most $CT^3$.
\item For any $D\subseteq V(H)$ of mass $d=\nu(D)\le m^{1/10}$,
$H-D$ contains a connected induced subgraph $P$ of diameter at most
$CT^3$ with $\nu(H)-\nu(P)\le CdT^2$.
\item With $H_1$ as in (1), including $Z=\varnothing$, let
$A'\subseteq V(H_1)$. A ball about any surviving vertex in $H_1-A'$ reaches mass at
least $N$ in at most $C\log^3(eN)$ steps, for $1\le N\le\nu(H)/2$,
provided each preceding ball of radius $i$ and mass less than $N$ has
at most $20(i+1)$ neighbours in $A'$ in $H_1$. It suffices to check
$i<C\log^3(eN)$.
\end{enumerate}
\end{lemma}

\begin{proof}
Put $B=N_H(X)$ and $y=\nu(B)$. Assume $y<x/2$.
Write $N_H(X)=\{v\in V(H)\setminus X:v\text{ has a neighbour in }X\}$,
so $X\cap B=\varnothing$.
Take maximising vectors $z,z'$ for $H,P_Y(H)$ in the definition of
$M$, and for vertex sets $S$ put
\[
 \omega(S)=\sum_{v\in S}(1-z_v)
          +(W-1)\sum_{v\in S\cap Y}(1-z'_v).
\]
Then $\omega(V(H))=r_W(H)$ and $r_W(F)\le\omega(V(F))$ for every
$F\subseteq H$ by \eqref{eq:restRank}. Summing the closed neighbourhood
bound over $X\cup B$ gives
\[
 \sum_{v\in X}z_v\le\frac{|X|+|B|}{q^2(\delta(H)+1)}
 \le\frac{w}{\lambda q^3}\big(\mu(X)+\mu(B)\big).
\]
The neighbours of each vertex of $U$ form a clique in $P_Y(H)$ and
therefore have total $z'$-mass at most $q^{-2}$. Summing over
$U\cap(X\cup B)$ counts each vertex of $Y\cap X$ at least
$\delta_Y(H)$ times. Hence
\[
 (W-1)\sum_{v\in X\cap Y}z'_v
 \le\frac{W(|X|+|B|)}{q^2\delta_Y(H)}
 \le\frac{w}{\lambda q^3}\big(\mu(X)+\mu(B)\big).
\]
Consequently $\omega(X)\ge Wx/2$, since $y<x/2$ and
$w/(\lambda q^3)$ can be made arbitrarily small. Set $F=H[X\cup B]$.
There is an edge of $F$ since $X$ is nonempty and $H$ has no isolates.
By optimality,
$\pi(H-X)\le\lambda\omega(V(H)\setminus X)$. Every edge lost on
deleting $X$ is in $F$. Thus additivity and optimality give
\[
 \lambda\omega(X)\le\pi(H)-\pi(H-X)\le\pi(F)
 \le\lambda\big(\omega(X)+Wy\big)\frac{g(F)}{g(H)}.
\]
Here $\omega(B)\le\mu(B)=Wy$. Rearranging and using $g(F)\le2$ gives
\[
 y\ge\frac{\omega(X)}{W}\frac{g(H)-g(F)}{g(F)}
 \ge\frac{x}{4}\big(g(H)-g(F)\big).
\]
Since $\nu(H)\ge2x$ and $\nu(F)=x+y\le3x/2$, either choice of
$g$ gives
\[
 g(H)-g(F)\ge \tfrac12\big(f(2x)-f(3x/2)\big)
 \ge\frac{\log(4/3)}{4\log^{3/2}(2\mathrm e x)}
\]
by integration of $f'$. Hence
\[
 y\ge\frac{x\log(4/3)}{16\log^{3/2}(2\mathrm e x)}
   \ge\frac{\gamma x}{\log^{3/2}(\mathrm e x)},\qquad
 \gamma=\frac{\log(4/3)}{128},
\]
since $16(1+\log 2)^{3/2}<128$ and $x\ge1$.
The case $y\ge x/2$ also satisfies this estimate.

\paragraph{Growth of balls.}
For the third assertion write $B_i$ for the ball of radius $i$ about
the given vertex and $v_i=\nu(B_i)$. When $i+1\le r$, every neighbour
of $B_i$ in $Z$ is a first contact within $i+1$ steps. The total mass
of neighbours lost to $Z$ and $A'$ is at most $b(i+2)+20(i+1)$ under
the stated condition, since each vertex has mass at most one.
The initial mass may be below one, but the neighbourhood of any vertex
in $H$ has mass at least $\lambda q/w$ by \eqref{eq:ranksides}. Thus if
a first step is needed, $v_1\ge\lambda q/w-2b-20$.
Thereafter, until the target is reached,
\[
 v_{i+1}\ge v_i\left(1+\frac{\gamma}{2\log^2(ev_i)}\right).
\]
To justify the induction, test the step out of $B_i$ only for
$i<C\log^3(eN)$ and $v_i<N$. All neighbour bounds used at
such a step are then available, since
$\lceil C\log^3(eN)\rceil\le T^7\le r$ for large $m$.
Assuming the preceding $i-1$ growth bounds gives
$(i-1)\gamma/(4\log^2(ev_i))\le\log(v_i/v_1)\le\log v_i$.
Thus $i\le1+4\gamma^{-1}\log^3(ev_i)$, and the lost mass is at most
$\gamma v_i/(2\log^2(ev_i))$ since $v_1$ can be made larger than any
fixed absolute constant. Apply \eqref{eq:rankexpansion}. These estimates
bound the index of any tested ball with $v_i<N$ by
$1+4\gamma^{-1}\log^3(eN)$. For $C>3+4/\gamma$ this rules out
$v_i<N$ already at $i=\lceil C\log^3(eN)\rceil-1$. This proves
the time bound using only the prescribed tests.

\paragraph{Connectivity and diameter.}
For $A'=\varnothing$ take $N=\nu(H)/2$. If equality holds on
first reaching the target, the same bound on the lost mass still
applies and \eqref{eq:rankexpansion} includes equality. One more
step, still within $r$, therefore gives strict inequality.
Balls of mass greater than $\nu(H)/2$ from any two centres intersect
within $O(T^3)$ steps, proving (1).

\paragraph{A large induced subgraph after vertex deletion.}
For (2) put $n_*=\nu(H)$ and $\eta=\gamma/(8T^2)$. In $H$ every
nonempty set of mass $x\le n_*/2$ has external neighbourhood of mass
at least $2\eta x$. For $x\ge1$ use \eqref{eq:rankexpansion}. If $x<1$
the set lies in $U$ and has a neighbour of mass one.
In $H-D$ choose a set $S$ of maximum mass $u\le n_*/2$ with external
neighbourhood of mass at most $\eta u$, allowing $S=\varnothing$.
Then $2\eta u\le d+\eta u$, so $u\le d/\eta$.
Thus the induced subgraph $P=H-D-S$ satisfies
$\nu(H)-\nu(P)=d+u=O(dT^2)$ and is nonempty for large $m$.
In $P$ every nonempty set $X$ of mass $x\le n_*/2$ has external
neighbourhood of mass at least $\eta x$. If $x+u\le n_*/2$, this follows
by maximality of $S$, since
$\nu(N_{H-D}(X\cup S))\le\eta u+\nu(N_P(X))$.
Otherwise $x>n_*/2-u$. Since $n_*\ge\sqrt m$ and
$u\le d/\eta$, we have $d+u=o(\eta n_*)$. In particular,
$x\ge n_*/3$ and $d+u\le\eta x$ for large $m$. The expansion
in $H$ therefore leaves mass at least $2\eta x-d-u\ge\eta x$
in the external neighbourhood of $X$ in $P$.
A ball starts with mass at least $1/W\ge1/m$ and thus exceeds
$n_*/2$ in $O(\eta^{-1}\log m)=O(T^3)$ steps. Two such balls
must intersect, giving connectivity and the diameter bound in (2).
\end{proof}

\section{Short cycles and paths of prescribed length}\label{sec:geometry}

\subsection{A common block after vertex deletions}

Suppose that we want to lengthen an $x,y$-path without changing
its ends. Replacing part of the path by an arc of a short cycle
changes the length by a bounded amount. The difficulty is to keep
such a replacement available when the path already uses many vertices.
We give one criterion that works both for the subgraphs recovered in
Proposition~\ref{prop:recovery} and for the large subgraphs of small
diameter in Lemma~\ref{lem:expand}. The latter need not share any edges.

Recall that a block of a connected graph with an edge is a maximal
$2$-connected subgraph or a bridge together with its ends. For a
family $\mathcal F$ of subgraphs let $\tau(\mathcal F)$ denote the
minimum size of a vertex set meeting every member. We say that two
subgraphs meet if they have a common vertex. When we require a
common edge we say so explicitly.

\begin{theorem}\label{lem:close-geometry}
Let $L\ge4$ and $s\ge1$ be integers. Let $\mathcal F$ be a family of
pairwise meeting connected subgraphs of a graph $H$, each with an
edge, and let $\tau(\mathcal F)>s$. For $X\subseteq V(H)$ with
$|X|<s$ put
\[
 \mathcal F_X=\{F\in\mathcal F:V(F)\cap X=\varnothing\},
 \qquad J_X=\bigcup_{F\in\mathcal F_X}F .
\]
For each such $X$ there is a unique block $B_X$ of $J_X$ sharing
an edge with every member of $\mathcal F_X$. Moreover
$B_Y\subseteq B_X$ whenever $X\subseteq Y$ and $|Y|<s$.

Suppose in addition that for every such $X$ the edges of $B_X$
belong to a single $L$-class of $H-X$. Let $x,y$ be distinct
vertices and let $Q$ be an $x,y$-path in $H$ using an edge of
$B_\varnothing$. For every integer $\len(Q)\le t\le s+L-2$
there is an $x,y$-path in $H$ of length in
\[
                         [t-L+3,t].
\]
If $H$ is bipartite, $L$ is even and $t$ has the prescribed parity,
the lower endpoint can be replaced by $t-L+4$.
\end{theorem}

We record two ways to check the additional hypothesis. In both
cases the short cycles witnessing the equivalence already lie in
$J_X$.
\begin{enumerate}
\item If each member has a single $L$-class and every two members
share an edge, all edges of $J_X$ are in one $L$-class. In this
case $B_X=J_X$, since a short cycle lies in one block and each edge
belongs to a unique block.
\item It suffices that $2\diam(J_X)+1\le L$ for every $X$.
Indeed, fix a vertex $v$ and two edges $vu,vw$ in one block.
The neighbours $u,w$ are joined in $J_X-v$ by a path in that
block. Root a BFS tree of $J_X$ at $v$. Each edge of the path
that changes branches forms a cycle with the tree paths from
its ends to $v$. This cycle has length at most $2\diam(J_X)+1$,
so the two first edges of the branches are in the same $L$-class.
Following the path puts $vu,vw$ in one class. The assertion
follows by connectivity of the block, and is immediate for bridges.
\end{enumerate}

\begin{proof}[Proof of Theorem~\ref{lem:close-geometry}]
\leavevmode\phantomsection\label{pf:blocks}%
\textit{Locating the block.}
The family $\mathcal F_X$ is nonempty and has no common vertex,
since $X$ together with that vertex would meet all of $\mathcal F$.
As its members meet pairwise, $J_X$ is connected. Form the tree
whose nodes are the blocks and the vertices of $J_X$, with incidence
as adjacency. This is the usual block-cutvertex tree with the
remaining vertices added as leaves~\cite[Lemma~3.1.4]{Diestel}.

Each $F\in\mathcal F_X$ gives a subtree. Take its vertex nodes and,
for every edge $uv$ of $F$, the two-edge path from $u$ to $v$ through
the block containing $uv$. The subtrees meet pairwise and hence have
a common node by the Helly property for subtrees of a tree
\cite[Chapter~1, Exercise~27(i)]{Diestel}. A common vertex node is
excluded. Two distinct common block nodes would give a common vertex
node on the path between them. Thus there is a unique common block
node, as claimed.

For $X\subseteq Y$, the block $B_Y$ lies in some block of $J_X$,
because $J_Y\subseteq J_X$. This larger block and $B_X$ both share
an edge with every member of $\mathcal F_Y$. Apply the same uniqueness
argument to the subtrees for $\mathcal F_Y$ in the tree of $J_X$.
They have no common vertex node, so the two blocks coincide.

\paragraph{Fixing an initial segment.}\phantomsection\label{par:nested}
We isolate the part of the argument that uses short cycles.
For $|X|<s$, let $K_X=E(B_X)$. The following properties suffice
for the path assertion.
\begin{enumerate}
\item Each $K_X$ is a nonempty set of edges in a single $L$-class
of $H-X$, and $K_Y\subseteq K_X$ for $X\subseteq Y$ with $|Y|<s$.
\item If $|X|=s-1$, for every $v\notin X$ some edge of $K_X$
avoids $v$.
\end{enumerate}
The first property follows from nesting and the hypothesis on short
cycles. For the second, a member of $\mathcal F$ avoiding
$X\cup\{v\}$ exists since $\tau(\mathcal F)>s$, and this member
shares an edge with $B_X$. In particular the path assertion applies
directly to nested nonempty sets $K_X\subseteq E(H-X)$ defined for
$|X|\le s$, provided they lie in a single $L$-class of $H-X$
for $|X|<s$ and $Q$ uses an edge of $K_\varnothing$. For the
second property we may then take any edge of $K_{X\cup\{v\}}$.
Suppose that no $x,y$-path has length in $[t-L+3,t]$. Call an
$x,y$-path available if its length is at most $t$. In particular
$Q$ is available, and every available path has length at most
\[
                           t-L+2\le s .
\]
We fix an initial segment of an available path, starting with the
single vertex $x$. Write $j$ for its length, $v$ for its last vertex
and $X$ for the $j$ vertices preceding $v$. We maintain $j<s$ and
require that some available path with this initial segment has a
$v,y$-suffix using an edge of $K_X$. This holds for $j=0$ by the
choice of $Q$.

With the segment fixed, call an edge reachable if it occurs in the
suffix of some available path extending the segment. Suppose that a
cycle of length at most $L$ in $H-X$ contains a reachable edge.
Take a witnessing suffix. The cycle visits it at least twice, at
the ends of that edge. Any edge of the cycle outside the suffix
belongs to an arc between consecutive visits. Replacing the portion
of the suffix between these visits by the arc gives a simple path.
Indeed, the interior of the arc misses the suffix, and the whole
cycle avoids $X$. The new total length is at most
\[
                         (t-L+2)-1+(L-1)=t .
\]
Thus every edge of the cycle is reachable. Propagating this
observation along the $L$-class shows that every edge of $K_X$
is reachable with the same initial segment.

If $j<s-1$, we have $\varnothing\ne K_{X\cup\{v\}}\subseteq K_X$.
Take a completion whose suffix uses an edge of this smaller set. The
edge avoids $v$, so it is still in the suffix after we fix the
first edge of the completion. This increases $j$ by one and
maintains the required property.

We therefore reach $j=s-1$. The remaining suffix of every
available path extending the fixed initial segment has at most
one edge and hence cannot use any edge avoiding $v$.
Yet the second property gives an edge of $K_X$ avoiding $v$,
contradicting reachability.
This proves the interval assertion. In the bipartite case all
$x,y$-paths have the same parity. For even $L$ and a target of that
parity the endpoint $t-L+3$ has the other parity, as required.
\end{proof}

The upper bound on $t$ cannot in general be increased by one.
Let $H=C_4$, take $L=4$, $s=1$ and let $\mathcal F$ consist of the
four paths of length two on the cycle. They meet pairwise, no vertex
meets them all and $B_\varnothing=H$. Between opposite vertices
every path has length two. For $t=4$ the interval $[3,4]$ is missed.

\paragraph{How to enter the common block.}
Suppose that $x,y$ lie in disjoint connected subgraphs $T_x,T_y$
of $J_\varnothing$, respectively. Suppose also that for every
vertex $w$ of $J_\varnothing$ some member of $\mathcal F$ avoids
$w$ and meets both $T_x$ and $T_y$. Then \emph{every} $x,y$-path
in $J_\varnothing$ uses an edge of $B_\varnothing$. Indeed, if a
path avoids its edges, the corresponding walk in the incidence tree
stays in one component after removal of the block node. Let $w$ be
the unique neighbour of the block node in this component. At least
one of $T_x,T_y$ avoids $w$. Its subtree lies on the same side of
$w$ as its terminal, away from the block node. Yet it meets the
subtree of a member avoiding $w$ and containing the block node.
This is impossible in a tree.

\paragraph{Cycles through two prescribed edges.}\phantomsection\label{par:chain}
We record a consequence of the same path replacement for use here
and in Part~III. Let $e,f$ be distinct edges in one $L$-class of a
graph $G$, where $L\ge4$ is an integer. Write $\ell_G(e,f)$ for
the length of a shortest cycle containing both edges. To see that
such a cycle exists, choose a chain of distinct edges
$e=e_0,e_1,\ldots,e_j=f$ in which successive edges lie on a common
cycle of length at most $L$. Let $d_i=\ell_G(e_i,e_{i+1})$
for $0\le i<j$. In particular $d_i\le L$. We show inductively
that $c_i=\ell_G(e,e_i)$ is defined for $1\le i\le j$ and that
\[
 c_1=d_0,\qquad c_{i+1}\le c_i+d_i-2\le c_i+L-2\quad(1\le i<j).
\]
For the inductive step take shortest cycles $C_i$ through $e,e_i$
and $D_i$ through $e_i,e_{i+1}$. If $e_{i+1}$ already lies on
$C_i$ there is nothing to change. Otherwise the arc of $D_i$
containing $e_{i+1}$ between consecutive visits to $C_i$ exists
since the two ends of $e_i$ are visits. Its interior misses $C_i$
and its length is at most $d_i-1$. It cannot use $e$, since it
contains the distinct new edge and has no internal vertex on $C_i$.
Replace the subpath of $C_i-e$ between the ends of the arc by
the arc and restore $e$. The resulting simple cycle contains
$e,e_{i+1}$, and its length increases by at most $d_i-2$.

Consequently, if $\ell_G(e,f)\ge a$ for an integer $a$, then some
edge $e_i\ne e$ on the chain satisfies
\[
                a\le\ell_G(e,e_i)\le\max\{L,a+L-3\}.
\]
Indeed, take the first $i\ge1$ with $c_i\ge a$. If $i=1$ use
$c_1\le L$. Otherwise $c_{i-1}\le a-1$, giving the second bound.
The lengths along the chain need not be monotone.

In Section~\ref{sec:finish} we use the case of three edges to
prove that lying on a common cycle below a given length threshold
is transitive on distinct edges under the hypotheses there.

\paragraph{Closing a cycle.}\phantomsection\label{par:closing}
In a bipartite graph $H$ let $F\subseteq H$ have distinct terminals
$x,y$ and supply $x,y$-paths of lengths $a,a+2,\ldots,a+2k$, with
$a\ge2$ and $2k\ge L-3$. Put $Z=V(F)\setminus\{x,y\}$.
Suppose that in $H-Z$ we have either the hypotheses of
Theorem~\ref{lem:close-geometry} or the
\hyperref[par:nested]{nested edge sets} in its proof, with deletion
budget $s$ and an initial path $Q$ satisfying $\len(Q)+a\le s$,
where $s$ is even.
Apply the path assertion at $t=s-a$. The resulting path
has length $b$ with $a\le s-b\le a+L-3$. By bipartiteness $s-b$
has the parity of $a$. The path of length $s-b$ in $F$ therefore
closes the new path to a simple $C_s$, since they have disjoint
interiors.

\paragraph{A consequence for subgraphs of small diameter.}
Here is a formulation that does not refer to blocks. Let $H$ have
$n$ vertices, let $s\ge2$ and $h\ge1$ be integers, and suppose that
deleting any set of at most $s-1$ vertices leaves a connected
subgraph of order greater than $n/2$ and diameter at most $h$.
For every integer $4h+1\le t\le s+4h-1$ the graph $H$ has a cycle
of length in
\[
                           [t-4h+2,t].
\]
Indeed, take all such subgraphs of $H$. Any two meet by order,
and the hypothesis gives hitting number greater than $s-1$.
The diameter of the union of any nonempty subfamily is at most
$2h$, by joining two vertices through a common vertex of their
respective members. Apply Theorem~\ref{lem:close-geometry} with
$L=4h+1$, budget $s-1$ and target $t-1$, starting with any edge
of the common block. Indeed $t-1\le(s-1)+L-2$. The resulting path
has length at least $t-4h+1\ge2$, so it avoids the starting edge
and that edge closes the required cycle.

Consequently, if $t\ge4h+1$ and no cycle has length in
$[t-4h+2,t]$, at most $t-4h$ vertices suffice to meet all connected
subgraphs of order greater than $n/2$ and diameter at most $h$.
This follows by taking $s=t-4h+1$. The triangle with $h=1$ and $s=2$ satisfies
the deletion hypothesis but has no cycle in $[4,6]$, so the upper
limit $s+4h-1$ cannot in general be increased.

\subsection{Changing the length on one arc}

\paragraph{Adding increments.}\label{par:sums}
We record a simple fact about sums for the construction of paths.
If $m\ge r$ and $1\le b_i\le r-1$ are integers,
then the sums obtained by choosing one term from each of
$\{0,b_i,b_i+1\}$ contain every integer from $\sum_{i=1}^r b_i$
to $\sum_{i=1}^m(b_i+1)$. Indeed, the first $r$ nonzero choices give
an interval of width $r$. For each subsequent index its translate
by $b_i+1\le r$ overlaps the current interval.

\paragraph{Two disjoint paths to a set.}\phantomsection\label{par:twoarms}
We first prove an observation for an arbitrary graph $H$. Fix
distinct starting vertices $a_0,b_0$ and a target set $D$. Suppose
there are vertex-disjoint paths from the starts to distinct vertices
of $D$. Choose such a pair
\[
 A=a_0\ldots a_m,\qquad B=b_0\ldots b_n
\]
minimising $m+n$. Neither target is assigned in advance, and paths
of length zero are allowed. Each path stops on first reaching $D$.
In $H-V(B)$ the distance from $a_i$ to $D\setminus V(B)$ is $m-i$.
Indeed, a shorter route preceded by the prefix of $A$ would give
a shorter walk from $a_0$ avoiding $B$. Erasing repetitions and
stopping at the first target would give a better pair. In particular
$A$ is a geodesic in $H-V(B)$, and the symmetric conclusions hold
for $B$.

Call a path from $a_i$ to $b_j$ internally outside $A\cup B$ a
link. Consider links $P,P'$ of lengths $t,t'$ joining $a_i$ to
$b_j$ and $a_{i'}$ to $b_{j'}$, where $i<i'$ and $j>j'$. Then
\begin{equation}\label{eq:cross-links}
 j-j'\le t+t'.
\end{equation}
If the links meet, their union contains a path from $b_j$ to
$b_{j'}$ avoiding $A$, so the inequality follows from geodesicity.
If they are disjoint, exchange the final portions of the paths to
obtain
\[
 A[a_0,a_i]\,P\,B[b_j,b_n]\quad\text{and}\quad
 B[b_0,b_{j'}]\,\overleftarrow{P'}\,A[a_{i'},a_m].
\]
The strict index inequalities ensure vertex-disjointness. If a link
meets $D$ early, truncating the new paths at their first targets
preserves distinct endpoints. Minimality now gives the stronger
inequality $(i'-i)+(j-j')\le t+t'$.

Let $r\ge3$ and $R\ge10^4r^2$ be integers with $\max\{m,n\}\ge R$.
We may name the paths so that $m\ge R$ and all links of length
at most $r$ from $a_0,\ldots,a_R$ end at indices at most $R+2r$
on $B$. If $n\le R$ this already holds. If both choices failed
when both paths have length at least $R$, we would have two links
with $i,j'\le R$ and $i',j>R+2r$, contrary to \eqref{eq:cross-links}.

For any such choice, fewer than $R/29$ vertices $a_i$ of this
prefix are exceptional in the following sense. A vertex is
exceptional if for some integer $1\le t_i\le r$ more than
$16(t_i+1)$ distinct vertices of $B$ are reachable by links of
length at most $t_i$. Fix one such $t_i$ for each exceptional
vertex and let $l_i,u_i$ be the extreme indices reached. For
exceptional $i<i'$, \eqref{eq:cross-links} gives $u_i-t_i\le l_{i'}+t_{i'}$
if $u_i>l_{i'}$, and otherwise the inequality is immediate.
Thus the intervals $[l_i+t_i,u_i-t_i]$ have disjoint interiors
in $[0,R+2r]$. Each has length at least $16(t_i+1)-2t_i\ge30$.
Their number is at most $(R+2r)/30<R/29$.

\paragraph{First contacts on a shortest cycle.}\phantomsection\label{par:armcontacts}
We isolate the part of the argument that concerns the position of
the edges to be replaced. Let $H$ be a bipartite graph in which the
special edges form a star forest, possibly empty. All other edges are
ordinary. Suppose that $r\ge3$ and $R\ge10^4r^2$ are integers. Let
$C$ be a shortest cycle containing two given distinct edges $e,f$.
We call the two components of $C-\{e,f\}$ its \emph{arms}. An arm
may consist of a single vertex. Suppose that at least one arm has
length at least $R$. We claim that we can take a segment $P$ consisting of
the first $R$ edges of an arm starting at an end of $e$ such that
at least $R/4$ ordinary edges $uv$ of $P$ have the following property.
The set $W=V(C)\setminus\{u,v\}$ satisfies \eqref{eq:contact}
in $H$ with $b=256$ and radius $r$. No assumption about the
existence of detours is required for this claim.

\begin{proof}[Proof of the claim]
Write the two arms as $A=a_0\ldots a_m$ and $B=b_0\ldots b_n$, with
$e=a_0b_0$ and $f=a_mb_n$.
Apply the preceding observation with starting vertices the ends of
$e$ and with $D$ the set of ends of $f$. The arms minimise total
length because adding $e$ and $f$ to any competing pair gives a
cycle through both edges. If the edges share an endpoint, the path
from that endpoint is trivial and the other path avoids it.
Choose the orientation given by the observation and put $P=A[0,R]$.

From a nonexceptional $a_i$ there are at most $18(t+1)$ points of $C$
reachable by positive-length paths of length at most $t\le r$ internally
off $C$, using geodesicity for the points of $A$. From a vertex outside
$C$, at most $4t+2$ first contacts are possible since the contacts on each
arm span at most $2t$ edges. Among every three consecutive edges of
$P$ at least one is ordinary, since a star forest contains no path of
length three. Thus at least $\lfloor R/3\rfloor-2R/29\ge R/4$ edges
are ordinary with both ends nonexceptional.

For each such edge $uv=a_i a_{i+1}$ let $W=V(C)\setminus\{u,v\}$. A first-contact
path to $W$ of length at most $t\le r$ either avoids $u,v$ or has a
last visit to one of them. In the former case the initial vertex is
outside $C$. In the latter the suffix after that visit is internally
off $C$. Thus there are at most $4t+2+2\cdot18(t+1)$ possible contacts,
which is at most $256(t+1)$. This proves the claim.
\end{proof}

\begin{lemma}\label{lem:stretch-geometry}
Let $H$ be bipartite with a star forest of special edges. Suppose its
ordinary graph $J$ satisfies $\mathcal D_r(J)$ with $b=256$, $r\ge3$.
Let $R\ge10^4r^2$ be an integer and let $C$ be a shortest cycle
containing two given distinct edges $e,f$.
If one arm of $C-\{e,f\}$ has length at least $R$, then for any end $x$
of $e$ some length-$R$ segment $P$ of an arm admits a replacement subgraph
$F$ between its ends with the following properties.
\begin{enumerate}
\item $F$ meets the complementary arc only at the ends of $P$,
$V(F)\subseteq B_H^{2R}(x)$ and $|F|\le3R$.
\item For some even $0\le\zeta\le2r^2$, the lengths supplied by $F$
include every second integer from $R+\zeta$ to $R+\zeta+2\lfloor R/80\rfloor$.
\end{enumerate}
\end{lemma}

\begin{proof}
Apply the preceding claim, naming the arms so that $P=A[0,R]$
and $B$ is the other arm, with $e=a_0b_0$. For each of the at
least $R/4$ ordinary edges $uv=a_i a_{i+1}$ supplied by the claim,
put $W=V(C)\setminus\{u,v\}$. Deleting the special edges cannot
create a new first-contact path to this fixed set. Hence
\eqref{eq:contact} holds in $J$. By $\mathcal D_r(J)$ we have two
$u,v$-detours avoiding $W$ and $uv$, of consecutive odd lengths between
$3$ and $2r-1$. Write $\ell_i$ for the longer length. Both detours
miss $B$. As $h(v)=\dist_{H-V(B)}(a_0,v)$ changes by at most one per
edge and $h(a_i)=i$, all their heights lie in $[i-\ell_i,i+\ell_i]$.

Greedily keep disjoint closed intervals in order of decreasing radius.
A kept interval accounts for at most $4\ell_i+1\le5\ell_i$ indices,
including its own, since each centre discarded by it lies within
$2\ell_i$ of $i$. Thus, summing over kept indices,
\[
 R/20\le\sum_i\ell_i\le (R+4r)/2 .
\]
The upper bound follows by containment in $[-2r,R+2r]$.
In particular we have at least $R/(40r)\ge r$ indices. Detours from
different kept indices are vertex-disjoint. The two at the same index
may meet because we use at most one of them.

Take $F$ to be $P$ together with all kept detours. At index $i$ the
possible excesses in units of two are $0,b_i,b_i+1$, where
$b_i=(\ell_i-3)/2\in[1,r-2]$. Here $\ell_i\ge5$. The observation on sums gives every
even excess from some $\zeta\le2r^2$ through
$\sum_i(\ell_i-1)\ge(4/5)\sum_i\ell_i\ge R/25$. The width is at least
$R/25-2r^2\ge R/40$. All detour interiors miss $C$, and
$|F|\le R+1+2\sum_i\ell_i\le3R$. Every vertex of $F$ is within
$R+1+2r\le2R$ steps of $x$.
\end{proof}

\begin{corollary}\label{cor:stretch-geodesic}
Let $H$ be bipartite with a star forest of special edges and with
ordinary graph satisfying $\mathcal D_r$ for $b=256$ and $r\ge3$.
Let $P$ be a segment of $R\ge10^4r$ edges of a geodesic in $H$.
There is a set of edges of $P$ with the following properties.
For each selected edge $i$ there are two detours of lengths
$\ell_i-2,\ell_i$, where $\ell_i$ is odd and $5\le\ell_i\le2r-1$.
Their interiors miss the whole geodesic. Detours at different
selected edges are disjoint, and
\[
              \sum_i\ell_i\ge R/20 .
\]
The union of $P$ and the detours has at most $3R$ vertices, all
within distance $2r$ of $P$. If $R\ge10^4r^2$, the same interval
of lengths as in Lemma~\ref{lem:stretch-geometry} is available.
\end{corollary}

\begin{proof}
Write the geodesic as $v_0\ldots v_n$ and $P=v_d\ldots v_{d+R}$.
Use the whole geodesic in place of the cycle in the detour
construction. For an ordinary edge $uv$ of $P$, forbid all other
vertices of the geodesic. Any two first contacts within $t$ steps
of a given vertex are at distance at most $2t$ in $H$, so their
indices differ by at most $2t$. This gives \eqref{eq:contact}
in the ordinary graph, and hence the two detours.

For $uv=v_{d+i}v_{d+i+1}$ every detour vertex has height
$\dist_H(v_0,\cdot)-d$ in $[i-\ell_i,i+\ell_i]$. At least
$\lfloor R/3\rfloor\ge R/4$ indices are ordinary. The same
decreasing-radius selection therefore gives disjoint intervals with
\[
           R/20\le\sum_i\ell_i\le(R+4r)/2 .
\]
This yields disjointness and the order bound
$R+1+2\sum_i\ell_i\le3R$ already for $R\ge10^4r$.
Each detour has length less than $2r$. If $R\ge10^4r^2$ there are
at least $r$ selected indices, so the final interval calculation of
Lemma~\ref{lem:stretch-geometry} applies as well.
\end{proof}

\subsection{An order bound at a fixed radius}

\begin{theorem}\label{th:order}
Use $b=256$. Let $A\ge1$, let $s$ be even and let the integer $r$ be sufficiently
large in absolute terms, with
\[
 \log(9sM)\le r\le s^{1/20},\qquad r\ge A,\qquad M\ge2 .
\]
Consider the cost score $\pi$ with a star forest of special edges in
Proposition~\ref{prop:recovery}. Let the bipartite input be $C_s$-free,
of order at most $\exp(20As)$ and maximum degree at most $M$, and assume
it is $C_4$-free if $W>1$. Let $H$ be the chosen maximiser of $\pi/h_W$
and put $m=|H|$. If $\lambda=\pi(H)/r_W(H)\ge\exp(c_0 A)$ for a
sufficiently large absolute $c_0$, then
\[
\log m\le C r\log(2M)
\]
for an absolute $C$.
\end{theorem}

The main point is that a short geodesic can supply useful detours
even if it does not by itself supply an interval of lengths.
We shall concatenate several geodesic segments and add their
increments only once. Thus we can start looking for a segment at
distance proportional to $r$.

\begin{proof}
Write $T=\log m$. Suppose $T>Cr\log(2M)$ for a sufficiently
large absolute constant $C$. Put
\[
 \begin{gathered}
 L_0=4\left\lceil\frac{10T}{\Lambda}\right\rceil,\qquad
 L=\max\{L_0,4\cdot10^8 r^2\},\qquad t_0=10^6r,\\
 B=\lceil(MT)^{10}\rceil,\qquad N=B^2 .
 \end{gathered}
\]
Recall that $\Lambda=10^9(A+1)$. From $T\le20As$ we have
$L_0\le800As/\Lambda+4$. Since $s\ge r^{20}$ and $r$ is large,
\[
             100t_0<L<s/10^5,\qquad L=O(T^2).
\]
The last estimate uses $r<T$. We also have
\[
  M\le m^{1/10},\qquad (M+2)B+2000L+s<m^{2/5}.
\]
Indeed $\log M,\log s\le r$, while
$\log((M+2)B)\le 11\log M+10\log T+O(1)$. All these bounds
hold uniformly by first taking $C$ large and then $r$ large.

\paragraph{The family of recovered graphs.}
For each $X\subseteq V(H)$ of size at most $m^{2/5}$ choose
$G_X\subseteq H-X$ by Proposition~\ref{prop:recovery}, setting
$G_\varnothing=H$. Each $G_X$ has no isolates, has a single
$L$-class and satisfies $\mathcal D_r$ on its ordinary graph.
Indeed, increasing the cutoff from $\max\{L_0,4r\}$ to $L$
preserves the single class. Each $G_X$ is connected, since a
chain of cycles sharing edges is connected. Any two of these
graphs share an edge, as each contains more than half the edges
of $H$.

For $Z\subseteq V(H)$ with $|Z|+s\le m^{2/5}$ we will apply the
\hyperref[par:nested]{nested edge set argument} in $H-Z$.
For each $Y\subseteq V(H)\setminus Z$ of size at most $s$, use the
majority class $K_{Z\cup Y}$ of Proposition~\ref{prop:recovery}.
These classes are nested, and each lies in a single $L$-class
of $H-(Z\cup Y)$ since we have only increased the cutoff.
For $Z\subseteq X$ with $|X|\le m^{2/5}$, the graph $G_X$
lies in the class $K_X$ at the original cutoff, by its single
class and strict majority. Thus $E(G_X)\subseteq K_X\subseteq K_Z$.
Any path in $H-Z$ using an edge of such a $G_X$ is an eligible
initial path.

For the estimates below write $G=G_X$. From
$m-|G|\le 5M|X|(1+T)^2\le20M|X|T^2$ we obtain
\begin{equation}\label{eq:geo-recovery}
 \begin{aligned}
 m-|G|&<N &&\text{if } |X|\le (M+2)B,\\
 m-|G|&<B &&\text{if } |X|\le 2000L .
 \end{aligned}
\end{equation}
For the first bound use $20M(M+2)T^2<B$. For the second use
$40000MLT^2=O(MT^4)<B$.

\paragraph{Distances in a recovered graph.}
Take distinct edges $e,f$ of $G$. Since $G$ consists of one
$L$-class, the \hyperref[par:chain]{two-edge argument} in
Section~\ref{sec:geometry} applies. If $\ell_G(e,f)\ge s-4L$,
take $a=s-4L$ there. Since $L<s/10^5$, we obtain an edge
$e_i\ne e$ with $\ell_G(e,e_i)\in[s-4L,s-3L]$.
On a shortest cycle through $e,e_i$ the longer arm
has length at least $(s-4L-2)/2>200L$. Apply Lemma~\ref{lem:stretch-geometry}
in $G$ with $R=200L\ge10^4r^2$. Its interval of even excesses
starts at most at $2r^2<3L$ and has width $2\lfloor 200L/80\rfloor=5L$
since $4\mid L$. The required excess is even and belongs to
$[3L,4L]$, giving a forbidden $C_s$. Consequently
\begin{equation}\label{eq:geo-diameter}
 \ell_G(e,f)<s-4L,\qquad \diam(G)\le s/2 ,
\end{equation}
where the diameter bound follows by choosing edges incident with any
two nonadjacent vertices.

\paragraph{Large balls at a controlled distance.}
For every $x\in V(G)$ we claim that some $y\in V(G)$ satisfies
\begin{equation}\label{eq:geo-balls}
 t_0\le t=\dist_G(x,y)\le400L,\qquad
 |B_G^{\lfloor t/20\rfloor}(y)|\ge N.
\end{equation}
First $Z=B_G^{400L}(x)$ has order greater than $m^{1/4}$. Otherwise
take an edge $e$ at $x$ and $f\in E(G)\cap E(G_Z)$, using the two strict
majorities in $H$. Both ends of $f$ are at distance at least
$400L+1$ from $x$, while both ends of $e$ are within distance one.
Thus both arms of a shortest cycle in $G$ through $e,f$ have length
at least $400L$.
Apply Lemma~\ref{lem:stretch-geometry} in $G$ with $R=200L$.
The replacement lies in $Z$ and supplies an interval of width $5L$.
The segment being replaced avoids $f$, since both ends of $f$
are outside $Z$. Let $Z'$ be the vertex set of the replacement
without its terminals. The complementary arc $Q$ avoids $Z'$ and
contains $f\in E(G_Z)$. As $Z'\subseteq Z$, the graph $G_Z$
has its edges in $K_{Z'}$. With $a=R+\zeta$ the lower endpoint of
the guaranteed progression,
\[
 \len(Q)+a\le\ell_G(e,f)+2r^2<s .
\]
Since $|Z'|+s\le600L+s<m^{2/5}$, the
\hyperref[par:closing]{cycle-closing argument} of
Section~\ref{sec:geometry}, with the replacement as $F$ and
$Z'$ as its internal vertex set, gives a forbidden $C_s$.

Suppose \eqref{eq:geo-balls} fails. Write $b_h=|B_G^h(x)|$.
For $2t_0\le h\le400L$ put $j=\lceil0.96h\rceil$. Each vertex
at distance in $(j,h]$ has a geodesic ancestor at distance $j$.
As $h-j\le\lfloor j/20\rfloor$ and $j\ge t_0$, the ball about
each such ancestor of radius $h-j$ has fewer than $N$ vertices.
Hence $b_h\le (N+1)b_j$. Since $j\le0.97h$, we reach a radius
below $2t_0$ in $O(\log(400L))$ iterations. Using the degree
bound there gives
\[
 \frac T4 <\log b_{400L}
 \le 2t_0\log(2M)+O(\log(400L))\log(N+1).
\]
Here $\log(400L)=O(\log T)$, and $\log(N+1)=O(\log M+\log T)$.
Since $T\le20As\le20r\exp(r)$ we have $\log T=O(r)$. It follows
for an absolute $C'$ that
\[
        T\le C'\big(r\log(2M)+\log^2 T\big).
\]
For large $T$, $C'\log^2 T<T/2$. Taking $C>2C'$ contradicts our
assumption, proving \eqref{eq:geo-balls}.

\paragraph{A geodesic segment and its end balls.}
Take $x,y,t$ as in \eqref{eq:geo-balls} and fix a geodesic from
$x$ to $y$ in $G$. Write $d=\lfloor t/20\rfloor$.
On its segment of length $R=\lceil t/4\rceil$ beginning at position
$\lfloor t/3\rfloor$, apply Corollary~\ref{cor:stretch-geodesic}.
We have $R\ge10^4r$, and the selected detours satisfy
\[
             \sum_i\ell_i\ge R/20\ge t/80 .
\]
For this stage keep the geodesic together with all these detours,
of total order at most $t+1+3R\le2t$. Every detour vertex is
within $2r$ of the chosen segment, hence outside both closed
end balls of radius $d$. The end balls are disjoint since $2d<t$.

Trim the final $d$ edges of the geodesic. The remaining graph
meets $V=B_G^d(y)$ only at its new terminal, by geodesicity.
This ball has at least $N$ vertices and any two of them can be
joined inside it in at most $2d$ steps via its centre. The same
trimming operation at the initial end is possible for any radius
at most $d$. All detours are retained.

\paragraph{Concatenation using two balls.}
In $H$ choose $x$ for which the least radius $d_*$ needed to
reach $B$ vertices is as small as possible. Fix
$U=B_H^{d_*}(x)$. Since $B>1$, the ball of radius $d_*-1$
has fewer than $B$ vertices, and hence
\[
                 B\le |U|\le(M+1)B.
\]
Apply \eqref{eq:geo-balls} at $x$ in $H$. The ball about $y$
of radius $d$ has at least $N\ge B$ vertices, so $d_*\le d$.
Trim the first $d_*$ and the last $d$ edges of this stage.
We now have a path with detours, its two terminals in the disjoint
balls $U,V$, and no other vertex of the path or its detours in
either ball. Denote the union of the path and its detours by $F$.

Keep $U$ fixed. Let $t_i$ be the untrimmed distances of successive
stages and stop when $\sum_i t_i\ge200L$. Before stopping,
recover $G$ after deleting $X=U\cup V(F)$. The size estimate below
gives $|F|\le2000L\le B$, so $|X|\le(M+2)B$.
By \eqref{eq:geo-recovery}, the current ball $V$ contains a vertex
of $G$. Within $V$ go from the terminal to a first contact $x'$
with $G$ along a path of length at most $2d$, and discard the rest
of $V$. This path meets $F$ only at the terminal and meets $G$
only at $x'$. Append a stage in $G$ starting at $x'$, trimming
only the far end and taking its far ball as the new $V$. This
preserves the stated intersections. In particular the new ball is
disjoint from $U$ and the previous $F$, and misses the connector
because it does not contain $x'$.

Each $t_i$ lies in $[t_0,400L]$. Thus the process is finite and
up to and including the stopping step we have $\sum_i t_i<600L$.
A connector after stage $i$ costs at most $t_i/10$. Therefore
$|F|\le2.1\sum_i t_i<2000L$ at every step. These estimates also
justify the deletion bound inductively, starting with one stage.

\paragraph{Adding all increments at once.}
Let $b_0$ be the length of the concatenated path before making
any detours. Each stage retains at least $0.9t_i$ edges, so
$b_0\ge2$. All selected positions, taken over all stages, may
be used independently. Indeed within a stage this follows from
Corollary~\ref{cor:stretch-geodesic}, and the whole earlier
support was deleted before the next stage. At each position the
two detours and the unchanged edge give excesses
$0,\ell_i-3,\ell_i-1$, where we now index all positions together.
We have
\[
     \sum_i\ell_i\ge 200L/80=5L/2,\qquad
     \sum_i(\ell_i-1)\ge (4/5)\sum_i\ell_i\ge2L .
\]
Since $\ell_i<2r$ and $L\ge4\cdot10^8 r^2$, there are at least
$r$ positions. In units of two apply the sum observation before
Lemma~\ref{lem:stretch-geometry} with $b_i=(\ell_i-3)/2$.
The first $r$ nonzero choices have minimum total excess
$\zeta\le2r^2$ in the original units. Hence $F$ supplies all
lengths of the prescribed parity from $a=b_0+\zeta$ up to at
least $b_0+2L$. This progression has width at least $L$, and
$2\le a<|F|<2000L$ since its first path is simple in $F$.

\paragraph{Closure.}
Recover $G$ after deleting $V(F)$, including both terminals. It
misses fewer than $B$ vertices by \eqref{eq:geo-recovery}.
Within each end ball join its terminal to a first contact with $G$.
The paths have lengths at most $40L$, since the initial and final
stage distances are at most $400L$. Even for a single stage the
balls are disjoint, so the contacts are distinct. A shortest path
in $G$ between the contacts meets the two access paths only at
their ends. By \eqref{eq:geo-diameter} the resulting complementary
path $Q$ has length at most $s/2+80L$ and contains an edge of $G$.

Let $Z$ be $V(F)$ without the terminals. The path $Q$ avoids $Z$
and uses an edge of $G_{V(F)}$, which lies in $K_Z$ by nesting.
We have $|Z|+s<m^{2/5}$ and $a+\len(Q)<2000L+s/2+80L<s$.
The progression in $F$ has width at least $L-2$. Applying the cycle
closure following Theorem~\ref{lem:close-geometry} gives a copy of
$C_s$ in $H$.
This contradiction proves the theorem.
\end{proof}

\section{Cycles in an additive maximiser}\label{sec:large}
Throughout this section $H$ maximises $\pi/(r_Wp)$ for either
additive score in Proposition~\ref{prop:recovery}, with its tie rule
and with $\lambda\ge e^{c_0A}$. Increase the absolute $c_0$ as
necessary. Put $m=|H|$, $T=\log m$ and use $\nu$ for
mass. We allow arbitrary bipartite graphs when $W=1$, and assume the absence
of $C_4$ for $W>1$. By \eqref{eq:ranksides}, both $T$ and the minimum
degree can be taken larger than any required absolute constants.

\begin{lemma}\label{lem:free}
No edge of $H$ is free at an integer radius $r\ge T^7$.
\end{lemma}
\begin{proof}
By Lemma~\ref{lem:expand} the test ball is all of $H$. If $xy$ is free,
remove its witness $Z$ and put $M=H-Z$. Each remaining degree is at least
$\lambda q/w-2b>4$ by \eqref{eq:contact}. Put $D=M-\{x,y\}$.

We first show that $D$ and, for every geodesic $P$ in $D$, the
graph $D-V(P)$ are connected with diameter $O(T^3)$ whenever
nonempty. Consider a ball of radius $i$ in either remaining graph.
There are at most two contacts with $\{x,y\}$. In the second case,
any two neighbours of the ball on $P$ are joined through the ball
by a walk in $D$ of length at most $2i+2$. Since $P$ is geodesic
in $D$, all such neighbours lie in a segment of $P$ with at most
$2i+3$ vertices. The total number of contacts is at most
$2i+5\le20(i+1)$. Lemma~\ref{lem:expand}(3), with $H_1=M$ and
$N=\nu(H)/2$, shows that every ball reaches mass at least
$\nu(H)/2$ in $O(T^3)$ steps. Any two balls that have reached
this mass intersect, since the remaining graph omits $x,y$ and
has total mass strictly less than $\nu(H)$.

Consider all paths in $D$ joining two distinct neighbours of $x$
or two distinct neighbours of $y$. Such paths exist by the degree
bound and connectivity. Choose a shortest path $P$ over both
types of pairs. Interchanging $x,y$ if necessary, assume its
ends are neighbours of $x$. Then $P$ is geodesic in $D$ and has
even length, say $P=p_0p_1\cdots p_{2j}$ with $j\ge1$. By
bipartiteness neither end is adjacent to $y$. Thus $y$ has at
most one neighbour on $P$, since the subpath between any two
such neighbours would be shorter than $P$.

Put $z=p_{j-1}$. Both $y$ and $z$ have neighbours in $D-V(P)$.
Indeed $y$ loses at most two neighbours, and $z$ loses at most
four since $P$ has no chord. Join one remaining neighbour of each
by a shortest path in $D-V(P)$, allowing a trivial path if they
coincide. This gives a $y,z$-path of length $O(T^3)$ whose
interior misses $P$ and $x$. From $x$ we can reach $z$ along $P$
via $p_0$ or $p_{2j}$ in $j$ or $j+2$ steps, respectively.
These lengths also hold for $j=1$, when $z=p_0$. Closing each
route with the same $z,y$-path and $yx$ gives two simple even
cycles through $xy$ whose lengths differ by two. They avoid $Z$
and have lengths at least four and at most $2r$, since
$\len(P)=O(T^3)$ and $r\ge T^7$. This contradicts the witness.
\end{proof}

\begin{lemma}\label{lem:long}
Let $H$ be a bipartite additive maximiser as above with
$\lambda\ge \exp(c_0 A)$, where $c_0$ is sufficiently large. If $W>1$
assume that $H$ is $C_4$-free. Suppose that at least one of
\[
 W>T^{50},\qquad \log\Delta(H)\le T^{1/100},\qquad
 \delta(H)\ge T^{100}
\]
holds. For any distinct vertices $u,v$, there is a $u,v$-path of
each length $s$ in $[T^7/2,m^{1/20}]$ of the prescribed bipartite
parity. Consequently $H$ contains a cycle of every even length
in $(T^7,m^{1/20}]$.
\end{lemma}
\begin{proof}
It suffices to prove the assertion for paths. Apply it to the
ends of any edge with length one less than the desired cycle
length. The path has length greater than one, so it avoids that
edge and closes to a simple cycle.

Fix $u,v$ and such a path length $s$. Mass always means $\nu$,
so each vertex has mass between $1/W$ and one.
By Proposition~\ref{prop:recovery}, $n_*=\nu(V(H))\ge\sqrt m$,
and the minimum degrees on $U,Y$ are at least $10,10W$,
respectively. Take $T$ sufficiently large and put
$h=\lceil CT^3\rceil$, with $C$ as in Lemma~\ref{lem:expand}.
After deleting a set of mass $z\le m^{1/10}$, any two disjoint
surviving sets of mass greater than $CzT^2$ can be joined in the
remaining graph by a path of length at most $h$. Indeed, each set
has a vertex in the connected subgraph of Lemma~\ref{lem:expand}(2).
Join these two vertices inside that subgraph.

We grow a single chain of short cycles starting from $u$. We keep
a smaller tree at $v$ in reserve. It is small enough to exclude
during the construction, yet large enough to reach the chain at
the end. On each cycle the two possible arcs differ in length by
two. To complete the chain we use Theorem~\ref{lem:close-geometry}
to find a path whose shortfall can be made up by the choices of arcs.
The maximum degree may now be too large for the recovery estimate. Instead we use the
second test after that theorem. Two subgraphs containing more than
half the total mass meet, and the diameter bound will put all edges
of each block in one short-cycle class.

\paragraph{Preparing two trees.}
Put $N=T^{25}$. Given $B\subseteq V(H)$ of order at most $T^{80}$
if $W\le T^{50}$, or $T^{26}$ otherwise, we find in $H-B$ a cycle
of length $O(T)$ with two terminals splitting it into arcs of lengths
half the cycle length plus and minus one. Each terminal roots a tree
of mass in $[N,N+1]$ and radius at most $h$. The trees are disjoint and
each meets the cycle only at its root. Their orders are at most
$W(N+1)$ when $W\le T^{50}$ and at most $3N$ otherwise. Throughout,
truncate trees at the first mass at least the target, listing parents
before children. A graph of minimum degree at least three on at most
$m$ vertices has a cycle of length $O(T)$, since BFS at least doubles
each noninitial level until a collision.

We also need an initial pair of trees with the same bounds,
rooted at the prescribed $u,v$, with $B=\varnothing$ and no
cycle. In this case the two roots themselves constitute the
set to be avoided by the rest of the trees. We describe both
constructions together.

First suppose that $W>T^{50}$ or $\delta(H)\ge T^{100}$. We
use the same depth-three construction in both cases. Its essential
feature is that from a vertex of $Y$ we can reach a fresh vertex
of $Y$ in two steps even after excluding all previously used vertices.

Start with $H-B$ and discard every vertex of $U$ having fewer than
ten remaining neighbours. Denote the resulting graph by $J$.
If $W\le T^{50}$, then $\delta(H)\ge T^{100}$ and $|B|\le T^{80}$,
so no additional vertex is discarded and $\delta(J)\ge T^{100}-T^{80}$.
If $W>T^{50}$, every $y\in Y$ has at least $10W$ neighbours in $H$.
Each has a second neighbour in $Y$, and these second neighbours
are distinct by $C_4$-freeness. Thus $|Y|>10W>|B|$. At a surviving
$y$ at most $|B\cap U|$ neighbours were removed directly. Every
further neighbour discarded at the second step had a neighbour in
$B\cap Y$, since its original degree was at least ten. For different
discarded neighbours of $y$ these witnesses are distinct, again by
$C_4$-freeness. Hence $d_J(y)\ge10W-|B|$.

When a cycle is needed take a shortest cycle of $J$ and choose the
terminals as specified above. This cycle has length $O(T)$ and has
no chord. For each terminal in $U$ reserve a neighbour in $Y$ off
the cycle, making the reservations distinct. This is possible since
at most two neighbours of each such terminal lie on the cycle and
its degree is at least ten. For the initial pair we have $B=\varnothing$
and $J=H$. Make the same reservations for roots in $U$, excluding
both prescribed roots. A terminal or root in $Y$ is its own base.
For one in $U$ the edge to its reserved base will be the first
edge of its tree.

At each base $y$ build branches $y u' y'$ of length two, one at a time,
using a new intermediate vertex $u'\in U$ for each branch. Let $X$ consist
of all cycle vertices, both roots, the reserved bases and all tree
vertices used so far, except for $y$ itself. Omit the cycle for the
initial pair. Each tree needs at most $\lceil N\rceil$ branches
since each completed branch contributes $1+1/W$ in mass.
Thus $|X|=O(T+N)$. If $W\le T^{50}$, both steps can be taken
outside $X$ by the minimum degree bound, with $y'\ne y$.
If $W>T^{50}$, at most $|X\cap U|$ choices for the intermediate
vertex are forbidden directly and at most $|X\cap Y|$ are adjacent
to a forbidden vertex of $Y$, by $C_4$-freeness. The degree bound
at $y$ leaves an available neighbour. Any of its other neighbours
in $J$ can be $y'$. This proves the extension at every step.
Stop on reaching mass at least $N$, even in the middle of a branch
if necessary. The order is at most $2+2\lceil N\rceil\le3N$,
and also at most $W(N+1)$ by the minimum vertex mass. The radius
is at most three.

It remains to consider $\log\Delta(H)\le T^{1/100}$ and $W\le T^{50}$.
Set $M=\Delta(H)$ throughout this case. For the initial pair put
$G=H$ and $Q=\{u,v\}$. When a cycle is needed, take the graph
$G\subseteq H-B$ from Proposition~\ref{prop:recovery} with $X=B$.
Indeed, $|B|\le T^{80}=o(m^{2/5})$ and
$M\le\exp(T^{1/100})=o(m^{1/10})$. The order loss is at most
$5M|B|\log^2(\mathrm e m)=o(m)$, and the recovered graph
satisfies $\lambda_G\ge\lambda/2$.
The factor in the maximisation is $p$ for the initial pair and
$(1+p)/2$ for a new cycle. The degree and rank estimates in the
proof of Proposition~\ref{prop:recovery} hold for either factor. Thus in both cases $\nu(G)\ge\sqrt{|G|}$,
$\log|G|\sim T$ and $N<\nu(G)/2$. We can apply
Lemma~\ref{lem:expand}(3) in $G$ with $Z=\varnothing$ and any
integer radius at least $(\log|G|)^7$.

When a cycle is needed take a shortest cycle $Q$ in $G$, of length $O(T)$
by the degree bound. In either case put
$a=\lceil C\log^3(eN)\rceil$ with $C$ from Lemma~\ref{lem:expand}.
There is a vertex $z$ at distance exactly $3a$ from $Q$, since $G$
is connected and the $3a$-neighbourhood of $Q$ has order at most
$|Q|(2M)^{3a}=\exp(o(T))$. Let $P$ be a shortest path from $z$ to
$Q$, ending at $x$. For the initial pair take $y$ to be the
other prescribed root. For the cycle take $y$ at circular
distance $|Q|/2-1$ from $x$. Regard $Q$ as its vertex set in
the deletions below.
Delete $(Q\cup V(P))\setminus\{y\}$. For a surviving ball of
radius $i$ any two of its neighbours in the deleted set are at
distance at most $2i+2$ in $G$. A shortest cycle is isometric,
since a shortcut together with the shorter arc would contain a
shorter cycle. Fixing one contact on the cycle, all the others
lie within circular distance $2i+2$ of it. Thus there are at
most $4i+5$ contacts on $Q$, and in the initial case at most
two. The contacts on the geodesic $P$ span at most $2i+2$ edges,
so there are at most $2i+3$ of them. The sum is at most $20(i+1)$.
By Lemma~\ref{lem:expand}(3) with $Z=\varnothing$,
a BFS tree at $y$ reaches mass $N$ within radius $a$. The
radius-$a$ ball about $z$ in $G$ also reaches mass $N$. It
misses $Q$ and the tree at $y$ because $\dist_G(z,Q)=3a$.
Take a BFS tree rooted at $x$ in the union of $P$ and the
subgraph induced by this ball. The path $P$ was deleted before
growing the tree at $y$, so the union misses that tree and meets
$Q$ only at $x$. Each vertex in the union can be reached from
$x$ within $3a+a=4a\le h$ steps there. Truncating at mass $N$
gives the required tree and the stated order bound.

\paragraph{Growing one chain.}
Start with the two trees at $u$ and $v$. Keep the entire tree at
$u$ and truncate the tree at $v$ at the first mass at least
$N_0=T^{12}$. Write $T_v$ for this smaller tree. The choice of
$N_0$ ensures that
\[
                T^8=o(N_0),\qquad (N_0+T^6)T^2=o(N).
\]
The first estimate will put $T_v$ within reach of the last join.
The second allows us to avoid $T_v$ at every earlier join.

Initially the chain $F$ consists of the vertex $u$, and its active
terminal $x=u$ carries the tree at $u$. At each stage $F$ misses
$T_v$ and the active tree $T_x$ has mass in $[N,N+1]$, misses
$T_v$ and meets $F$ only at $x$. We do not include the rest of
$T_x$ in $F$. After $j$ steps we will have
\[
                       |F|\le 1+j(3h+C'T),
\]
where $C'T$ bounds the length of any new cycle.

Suppose $j<6h$. Use the preceding construction with
$B=V(F)\cup V(T_x)\cup V(T_v)$ to find a new cycle with two
trees. Indeed, the chain has order $O(T^6)$, while the trees
in $B$ together have order at most $2W(N+1)$ if $W\le T^{50}$
and at most $6N$ otherwise. These orders fit the respective
bounds $T^{80}$ and $T^{26}$ on $|B|$.

Temporarily delete all of $T_v$, all of $F$ except $x$, and the
new cycle except for its two terminals. The deleted mass $z$ is
at most $N_0+1+O(T^6)$, so $z\le m^{1/10}$ and $CzT^2<N$.
All three large trees are intact. Take a shortest path from
$T_x$ to the union of the two new trees in the remaining graph.
It has length at most $h$ and no internal vertex in any of the
three trees. Extend it at each end to the corresponding root
within its tree. This gives a simple join of length at most $3h$,
meeting $F$ only at $x$ and the new cycle only at one terminal.
Append the join and the cycle to $F$. Discard the unused parts of
the two trees used by the join. The other terminal of the cycle,
with its untouched tree, becomes active. This proves the order
bound and preserves all the stated disjointness conditions.

After $6h$ steps let $x$ be the active terminal. Between $u$ and
$x$ the chain $F$ supplies paths of every length
\[
             a,\ a+2,\ \ldots,\ a+12h,\qquad 2\le a=O(T^6).
\]
Here $a$ counts the fixed joins and the shorter arc of each
cycle. To preserve all choices of arcs, put $Z=V(F)\setminus\{x\}$
and seek an $x,v$-path in $H-Z$.

\paragraph{Connecting to the reserved tree.}
For each $X\subseteq V(H)\setminus Z$ with $|X|\le s$, take
$P_X\subseteq H-(Z\cup X)$ from Lemma~\ref{lem:expand}(2).
This is possible since $\nu(Z\cup X)\le O(T^6)+s\le m^{1/10}$.
Each $P_X$ is connected, has diameter at most $h$, and satisfies
\[
 \nu(P_X)\ge n_*-C\big(\nu(Z)+|X|\big)T^2>n_*/2 .
\]
In particular each has an edge, and every two meet. If $|X|\le1$
the missing mass is $O(T^8)<N_0$. Thus even the smaller tree
$T_v$ meets $P_X$, as does $T_x$. These two disjoint trees lie
in $H-Z$.

In $H-Z$ use the family
\[
 \mathcal F=\{P_X:X\subseteq V(H)\setminus Z,\ |X|\le s\}
       \cup\{P_\varnothing\cup T_x,\ P_\varnothing\cup T_v\}.
\]
Adding the two trees in separate members gives a uniform diameter
bound. Indeed, each tree has diameter at most $2h$ and meets
$P_\varnothing$, of diameter at most $h$. Thus all members are
connected and have diameter at most $3h$. Each contains a subgraph
of mass greater than $n_*/2$, so any two meet. Consequently the
union of every nonempty subfamily has diameter at most $6h$, by
passing through a point of intersection. Every set $X$ of at most
$s$ vertices misses its own $P_X$, whence $\tau(\mathcal F)>s$.

Take $L=12h+1$. Since $2\diam(J_X)+1\le L$ for $|X|<s$,
the second test after Theorem~\ref{lem:close-geometry} applies.
The union $J_\varnothing$ contains both terminal trees, and
for each vertex $w$ in that union the member $P_{\{w\}}$
avoids $w$ and meets both trees. By the observation on entering
the common block, a shortest $x,v$-path $Q$ in $J_\varnothing$
uses an edge of that block. Its length is at most $6h$.
Since $s\ge T^7/2$ and $a=O(T^6)$, we have
$\len(Q)\le s-a\le s$ for large $T$. The theorem gives an
$x,v$-path in $H-Z$ of length $b$ satisfying
\[
                       s-a-L+3\le b\le s-a .
\]
Since $L-3=12h-2$, we have $a\le s-b\le a+12h$.
The connector meets $F$ only at $x$,
so its concatenation with a shortest chain path has the prescribed
$u,v$ parity. Thus $s-b$ has the parity of $a$. Choosing the chain
path of length $s-b$ gives a simple $u,v$-path of length $s$.
\end{proof}

\section{Reducing the order under a degree bound}\label{sec:reduce}

The reduction uses one missing even length at a time. We give
its local form so that the length may be chosen anew in each subgraph.
Keep \eqref{eq:rankconstants} with $A\ge1$. Let $D\ge e^{BA}$ be real,
where $B$ is a sufficiently large absolute constant. We write $E_A$ in
bounds for quantities at most $e^{cA}$ for absolute $c$. The constant
$c$ may change a fixed number of times and is independent of $B$.
For fixed $a,\eta>0$ we may thus require $E_A(\log D)^a<D^\eta$
by taking $B$ sufficiently large.
Write $R_W(X)=e(X)/h_W(X)$, with value zero in the edgeless case.
An ordinary maximiser is a bipartite graph with an edge maximising
$R_W$ over its own subgraphs, breaking ties by fewest edges and
omitting isolates. We require $C_4$-freeness if $W>1$. The choice
of the shores is part of the data. A maximiser selected in a larger
graph is an ordinary maximiser in this sense.

\begin{lemma}\label{lem:step}
Let $H$ be an ordinary maximiser with $\Delta(H)\le M$, $M\ge D$. Put
\[
 m=|H|,\quad T=\log m,\quad v=\log T,\quad z=\log\log M.
\]
Suppose $H$ misses some even length $s\ge4$ with
$T/(20A)\le s\le m^{1/20}$.
If $v>10^5 z$ and $R_W(H)\ge e^{c_1 A}$ for a sufficiently large absolute
$c_1$, then there is an ordinary maximiser $H^+\subseteq H$,
with the same $W$ and inherited shores, such that
\[
 \log\log|H^+|\le v/2,\qquad
 R_W(H^+)\ge R_W(H)-E_A\left(\frac{z+\log v}{v}\right)^{1/5}.
\]
\end{lemma}
\begin{proof}
We shall use a smaller radius to control the order of a subgraph
and a larger radius to ensure that no special edge remains in the
final maximiser. We first describe how to choose the two radii
while controlling the loss in the ratio.

\paragraph{The range of the radii.}
Write $R=R_W(H)$, so $\lambda=p(H)R\ge R$. Take $c_0$ sufficiently
large for Theorem~\ref{th:order} and Lemmas~\ref{lem:free}
and~\ref{lem:long}, and $c_1\ge c_0$ as specified below.
Since $v>10^5z$, we have $T>(\log M)^{10^5}$, so
$\log\Delta(H)\le\log M\le T^{1/100}$. The upper bound
$s\le m^{1/20}$ and Lemma~\ref{lem:long} now rule out $s>T^7$. Thus
\begin{equation}\label{eq:window}
 T^{9/10}\le T/(20A)\le s\le T^7,\qquad m\le e^{20As}.
\end{equation}
Indeed $20A\le (20/B)\log M\le T^{1/10}$ for large $B$.
Every subgraph considered below is bipartite, misses $C_s$ and
has order at most $\exp(20As)$.

Put $r_0=\lceil\log(9sM)\rceil$ and $r_i=r_{i-1}^{32}$ for $i\ge1$.
Since $\log s\le7v$ and $\log M=e^z$, we have
$r_0\le 4+7v+e^z$ and $\log r_0\le z+\log v+4$. In particular
$32\log r_0\le v/25$, using $z<v/10^5$ and the fact that $v$
is uniformly large as $M\ge D\ge e^{BA}$. Hence
\[
                 j=\max\{i:r_i\le T^{1/25}\}
\]
exists and is at least one. For $0\le i\le j$ the radii satisfy
$\lceil\log s\rceil\le r_i\le T^{1/25}\le s^{1/20}$ by
\eqref{eq:window}. Maximality gives
$32^{j+1}\log r_0>v/25$. Since $32=2^5$ and $j\ge1$, we obtain
\[
 (2^j-1)^{-1}\le 2^{1-j}
       =O\left(\left(\frac{z+\log v}{v}\right)^{1/5}\right).
\]

\paragraph{Choosing consecutive radii.}
For $0\le i\le j$ put
\[
 D_i=\max_{\substack{X\subseteq H\\ e(X)>0}}
     \frac{e(X)+\varphi_{r_i}(X)}{h_W(X)}.
\]
Then $D_0\ge\cdots\ge D_j\ge R$ by restriction to smaller radii.
By Lemma~\ref{lem:deletion}, $\varphi_{r_0}(X)\le C_A b|X|$.
We can omit isolates in the maximum, so $h_W(X)\ge q|X|/2$ gives
$D_0-R\le 2C_A b/q=:C_*'$. For some $1\le i\le j$,
\begin{equation}\label{eq:sum}
 2D_i-D_{i-1}\ge R-C_*'/(2^j-1).
\end{equation}
In fact, writing out the weighted sum gives
\[
 \sum_{i=1}^{j}2^{i-1}\big((D_{i-1}-R)-2(D_i-R)\big)
  =(D_0-R)-2^j(D_j-R)\le C_*'.
\]
The weights sum to $2^j-1$, so at least one expression in
parentheses is at most $C_*'/(2^j-1)$. By
\eqref{eq:rankconstants} we may fix $c_1$ so that
$e^{c_1 A}\ge e^{c_0 A}+C_*'$ for all $A\ge1$.
In particular $2D_i-D_{i-1}\ge e^{c_0 A}$ for the chosen $i$.

\paragraph{Paying for the deleted edges.}
Put $r=r_{i-1}$ and $r'=r_i$. Choose $X$ attaining $D_i$,
omitting isolates. Let $F$ consist of the edges of a longest
sequence of free deletions at radius $r'$ in $X$ and put
$J=X-E(F)$. Thus $e(F)=\varphi_{r'}(X)$.

Each deletion in this sequence is also free at radius $r$ in
the graph present at that step. By the second inequality in
\eqref{eq:cost}, the cost at radius $r$ cannot decrease as we
perform these deletions. Consequently
\[
 \begin{aligned}
  2e(X)-c_r(J)&\le 2e(X)-c_r(X)\\
  &=\max_{Z\subseteq E(X)}\{e(X-Z)+\varphi_r(X-Z)\}\\
  &\le D_{i-1}h_W(X).
 \end{aligned}
\]
The equality follows from the definition of $c_r$. For the last
line, each term with $e(X-Z)>0$ is bounded by
$D_{i-1}h_W(X-Z)$, and $h_W$ is monotone. The term for the
edgeless graph is zero.

Let $n_F$ be the number of nonisolated vertices of $F$. Restricting
the deletion sequence to $F$ on these vertices preserves freeness,
so Lemma~\ref{lem:deletion} gives $e(F)\le C_A b n_F$. Choose a side
of the bipartition containing at least $n_F/2$ nonisolated vertices
and select one incident edge at each of them. These edges form a
star forest $P$, with its centres on the other side. Thus
$we(P)\ge wn_F/2\ge2e(F)$. If $F$ has no edges, take $P$ empty.
Since $e(X)+e(F)=D_i h_W(X)$, the cost score of $J\cup P$
with $P$ special satisfies
\[
 c_r(J)+we(P)\ge2e(X)-D_{i-1}h_W(X)+2e(F)
                =(2D_i-D_{i-1})h_W(X).
\]
\paragraph{Returning to the ordinary ratio.}
The graph $J\cup P$ has an edge, since $P$ is nonempty whenever
$F$ has an edge, and otherwise $J=X$. Its denominator is at most
$h_W(X)$. Maximise the cost ratio in $J\cup P$ with the usual
tie rule, obtaining $U'$. Its cost ratio is at least $2D_i-D_{i-1}$.
Multiplying by $p(U')\ge1$ gives
$\lambda\ge2D_i-D_{i-1}\ge e^{c_0 A}$. The input $J\cup P$ has
maximum degree at most $M$ and inherits $C_4$-freeness when
$W>1$. Moreover $\log(9sM)\le r\le s^{1/20}$ and $r\ge BA$.
Thus Theorem~\ref{th:order} gives
\[
 \log |U'|\le C r\log(2M)\le C r^2 .
\]

Inside $U'$ maximise the additive ratio with inherited weights
$1,w$, obtaining $H^+$ with the same tie rule. Evaluated on
$U'$ the additive score dominates the cost score because
$c_r$ is at most the ordinary edge count. Hence the new ratio
is at least $2D_i-D_{i-1}$, and the additive parameter
$\lambda$ for $H^+$ is again at least $e^{c_0 A}$.
If any special edge survived,
take the earliest surviving one in the chosen deletion sequence.
All ordinary edges of $H^+$ lie in $J$, and every other special edge
of $H^+$ comes later. Thus $H^+$ was present at this deletion and the
edge is free in $H^+$ at radius $r'$ by restriction. This contradicts
Lemma~\ref{lem:free}, since
\[
(\log|H^+|)^7\le C^7r^{14}<r^{32}.
\]
Hence $H^+$ has only ordinary edges. On all its subgraphs the
additive ratio is $R_W$, with the same tie rule. Thus $H^+$
is an ordinary maximiser. By \eqref{eq:sum} and the estimate on
$(2^j-1)^{-1}$,
\[
 R_W(H^+)\ge R-\frac{C_*'}{2^j-1}
  \ge R-E_A\left(\frac{z+\log v}{v}\right)^{1/5}.
\]
Also $\log |H^+|\le C r^2\le C T^{2/25}\le T^{1/2}$.
Taking logarithms gives $\log\log|H^+|\le v/2$.
All comparisons are uniform since $A\le(\log M)/B$.
\end{proof}

\paragraph{Accumulated loss.}
We will use only two rules for the degree bound. Either $M$ stays
fixed throughout a run of the reduction or $M=T^7$ at each input.
In both cases the total loss over any finite run is at most $E_A$.
To see this, number the inputs backwards, starting at the last
input, and denote their parameters by $v_i,z_i$. By
Lemma~\ref{lem:step}, $v_i\ge 2^i v_0$. For both rules we may
write $z_i=z(v_i)$, where $z(v)$ is constant for the first rule
and equals $\log(7v)$ for the second. The function
\[
                   \frac{z(v)+\log v}{\sqrt v}
\]
is decreasing for $v\ge v_0$. Indeed, its derivative has the
sign of $v z'(v)+1-(z(v)+\log v)/2$, which is negative since
$v z'(v)\le1$ and $v_0$ is sufficiently large. Therefore
\[
 \left(\frac{z_i+\log v_i}{v_i}\right)^{1/5}
 \le\left(\frac{v_0}{v_i}\right)^{1/10}
       \left(\frac{z_0+\log v_0}{v_0}\right)^{1/5}
 \le 2^{-i/10}.
\]
The last inequality uses $v_0>10^5 z_0$ and large $v_0$.
The geometric series is bounded independently of the number
of reductions.

\paragraph{A local hypothesis.}
Let $0\le t\le D$ and $e^{c_1 A}\le R_0\le D/1000$.
For an input graph $G$, consider all ordinary maximisers
$H\subseteq G$ of ratio at least $R_0$, for all allowed weights
and choices of shores. For each put $m=|H|$ and $T=\log m$.
Whenever
\begin{equation}\label{eq:trigger}
 W>T^{50}\quad\text{or}\quad\log\Delta(H)\le T^{1/100}
 \quad\text{or}\quad\delta(H)\ge T^{100},
\end{equation}
we require that $H$ miss an even length $s\ge4$ satisfying
\begin{equation}\label{eq:localmissing}
                  T/(20A)\le s\le\max\{t,m^{1/20}\}.
\end{equation}
For a graph avoiding a sequence of even integers with first term $t\ge12$
and growth \eqref{eq:growth}, take the first term at least $T/(20A)$.
If it is not $t$, its predecessor gives the upper bound $m^{1/20}$.
No condition on the next missing length is needed.

For fixed $A$ and $R_0$, say that an edge $e$ has a \emph{witness
at label $\ell$ in $Y$} if some ordinary maximiser $H\subseteq Y$
of weight one satisfies
\[
 e\in E(H),\qquad R_1(H)\ge R_0,\qquad |H|\le \exp(\ell).
\]
Here the witness is a subgraph. The vertex set used to certify
a free deletion plays a separate role.
We do not impose \eqref{eq:trigger} on a witness. Whether $H$ is an
ordinary maximiser depends only on $H$ and its subgraphs. Thus a
witness in $Y$ remains a witness in every supergraph of $Y$.
Equivalently, absence of a witness persists on passing to a
subgraph that still contains $e$.

\begin{proposition}\label{prop:three}
Assume the local hypothesis above. Let $C_0=10^9$.
For an absolute $c_2$, put $C_*=e^{c_2 A}R_0$.
The following hold for subgraphs $F$ of $G$.
\begin{enumerate}
\item If $|F|\ge1$, $D\ge C_0t$ and $\Delta(F)\le D^{100}$, then $d(F)<D/4$.
\item Suppose $F$ is bipartite on $U,Y$, is $C_4$-free and has
maximum degree at most $M\ge e^e$. With $P_0=10^8$ and
$W=\max\{D^{20},(\log M)^{P_0}\}$, we have
\[
                       e(F)\le C_*(|U|+W|Y|).
\]
\item Let $F$ be bipartite. Give each edge $e=xy$ an integer label
$\ell_e\ge\max\{D,d_F(x),d_F(y)\}$. Suppose the edges can be deleted
in nonincreasing label order. Suppose that in the graph present
just before its deletion each $e$ is free at radius $\ell_e$ or has
no witness at label $\ell_e$. Then $e(F)\le C_*|F|$.
\end{enumerate}
\end{proposition}
\begin{proof}
In each iteration with $M\ge D$ and $v>10^5z$ we have
$\log\Delta(H)\le T^{1/100}$ and $m^{1/20}\ge D\ge t$.
Thus \eqref{eq:localmissing} supplies the length for
Lemma~\ref{lem:step} whenever $R_W(H)\ge R_0$.
In (1) and (2) we use a fixed bound $M$. In (3) we will check
that we may use $M=T^7$ at each input. The preceding estimate
then bounds the total loss in all three cases.

For (1), if $d(F)\ge D/4$, a maximum cut gives a bipartite graph
whose maximum $R_1$ is at least $D/32$ since $h_1(X)\le2|X|$.
Iterate with $M=D^{100}$ while $v>10^5 z$. The total loss is less
than $D/100$, so every ratio remains at least $D/100>R_0$.
The orders decrease strictly. At termination, by
Proposition~\ref{prop:recovery} and $h_1(H)\ge0.99m$, we have
\[
 T\le (100\log D)^{10^5},\qquad
 d(H)\ge D/100,\qquad \delta(H)\ge Dq/(100w)\ge D^{9/10}>T^{100}.
\]
Take $s$ from \eqref{eq:localmissing}. If $s>m^{1/20}$, then
$T<s\le t$ for large $D$. Equation~\eqref{eq:local}, with the
local density bounded by $s$, gives $d(H)\le16(1+e^4)t$,
impossible since $D\ge C_0t$. Otherwise Lemma~\ref{lem:long}
gives $s\le T^7$ and \eqref{eq:local} yields
\[
             d(H)\le16(1+e^{80A})T^7<D/100.
\]
This keeps the coefficient of $t$ absolute.

For (2) assume $F$ has an edge and $W<M$, since $e(F)\le M|Y|$.
Then $M>D$. If the initial maximum of $R_W$ exceeds $R_0$ plus
the loss bound, iterate with this $M$ to reach a maximiser with
$T\le(\log M)^{10^5}$. Proposition~\ref{prop:recovery} gives
$m\ge W\ge D^{20}$. Since $W\ge T^{1000}$, we get
$s\le m^{1/20}$ by \eqref{eq:localmissing}, hence
$s\le T^7\le W$ by Lemma~\ref{lem:long}. We have $m\le e^{20As}$,
so Lemma~\ref{lem:asym} bounds $e(H)$ by $E_A\mu(H)$.
As $h_W(H)\ge0.99\mu(H)$, the final ratio is at most $E_A$.
In either case the initial maximum is at most $R_0+E_A$.

For (3) restrict the given deletion order to each successive
ordinary maximiser of weight one. At the deletion of a surviving
edge the restricted graph is a subgraph of the graph at its
original deletion. Both freeness and absence of a witness therefore
persist. Suppose the current maximiser $H$ has ratio at least $R_0$.
Write $\ell$ for the label of its first remaining edge $e$.
Then $\ell\ge\max\{D,\Delta(H)\}$, since it is the largest label
in $H$ and the original labels bound the degrees of both ends.
If $e$ is free in $H$ at radius $\ell$, Lemma~\ref{lem:free}
gives $\ell<T^7$. Otherwise $e$ has no witness at label $\ell$
in $H$. If $m\le \exp(\ell)$, the graph $H$ itself would be such a
witness. Thus $\ell<\log m=T<T^7$ in this case as well.

We can therefore use $M=T^7$ at this input. Now
\[
        v>(\log D)/7,\qquad z=\log(7v).
\]
As $v/\log(7v)\to\infty$, we have $v>10^5z$ uniformly for large
$D$. Thus another reduction is available.
Strict decrease of the order forces the ratio below
$R_0$. The loss bound for changing caps bounds the initial maximum
by $R_0+E_A$. In both (2) and (3) use $h_W(F)\le2\mu(F)$ and
increase $c_2$ to obtain the claimed edge counts.
\end{proof}

\section{Projections and the proof of the growth criterion}\label{sec:end}
Write $t=2p\ge12$ and retain $C_0=10^9$. We use $A\ge1$,
$D\ge e^{BA}$ and the notation $E_A$ of Section~\ref{sec:reduce}.
The constants implicit in $E_A$ are absolute and independent of $B$.
After fixing $c_2$ in Proposition~\ref{prop:three}, choose $B$ large
enough for the preceding results and for all the fixed products of
$E_A$ bounds below to be at most $D^{1/10}$.

\subsection{A projection with a single change of length}\label{sec:wedge}
Suppose $G$ has order $n$ and average degree $D\ge C_0t$, every subgraph
has average degree at most $D$, and $G$ misses $C_t$. Let
\[
 S=\{v:d_G(v)>D^{100}\},\qquad |S|\le n/D^{99}.
\]
Assume $e(G-S)<Dn/8$. Since $e(G[S])\le D|S|/2$, there are at least
$Dn/3$ edges across the cut. For
$X=\{x\notin S:|N_G(x)\cap S|\ge D/8\}$ this gives
\[
 \frac{D}{2}(|S|+|X|)\ \ge\ e(S,X)\ \ge\ \frac{5Dn}{24},
 \qquad |X|\ge n/3.
\]
Colour a pair of vertices of $S$ red if they have at least $p$ common
neighbours in $X$, and blue otherwise. Write $S_x=N_G(x)\cap S$.
For $x\in X$, no $S_x$ is entirely red. Otherwise $|S_x|\ge D/8\ge p$
gives a red path on $p$ vertices. Each edge has at least $p-1$ common
neighbours in $X\setminus\{x\}$. Choosing distinct ones greedily lifts
the path to one of length $2p-2$, and closing through $x$ gives $C_t$.

A $K'$-uniform hypergraph consists of a vertex set and a family
of distinct $K'$-element subsets, called hyperedges. Its incidence
graph has one side for the vertices and one for the hyperedges,
with adjacency given by membership. A hypergraph vertex has
degree equal to the number of hyperedges containing it.

\begin{lemma}\label{lem:wedge}
At least one of the following conclusions holds.
\begin{enumerate}
\item For every integer $2\le K'\le D/8$ there is a linear $K'$-uniform
hypergraph on a subset of $S$ with at least $n/6$ hyperedges,
whose incidence graph is a subgraph of $G$. Here linear means that
distinct hyperedges meet in at most one vertex.
\item There is a simple graph $J$ on a subset of $S$ with
$d(J)\ge D^{99}/(96p)$ such that every cycle of length $a$ in $J$
gives cycles of both lengths $2a$ and $2a+2$ in $G$.
\end{enumerate}
\end{lemma}
\begin{proof}
Say that a pair of $S$ is shared if it has at least two common
neighbours in $X$. If at least $n/6$ centres $x$ have no shared
pair in $S_x$, take an arbitrary $K'$-set in each such $S_x$.
No two chosen sets can share a pair. The chosen centres supply
the hyperedge nodes of the incidence graph, giving (1).

Otherwise at least $n/6$ centres have a shared pair. For each of
them choose distinct $u,w',v\in S_x$ with $uw'$ shared and $uv$
blue. When all pairs are blue, extend any shared pair by a third
vertex. If a red pair exists, it suffices to find incident red and
blue pairs. These exist since any two edges of a complete graph
are joined by a sequence of incident edges, and $S_x$ has a blue pair.
Fix $x'\in X\setminus\{x\}$ adjacent to $u,w'$. Split $S$ and $X$
independently into two random classes each, by fair coin tosses.
Retain a centre when $u,v$ lie in the first class of $S$, $w'$ in the
second, $x$ in the first class of $X$, and $x'$ in the second.
The probability is $1/32$, since the five specified vertices
are distinct. By linearity of expectation at least $n/192$ centres
survive in some outcome, even if the events for different centres
are dependent. Select one centre per distinct blue pair $uv$,
obtaining a simple graph $J$ with at least $n/(192p)$ edges, since each blue
pair has fewer than $p$ common neighbours in $X$. The bound
$|J|\le|S|\le n/D^{99}$ gives the claimed average degree.

For every cycle of $J$ replace each edge by its path $u x v$.
The centres are distinct because each centre was assigned only one pair.
On any one edge we may instead use $u x'w'x v$. The two extra vertices
lie in the reserved classes and do not occur on any of the other paths.
Only one change is needed, so choices for different edges may reuse the
same reserved vertices. This proves the second assertion.
\end{proof}

\subsection{A projection with three path lengths}\label{sec:threepaths}

The next lemma uses just the two edge bounds in
Proposition~\ref{prop:three}(2),(3). It does not use any conclusion
about which cycle lengths occur. This will let us use it both in
the induction below and in Section~\ref{sec:ambient}. For $z\ge1$ write
\[
                     M(z)=\lceil\exp(\exp z)\rceil .
\]
The extra exponential will allow us to bound $e^\ell$, the order
bound on a witness for a base edge, by a single logarithm of the
scale in the supergraph theorem.

\begin{lemma}\label{lem:projection}
Let $D$ be sufficiently large, $C_*\ge2$, and set
\[
  k=\lceil5(C_*+1)\rceil,\qquad K'=12\lceil C_*\rceil(k+3)\le D .
\]
Let $I$ be the incidence graph of a linear $K'$-uniform hypergraph
with $h>0$ hyperedges. Each vertex of the hypergraph belongs to
at least $D^{40}$ hyperedges.
Suppose every subgraph of $I$ satisfies the conclusions of
Proposition~\ref{prop:three}(2),(3) for $D,C_*$, with the same
parameters $A,R_0$ for witnesses throughout and with $b=256$ in
the definition of a free deletion.

There exist an integer $\ell\ge D^{40}$ and a simple graph $J$
on a subset of the hypergraph vertices with $d(J)\ge M(\ell)$.
Each edge of $J$ is represented in $I$ by three paths between
its ends, of lengths
\[
                 4,\quad 2j+2,\quad 2j+4
                   \qquad(3\le j<\ell),
\]
where $j$ may depend on the edge. The length-four path contains
an edge $f$ with a witness at label $\ell$ in $I$. The interiors
of the three paths avoid $V(J)$, and their union is disjoint from
the interiors for every other edge of $J$. Paths for the same edge
may intersect. We impose no disjointness condition on the witnesses.
\end{lemma}

\begin{proof}
Write $d_v$ for the degree of a hypergraph vertex in $I$.
A hyperedge is identified with its node in $I$.
Set $P_0=10^8$ and $\tau_0=D^{40}$.

\paragraph{Separating degrees.}
Group vertices by degrees $d_v\in[\tau_i,\tau_{i+1})$, starting at $i=0$,
where $\tau_{i+1}=\exp(\tau_i^{1/(2P_0)})$. Since $P_0$ is absolute, we
may assume $D$ so large that $\tau_{i+1}\ge \tau_i^{8P_0}$ for every $i$.
For each $i$ retain the incidences of the $i$th group with hyperedges
containing more than $2C_*$ of its vertices. Let $I_i$ be their number
and $X_i,Y_i$ the participating hyperedge nodes and vertices, respectively.
This incidence graph is $C_4$-free, has degree cap $\tau_{i+1}$, and the
weight in Proposition~\ref{prop:three}(2) is $\sqrt{\tau_i}\ge D^{20}$.
Thus
\[
 I_i\le C_*|X_i|+C_*\sqrt{\tau_i}\,|Y_i|
 \le I_i/2+\frac{C_*}{\sqrt{\tau_0}}\sum_{v\in Y_i}d_v .
\]
Here $d_v$ refers to the degree before restricting to the group.
Summing gives $\sum_i I_i\le2C_*K'h/\sqrt{\tau_0}\le K'h/4$.
On at least half the hyperedges there are at least $K'/2$ vertices
whose groups each contain at most $2C_*$ vertices of that edge.
Let $X'$ be the nodes of these hyperedges and $h'=|X'|\ge h/2$.
For each $x\in X'$ we have at least $K'/(4C_*)\ge3(k+3)$ such
group indices. Take one vertex from each of the $k$ smallest of these
groups, forming a set $Y_x$, and one from each of the two largest,
denoted by $a_1(x),a_2(x)$. If $y\in Y_x$ is in group $i$, each
of these last two vertices is in a group of index at least $i+4$.
Indeed, the gap in ranks is at least $3(k+3)-1-k\ge4$, and the gap
in indices is at least as large. We use all four steps of separation.
First,
\[
        \tau_{i+3}=\exp(\tau_{i+2}^{1/(2P_0)})
           \ge\exp(\tau_{i+1}^4)\ge\exp(d_y^4).
\]
Taking one further step gives, for $u\in\{a_1(x),a_2(x)\}$,
\[
 d_u\ge\tau_{i+4}
 \ge\exp\!\left(\exp\!\left(\frac{d_y^4}{2P_0}\right)\right)
 \ge\exp(\exp(2d_y))\ge M(d_y)^4 .
\]
For the last two inequalities use $d_y\ge D^{40}$ and take $D$ large
enough that $z^4/(2P_0)\ge2z$ and
$4\log M(z)\le4(e^z+\log 2)\le e^{2z}$ for every $z\ge D^{40}$.

Put $A(x)=\{a_1(x),a_2(x)\}$ and $Y=\bigcup_{x\in X'}Y_x$.
Make a bipartite graph $F$ on $X',Y$ by joining each $x$ to the
$k$ vertices of $Y_x$. Give $xy\in E(F)$ the label $\ell(xy)=d_y$,
where $d_y$ is the degree in the original graph $I$. In particular,
all edges at $y$ have the same label. Since $\sum_v d_v=K'h$,
we have $|Y|\le K'h/D^{40}\le h'$. For every $xy\in E(F)$,
\begin{equation}\label{eq:levels}
 \ell(xy)\ge D^{40},\qquad
 d_u\ge M(\ell(xy))^4\quad(u\in A(x)).
\end{equation}
The label dominates both endpoint degrees in $F$, since
$d_F(x)=k\le D$ and $d_F(y)\le d_y$.

\paragraph{Choosing the interiors of the paths.}
Start with $R=F$. We delete edges but retain all the vertices of
$R$ throughout. At each step take an edge $xy$ of maximum remaining
label $\ell=\ell(xy)$, where $x\in X'$ and $y\in Y$. We either
record $xy$ and delete it alone, or construct paths and delete all
edges meeting their interiors.

If $xy$ has no witness at label $\ell$ in $R$, record and delete
$xy$. Do the same if
$y$ has no other neighbour in $R$. In the latter case the deletion
is free at radius $\ell$ since no cycle contains $xy$.
Otherwise choose any neighbour $z\ne x$ of $y$ in $R$. Look for
two $x,y$-paths in $R-z-xy$ of lengths $2j-1,2j+1$ for a common
$2\le j<\ell$. If no such pair exists, record and delete $xy$.
This deletion is free at radius $\ell$, since $\{z\}$ satisfies
\eqref{eq:contact} and can be intersected with the test ball.

When the paths exist, choose two of them with the stated lengths.
In fact $j\ge3$, since a path of length three together with $xy$
would give a $C_4$ in $I$. For each $a\in A(x)$ and $a'\in A(z)$
use the incidences of $I$ at the two ends to form the path
\[
                           a\,x\,y\,z\,a'
\]
and its two variants replacing $xy$ by the chosen paths. Their
lengths are $4,2j+2,2j+4$, and the base path contains the edge
$xy$. Fix a witness for $xy$ at label $\ell$ in the current $R$.
This is a witness in $I$, regardless of which edges are deleted
in subsequent steps.

We check that all four choices of ends are valid. The hyperedges
$x$ and $z$ already meet at $y$, so linearity gives
$A(x)\cap A(z)=\varnothing$. As $\ell(zy)=\ell(xy)=\ell$,
\eqref{eq:levels} gives degree at least $M(\ell)^4$ in $I$ for
all four candidate ends. Every internal vertex on the hypergraph
vertex side has degree at most $\ell$ in $I$, since it is incident
with a remaining edge of $R$ and $\ell$ is a maximum label.
The chosen paths avoid $z$, and the other internal vertices are
hyperedge nodes. Hence each proposed path is simple. Moreover,
for a fixed label, no candidate end at any step can be an internal
vertex at any other step with that label.

Save $x,y,z$, the two chosen paths and the fixed witness through
$xy$ as one configuration of label $\ell$, leaving the ends
undecided. Let $B'$ be the union
of the interiors of its three paths, which does not depend on the
choice of ends. The two longer paths have $2j+1$ and $2j+3$ internal
vertices and share at least $x,y,z$, which are all the internal
vertices of the base path. Thus $|B'|\le4j+1<4\ell$.
Delete every edge of $R$ incident with $B'$, including $xy$.
At most $4\ell^2$ edges are deleted, since $\Delta(R)\le\ell$.
The vertices of $B'$ are now isolated in $R$, so the sets of
internal vertices of different configurations are disjoint.

\paragraph{Finding a label with many configurations.}
Continue until no edge remains. Consider the recorded edges in
the order of their deletion. The labels are nonincreasing, and
for each recorded edge the graph consisting of it and all later
recorded edges is a subgraph of $R$ at its deletion. Both reasons
for recording an edge persist under this restriction.
Proposition~\ref{prop:three}(3) bounds the number of recorded edges
by $C_*(h'+|Y|)\le2C_*h'$. Since $e(F)=kh'$, the steps saving
configurations deleted at least $(k-2C_*)h'\ge h'$ edges.

Write $m_\ell$ for the number of configurations of label $\ell$.
The preceding bounds give
\[
                  h'\le\sum_{\ell\ge D^{40}}4\ell^2m_\ell .
\]
Since $4\sum_{\ell\ge D^{40}}\ell^{-2}<1$ for large $D$, some label
$\ell$ satisfies $m_\ell\ge h'/\ell^4$. Fix this label and put
$M_0=M(\ell)$.

\paragraph{Choosing the ends.}
For this label start with the empty edge set on all candidate
ends and process the $m_\ell$ configurations in any order.
For a configuration with nodes $x,z$, add one unused pair in
$A(x)\times A(z)$ as an edge, if possible, and assign it the
three paths of this configuration. Skip the configuration only
when all four pairs are already edges. The graph $J_0$ so obtained
is simple, and its edges already have distinct configurations.
Every candidate end has degree at least $M_0^4$ in $I$, so
$|J_0|\le K'h/M_0^4$.

Suppose every nonempty subgraph of $J_0$ has average degree
less than $M_0$. Successively deleting a vertex of degree less
than $M_0$ gives an order with fewer than $M_0$ later neighbours
at every vertex. Fewer than $|J_0|M_0/2$ configurations added an
edge. For each skipped configuration, record the earliest of its
four ends and the unordered pair on the opposite side of its
$K_{2,2}$. Both vertices of this pair are later neighbours of the
recorded end, since all four edges are present in $J_0$.

These records are distinct. Indeed, by linearity the opposite
pair determines a unique hyperedge of the original hypergraph,
either $x$ or $z$. Its node is internal to the base path of the
configuration and cannot be used by any other configuration.
Counting used and skipped configurations now gives
\[
 \frac{h'}{\ell^4}\le m_\ell
  \le |J_0|\left(\frac{M_0}{2}+\binom{M_0}{2}\right)
  \le\frac{K'h}{2M_0^2}<\frac{h'}{\ell^4}.
\]
The last inequality uses $h\le2h'$, $K'\le D\le\ell$ and
$M_0\ge\exp(\exp\ell)$. This contradiction yields a subgraph
$J\subseteq J_0$ of average degree at least $M_0$. Keep the paths
already assigned to its edges. Their interiors are disjoint across
edges by the deletion rule, and avoid $V(J)$ by degree separation
at the fixed label.
\end{proof}

\subsection{Lifting a cycle with or without an extra path}

We give one length calculation for both uses of the projection. For a
cycle in the projected graph, a \emph{position} means one of its edges
together with the three paths representing it in the incidence graph.
We call its path of length four the base path.

\begin{lemma}\label{lem:liftboth}
Suppose the paths representing the edges of $Q$ in $I$ satisfy the
conclusions of Lemma~\ref{lem:projection} with parameter $\ell$.
Let $s\ge1000\ell^2$ be an integer. Suppose $Q$ contains a cycle of
length $r$ with
\[
                       2s/9\le r\le 6s/25.
\]
Replacing its edges by base paths gives a cycle $C'$ in $I$.
\begin{enumerate}
\item If $s$ is even, $I$ contains $C_s$.
\item If $s$ is odd and an odd cycle of length at most $s/80$ in a
supergraph of $I$ has at least two vertices on $C'$, that supergraph
contains $C_s$.
\end{enumerate}
\end{lemma}
\begin{proof}
The base paths have disjoint interiors off $V(Q)$, so $C'$ is simple
and has length $4r$. For an even target use the entire cycle, write
$q=4r$ and $p=0$, and set $U=\varnothing$.

For an odd target, split the given odd cycle at all its visits to $C'$.
Its segments have distinct ends and interiors disjoint from $C'$.
Colour $C'$ properly with two colours, regarded as $0,1$ modulo two.
If every segment length had parity equal to the colour difference
of its ends, summing around the odd cycle would give zero modulo two.
Choose a segment $P$ for which equality fails, put $U=V(P)$ and let
$p=\len(P)$. Join $P$ to the longer of the two arcs of $C'$ between
its ends, choosing either in a tie. Write $q$ for the arc length.
Both arcs have parity opposite to $p$. In particular if $P$ is a
single edge, it cannot be an edge of $C'$, since adjacent vertices
there have different colours. The union is a simple odd cycle.

In either case we have a cycle of length $p+q$ with the parity of $s$,
where $0\le p\le s/80$ and $2r\le q\le4r$. The chosen part of $C'$
contains at least $q/4-2$ whole base paths, since only the two end
portions can be incomplete. This estimate also holds if the two ends
are internal to the same base path. Discard a whole position if
the interior of any of its three paths meets $U$. Distinct positions
have disjoint sets of interior vertices, so at most $|U|\le p+1$
positions are discarded. The number $a$ still available satisfies
\[
 a\ge q/4-p-3\ge (1/9-1/80)s-3\ge\ell.
\]
At each such position we may choose any of the three paths.
The old interior is removed before replacement. The new interior
misses the other positions, all junctions in $V(Q)$, and $U$.
Consequently simultaneous replacements always give a simple cycle,
even when paths at the same position intersect each other.

It remains to choose the lengths. The bounds on $r$ give
\[
 \begin{aligned}
  p+q+2\ell^2
   &\le (1/80+24/25+2/1000)s<s,\\
  p+q+6a
   &\ge (5/2)q-5p-18\ge(10/9-1/16)s-18>s.
 \end{aligned}
\]
Thus the required increase in units of two is an integer
$t=(s-p-q)/2$ with $\ell^2<t<3a$. At the $i$th available position
the possible increments in these units are $0,j_i-1,j_i$, where
$3\le j_i<\ell$. Apply the observation on adding increments in
Section~\ref{sec:geometry} with $m=a$, $r=\ell$ and $b_i=j_i-1$.
Its hypotheses hold since $a\ge\ell$ and $1\le b_i\le\ell-1$.
The interval it supplies contains $t$, because
\[
 \sum_{i=1}^{\ell}(j_i-1)\le\ell(\ell-2)<t
       \quad\text{and}\quad
 \sum_{i=1}^a j_i\ge3a>t.
\]
Choosing the corresponding paths gives a cycle of length $s$.
\end{proof}

\subsection{Induction across sequences}
\begin{proof}[Proof of Theorem~\ref{th:seq}]
\leavevmode\phantomsection\label{pf:th:seq}%
With $C_0,B$ fixed as above, suppose the assertion fails. Choose a
counterexample $(G,\sigma,A)$ of minimum order $n=|G|$ over
\emph{all} admissible sequences and parameters $A\ge1$. Thus the
assertion holds on fewer vertices even when both the sequence and
the growth parameter change. Write $t=2p$ for the first term of
$\sigma$. Put $D=d(G)\ge\max\{C_0t,e^{BA}\}$.
Every nonempty subgraph has average degree at most $D$, by minimality
for proper vertex sets and by edge counting for spanning subgraphs.
Take $R_0=e^{c_1A}$ in Section~\ref{sec:reduce}.
The sequence gives \eqref{eq:localmissing} in every subgraph as
explained there. By our choice of $B$, $R_0\le D/1000$ and the
constant $C_*=e^{c_2 A}R_0$ in Proposition~\ref{prop:three}
has $K'=12\lceil C_*\rceil(\lceil5(C_*+1)\rceil+3)\le D^{1/10}$.
Define $S$ as in Section~\ref{sec:wedge}. Since $|S|\le n/D^{99}<n$
and $\Delta(G-S)\le D^{100}$, Proposition~\ref{prop:three}(1) gives
$d(G-S)<D/4$ and hence $e(G-S)<Dn/8$.

We record one consequence of minimality for both projections.
Let $u\ge12$ and suppose that for each $s\in\sigma$ with $s\ge u$
we have a nondecreasing choice of even length $a(s)$ with
\[
              12\le a(s),\qquad s/5\le a(s)\le s .
\]
If a nonempty graph $J$ of order less than $n$ avoids all these
lengths, then
\begin{equation}\label{eq:roundedinduction}
      d(J)<\max\{C_0t,C_0\exp(Au),\exp(5BA)\}.
\end{equation}
Indeed, the distinct values form an infinite increasing sequence.
Its first term is at most $t$ if $t\ge u$. Otherwise the first
eligible term of $\sigma$ has a predecessor less than $u$, so its
image is at most $\exp(Au)$. For two consecutive distinct values
$a,a'$, take the last $s$ with $a(s)=a$. Its successor $s'$ gives
$a'$, whence $\log a'\le\log s'\le As\le5Aa$. Minimality with
growth parameter $5A$ gives \eqref{eq:roundedinduction}.

In the second alternative of Lemma~\ref{lem:wedge}, take $u=24$
and $a(s)=2\lfloor s/4\rfloor$. For even $s$ we have $s=2a(s)$
or $s=2a(s)+2$, so any cycle of length $a(s)$ in $J$ would
give a forbidden $C_s$ in $G$. These lengths meet the bounds
above and $|J|\le|S|<n$. Hence
\[
      \frac{D^{99}}{96p}\le d(J)<
      \max\{C_0t,C_0\exp(24A),\exp(5BA)\}\le D^5 ,
\]
a contradiction since $p=t/2\le D$.

In the first alternative of Lemma~\ref{lem:wedge}, use this $K'$.
Repeatedly prune hypergraph vertices of degree less than $D^{40}$
together with their incident hyperedges. At most
$D^{40}|S|\le n/D^{59}<n/6$ hyperedges are lost.
The incidence graph of the remaining nonempty hypergraph is a
subgraph of $G$, so Proposition~\ref{prop:three}(2),(3) supply the
hypotheses of Lemma~\ref{lem:projection}. Let $\ell,J$ be its output.

For each $s\in\sigma$ with $s\ge1000\ell^2$ put $m_s=2\lceil s/9\rceil$.
Then $2s/9\le m_s\le2s/9+2\le6s/25$. If $J$ contained a cycle
of length $m_s$, Lemma~\ref{lem:liftboth}(1) would give $C_s$ in the
incidence graph and hence in $G$.

Now $a(s)=m_s$ satisfies the same rounding conditions for
$u=1000\ell^2$. Since $|J|\le|S|<n$, \eqref{eq:roundedinduction}
gives
\[
 \begin{aligned}
 e^{\ell^3}< M(\ell)\le d(J)
   &<\max\{C_0t,C_0\exp(1000A\ell^2),\exp(5BA)\}\\
   &\le \exp(1001A\ell^2)<e^{\ell^3}.
 \end{aligned}
\]
Here $\ell\ge D^{40}$, $C_0t\le D$ and $BA\le\log D$. This contradiction
completes the induction.
\end{proof}

\section{Odd cycles in supergraphs}\label{sec:ambient}

We prove Theorem~\ref{th:ambient}. The constants in the reduction now
depend on the prescribed minimum degree and the forbidden subdivision.
For the odd targets we will use the witnesses obtained in the
projection. They can be chosen within $J$ before any odd cycle in
a larger graph is specified.

\begin{proof}[Proof of Theorem~\ref{th:ambient}]
\leavevmode\phantomsection\label{pf:th:ambient}%
Use the ordinary maximisers of Section~\ref{sec:reduce} with parameter $A$ and all
allowed shores and weights. Choose the ratio threshold $R_0$ large
enough for Proposition~\ref{prop:recovery}, Lemma~\ref{lem:long} and Proposition~\ref{prop:three}, including
$R_0\ge e^{c_1A}$. For every such maximiser $H\subseteq J$ of ratio
at least $R_0$, its parameter $\lambda$ is at least $R_0$.
By \eqref{eq:ranksides}, its minimum degree is at least $R_0q/w$,
where the parameters $q,w$ of \eqref{eq:rankconstants} are fixed by $A$.
We may therefore require minimum degree at least $d$ and order
$m=|H|\ge Z_0$ as large as needed. Its edges form a single
short-cycle class. Since there are no isolates and at least two edges,
$H$ is $2$-connected. Indeed start with one defining cycle and add
cycles along chains of shared edges until all edges are covered.
Each union remains $2$-connected. In particular, every witness
obtained inside $J$ is a $2$-connected bipartite graph of minimum
degree at least $d$ and order at least $Z_0$.

Put $T=\log m$. Suppose some such $H$ satisfying
\[
 W>T^{50}\quad\text{or}\quad \log\Delta(H)\le T^{1/100}
                    \quad\text{or}\quad \delta(H)\ge T^{100}
\]
contains all even lengths in $[T/(20A),m^{1/20}]$. Take $Z=m$ and
$H_s=H$. The interval just obtained contains the one in (1).

Now let $G\supseteq J$ and suppose an odd cycle of length at most
$s/100$ meets $H$ in at least two vertices. Split the cycle at
all visits to $H$. Summing the differences of the two vertex colours
of $H$ around the cycle modulo two gives zero. Thus one segment has
parity opposite to that of a path in $H$ joining its ends. Write $p$
for its length. Its ends are distinct and its interior misses $H$.
For large $m$ we have
\[
                  T^7/2<(99/100)T^7\le s-p\le m^{1/20}.
\]
Since $s$ is odd, $s-p$ has the required bipartite parity.
Lemma~\ref{lem:long} gives a return path of this length in $H$. The union is
a simple $C_s$, proving both conclusions in this case.

\paragraph{Reduction to a linear hypergraph.}

Otherwise every maximiser subject to the displayed degree alternatives
misses an even length in $[T/(20A),m^{1/20}]$. We may take $T/(20A)\ge4$.
Thus \eqref{eq:localmissing} holds with $t=0$.
Take $J_0\subseteq J$ of maximum average degree $D$ and write $n=|J_0|$.
We can suppose $D\ge\max\{1000R_0,e^{BA}\}$ for the constant $B$ of
Section~\ref{sec:reduce}. Its constant $C_*=e^{c_2 A}R_0$ is fixed before $D$ grows.

Put $Y=\{y:d_{J_0}(y)>D^{100}\}$. Then $|Y|\le n/D^{99}$,
$e(J_0[Y])\le D|Y|/2$ and $e(J_0-Y)<Dn/8$ by Proposition~\ref{prop:three}(1).
Thus at least $Dn/3$ edges cross the cut. For $X$ the set of vertices
outside $Y$ with at least $D/8$ neighbours in $Y$, we have
\[
 D(|X|+|Y|)/2\ge e_{J_0}(X,Y)\ge 5Dn/24,
 \qquad |X|\ge n/3.
\]
Set $k_1=\lceil5(C_*+1)\rceil$ and $K=12\lceil C_*\rceil(k_1+3)\le D$.
Colour pairs of $Y$ red if they have at least $k^2$ common neighbours
in $X$, and blue otherwise. A red $K_k$ would give $\Tsub_k$ by assigning
distinct neighbours greedily. As $D/8$ exceeds the Ramsey number
for $k,K$, choose a blue $K$-set among the neighbours of each $x\in X$.
Keep a set and discard the remaining sets sharing a pair with it, and
repeat. Each step accounts for at most $1+k^2\binom K2$ sets including
the chosen one. This gives at least $c n$ hyperedges for $c=1/(3(1+k^2\binom K2))$,
with distinct centres in $X$ and pairwise intersections of size at most one.

Repeatedly delete a vertex of $Y$ of current hypergraph degree below
$D^{40}$ with all incident hyperedges. This loses at most
$D^{40}|Y|\le nD^{-59}<cn$ hyperedges when $D$ is sufficiently large.
The remaining hypergraph is nonempty, linear and $K$-uniform.
Represent each hyperedge by its chosen centre. The incidence graph
$I\subseteq J_0$
meets the hypotheses of Lemma~\ref{lem:projection} by Proposition~\ref{prop:three}(2),(3), with
the same $A,R_0$ for witnesses. In particular $I$ is $C_4$-free
by linearity.
We obtain an integer $\ell\ge D^{40}$ and a graph $Q$ on a subset
of $Y$ of average degree $d_Q\ge M(\ell)$. Each edge of $Q$ has
paths of lengths $4,2j+2,2j+4$ in $I$ for some $3\le j<\ell$ depending
on the edge. Their interiors avoid $V(Q)$ and all interiors belonging
to other edges. Each length-four base path has an edge $f$ with a
witness at label $\ell$ in $I$.

\paragraph{Choosing the scale.}
By Theorem~\ref{th:main} there is an even $Z\ge c'd_Q$ such that $Q$
contains every even cycle length in $[C\log Z/\log d_Q,Z]$.
For large $D$ the interval contains $Z$, so $Z_0\le Z\le |Q|\le |J|$.
The extra step in the degree separation now gives
\[
          \log d_Q\ge e^\ell,\qquad
          \log Z\ge e^\ell+\log c',\qquad e^\ell\le 2\log Z .
\]
The last inequality holds once $D$ is large in terms of $c'$.

For every target in (1) or (2), we have $s\ge(\log Z)/A$.
As $\ell\ge D^{40}$, we may require $e^\ell/(2A)\ge1000\ell^2$
and $C/e^\ell\le2/(9A)$. Hence $s\ge1000\ell^2$.
The even integer $r=2\lceil s/9\rceil$ satisfies
\[
 \frac{C\log Z}{\log d_Q}\le\frac{2\log Z}{9A}
          \le\frac{2s}{9}\le r\le\frac{2s}{9}+2
          \le\frac{6s}{25}\le Z .
\]
For odd targets we will also use $e^\ell\le2\log Z\le s/400$,
since then $s\ge(\log Z)^7$. All these bounds hold simultaneously
after one choice of the degree threshold.

For each target choose an $r$-cycle of $Q$ and lift it using the
length-four base paths in $I$, obtaining a cycle $C'$ of length $4r$.
Lemma~\ref{lem:liftboth}(1) gives all the even targets in $I\subseteq J$.

\paragraph{Choosing the subgraph for an odd target.}
Fix an odd $s$ in the required range and use its cycle $C'$.
Choose one of the base paths used to form $C'$ and let $f$ be
its indicated edge. Take for $H_s$ its witness at label $\ell$
in $I\subseteq J$. By the first paragraph of the proof, $H_s$ is
$2$-connected and bipartite, $\delta(H_s)\ge d$ and
$Z_0\le |H_s|\le e^\ell\le Z$. This completes all choices within $J$.

Let $G\supseteq J$ and let $C$ be an odd cycle in $G$ of length at
most $s/100$ sharing at least two vertices with $H_s$. The graph
$H_s\cup C$ is $2$-connected, since after any one vertex deletion
both pieces remain connected and share a surviving vertex. Within
this union there is an even path between the ends of $f$. Indeed,
Menger's theorem gives two vertex-disjoint paths from these ends
to distinct vertices of $C$. A single vertex cannot separate these
sets, and paths of length zero are allowed. Stop at the first
contacts. The two possible arcs between these contacts give paths
of opposite parity. The even path has length at least two, so it
avoids $f$. Closing it with $f$ gives an odd cycle through $f$ with
length at most
\[
                |H_s\cup C|\le e^\ell+s/100\le s/80,
\]
where we used $e^\ell\le s/400$. This cycle meets $C'$ in both
ends of $f$. Apply Lemma~\ref{lem:liftboth}(2) in $G$ to obtain $C_s$.
\end{proof}

\section{Extremal and Ramsey applications}\label{sec:apps}

We first describe the cost of a gap between two forbidden lengths in a
graph of given order. The construction gives a colouring of the entire
complete graph. Its largest colour class then gives the extremal example.

\subsection{Finite sets of forbidden lengths}\label{sec:finite}

Let $C_j$ be the cycle of length $j$. For any nonempty set $S$ of
lengths we write $\RR_r(S)$ for the least $n$ such that each
edge-colouring of $K_n$ with at most $r$ colours has a monochromatic
cycle of length in $S$. Such an $n$ exists by the finite Ramsey
theorem. We write $\RR_r(C_j)$ for $\RR_r(\{j\})$.

For a set $S$ of even integers at least four let $\ex(n,S)$ denote
the largest edge count of an $n$-vertex graph avoiding $S$. We also
write $\ex(n,C_j)=\ex(n,\{j\})$ for even $j$. Write $p_S(n)$
for the least number of colours needed to colour the edges of $K_n$
so that every colour class
avoids $S$. Thus $\RR_r(S)>n$ if and only if $p_S(n)\le r$.
For the rest of this subsection suppose $S\cap[4,n]$ is nonempty.
All maxima below therefore have at least one term. Write
\[
 S\cap[4,n]=\{s_1<\cdots<s_m\},\qquad
 s_i=2h_i,\quad h_1=k,\quad s_{m+1}=2\lfloor n/2\rfloor+2.
\]
The extra term is the first even length exceeding the order. Put
\[
 A_n=\max_{1\le i\le m}\frac{\log s_{i+1}}{s_i},\qquad
 D_n=\max\left\{k,\max_{1\le i\le m}
          (k^{h_i-1}s_{i+1})^{1/(2h_i-1)}\right\}.
\]

The next lemma supplies the construction both for the lower bound
in Theorem~\ref{th:gaps} and for bipartite graphs with unequal part
sizes in Part~\ref{part:turan}.

\begin{lemma}\label{lem:duplication}
Let $a,u,h,k$ be integers with $a,u\ge1$ and $2\le k\le h$. Put
$b=\lceil u/(k-1)\rceil$. The edges of $K_{a,u}$ can be coloured
with at most
\[
                  \left\lceil3(ab)^{(h-1)/(2h-1)}\right\rceil
\]
colours so that no monochromatic cycle has length in $[2k,2h]$.
\end{lemma}
\begin{proof}
We first colour a smaller bipartite graph. Write

\[
 M=\sqrt{ab},\qquad \beta=1-\frac1{2h-1},\qquad
 q=\lceil3M^\beta\rceil,\qquad \lambda=2M^\beta .
\]
We claim that we can colour the edges of $K_{a,b}$ from arbitrary
lists of $q$ colours per edge so that each colour class has girth
greater than $2h$. Apply the hypergraph colouring theorem of
Wanless and Wood~\cite[Theorem~3]{WW}. The vertices of the hypergraph
are the edges of $K_{a,b}$. Its hyperedges are the edge sets of
cycles of lengths $2j$ with $2\le j\le h$, and the forbidden
colourings on each hyperedge are the monochromatic ones.

In the terminology of that theorem a cycle of length $2j$ has weight
$2j-2$ at each of its edges, since the colour of one other edge
determines a monochromatic colouring. A fixed edge lies in at most
$(ab)^{j-1}$ such cycles, as is seen by traversing it in a fixed
direction and choosing the remaining vertices in order. The required
inequality with parameter $\lambda$ is satisfied, since
\[
 \lambda+\sum_{j=2}^h\frac{(ab)^{j-1}}{\lambda^{2j-2}}
 =2M^\beta+\sum_{j=2}^h4^{1-j}M^{(2j-2)/(2h-1)}
 \le\tfrac73M^\beta<q.
\]
Here $M\ge1$ and $(2j-2)/(2h-1)\le\beta$. We use this conclusion
with the same palette on every edge.

Partition the side of size $u$ into $b$ nonempty groups of size at
most $k-1$. Identify these groups with the vertices on the side
of size $b$ in $K_{a,b}$. Give each edge of $K_{a,u}$ the colour
of its image. This duplication is related to
\cite[Theorem~4]{NV} and \cite[Section~1]{He}.

Suppose a monochromatic cycle $x_1y_1\ldots x_jy_jx_1$ with $k\le j\le h$
occurs in $K_{a,u}$, with $x_i$ in the first part.
Let $z_i$ denote the group of $y_i$, with subscripts read cyclically.
The $z_i$ cannot all be equal since $j\ge k$. Retain the segments
$z_{i-1}x_i z_i$ for which $z_{i-1}\ne z_i$. They concatenate to a
nonempty closed trail. Indeed, a discarded segment does not change the
group, and the retained segments have different middle vertices $x_i$,
each incident with two distinct groups. This gives a
monochromatic cycle of length at most $2h$ in the original colouring,
a contradiction.
\end{proof}

\begin{proof}[Proof of Theorem~\ref{th:gaps}]
\leavevmode\phantomsection\label{pf:th:gaps}%
Append to $s_1,\ldots,s_m$ all even lengths beginning with $s_{m+1}$.
Since $\log(a+2)/a\le1$ for $a\ge4$, the resulting sequence has
growth parameter at most $\max\{1,A_n\}$. An $n$-vertex graph avoiding
$S$ also avoids this sequence. Use Theorem~\ref{th:seq} in the
extension to first terms at least four given immediately after its
statement. This gives the upper bound after adjusting the absolute
constants.
The middle inequality follows
by taking a largest colour class. For the last assertion of the statement,
use $h_i\ge k$ and
$k^{(h_i-1)/(2h_i-1)}=\sqrt{k}\, k^{-1/(4h_i-2)}\ge\sqrt{k}/2$
together with $s_{i+1}^{1/(2h_i-1)}\ge\exp((\log s_{i+1})/s_i)$.

\paragraph{A colouring of the complete graph.}
Fix $i$ and put $h=h_i$, $u=s_{i+1}$ and $N=\min\{n,u-1\}$.
Write $\beta=1-1/(2h-1)$. We colour $K_N$ so as to avoid
\emph{all} even lengths from $2k$ to $2h$ in each colour.
At a node of order $v\ge2k$, split the vertices into parts of orders
$a=\lfloor v/2\rfloor$ and $v-a$. With $b=\lceil(v-a)/(k-1)\rceil$,
Lemma~\ref{lem:duplication} colours the crossing edges with at most
$\lceil3(ab)^{\beta/2}\rceil$ colours and avoids the required lengths.
Recurse inside the two parts, using a fresh palette at each depth and
sharing it between disjoint nodes at that depth. Colour all terminal
cliques of order less than $2k$ with one further colour. Any monochromatic
cycle then occurs in a single bipartite step or a terminal clique.
At depth $j$ every active node has order $v\le 2N/2^j$ and $b=O(v/k)$.
The number of colours in total is therefore
\[
 1+O\left(\sum_{j\ge0}
       \left(\frac{N}{2^j\sqrt{k}}\right)^\beta\right)
 =O\big((N/\sqrt{k})^\beta\big),
\]
uniformly since $\beta\ge2/3$. This colouring avoids $S$ because $N<u$.

\paragraph{Passing to arbitrary order.}
For $2\le N\le n$, an $S$-avoiding colouring of $K_N$ with $q'$ colours
gives one of $K_n$
with at most $\lceil n/\lfloor N/2\rfloor\rceil q'$ colours.
Partition the vertices into $g=\lceil n/\lfloor N/2\rfloor\rceil$ groups
of size at most $\lfloor N/2\rfloor$, indexed modulo $g$. Assign the pair
of groups $i,j$ with $i\ne j$ to round $i+j\bmod g$. The pairs within a
round form a matching. On each pair use the given colouring restricted
to their union, with a new palette for each round. Colour edges inside a
group in just one round incident with that group, using the same
restriction as for the corresponding pair. Such a round exists since
$g\ge2$. Within a round the coloured graph is a disjoint union of
subgraphs of the starting colouring. Thus no colour contains a cycle
of any length in $S$.

Since $g\le 4n/N$, the construction with
$q'=O((N/\sqrt{k})^\beta)$ gives
\[
 \frac{n-1}{p_S(n)}
 \ge c N^{1-\beta}k^{\beta/2}
 = c(k^{h-1}N)^{1/(2h-1)}
 \ge c'(k^{h-1}u)^{1/(2h-1)} .
\]
Here $N\ge u/2$. Starting instead with the one-colour graph $K_{2k-1}$
gives the term $ck$. Maximising over the gaps proves the theorem.
\end{proof}

\subsection{Monochromatic even cycles}

Let $\RR_r(C_{2k})$ be the least $N$ such that every colouring of the
edges of $K_N$ with at most $r$ colours contains a monochromatic $C_{2k}$.
In 1975 Erd\H os and Graham \cite[p.~522, (15)]{EG} observed that
\[
            \RR_r(C_{2k})\le 201kr
            \qquad\text{if}\qquad r\le\frac{10^k}{201k}.
\]
In the other direction, Sun, Yang, Xu and Li~\cite{Sun} proved that
$\RR_r(C_{2k})\ge 2(r-1)(k-1)+2$. Thus the order is $kr$ once $k$
is at least a sufficiently large multiple of $\log r$.

The two cases in which one parameter is fixed have quite different
behaviour. For fixed $r\ge4$ and $k\to\infty$, Knierim and Su
\cite[Theorem~2]{KS} obtained the upper bound
$2k(r-\tfrac12+o(1))$.

Our contribution to the Erd\H os--Graham problem concerns the
range where both parameters may vary.

For fixed $k$, even the order of growth in $r$ is of interest.
Li and Lih~\cite{LL} showed that
$\RR_r(C_{2k})=\Theta(r^{k/(k-1)})$ for $k\in\{2,3,5\}$.

Put $f_0(x)=\log x/\log\log x$ for $x>\mathrm e$.
We now determine the order of the transition in the number of colours.
\begin{proof}[Proof of Theorem~\ref{th:ramsey}]
\leavevmode\phantomsection\label{pf:th:ramsey}%
Apply Theorem~\ref{th:gaps} to $S=\{2k\}$. Since $n<s_2\le n+2$,
the lower bound on $(n-1)/p_S(n)$ gives
\begin{equation}\label{eq:colour-single}
 p_{\{2k\}}(n)\le C\min\{n/k,(n/\sqrt{k})^{1-1/(2k-1)}\}\quad(n\ge2k).
\end{equation}

Inverting \eqref{eq:colour-single} gives the Ramsey lower bound.
Explicitly, take $n$ to be the integer part of a sufficiently small
absolute constant times $r\max\{k,\sqrt{k}\,r^{1/(2k-2)}\}$. If $n<2k$
then $\RR_r(C_{2k})\ge2k>n$. Otherwise, writing $\eta$ for the small
constant and $\beta=1-1/(2k-1)$, we have either $n/k\le\eta r$
or $(n/\sqrt{k})^\beta\le\eta^\beta r$. Since $\beta\ge2/3$,
a single choice of $\eta$ makes \eqref{eq:colour-single} at most $r$
in both cases.
For $k\le f_0(r)$ we have $r^{1/(k-1)}/k\ge\log\log r$,
so the stated divergence follows.

For the upper bound, let $C$ be the absolute constant in
Theorem~\ref{cor:turan}. Its upper bound is proved in
Section~\ref{sec:transitions} from Proposition~\ref{prop:upper},
independently of the present Ramsey estimate. Choose $D>2C+2$
and put $n=\lceil Dkr\rceil$. For fixed $\varepsilon>0$ and
$k\ge(2+\varepsilon)f_0(r)$ we have
\[
 n^{2/k}\le(2Dk)^{2/k}r^{2/k}
    \le 2(\log r)^{2/(2+\varepsilon)}=o(k).
\]
Indeed, $(2Dk)^{2/k}$ tends to one as $k$ tends to infinity,
and $(\log r)^{2/(2+\varepsilon)}=o(f_0(r))$, so the estimate
is uniform in the indicated range. Since $2k\le n$, if every
colour avoids $C_{2k}$, a largest colour class gives
\[
             \frac{n(n-1)}{2r}\le\ex(n,C_{2k})\le Ckn
\]
for large $r$. This contradicts $n-1>2Ckr$.
\end{proof}

\subsection{The limiting Ramsey ratio}

We prove the Ramsey limit for an arbitrary family $\mathcal P$
of patterns as defined in Section~\ref{sec:evenintro}. A single argument
will also give the limit for a set $S$ of lengths by taking
$\mathcal P=\{\{s\}:s\in S\}$. The issue for general patterns
is that a disjoint union of different graphs can realise a pattern
even if each component avoids it. We use only copies of a single
graph in each colour.

\begin{proof}[Proof of the Ramsey limit in Theorem~\ref{th:patterns}]
\leavevmode\phantomsection\label{pf:patternlimit}%
For $n=\RR_r(\mathcal P)-1$ there is an $r$-colouring of $K_n$
in which no colour realises a pattern. The average degrees of the
spanning colour classes sum to $n-1$. Thus
$\RR_r(\mathcal P)\le r d_{\mathcal P}+2$ when $d_{\mathcal P}$
is finite.

For the lower bound consider graphs realising no pattern. It
suffices to use graphs with edges and no isolated vertices, since
$K_2$ realises no pattern and discarding isolates can only increase
the average degree. Fix such an $H$ with $e=e(H)$ and $d=d(H)$.
For every sufficiently large integer
$N\equiv1\pmod{2e}$ the complete graph $K_N$ has an $H$-decomposition
by Wilson's theorem~\cite{W}. Indeed $e$ divides $\binom N2$ and the greatest
common divisor of the vertex degrees of $H$ divides their sum
$2e$, hence divides $N-1$.
By Alon and Yuster \cite[Theorem~1.1]{AY} we may choose the decomposition
so that its copies can be partitioned into
\[
                 (1+o(1))\frac{N-1}{d}
\]
classes, with copies in the same class pairwise vertex-disjoint. Here
$H$ is fixed and $N$ tends to infinity through the indicated progression.
Give each class its own colour. Every cycle of that colour lies in
a single copy of $H$. Even if the cycles witnessing different
lengths lie in different copies, all their lengths belong to
$\Cyc(H)$. A monochromatic pattern would therefore be a pattern
of $H$, a contradiction.

Fix $0<\varepsilon<1$ and let $N$ be the largest integer at most
$(1-\varepsilon)dr$ in that progression. Then
$N=(1-\varepsilon)dr+O_H(1)$ and the colouring uses at most $r$
colours for all sufficiently large $r$. Thus
$\liminf_{r\to\infty}\RR_r(\mathcal P)/r\ge (1-\varepsilon)d$.
Let $\varepsilon$ tend to zero and take the supremum over $H$.
This works also when $d_{\mathcal P}=\infty$, since $H$ is fixed
before $r$ tends to infinity.
\end{proof}

\begin{proof}[Proof of Theorem~\ref{th:slope}]
\leavevmode\phantomsection\label{pf:th:slope}%
With the singleton patterns above, $d_{\mathcal P}=d_S$ and
$\RR_r(\mathcal P)=\RR_r(S)$, giving the asserted limit.
For infinite $S$ its finiteness is exactly the criterion in
Theorem~\ref{th:criteria}(1). For finite $S$, graphs of
arbitrarily large girth and average degree~\cite{E59} give
$d_S=\infty$.
\end{proof}

\subsection{Chromatic number and independence}

Return to sets $S$ of even integers. For a graph $G$ let $\alpha(G)$,
$\chi(G)$ and $\chi_\ell(G)$ denote its independence number, chromatic
number and list chromatic number. Here $\alpha(G)$ is the largest size
of a set of pairwise nonadjacent vertices, and $\chi_\ell(G)$, also
called the choice number, is the least integer $q$ such that every
assignment of a list of $q$ colours to each vertex admits a proper
colouring using a colour from each vertex's own list.
The maxima in Corollary~\ref{cor:chrom} range over all nonempty
$S$-avoiding graphs of order at most $n$.

\begin{proof}[Proof of Corollary~\ref{cor:chrom}]
\leavevmode\phantomsection\label{pf:cor:chrom}%
The upper bound follows by applying Theorem~\ref{th:seq} to the sequence
extended as in Theorem~\ref{th:gaps}, in every subgraph. Indeed, we may
repeatedly remove a vertex of degree at most the average and colour from
lists in reverse order. The two middle inequalities are immediate.

We first prove \eqref{eq:independent-girth}, keeping track of the
parameters in the construction of Erd\H os~\cite{E59}.
In the random graph of order $N$ and edge
probability $D/N$ the expected number of cycles of length at most $a$ is
at most $\sum_{j=3}^a D^j/(2j)\le D^a\le N/256$. For
$u=\lceil4N\log D/D\rceil$ the expected number of independent $u$-sets is
\[
 \binom Nu(1-D/N)^{\binom u2}
 \le \left(\frac{eN}{u}\exp\left(-\frac{D(u-1)}{2N}\right)\right)^u
 <1/2.
\]
For the last inequality, $eN/u\le eD/(4\log D)$ and
$D(u-1)/(2N)\ge2\log D-D/(2N)$. By Markov's inequality the probability
of at least $N/2$ short cycles is at most $1/128$. Thus some outcome
has fewer than $N/2$ short cycles and no independent
$u$-set. Deleting one vertex from each surviving short cycle
leaves a graph $H$ of girth greater than $a$ with at least $N/2$
vertices and $\alpha(H)<u$. Since $u\le5N\log D/D$ for large $D$,
this proves \eqref{eq:independent-girth}.

The clique $K_{2k-1}$ gives the lower bound of order $k$. To obtain
the other term, take $a=s_i$ and $b=s_{i+1}$ with $(\log b)/a=A_n$
and put $N=\min\{n,b-1\}$. Since $N\ge b/2$,
$e^{A_n}/8\le D\le e^{A_n}/4$. For bounded $D$ the clique suffices.
Otherwise all cycle lengths of $H$ lie strictly between $a$ and $b$.
Thus $H$ avoids $S$ and \eqref{eq:independent-girth} gives the
desired lower bound. If the growth condition fails, take successive
gaps with $(\log b)/a\to\infty$ and $n=b-1$. The girth tends to
infinity with $a$.
\end{proof}

\subsection{Uniform extremal bounds for finite lists}

Let $S=\{s_1<\cdots<s_j=2k\}$ be a nonempty finite set of even integers
at least four. In this subsection $2k$ denotes the \emph{last} length
in the list.
Define
\[
 D(S)=\max_{1\le v\le 2k}\frac{\ex(v,S)}v,\qquad
 a(S)=\max_{0\le i<j}\frac{\log s_{i+1}}{s_i},\quad s_0=2 .
\]
The term $s_0$ accounts for the initial length. For $m\le n$ write
$z(m,n,S)$ for the largest number of edges in an $S$-avoiding bipartite
graph with parts of sizes $m,n$, and put
\[
 \Psi_k(m,n)=
 \begin{cases}
 (mn)^{(k+1)/(2k)}&\text{if $k$ is odd},\\
 m^{1/2+1/k}n^{1/2}&\text{if $k$ is even}.
 \end{cases}
\]
Naor and Verstra\"ete \cite[Corollary 3]{NV} obtained a bound of order
$m+n+\Psi_k(m,n)$ by forbidding $2k$ together with all short cycles up
to a constant times $\log k$. We determine which collections of lists
give this estimate with a uniform constant.

\begin{proof}[Proof of Theorem~\ref{th:transfer}]
\leavevmode\phantomsection\label{pf:th:transfer}%
Put $D_*=D(S)$. Since the largest prescribed integer is $s=2k$,
the local estimate \eqref{eq:layer} uses exactly the range of
orders appearing in $D(S)$.

Let $F$ be a bipartite graph counted by $z(m,n,S)$, with $E$ edges.
It suffices to consider $E>96D_*(m+n)$. Repeatedly delete any vertex
of degree less than $E/(4m)$ or $E/(4n)$ on the corresponding side.
At most $E/2$ edges are lost. In the remaining graph choose a BFS root
so that the $k$th level lies on the side of original order $m$.
Let $n_i$ be the original order of the side of level $L_i$, and
$L_{-1}=\varnothing$. If $|L_{i-1}|\le|L_i|$, then by
\eqref{eq:layer}, applied with $s=2k$, for $0\le i<k$ we have
\[
 \frac{E}{4n_i}|L_i|
 \le 4D_*(3|L_i|+|L_{i+1}|).
\]
Here \eqref{eq:layer} is used for the two pairs of levels incident
with $L_i$. Its local density parameter is at most $D_*$ because
$s=2k$ and every subgraph still avoids $S$. Since $E/(D_*n_i)>96$,
\[
 |L_{i+1}|\ge \left(\frac{E}{16D_*n_i}-3\right)|L_i|
 \ge \frac{E|L_i|}{32D_*n_i}\ge3|L_i|.
\]
Induction gives
\[
 (E/(32D_*))^k\le m\prod_{i=0}^{k-1}n_i.
\]
For odd $k$ the product on the right, including the first $m$, is
$(mn)^{(k+1)/2}$, and for even $k$ it is $m(mn)^{k/2}$.
This proves the bipartite upper bound. Taking a maximum cut and adding
isolates to give both parts order $n$ bounds the first supremum by at
most six times the second one. Taking a graph attaining $D(S)$ gives a
lower bound $D(S)/2$ for the first supremum since $(2k)^{1/k}\le2$.

For the estimate of $D(S)$, any graph counted by it avoids the infinite
sequence obtained by adjoining all even lengths greater than $2k$.
The first term is at most $\exp(2a(S))$ and the growth parameter
is at most $\max\{1,a(S)\}$. The extension of Theorem~\ref{th:seq}
to first terms at least four therefore gives the upper bound.
For the lower bound, if the maximum defining $a(S)$ occurs
at $i=0$, the graph $K_{s_1-1}$ has density
$(s_1-2)/2\ge\sqrt{s_1}/2=\exp(a(S))/2$ and avoids $S$.
Otherwise a maximising gap is between two consecutive terms of
$S$. Apply Theorem~\ref{th:gaps} at order $2k$, writing
$k_0=s_1/2$ for the parameter denoted by $k$ in that theorem.
The maximising gap is included in $A_{2k}$, so $A_{2k}\ge a(S)$.
Consequently, for an absolute $c>0$,
\[
 D(S)\ge \frac{\ex(2k,S)}{2k}
       \ge c\sqrt{k_0}\exp(A_{2k})\ge c\exp(a(S)).
\]
\end{proof}

Write $\log^* x$ for the number of iterations of the natural logarithm
needed to reach a value at most one. The next consequence counts the
number of prescribed lengths, including $2k$.

\begin{proof}[Proof of Corollary~\ref{cor:logstar}]
\leavevmode\phantomsection\label{pf:cor:logstar}%
For such a list we have $a(S)\le A$ with $A\ge1$ depending only on $M$.
Choose $b\ge1$ with $e^b\ge A+b$. Then $y_i=A s_i+b$ satisfies
$y_{i+1}\le A e^{As_i}+b\le e^{y_i}$, so
$j\ge\log^*(2k)-\log^* y_0$.
Conversely start at $2$, repeatedly take the least even integer at least
the exponential of the previous term, and replace the first term at least
$2k$ by $2k$. Omit the initial $2$. This gives a list of size at most
$\log^*(2k)+1$ and $a(S)\le2$. Apply Theorem~\ref{th:transfer}.
\end{proof}

For the upper bound on the size alone one can also use
\cite[Corollary~1.3]{LM} together with the first part of
Theorem~\ref{th:transfer}. Fix a sufficiently large even $s_1$
and suppose $2k\ge s_1$, since bounded $k$ can be handled by
forbidding all even integers up to $2k$. Take $s_{i+1}$ to be
the largest even integer at most $\exp(s_i^{1/10})$.
For $s_1$ large these terms strictly increase, and
$u_i=s_i^{1/10}/20$ satisfies $u_{i+1}\ge e^{u_i}$, since
$s_{i+1}\ge \exp(s_i^{1/10})/2$. Thus the first term at least
$2k$ is reached in at most $\log^*k+O(1)$ steps. Replace that term
by $2k$ and append all larger even integers. The cited result
bounds $D(S)$ uniformly. The criterion in
Theorem~\ref{th:transfer} also determines which placements of the
lengths suffice.

\subsection{Packing cycles of power-of-two length}

The high-average-degree result for powers of two in \cite{LM} implies
that one may greedily cover all but $O(n)$ edges with such cycles.
Here we control the lengths used. Part (1) of Corollary~\ref{cor:powers}
uses the separate dependence on the initial length in Theorem~\ref{th:seq}.
For instance, if $d(G)\to\infty$, taking any $T\to\infty$ with
$T=o(d(G))$ covers a $1-o(1)$ fraction of the edges. The second assertion
gives an explicit coefficient when there is no lower cutoff.

\begin{proof}[Proof of Corollary~\ref{cor:powers}]
\leavevmode\phantomsection\label{pf:cor:powers}%
For (1), we may assume $T\le n$. Take the powers of two starting with
the first one at least $T$ and ending with the first one $u$ at least
$\max\{T,B\log(n+2)/\log T\}$, where $B$ is the constant of
Theorem~\ref{th:seq} valid for initial lengths at least four.
Append all even lengths exceeding both $n$ and $u$. The growth parameter
is at most $\max\{1,(\log T)/B\}$. Indeed the only possible large gap
starts at $u$ when $u\le n$. The graph remaining after a maximal packing
avoids the sequence and hence has average degree $O(T)$.

For (2) choose the least power of two $2k\ge(2+\varepsilon/2)\log n/\log d$.
This is at least four and at most the claimed upper bound. For the list
$S$ of all powers of two from $4$ to $2k$, $a(S)$ is absolutely bounded.
The remainder of a maximal packing thus has
$O(n^{1+1/k})=O(nd^{4/(4+\varepsilon)})$ edges by Theorem~\ref{th:transfer}.
\end{proof}

\subsection{Consequences of one missing length}\label{sec:missing}

Let $b_m(2k)$ be the supremum of average degrees of graphs containing no
cycle of length $2k$ modulo $m$, where $4\le2k\le m$.
Sudakov and Verstra\"ete \cite[Theorem 1 and Corollary 3]{SV17}
related this parameter to $\ex(m,C_{2k})/m$ up to a constant factor
when $2k<m$. In particular they obtained $b_m(2k)=\Theta(k)$ for
$k=\Omega(\log m)$. Applying their comparison with twice the
modulus gives a uniform argument that includes $2k=m$.

\begin{proof}[Proof of Corollary~\ref{cor:mod}]
\leavevmode\phantomsection\label{pf:cor:mod}%
In a graph on $m$ vertices the only possible cycle length
congruent to $2k$ modulo $m$ is $2k$ itself. This gives the
lower bound. For the upper bound, a graph avoiding this residue
modulo $m$ also avoids it modulo $2m$. Let $d_{2m}(2k)$ be the
largest average degree of a bipartite $C_{2k}$-free graph on
$2m$ vertices. Since $4\le2k<2m$, the comparison in
\cite[Theorem~1]{SV17} gives
\[
 b_m(2k)\le b_{2m}(2k)
      \le 96\,d_{2m}(2k)
      \le 96\,\frac{\ex(2m,C_{2k})}{m}.
\]
Theorem~\ref{cor:turan} bounds the last expression by
$C\max\{k,m^{2/k}\}$, since $2^{2/k}\le2$.
For $k\ge(2+\varepsilon)f_0(m)$ we have
$m^{2/k}\le(\log m)^{2/(2+\varepsilon)}=o(k)$ uniformly.
The lower bound of order $k$ and the divergence for $k\le f_0(m)$
both follow from the lower bounds of Theorem~\ref{cor:turan}
at order $m$.
\end{proof}

The harmonic sum of distinct cycle lengths was introduced by Erd\H os
and Hajnal \cite{EH}. For the unrestricted sum see
\cite{GKS,LM,MM}. We count only even lengths and assume a single
specified length is absent. Write
$H_{\rm ev}(G)=\sum_{\ell\in\EvenCyc(G)}1/\ell$.

\begin{proof}[Proof of Corollary~\ref{cor:harmonic}]
\leavevmode\phantomsection\label{pf:cor:harmonic}%
Take $C'$ large enough that the guaranteed endpoint $L\ge cd$ is at
least $2k$. The absence of $2k$ forces $C\log L/\log d>2k$.
Thus $\log L>(2k/C)\log d$ and the interval contains every even
integer from $\sqrt L$ to $L$ for sufficiently large $d$, since
$C\log L/\log d\le C\log L\le\sqrt L$ uniformly for $L\ge cd$.
Their reciprocal sum is $\tfrac14\log L+O(1)$.
Conversely, the Erd\H os--Sachs theorem as used in
Section~\ref{sec:deductions}, with $g=2k$ and degree $\lceil d\rceil$,
gives an admissible graph of order at most $4\lceil d\rceil^{2k}$.
Summing over all even integers up to this order gives the upper bound.
\end{proof}

\subsection{Patterns in the cycle spectrum}\label{sec:patterns}

We prove the criterion for linear growth for the patterns discussed
in Section~\ref{sec:evenintro}. We first recall the notation.

Let $\mathcal P$ be a nonempty family of nonempty finite subsets of
$\{3,4,\ldots\}$. A graph realises a pattern if $P\subseteq\Cyc(G)$
for some $P\in\mathcal P$. No disjointness of the cycles is imposed.
Let $d_{\mathcal P}$ be the supremum of average degrees of nonempty
graphs realising no pattern, and $\RR_r(\mathcal P)$ the least $n$
such that in every $r$-edge-colouring of $K_n$ some colour class
realises a pattern. This number is finite by the ordinary Ramsey
theorem applied to a clique of order $\max P$ for any fixed
$P\in\mathcal P$. Write $\ex(n,\mathcal P)$ for the largest number
of edges of an $n$-vertex graph realising no pattern. For even $a\ge2$ put
\[
 b(a)=\min\{\max P:P\in\mathcal P,\ P\subseteq 2\mathbb Z,\ \min P>a\},
 \qquad \min\varnothing=\infty .
\]

\begin{proof}[Proof of Theorem~\ref{th:patterns}]
\leavevmode\phantomsection\label{pf:th:patterns}%
Put $A=\max\{1,\sup_{a\ge4,\ a\ {\rm even}}(\log b(a))/a\}$.
Suppose $b(2)$ and $A$ are finite
and $G$ realises no pattern. List its missing even lengths from four
onwards. The first is at most $b(2)$, and the successor of any missing
length $a$ is at most $b(a)$: some length in a pattern attaining the
minimum must be absent. Theorem~\ref{th:seq} bounds $d(G)$ by
$\max\{C_0 b(2),\exp(BA)\}$, with the version allowing first term four.
The bound holds also for every subgraph, giving the chromatic bound.

Conversely suppose the displayed supremum over $a\ge2$ is infinite.
Take even $a\ge4$ and finite integers $b\le b(a)$ with $(\log b)/a$
arbitrarily large. This is also possible when $b(2)=\infty$,
since $b(4)\ge b(2)$. Set $N=b-1$. The random graph argument of
Corollary~\ref{cor:chrom} with cutoff $a$ gives graphs of order at most
$N$, girth greater than $a$ and arbitrarily large chromatic number, since
$N^{1/a}\to\infty$. If all patterns consist of even lengths, such a graph
cannot realise one, for that would imply $b(a)\le N$. In general pass to
a subgraph of large minimum degree and take a maximum cut, retaining at
least half its edges. All cycles now have even lengths in $(a,b)$, so
the same argument rules out every pattern. This proves necessity.

To prove the identities, fix $H$ as in the statement. Identify one
chosen vertex across $\lfloor(n-1)/(|H|-1)\rfloor$ copies of $H$ and
add isolated vertices to reach order $n$. Every simple cycle stays
in a single copy, so the graph still realises no pattern. Thus
\[
 \sup_H\frac{2e(H)}{|H|-1}
 \le\liminf_{n\to\infty}\frac{2\ex(n,\mathcal P)}n
 \le\limsup_{n\to\infty}\frac{2\ex(n,\mathcal P)}n
 \le d_{\mathcal P}\le\sup_H\frac{2e(H)}{|H|-1}.
\]
The Ramsey limit was proved for the same family of patterns
in the \hyperref[pf:patternlimit]{decomposition argument above}.
Together with the density identities this proves all the assertions.
\end{proof}

\begin{proof}[Proof of Corollary~\ref{cor:cofinite}]
\leavevmode\phantomsection\label{pf:cor:cofinite}%
Apply Theorem~\ref{th:patterns} to the singleton patterns
$\{\{s\}:s\in S_B\}$. It remains to estimate $d_{S_B}$. For $B>8$
take the largest power of two $q$ with $2q^2<B$. The incidence
graph of points and nonvertical lines over $\mathbb F_q$ used in
Section~\ref{sec:deductions} is $q$-regular, bipartite and
$C_4$-free. Its order is less than $B$, so it avoids $S_B$.
Since $8q^2\ge B$, this proves the lower bound. For $6\le B\le8$
a triangle suffices.

For the upper bound let $G$ be any nonempty graph avoiding $S_B$.
In each nonempty subgraph $Y$ of order $v\le B$, any two vertices
have at most one common neighbour, since $C_4$ is forbidden.
Counting paths of length two by their middle vertices gives
\[
 v\binom{d(Y)}2
 \le\sum_{x\in V(Y)}\binom{d_Y(x)}2\le\binom v2 ,
\]
where the first inequality is convexity. Hence $d(Y)\le1+\sqrt v$.
In the notation of Lemma~\ref{lem:local}, this gives
$D_B(G)\le(1+\sqrt B)/2$. Since $G$ contains no cycle of length
at least $B$, part (1) of that lemma yields
$d(G)\le8D_B(G)\le4(1+\sqrt B)$, as required.
\end{proof}

We next take all runs of $q$ consecutive powers of two starting at
any power at least four. We need a bound uniform in both parameters.

\begin{proof}[Proof of Corollary~\ref{cor:runs}]
\leavevmode\phantomsection\label{pf:cor:runs}%
Here $b(2)=2^{q+1}$ and $b(a)\le 2^q a$, since the next power of
two is at most $2a$. To retain linear dependence on $2^q$, use
Theorem~\ref{th:main} directly. For sufficiently large average degree
$d$ the ratio of the endpoints of its interval is
\[
 \frac{L\log d}{C\log L}\ge\frac{cd\log d}{C\log(cd)}\ge c'd ,
\]
by monotonicity of $x/\log x$ for $x>e$. We may increase $C$ so the
left endpoint is at least four. For $c'd\ge2^q$, the first power of
two at or above the left endpoint and the next $q-1$ powers all lie
in the interval. Apply this to a largest colour class. Conversely
partition $r(2^q-1)$ vertices into $r$ groups of size $2^q-1$.
Colour each edge by the smaller group index of its ends. Each colour
has a vertex cover of size at most $2^q-1$, so no monochromatic cycle
has length at least $2^{q+1}$.
\end{proof}

\clearpage
\part{Cycle lengths and chromatic number}\label{part:odd}
\section{The mixed criterion and its consequences}\label{sec:oddintro}

We now turn to Theorem~\ref{th:criteria}(2). An even forbidden
length can control an interval that extends exponentially far
beyond it. An odd forbidden length alone has a polynomial range.
The two effects can occur at different positions in the sequence.
We give a finite criterion that takes both into account. In this
part, \emph{unavoidable} without qualification refers to high
chromatic number.
\subsection{A criterion for sequences of integers}

Recall that $a_i$ in Theorem~\ref{th:criteria} is the last even
term among $\sigma_1,\ldots,\sigma_i$, or zero if there is none.
For example, if $\sigma_i$ is odd and $\sigma_{i-1}=\sigma_i-1$,
then \eqref{eq:successor} allows the next term to grow
exponentially in $\sigma_i$.

For the proof we use a finite version that applies even when the
sequence stops before the order of the graph. Fix $D\ge1$ and an
integer $n\ge3$. For a set $S\subseteq\{3,4,\ldots\}$ and an
integer $b\ge4$, put
\[
 u_b=\max(\{2\}\cup\{s\in S:s<b,\ s\text{ even}\}),\qquad
 v_b=\max(\{3\}\cup\{s\in S:s<b,\ s\text{ odd}\}).
\]
Consider the following condition, which depends on $S$ only through
$S\cap[3,n]$.
\begin{equation}\label{mixedcondition}
             \log b\le D(u_b+\log v_b)
                  \qquad (4\le b\le n+1,\ b\text{ integral}).
\end{equation}

\begin{theorem}\label{full}
For every $D\ge1$ there is $K(D)$ such that \eqref{mixedcondition}
implies $\chi(G)\le K(D)$ for every graph of order at most $n$
avoiding $S$. Consequently, for any set $S\subseteq\{3,4,\ldots\}$,
the graphs avoiding $S$ have bounded chromatic number if and only if
\[
      \sup_{b\in\mathbb Z,\ b\ge4}
            \frac{\log b}{u_b+\log v_b}<\infty .
\]
\end{theorem}

\begin{proof}[Proof of Theorem~\ref{th:criteria}(2) from Theorem~\ref{full}]
\leavevmode\phantomsection\label{pf:criteriaB}%
Take $S=\{\sigma_1,\sigma_2,\ldots\}$. On $\sigma_i<b\le\sigma_{i+1}$
both $u_b$ and $v_b$ are constant, so it suffices to test the right
endpoint. The finitely many tests with $b\le\sigma_1$ do not affect
boundedness. Throughout this gap,
\[
 \max\{a_i,\log\sigma_i\}
 \ \le\ u_b+\log v_b\ \le\ 3\max\{a_i,\log\sigma_i\}.
\]
Indeed, $u_b=\max\{2,a_i\}$ and $v_b\le\sigma_i$. If $\sigma_i$
is odd then $v_b=\sigma_i$, and otherwise $a_i=\sigma_i$.
Taking logarithms in \eqref{eq:successor} now gives the equivalence.
Indeed, the logarithm of its right-hand side is
$A\max\{a_i,\log\sigma_i\}$. A bound of $D$ for the supremum in
Theorem~\ref{full} therefore allows $A=\max\{1,3D\}$. Conversely,
\eqref{eq:successor} bounds all the ratios with $b>\sigma_1$ by $A$.
\end{proof}

Theorem~\ref{full} also implies Corollary~\ref{joint}, where both
intervals have the same right endpoint. 
For a graph avoiding a fixed set $E$ of even integers, take $A=P=K\ge2$ and $b_0>\exp(2K)$.
The even interval forces $u_b<(\log b)/K$ even for the default
$u_b=2$. Thus for a graph avoiding $E$ the right endpoint of the
odd interval can be chosen to satisfy $\log b>K u_b$, where
$u_b$ is computed for $E$.

By comparison, the average-degree criterion is
$\sup_{b\ge4}(\log b)/u_b<\infty$. For an infinite even part
$e_1<e_2<\cdots$ this supremum is the maximum of the initial value
$(\log e_1)/2$ and $\sup_i(\log e_{i+1})/e_i$, since between successive
terms the denominator is constant. A finite even part gives an
infinite supremum.

\subsection{Polynomial gaps and marked even lengths}
Liu and Montgomery~\cite[Theorem
1.4 and Corollary 1.6]{LM} proved that sufficiently large chromatic
number forces an interval of odd lengths of arbitrarily large
endpoint ratio. In particular their result covers increasing sequences
of odd integers with $o_{i+1}\le C o_i$. We replace that condition by
$o_{i+1}\le o_i^P$ for any fixed $P$. Their exact path theorem for
bipartite expanders is a key input.

For an infinite increasing sequence of integers $S$, put
$\sigma(x)=\min\{s\in S:s>x\}$, the first term strictly after $x$.
Throughout this subsection $P\ge2$ and $x_0\ge3$. We first
consider the polynomial condition
\begin{equation}\label{poly}
             \sigma(x)\le x^P\qquad\text{for all integers }x\ge x_0,
             \qquad P\ge2,\quad x_0\ge3 .
\end{equation}

\begin{theorem}\label{main}
For every $P,x_0$ there exists $K=K(P,x_0)$ such that if $S$
satisfies \eqref{poly}, every graph avoiding $S$ has
$\chi(G)\le K$. The terms of $S$ may have either parity.
\end{theorem}

\begin{corollary}\label{pure}
For an infinite increasing sequence of odd integers
$3\le o_1<o_2<\cdots$, the graphs avoiding the sequence have bounded
chromatic number if and only if
\[
                        \sup_i\frac{\log o_{i+1}}{\log o_i}<\infty .
\]
In particular the sequence $o_1=3$, $o_{i+1}=o_i^2$ forces a
constant bound.
\end{corollary}
\begin{proof}
For sufficiency, take $x_0=o_1$ and let $P$ be the maximum of two
and the displayed supremum. If $o_i\le x<o_{i+1}$ then
$\sigma(x)=o_{i+1}\le o_i^P\le x^P$. Apply Theorem~\ref{main}.
For necessity fix $k\ge3$ and let $L=o_i$.
Take the lattice points on the boundary of $[-L,L]^k$, joining
$x,y$ if $\|x+y\|_\infty\le1$. There are $O_k(L^{k-1})$ such points.
The closed balls of radius $1/2$ about them in the supremum norm
cover the boundary. A $k$-colouring gives a cover by $k$ closed sets,
one per colour. By the antipodal covering form of the Borsuk--Ulam
theorem, one of these sets contains antipodal points, as the boundary
is antipodally homeomorphic to the sphere $S^{k-1}$. The two
corresponding centres are distinct and adjacent, a contradiction.
For any odd closed walk $x_0,\ldots,x_j=x_0$, the alternating sum
of the vectors $x_h+x_{h+1}$, $0\le h<j$, equals $2x_0$, so
$j\ge 2L$. If the supremum is infinite, choose $i$ so that $o_{i+1}$
exceeds the order of this graph. It avoids the sequence.
\end{proof}

\begin{corollary}\label{interval}
For every real $p\ge2$ and integer $b_0\ge4$, if $\chi(G)$ is
sufficiently large in terms of $p,b_0$, then for some integer
$b_0\le b\le |G|+1$ every integer in $[b^{1/p},b)$ is a cycle length of $G$.
\end{corollary}
\begin{proof}
Suppose the conclusion fails and take $S$ to be the set of all
missing lengths at least three. For an integer $x\ge b_0$ put
$b=\sigma(x)$. If $b\le |G|+1$ and $b^{1/p}>x$, then every integer
in $[b^{1/p},b)$ is present by minimality of $b$, a contradiction.
If $b>|G|+1$ then $b=x+1$. Thus \eqref{poly} holds with
$P=p$ and $x_0=b_0$. Apply Theorem~\ref{main}.
\end{proof}

\paragraph{A uniform extension.}
We now replace \eqref{poly} by a weaker hypothesis, keeping the
same parameter ranges. Let $E_*\subseteq S$ be a set of even
integers and put $e_*(x)=\max(\{0\}\cup(E_*\cap[1,x]))$.
Consider the condition
\begin{equation}\label{exceptions}
 \sigma(x)\le\max\{x^P,\exp(A e_*(x))\}\quad
(x\ge x_0,\ x\text{ integral}),\qquad P\ge2,\quad x_0\ge3,\quad A\ge1.
\end{equation}

\begin{theorem}\label{finitejump}
For fixed $P,x_0,A$ there is a constant $C=C(P,x_0,A)$ such
that if \eqref{exceptions} holds with any set $E_*$ of even marks, every graph
avoiding $S$ has chromatic number at most $C$.
\end{theorem}
The constant is uniform in the choice of the marks, including
infinite choices. Theorem~\ref{main} follows by taking $E_*=\varnothing$.
We also give a direct proof of that case in Section~\ref{sec:global}.
The next lemma reduces the finite assertion of Theorem~\ref{full} to Theorem~\ref{finitejump}.

\begin{lemma}\label{reduce}
Under \eqref{mixedcondition}, adjoin all lengths greater than $n$
to $S$ and mark all even members of the original set up to $n$.
Then \eqref{exceptions} holds with $P=A=2D$ and
$x_0=\lceil\exp(2A)\rceil+1$.
\end{lemma}
\begin{proof}
Fix an integer $x\ge x_0$, and let $\sigma$ refer to the enlarged
set. If $b=\sigma(x)\le x^{2D}$ there is nothing to prove.
Otherwise $b\le n+1$, since $b>n+1$ would imply $b=x+1$.
There is no forbidden length strictly between $x$ and $b$, so
$v_b\le x$ and $D\log v_b<\tfrac12\log b$.
By \eqref{mixedcondition}, $\log b<2Du_b$. In particular
$u_b>\log x>2$ is an actual forbidden even length. Since
$u_b<b\le n+1$, it was marked, and $u_b\le x$. Hence
$b\le\exp(Ae_*(x))$.
\end{proof}

\paragraph{A proposed test of Mih\'ok.}
Mih\'ok's proposed criterion~\cite[Problem~16.11]{JT} identifies
the sequences $S$ met by the cycle lengths of every graph of
infinite chromatic number with those for which
$\sum_{s\in S}1/s$ diverges.

\begin{corollary}\label{cor:test}
Neither implication in this proposed equivalence holds. The powers of two
starting at four are unavoidable and have convergent reciprocal
sum. Conversely, if $a_1=4$ and $a_{i+1}=2^{a_i^2}$, the set of odd
integers in $\bigcup_{i\ge1}[a_i,2a_i]$ has divergent reciprocal
sum and can be avoided by a graph of infinite chromatic number.
\end{corollary}

The first example already follows from Liu and Montgomery~\cite{LM}.
We give both arguments in Section~\ref{sec:logdensity}.

\subsection{Reciprocal sums and logarithmic density}

We count each cycle length once. Two kinds of intervals will be
useful. For the finite problem we need the ratio of the endpoints
to grow linearly with the chromatic number. For the infinite problem
we need the logarithm of the left endpoint to be small compared
with the logarithm of the right endpoint.

\paragraph{An additive bound for odd cycle lengths.}
Sudakov and Verstra\"ete~\cite[p.~101]{SV11} sought an absolute
constant $B$ such that every nonempty finite graph $G$ satisfies
\[
       \sum_{\ell\in\OddCyc(G)}\frac1\ell
                \ge \tfrac12\log\chi(G)-B.
\]

Theorem~\ref{th:odd} answers this question affirmatively.
The constant error cannot be replaced by $o(1)$.
Indeed for $K_k$ the sum is
$\tfrac12\log k+\tfrac12(\gamma+\log 2)-1+o(1)$, where $\gamma$
is Euler's constant.
Liu and Montgomery~\cite[Theorem~1.4]{LM} obtained an interval of
ratio $k^{1-\varepsilon}$ for each fixed $\varepsilon>0$ and all
sufficiently large $k$. The linear ratio in Theorem~\ref{th:odd}
gives an absolute additive error after summation. The proof in
Section~\ref{sec:harmonic} is independent of the characterisation.

\paragraph{From fixed to variable moduli.}
In problem (5) of~\cite[p.~121]{E84}, Erd\H os sought a lower bound
of order $\log k$ for the sum of the reciprocals of the distinct
cycle lengths in a fixed residue class $a$ modulo $b$ in graphs
of chromatic number $k$. Liu and Montgomery~\cite[Corollary~1.5]{LM}
obtained the lower bound $(1/b-o(1))\log k$
for each fixed modulus. We give a uniform estimate allowing $b$
to grow with $k$. Write $\log^+t=\max\{0,\log t\}$.

\begin{corollary}\label{moduli}
Uniformly over all integers $b,k\ge1$,
\[
 \inf_{\substack{G\ {\rm finite}\\ \chi(G)\ge k}}\
       \min_{a\bmod b}
       \sum_{\substack{\ell\in\Cyc(G)\\\ell\equiv a\pmod b}}
                         \frac{1}{\ell}
        =\frac{\log^+(k/b)}{b}+O\!\left(\frac1b\right),
\]
with an absolute implied constant.
\end{corollary}

For $b=1$ this determines the minimum reciprocal sum over
\emph{all} distinct cycle lengths up to an absolute additive
constant. Indeed $K_k$ gives $\sum_{\ell=3}^k1/\ell=\log k+O(1)$.
Erd\H os and Hajnal~\cite[p.~283]{EH85} suggested that $K_k$
might be an exact minimiser among graphs of chromatic number $k$.
The corollary gives an additive approximation to the minimum.
The proof for general $b$ can use different
intervals for the two parities.

\paragraph{Upper logarithmic density.}
Theorem~\ref{densityE} shows that intersecting a set of lengths
of well-defined logarithmic density with the cycle lengths of a
graph of infinite chromatic number preserves its upper logarithmic
density. Taking the odd integers and then all integers at least
three gives the two assertions of Erd\H os.
The proof uses only the polynomial intervals in
Corollary~\ref{interval}. The upper limits cannot in general
be replaced by limits, as the example in Section~\ref{sec:logdensity}
shows.

\paragraph{Prime lengths and smaller weights.}
The same intervals yield a criterion for all nonnegative weights
on odd integers.

\begin{theorem}\label{oddweights}
Let $w_\ell\ge0$ be finite weights on the odd integers $\ell\ge3$.
Each of the following properties implies the other two.
\begin{enumerate}
\item $\sum_{\ell\in\OddCyc(G)}w_\ell$ tends uniformly to infinity
as $\chi(G)\to\infty$ over finite graphs.
\item The sum is infinite in every graph of infinite chromatic number.
\item For some integer $P\ge2$,
\[
  \liminf_{\substack{b\to\infty\\b\in\mathbb N}}
  \sum_{\substack{b^{1/P}\le\ell<b\\\ell\ge3,\ \ell\ {\rm odd}}}w_\ell>0 .
\]
\end{enumerate}
\end{theorem}

The criterion gives two sparse sums that diverge even though
a factor tending to zero can destroy both conclusions at once.

\begin{corollary}\label{prime}
Let $a,m$ be fixed relatively prime positive integers. Over finite
graphs with $\chi(G)\to\infty$ we have
\[
 \sum_{\ell\in\OddCyc(G)}\frac1{\ell\log\ell}\longrightarrow\infty,
 \qquad
 \sum_{\substack{p\in\Cyc(G),\ p\ {\rm prime}\\p\equiv a\pmod m}}
                 \frac1p\longrightarrow\infty .
\]
Both sums are infinite in every graph of infinite chromatic number.
For any two nonnegative functions $f_1,f_2$ with
$f_i(\ell)\to0$ as $\ell\to\infty$ for $i=1,2$,
there is a single countable graph of infinite chromatic number in
which both sums converge after the terms of the first are multiplied
by $f_1(\ell)$ and those of the second by $f_2(p)$.
\end{corollary}

\subsection{Simultaneous occurrence of cycle lengths}

\paragraph{Simultaneous control of girth and odd girth.}
Write $g(G)$ and $\go(G)$ for the lengths of a shortest cycle and a
shortest odd cycle in $G$, respectively, taking the corresponding
value to be infinity if there is no such cycle. To construct graphs
whose cycle lengths avoid a prescribed set, we need to keep both
girths large while controlling the order.

\begin{theorem}\label{lift}
For integers $r\ge3$, $a\ge2$ and $L\ge3$, let $N_r(a,L)$ be the
least order of a graph $G$ with $\chi(G)>r$, $g(G)>a$ and $\go(G)>L$.
There is an absolute $C$ such that, writing
$c_r=1/(2(9(r-1))^{r-1})$,
\[
 c_r (r-1)^{\lfloor a/2\rfloor}
       \max\left\{1,\left(\frac L{2a+1}\right)^{r-1}\right\}
 \le N_r(a,L)\le (2L+1)^{r-1}\exp(Cra).
\]
\end{theorem}

In particular, for fixed $r$ and $a$ the minimum order is
$\Theta_{r,a}(L^{r-1})$ as $L\to\infty$. The upper bound combines
a lattice construction with the sparse blow-up theorem of Mohar
and Wu~\cite{MW}. We give the proof in Section~\ref{sec:uniform}.

\paragraph{An exact description of cycle spectra.}
Write $\mathcal L=\{3,4,\ldots\}$. For integers $D\ge2$ and
$b\ge4$ put
\[
 W_D(b)=\{\ell\in\mathcal L:\ell<b,\ \ell\text{ even},\
             \ell\ge (\log b)/D\}
   \ \cup\
       \{\ell\in\mathcal L:\ell<b,\ \ell\text{ odd},\
             \ell\ge b^{1/D}\}.
\]
By Corollary~\ref{joint}, graphs of sufficiently large chromatic
number contain all lengths in some such set with $b$ arbitrarily
large as the chromatic number increases. The converse construction
from Theorem~\ref{lift} confines all cycle lengths to such a set.
These two facts give an exact criterion.

\begin{corollary}\label{spectrum}
A set $T\subseteq\mathcal L$ is the set of all cycle lengths of
a countable graph of infinite chromatic number if and only if for
each $D\ge2$ there are arbitrarily large $b$ with $W_D(b)\subseteq T$.
\end{corollary}

\paragraph{Minimum weight of a cycle spectrum.}
For a nonnegative increasing set function $\Phi$ on the finite
subsets of $\mathcal L$ (increasing means monotone under inclusion),
write
\[
 M_k(\Phi)=\inf_{\substack{G\ {\rm finite}\\\chi(G)\ge k}}\Phi(\Cyc(G)),
 \qquad
 \Lambda(\Phi)=\sup_{D\ge2}\liminf_{b\to\infty}\Phi(W_D(b)).
\]
We identify a sequence of finite weights $w_\ell\ge0$ with the
additive function $w(U)=\sum_{\ell\in U}w_\ell$, also defined
for infinite $U$. All limits below are over integers and may
be infinite.

\begin{theorem}\label{weighted}
For every such increasing function $\Phi$,
\[
                       \lim_{k\to\infty} M_k(\Phi)=\Lambda(\Phi).
\]
For weights $w$, $\Lambda(w)>0$ if and only if $w(\Cyc(G))$
is infinite for \emph{every} graph $G$ of infinite chromatic number.
\end{theorem}

In particular, take $\Phi(U)=|U\cap S|$ for a set $S$ of lengths.
The formula gives the minimum number of distinct lengths from $S$
forced by large chromatic number. The two parities can compensate
for gaps in each other. Write $\mathbf 1_S$ for the indicator
weight of $S$.

\begin{proposition}\label{separation}
For each positive integer $m$, and also for $m=\infty$, there is
an increasing sequence $S=(s_n)$ of integers with
\[
 \Lambda(\mathbf 1_S)=m,\qquad
 \Lambda(\mathbf 1_{S\cap 2\mathbb Z})=
 \Lambda(\mathbf 1_{S\cap(2\mathbb Z+1)})=0,\qquad
                    s_{n+1}/s_n\longrightarrow\infty .
\]
For finite $m$ and any prescribed $K>1$ one can require
$s_{n+1}\ge s_n^K$ for every $n$. In this case there are graphs
of arbitrarily high finite chromatic number with exactly $m$
cycle lengths in $S$, although every graph of infinite chromatic
number has infinitely many.
\end{proposition}

\paragraph{Rates of divergence.}
For a set $T$ of lengths, consider the growth of its weight up to
a variable cutoff. More generally let $\Phi$ be a finite-valued,
nonnegative increasing function of finite subsets of $\mathcal L$,
with $\Phi(\varnothing)=0$ and
$\Phi(U\cup V)\le\Phi(U)+\Phi(V)$. Besides sums of weights this
includes, for example, the maximum of finitely many such sums.
Let $h(x)>0$ be nondecreasing on integers $x\ge4$ and tend to
infinity. Put
\[
  D_h(T)=\limsup_{x\to\infty}\frac{\Phi(T\cap[3,x))}{h(x)},\qquad
  B_D(b)=\max_{4\le x\le b}
          \frac{\Phi(W_D(b)\cap[3,x))}{h(x)} .
\]
Here $x$ is integral. The maximum includes intermediate cutoffs
because most of the weight may occur well before $b$.

\begin{theorem}\label{profiles}
For every $\Phi,h$ as above,
\[
 \min_{\substack{G\ {\rm countable}\\\chi(G)=\infty}}D_h(\Cyc(G))
        =\sup_{D\ge2}\liminf_{b\to\infty} B_D(b).
\]
If $\Phi$ depends only on odd lengths, this assertion uses only
the polynomial theorem and the lattice construction.
\end{theorem}

For example, both divergent sums of Corollary~\ref{prime} can
simultaneously be $o(h(x))$ when truncated below $x$, in a single
countable graph of infinite chromatic number chosen for $h$.

\paragraph{Patterns of lengths.}
Let $\mathcal P$ be a nonempty family of nonempty finite subsets
of $\mathcal L$. Say that $G$ realises a pattern if some
$P\in\mathcal P$ is contained in $\Cyc(G)$. No disjointness
condition is imposed on the witnessing cycles. For singletons the
finite and infinite questions are equivalent by disjoint unions
and compactness. The following result describes the difference
for general patterns.

\begin{corollary}\label{mixedpatterns}
\leavevmode
\begin{enumerate}
\item Every finite graph of sufficiently large chromatic number
realises a pattern if and only if for some fixed integer $D\ge2$
and every sufficiently large integer $b$ there is $P\in\mathcal P$
with $P\subseteq W_D(b)$.
\item Every graph of infinite chromatic number realises a pattern
if and only if for every sequence of integers $b_j\ge4$ tending
to infinity, indexed by $j\ge2$, some $P\in\mathcal P$ satisfies
\[
                   P\subseteq\bigcup_{j\ge2}W_j(b_j).
\]
\end{enumerate}
\end{corollary}

The two criteria differ even for pairs. Every graph of infinite
chromatic number has two cycle lengths $a,t$ with $t>\exp(a^2)$,
whereas some finite graphs of arbitrarily large chromatic number
avoid all such pairs. We give the example after the proof in
Section~\ref{sec:weights}.

\subsection{Pairs of forbidden lengths and quantitative bounds}

\paragraph{The paired case raised by Erd\H os.}
Erd\H os~\cite[p.~121]{E84} singled out sequences consisting of
consecutive pairs when comparing the two boundedness questions.
In this case we show that the two answers coincide.

\begin{corollary}\label{paired}
Suppose $S$ consists of infinitely many successive disjoint pairs
$\{t_i,t_i+1\}$ with $t_{i+1}\ge t_i+2$ and $t_1\ge3$.
Let $e_i$ be the even term of the $i$th pair. The following are
equivalent.
\begin{enumerate}
\item Graphs avoiding $S$ have bounded average degree.
\item Graphs avoiding $S$ have bounded chromatic number.
\item $\sup_i(\log e_{i+1})/e_i<\infty$.
\end{enumerate}
\end{corollary}

There is a more general condition under which the odd terms can
be discarded. For a strictly increasing infinite sequence $S$ of
integers at least three, let $E$ be its set of even terms. Write
$\alpha(G)$ for the maximum size of an independent set.

\begin{theorem}\label{th:mixed}
Suppose there is a constant $K\ge1$ such that every sufficiently large
odd $o\in S$ has a partner $e\in E$ satisfying
\[
                   K^{-1}\log o\le e\le o^K .
\]
The following conditions are equivalent.
\begin{enumerate}
\item $E=\{e_1<e_2<\cdots\}$ is infinite and
$\sup_i(\log e_{i+1})/e_i<\infty$.
\item The graphs avoiding $S$ have bounded average degree.
\item The graphs avoiding $S$ have bounded chromatic number.
\end{enumerate}
When these conditions fail there are graphs avoiding $S$ with both girth and
chromatic number tending to infinity. If $e\ge o/K$ can be required
as well, one may also make $|G|/\alpha(G)$ tend to infinity.
\end{theorem}

\paragraph{A bound in terms of the order.}
When the parameter in \eqref{mixedcondition} varies with the order,
we obtain a second estimate. For $n\ge3$ and $S\subseteq\mathcal L$
put
\[
 A=\max_{4\le b\le n+1}\frac{\log b}{u_b+\log v_b},\qquad
 X_S(n)=\max\{\chi(G):1\le |G|\le n,\ \Cyc(G)\cap S=\varnothing\},
\]
where $b$ ranges over integers.
Here a ball of radius $R$ consists of all vertices at distance at
most $R$ from its centre, with all edges between them.

\begin{theorem}\label{th:arbitrary}
For absolute constants $c,C>0$, every $n\ge3$ and every
$S\subseteq\{3,4,\ldots\}$,
\[
             cA\le X_S(n)\le (C\log n)^{A+1}.
\]
More precisely, every ball of integer radius $R\ge2$ in an $S$-avoiding
graph of order at most $n$ is colourable with at most $C(CR)^A$ colours.
\end{theorem}

For bounded $A$, Theorem~\ref{full} gives a bound independent of $n$.

\paragraph{A reduction to sparse sequences of odd integers.}
For a fixed set of forbidden even lengths it suffices to test odd
sequences whose terms are far apart and far from the even lengths.
The next equivalence isolates this reduction. Its proof in
Section~\ref{sec:reduction} does not use the mixed criterion.

Fix any set $E$ of even lengths at least four, possibly empty.
For a set $O$ of odd lengths at least three put
\[
 A(E,O)=\sup_{b\ge4}\frac{\log b}{u_b+\log v_b},
\]
where $b$ ranges over integers and $u_b,v_b$ are computed from
$E,O$, respectively.

\begin{theorem}\label{th:reduction}
Fix $E$ as above and any real $M\ge2$. The following are equivalent.
\begin{enumerate}
\item For each $O$ with $A(E,O)<\infty$, the graphs avoiding $E\cup O$
have bounded chromatic number, with the bound allowed to depend on $O$.
\item For each $D\ge1$ there is a bound depending only on $E,D$
that works simultaneously for all $O$ with $A(E,O)\le D$.
\item For each integer $K\ge2$, every graph avoiding $E$ of sufficiently
large chromatic number depending on $E,K$ contains all odd cycle
lengths in $[b^{1/K},b)$ for some integer $b\ge4$ with $\log b>K u_b$.
\item Statement (1) holds for all $O$ subject to the extra conditions
\[
  o'>o^M\quad\text{for consecutive }o<o'\text{ in }O,\qquad
  E\cap[(\log o)/M,o^M]=\varnothing\quad(o\in O).
\]
\end{enumerate}
\end{theorem}

\subsection{Proof strategy and organisation}
We partition edges by chains of short cycles, using progressively
smaller length thresholds. Each part is confined to a small ball
by lengthening two shortest disjoint paths to an odd cycle or an
edge. The difficulty is that the parts can share vertices. Choosing
a part at each vertex separately at each scale would accumulate
a loss depending on the number of scales. We build the whole tree
first and use random partitions to control the total overlap.
Large overlap would supply many short paths in a narrow band of
breadth-first levels. We show that they can be joined to form a
long path by bounding the total weight of the continuations that
approach an earlier vertex. We close a subpath with the required
parity and change its length at separated edges. The resulting
bound on the overlap allows us to choose a single leaf at each
vertex.

The passage from polynomial gaps to \eqref{exceptions} requires
additional control of the bipartite subgraphs used for these
replacements. In Section~\ref{sec:uniform} we apply
Theorem~\ref{th:ambient} to bound their orders
in terms of the odd cycles meeting them and the relevant even marks.
The family of subgraphs is fixed before we start deleting edges.
This allows the same colouring argument to handle any number of marks.

\paragraph{Organisation.}
Sections~\ref{sec:oddtools}--\ref{sec:global} give a direct proof of
Theorem~\ref{main} and the local colouring result needed for the
general case. These proofs, including the criterion for sequences of odd integers,
are independent of the average degree results of Part~\ref{part:even}.
We use the elementary \hyperref[par:twoarms]{argument for two
disjoint paths} from Section~\ref{sec:geometry} in the proof of
Lemma~\ref{stretch}.
Section~\ref{sec:uniform} proves Theorems~\ref{finitejump},
\ref{lift} and~\ref{full} and Corollary~\ref{joint}.
Sections~\ref{sec:logdensity} and~\ref{sec:harmonic} address the
density and reciprocal sum questions, respectively.
Section~\ref{sec:weights} treats spectra, weights and patterns.
Section~\ref{sec:mixed} treats pairs of forbidden lengths,
quantitative bounds and a reduction to sparse odd sequences.
\section{Bipartite subgraphs and avoidance of obstacles}\label{sec:oddtools}

We use bipartite subgraphs to replace an edge by paths of prescribed
lengths. The same subgraph must provide paths for all the required
lengths, even when its two attachment vertices are specified later.

A \emph{support} is a connected bipartite graph $F$ equipped with
an interval $[a,B]$, where $a\ge3$ is an integer and $B\ge a+4$.
For every pair of distinct vertices $u,v$ it contains a $u,v$-path
of each integer length $\ell\in[a,B]$ with
$\ell\equiv\pi(u,v,F)\pmod 2$. In particular $\diam(F)\le a+1$.

We use Liu and Montgomery~\cite[Definition 2.1 and Theorem 2.7]{LM}
in the following fixed-parameter form. Fix $\epsilon_2=1/10$.
There are absolute $\epsilon_1>0$ and a sufficiently large fixed
even integer $d$ such that a bipartite graph $F$ of order $N$,
minimum degree at least $d$, containing no $\Tsub_{d/2}$, and
satisfying
\begin{equation}\label{LM}
 |N_F(X)|\ge \frac{\epsilon_1 x}{\log^2(15x/k)}
       \qquad(k/2\le x=|X|\le N/2),\qquad k=d/10 ,
\end{equation}
is a support with
\begin{equation}\label{LMpaths}
               [a,B]=[\lceil\log^7 N\rceil,N/\log^{12}N].
\end{equation}
We choose $d$ sufficiently large, and divisible by ten. To specify
the margins used in the replacements, fix $K_*=10^6$ and require
$d>1000K_*$ and $B\ge10K_*(a+10)$ in \eqref{LMpaths} for
every $N\ge d$. Such a choice is possible since the ratio
$B/(a+10)$ tends to infinity. We fix $d$ before the larger
absolute degree thresholds below are chosen.

We use the following form of the Koml\'os--Szemer\'edi expander
theorem. The exponent $3/2$ leaves room for the vertex deletions in
Lemma~\ref{windows}. To make the constant explicit, we derive this
form using the same function as in Section~\ref{sec:rank}.

\begin{lemma}[{Koml\'os--Szemer\'edi, see \cite[Theorem~7.12]{KSim}}]\label{expand}
Let $c=\log(4/3)/64$. For every sufficiently large
integer $D$, any graph of average degree at least $16D$ has a
bipartite subgraph $F$ of minimum degree at least $D$ satisfying
\begin{equation}\label{strong}
 |N_F(X)|\ge c|X|/\log^{3/2}(e|X|)\qquad(1\le |X|\le |F|/2).
\end{equation}
\end{lemma}
\begin{proof}
A maximum cut gives a bipartite graph of average degree at least
$8D$. Among its nonempty subgraphs choose $F$ maximising
\[
        \lambda=\frac{e(F)}{|F|f(|F|)},\qquad
        f(t)=2-\frac{1}{\sqrt{\log(\mathrm e t)}}\quad(t\ge1).
\]
Since $1\le f<2$, we have $\lambda\ge2D$ and $n=|F|\ge2$.
For any $X\subset V(F)$ with $1\le x=|X|\le n/2$, maximality
and monotonicity of $f$ imply
\[
 e(F)-e(F-X)\ge\lambda\big(nf(n)-(n-x)f(n-x)\big)
              \ge\lambda x f(n).
\]
Taking singletons gives $\delta(F)\ge\lambda f(n)\ge D$.

Put $y=|N_F(X)|$. If $y\ge x/2$, the desired bound is immediate.
Otherwise all the edges counted by this difference belong to
$F[X\cup N_F(X)]$, so
$\lambda x f(n)\le\lambda(x+y) f(x+y)$.
Since $n\ge2x$ and $x+y<3x/2$, it follows that
\[
 y\ge \frac{x}{2}\big(f(2x)-f(3x/2)\big)
   =\frac{x}{4}\int_{3x/2}^{2x}
            \frac{dt}{t\log^{3/2}(\mathrm e t)}
   \ge \frac{x\log(4/3)}{4\log^{3/2}(2\mathrm e x)}.
\]
Now $\log(2\mathrm e x)\le2\log(\mathrm e x)$ gives \eqref{strong}.
\end{proof}
We keep this value of $c$ throughout the section.

A path is isometric if distances between its vertices agree with
distances along the path. Path deletions remove all vertices of the
path. The following stability observation allows even disconnected
obstacles, provided they have few contacts with balls of the
remaining graph.

\begin{lemma}\label{windows}
For sufficiently large absolute $D$, let $F$ satisfy \eqref{strong}
with minimum degree at least $D$. Let $F'=F-Z$ be nonempty.
Suppose that for every integer $i\ge0$ and every centre in $F'$,
the radius-$i$ ball in $F'$ has at most $4i+6$ neighbours in $Z$
in the graph $F$. Then $\delta(F')\ge d$ and
$F'$ satisfies \eqref{LM}.
\end{lemma}
\begin{proof}
Put $\phi(x)=c/(2\log^{3/2}(ex))$. We claim
$|N_{F'}(X)|\ge x\phi(x)$ for $1\le x=|X|\le |F'|/2$.
Take a smallest counterexample $X$. Since $\delta(F')\ge D-6$
by the hypothesis at radius zero, $x$ can be assumed as large
as required in terms of the absolute constants.

Fix $v\in X$ and put $X_i=X\cap B_{F'}^i(v)$, $z_i=|X_i|$.
When $z_i\le x/2$,
the sets $X_i$ and $X\setminus X_{i+2}$ are at distance at least
three. Their external neighbourhoods are disjoint, with union
contained in $N_{F'}(X)\cup(X_{i+2}\setminus X_i)$.
Minimality, using zero for the empty set, gives
\[
 z_i\phi(x/2)+(x-z_{i+2})\phi(x)
 < x\phi(x)+z_{i+2}-z_i.
\]
Thus
\[
 z_{i+2}-z_i>
 z_i\,\frac{\phi(x/2)-\phi(x)}{1+\phi(x)}
       =\Omega\bigl(z_i/\log^{5/2}(ex)\bigr).
\]
In $O(\log^{7/2}(ex))$ steps the ball meets more than half
of $X$. This works from every centre in $X$, so any two such
balls of the same sufficiently large radius meet. Hence $X$ lies
in one ball of radius $O(\log^{7/2}(ex))$ in $F'$. It loses only
$O(\log^{7/2}(ex))$ neighbours, less than $x\phi(x)$,
contradicting \eqref{strong}.
Finally $\phi(x)\ge\epsilon_1/\log^2(15x/k)$ for all sufficiently
large $x$ since $k$ is fixed. For the remaining finite range in
\eqref{LM}, increase $D$ and use the minimum degree bound.
\end{proof}

In particular we may delete one or two disjoint paths of an
ambient graph $H\supseteq F$, provided each is isometric after
deleting the other. Indeed, contacts of a radius-$i$ ball with
one path are at distance at most $2i+2$ in the graph without
the other, so there are at most $2i+3$ such contacts.

Fix $D$ as in Lemma~\ref{windows}, increased if necessary. Call the
following two kinds of supports admissible.
\begin{enumerate}
\item A copy of $\Tsub_{d/2}$, with $[a,B]=[6,d-8]$.
\item A $\Tsub_{d/2}$-free bipartite graph of minimum degree at least
$D$ satisfying \eqref{strong}, with the interval given by \eqref{LMpaths}.
\end{enumerate}
For the first type choose the initial step at each subdividing
endpoint so that the two resulting original vertices are distinct.
In particular, for two subdivided edges sharing an end use their
nonshared ends. For an original endpoint and an incident subdividing
endpoint take the step to the other original vertex. After subtracting
these initial steps from a prescribed length and dividing by two we
need a path in the clique of length between $2$ and $d/2-4$. Its
internal vertices can avoid all original vertices involved at the two
ends, at most four. Thus the path uses none of the edges responsible
for the initial steps. Subdividing and appending those steps gives the
desired simple path. For the second type, \eqref{LM} follows from
\eqref{strong} and large minimum degree as in Lemma~\ref{windows}.
By Lemma~\ref{expand}, average degree $16D$ suffices for an
admissible support.

A graph is $k$-degenerate if every nonempty subgraph contains
a vertex of degree at most $k$. Equivalently it has a vertex
ordering with at most $k$ later neighbours per vertex, obtained
by repeatedly deleting such a vertex. A greedy colouring in the
reverse order uses at most $k+1$ colours.

\begin{lemma}\label{peel}
Let $\mathcal F_1,\ldots,\mathcal F_h$ be fixed families of
subgraphs of $G$, each member having an edge. For each $i$ fix
$n_i\ge1$ and $M_i\ge0$. Suppose that whenever $Y\subseteq G$ has
$1\le |Y|\le n_i$ and contains no member of $\mathcal F_i$, we have
$d(Y)\le M_i$. Let $b\ge1$ be an integer and $p=1/(2b)$.

The edges of $G$ can be partitioned into spanning subgraphs
$H,J_1,\ldots,J_h$ with the following properties.
\begin{enumerate}
\item For every $xy\in E(H)$, every set of at most $b$ vertices
other than $x,y$ and every $i$, some member of $\mathcal F_i$ in
$H$ contains $xy$ and avoids the set.
\item For every $i$ and every $Y\subseteq J_i$ with
$1\le |Y|\le n_i$, we have
\[
                         d(Y)\le\frac{M_i}{p(1-p)^b}.
\]
\end{enumerate}
In particular, for a single family with no restriction on order
we write $M=M_1$ and $J=J_1$. Then $J$ is
$\lceil M/(p(1-p)^b)\rceil$-degenerate.
\end{lemma}
\begin{proof}
Delete an edge $e$ whenever there is an index $i$ and a set $Z_e$
of at most $b$ vertices other than its ends meeting every member
of $\mathcal F_i$ still present and containing $e$. Record one
such index and set, and put $e$ in $J_i$. Test all families
throughout the process. At termination the graph $H$ left over
satisfies (1) simultaneously for all $i$.

Fix $i$ and a subgraph $Y\subseteq J_i$ with $1\le |Y|\le n_i$.
Sample the vertices of $G$ independently with probability $p$.
On the sampled vertices of $Y$ keep just those edges $e$ of $Y$
whose ends were sampled and whose $Z_e$ was missed. If a member
of $\mathcal F_i$ survived, all its edges would still have been
present when the earliest of them was deleted. That edge was
assigned to $J_i$, so its recorded set must meet this member.
This is impossible since all vertices of the member were sampled.

The sampled graph therefore has at most $M_i/2$ times its order
in edges, also when it is empty. Each edge survives with probability
$p^2(1-p)^{|Z_e|}\ge p^2(1-p)^b$, since $Z_e$ misses its ends.
Taking expectations gives
\[
                  p^2(1-p)^b e(Y)\le M_i p|Y|/2 .
\]
This proves (2). With no order restriction it applies to every
nonempty subgraph of $J_i$, giving the degeneracy assertion.
\end{proof}

For the family of admissible supports we may take $M=16D$.
We shall use $b=1000$ both for this family and for a more restrictive
family defined in Section~\ref{sec:uniform}.

\paragraph{An odd cycle meeting a bipartite graph.}\phantomsection\label{par:oddpiece}
Suppose an odd cycle $C$ meets a bipartite graph $Y$ in at least
two vertices. Fix a two-colouring of $Y$. Split $C$ at the visits
to $Y$ in cyclic order. Each resulting path has distinct ends
and interior off $Y$. If every path had length congruent modulo
two to the difference of the colours at its ends, these differences
would telescope to zero modulo two, contrary to the odd length of $C$.
Thus there is a path whose parity is opposite to that of every
path in $Y$ between its ends. Whenever such a return path exists,
their union is a simple odd cycle. In particular the two paths
cannot both consist of the same edge.

For the next lemma assume \eqref{poly} and let $H$ avoid $S$.
The implied constants here may depend on $P,x_0$.

\begin{lemma}\label{cap}
If an admissible support $F\subseteq H$ contains an edge on an odd
cycle of length at most $u$ in $H$, then
\[
              |F|\le (2u)^{O(1)},\qquad a+4=O(\log^7(2u)).
\]
\end{lemma}
\begin{proof}
Since the two ends of the shared edge are distinct, the preceding
observation gives a path of length at most $u$ between vertices of
$F$, internally off $F$, with the opposite parity to a return in $F$.
Closing this path in $F$ gives every
odd length in $(a+u,B]$. Closing a path between the ends of an edge
with that edge gives every even length there. Thus
$B<\sigma(\lceil\max\{x_0,a+u\}\rceil)$. For the second type, writing
$N=|F|$, we get $N/\log^{12}N=O(u^P+\log^{7P}N)$.
Absorb the pure logarithmic term in $N$, then use
$\log^{12} N\le\sqrt N$ for large $N$ to obtain $N=O(u^{2P})$.
This also bounds $a+4$. The first type
has fixed size.
\end{proof}

\begin{lemma}\label{replacementpacking}
Let $h>0$ be even. Along an oriented subpath of a simple cycle,
index the edges consecutively by integers. Let $I$ be a set of
these positions. At $i\in I$ suppose that we may replace the edge by
a path between its ends with interior off the cycle, increasing its
length by any even integer in $[c_i,K_* R_i]$. Here $R_i$ is an
integer, $c_i$ is even, and $2\le c_i\le R_i\le h/2$.
Suppose also that whenever $|i-j|>R_i+R_j$, all replacement
interiors at $i$ are disjoint from all those at $j$. If
$|I|\ge 5h/K_*$, the cycle can be lengthened by exactly $h$.
\end{lemma}
\begin{proof}
Choose a remaining position $i$ of largest radius $R_i$. Discard
it and every remaining position within $2R_i$ of it, and repeat.
A step accounts for at most $4R_i+1\le5R_i$ positions. The selected
radii therefore have sum at least $|I|/5\ge h/K_*$. For any two
selected positions the earlier radius is at least the later one,
so the required separation holds. In particular the chosen
replacements can be made simultaneously without repeating a vertex.

Take the shortest initial segment of the selection with total
radius at least $h/K_*$. On this segment we have
\[
 \sum c_i\le \sum R_i \le h/K_*+h/2<h,\qquad
 \sum K_*R_i\ge h .
\]
After division by two each set of allowed increments is an interval
of consecutive integers, since $K_*$ is even. Their sum contains
all integers between the sums of the endpoints, in particular $h/2$.
\end{proof}

\section{Localisation of short-cycle classes}\label{sec:oddlocal}

For an integer $r\ge3$, partition the edges of $H$ by the equivalence
relation generated by lying on a common cycle of length at most $r$.
We call the parts $r$-classes. The relation is always computed in
the fixed graph $H$, even when we colour a subgraph.

Throughout this section and the next, assume \eqref{exceptions}.
We call the members of $E_*$ \emph{marks}, listed as $e_i$ in
increasing order. This list may be empty, finite or infinite. Set
\[
                \beta=1/(100P),\qquad A_1=A/\beta=100PA .
\]
An \emph{odd witness} for an edge is an odd cycle containing it.
Let $H$ be a graph avoiding $S$. Suppose for each $xy\in E(H)$ and each
$Z\subseteq V(H)\setminus\{x,y\}$ of size at most $1000$ there is
an admissible support $F\subseteq H$ containing $xy$ with
$V(F)\cap Z=\varnothing$. For the same choice of $F$ require,
for every odd witness of length $u$ through $xy$ in $H$,
\begin{equation}\label{twocaps}
 a+5\le C_1\log^7(2u),\qquad
 a+5\le C_1\log^7(2e_i)
           \quad\text{if }u\le\exp(A_1e_i)+e_i .
\end{equation}
Here $C_1$ is fixed and the second inequality is required for
each mark satisfying its hypothesis. All large-size thresholds
may depend on $P,A,x_0,C_1$.

We use the fact that in a 2-connected nonbipartite graph every
two distinct vertices admit paths of both parities. Indeed, link
them disjointly to an odd cycle by Menger's theorem, allowing
trivial paths, stop at the first visits, and use either arc.
In particular every edge lies on an odd cycle, by using an even
path between its ends.

\paragraph{Replacing one edge.}
Here is a local observation we will also use in Section~\ref{sec:global}.
Let $J$ be an isometric path in $H-B$, where $B$ is empty
or is a disjoint path isometric in $H-J$. Let $xy$ be an
edge of $J$. Suppose at most $400$ vertices of $B$ can be
reached from $x$ or $y$ by paths of length at most ten with
interior outside $J\cup B$. Forbid these vertices and the
at most twenty vertices of $J$ other than $x,y$ within ten
steps along $J$ of $x$ or $y$. Take an admissible support
of $xy$ with \eqref{twocaps} avoiding them.

There are integers $10\le R\le a+5$ and $2\le c'\le R$, with
$c'$ even, such that replacing $xy$ permits every even
increase from $c'$ to $K_*R$. All replacement interiors miss
$J\cup B$ and have distance at most $R$ from $x$ in $H-B$.
For the first type of support the subdivided clique has diameter at
most four. If it contains
another vertex of $J\cup B$, take a shortest path within the support
from $\{x,y\}$ to such a vertex. Its interior misses $J\cup B$.
An end on $J$ is excluded by isometry in $H-B$, and an end on $B$
by the forbidden set. Thus only $x,y$ lie on $J\cup B$.
Use $R=10,c'=6$ and odd paths starting at length seven.

For a support $F$ of the second type put $F'=F-V(J\cup B)$.
We have
\[
 \min\{|N_F(x)\cap V(F')|,|N_F(y)\cap V(F')|\}\ge D-1 .
\]
Indeed an additional neighbour on $J$ would be within one path
step by isometry and hence was forbidden. Every neighbour in $B$
was also forbidden. In particular $F'$ is nonempty. It is bipartite
and $\Tsub_{d/2}$-free by inheritance. By Lemma~\ref{windows}
and \eqref{LMpaths} it has the path interval with lower end
$a'\le a$. Choose one remaining neighbour of each end.
They lie on opposite sides, so join them by each allowed odd
length. With the two end edges restored the increase is one more
than that odd length. Take $R=a'+5$ and $c'$ one plus the first
odd integer at least $a'$. The diameter bound $a'+1$ in the
remainder and the choice of $d$ give both assertions.

\begin{lemma}\label{stretch}
Let $s\in S$ be sufficiently large, $3\le r\le s/1000$, and
let $\mathcal A$ be an $r$-class in $H$.
\begin{enumerate}
\item If some odd cycle of length at most $s/4$ has an edge
in $\mathcal A$, the class lies in a ball of radius
$\lfloor s/3\rfloor$ in $H$, and every edge of it lies on an
odd cycle in $H$ of length at most $s$. If the given odd cycle
has length at most $s/1000$, the witnesses for all class edges
can be taken to have length at most $s/40$.
\item If $s=e_i$ and some edge of $\mathcal A$ lies on an odd
cycle of length at most $\exp(A_1s)$, the same radius conclusion
holds without the short odd cycle assumption.
\end{enumerate}
\end{lemma}
\begin{proof}
In the first case use the stated odd cycle as $C$. In the second
case we need only consider the situation where no odd cycle of length
at most $s/4$ touches the class in an edge. Use for $C$ just the
single edge $f$ with the given odd witness.

For an edge $e$ let $m(e)$ be the least total length of two
vertex-disjoint paths from its ends to distinct vertices of $C$,
with interiors off $C$. We stop each path at its first visit to $C$.
Trivial paths are allowed. Set $m(e)=\infty$ if there is no such pair.
The edges of $C$ have value zero. If $e,e'$ lie on a common cycle $Q$ of
length at most $r$ and $m(e)$ is finite, then
\begin{equation}\label{lip}
                         m(e')\le m(e)+r .
\end{equation}
Indeed, starting from $C$, truncate the two paths at their first
contacts with $Q$. In the path $Q-e'$ route the two distinct contacts
outwards to its ends, in their order. The paths are disjoint and may
be stopped on first reaching $C$ when read from $e'$.

By following a chain from $C$, if some value reaches $s/50$, we can find a class edge $e$
with
\[
                 s/50\le m(e)\le s/50+r.
\]
Use minimising arms $A=p_0\ldots p_\ell$, $B=q_0\ldots q_b$
where $p_0q_0=e$ and $p_\ell,q_b$ are the targets,
with $\ell\ge b$. Close them with $e$ and an arc of $C$ giving
the parity of $s$, or with $e$ and $f$ in the second case. The
latter cycle is even since its length is below $s/4$ and it
contains $f$. Write $h$ for the resulting length, so $h<s/3$.

In the first case, independently of the choice for $h$, take the
arc making the entire cycle odd. This gives a short odd witness
for every arm edge. In the second case the new cycle and the given
odd witness share $f$. Their union is 2-connected and nonbipartite,
so each arm edge is on an odd cycle of length at most
$\exp(A_1s)+s$. By \eqref{twocaps} we can therefore take
$L=C_2\lceil\log^7 s\rceil$ with $C_2$ large enough to bound
$a+5$ for all the supports chosen on the arms.

Apply the \hyperref[par:twoarms]{observation on two disjoint paths}
from Section~\ref{sec:geometry} with target set $V(C)$, prefix length
$\ell$ and link length bound $10$. This uses only the minimality
of the two arms in $H$. In particular, $A$ is isometric in $H-V(B)$
and
\[
 \dist_{H-V(B)}(p_i,V(C)\setminus V(B))=\ell-i.
\]
Here the distance to a set is the minimum of the distances to its
vertices. Since $b\le\ell$, we can use the whole of $A$ as the
prefix. Also $\ell\ge s/100$ is sufficiently large for the observation.

Fewer than $\ell/29$ vertices of $A$ are exceptional. For each
other vertex there are at most $16(10+1)$ possible contacts on
$B$ by paths of length at most ten internally off the two arms.
Discard edges of $A$ incident with an exceptional vertex, and
discard all positions outside $2L\le i\le\ell-2L$. We retain at
least $\ell-2\ell/29-4L\ge\ell/2$ positions, since $L=o(s)$.
For each retained edge $p_i p_{i+1}$ the two ends together have
at most $2\cdot16\cdot11\le400$ such contacts on $B$.

We may therefore apply the replacement observation with $J=A$
at each retained position $i$.
Write $R_i,c_i$ for the resulting radius and least increase.
As $R_i\le L$ and $\dist_{H-B}(p_i,V(C)\setminus V(B))\ge2L$,
no replacement interior meets $C$.

If two such replacement interiors intersect, their initial vertices
are at distance at most $R_i+R_j$ in $H-B$. Isometry of $A$ forces
$|i-j|\le R_i+R_j$. Thus Lemma~\ref{replacementpacking} applies
to the cycle of length $h$ with target increment $s-h$. Indeed
$s-h$ is even and greater than $2s/3$, each radius is at most
$L=o(s)$, and there are at least $\ell/2\ge s/200$ permitted positions.
This produces a forbidden cycle of length $s$.

It follows that $m(e)<s/50$ throughout the class. Every vertex of
a class edge can reach $C$ in fewer than $s/50$ steps, and along $C$
it can reach a fixed vertex of $C$ in at most $s/4$ more. This gives
the required ball. In the first case, for a class edge outside $C$
close its two arms and the edge with the appropriate arc of $C$.
The resulting odd cycle has length at most
\[
                m(e)+1+|C|<s/50+1+|C|.
\]
This is at most $s$ when $|C|\le s/4$, and at most $s/40$ when
$|C|\le s/1000$ and $s$ is sufficiently large. Edges on $C$
already have $C$ as their witness.
\end{proof}

\subsection{Colouring the terminal parts}

We give the ordinary colouring estimate needed when the odd girth
is large compared with the current scale. The ambient graph that
supplies the radius bound may have smaller odd girth.

For a graph $G$ put
\[
          F_G(R)=\max_{v\in V(G)}\chi(G[B_G^R(v)]) .
\]
We take integer parts of nonintegral radii. A rooted forest on
$V(Q)$ is an elimination forest for $Q$ if the ends of every edge
are comparable in its ancestor order. Its height counts vertices
on a longest root-to-leaf path. Its own edges need not be edges
of $Q$.

\begin{lemma}\label{depth}
Suppose $Q\subseteq G$ has an elimination forest of height at most
$m$, where $1\le m\le B^k$ for integers $B\ge2$, $k\ge1$. Put
\[
             u=\lceil3B\log(2m)\rceil,\qquad
             R'=(2B+1)u+B .
\]
Then $\chi(Q)\le (2k+1)2^k F_G(R')$.
\end{lemma}
\begin{proof}
We partition $V(Q)$ into at most $(2k+1)2^k$ classes such that every
connected component within a class lies in a ball of radius $R'$ in
$G$. Colour each component by restriction from its ball, reusing
colours in the same class.

First, every graph on at most $m$ vertices admits a partition into
$k$ classes whose monochromatic components have ambient radius at
most $u$ in that graph. In one phase work repeatedly in the current
remainder. Around any vertex some ball of radius $j<u$ has next
layer of size at most $1/B$ times the ball size, since
$(1+1/B)^u>m$. Keep the ball in the current class and set its next
layer aside for the next phase. Remove both before continuing the
phase. The kept balls have no edges between them. At most a fraction
$1/(B+1)$ of the vertices enter the next phase, and
$m/(B+1)^k<1$.

We now induct on $k$, allowing height one at $k=0$ as an
independent set with just one class. Number depths from zero.
Divide the depths into $B$ bands of width $B^{k-1}$, with
indices $b(v)\in\{0,\ldots,B-1\}$. Define
\[
        a(v)=\min_x\{b(x)+\dist_Q(x,v)\}.
\]
This is 1-Lipschitz on edges and $a\le b$. On vertices with
$a=b$, split by parity of $a$. Each component stays in one band,
so has height at most $B^{k-1}$ by taking nearest retained
ancestors as parents. Recurse with the smaller height bound
$\min\{m,B^{k-1}\}$ and reuse classes across components. Its
radius bound does not increase.

On vertices with $a<b$ split again by parity of $a$. In each
component $W$ we have $a=c$ constant. All its vertices are
strictly deeper than the last depth $j$ of band $c$. They have
a common ancestor at depth $j$, since adjacent vertices are
comparable. From each $v\in W$ follow a minimising path to $x$
in the definition of $a$ until the first vertex of depth at most
$j$. This takes at most $B$ steps since $b(x)\le c$. By
comparability all earlier vertices stay below the common ancestor
and the first such vertex lies on the chain from it to the root.
Map $v$ to this vertex. On the at most $m$ image vertices join
distinct pairs at $G$-distance at most $2B+1$. Adjacent vertices
in $W$ map to equal or adjacent vertices. Pull back the $k$ classes
from the preceding small-graph construction. Their components
have ambient radius at most $(2B+1)u+B$. Thus the class counts
satisfy $N_0=1$, $N_k\le2N_{k-1}+2k$, giving the stated bound.
\end{proof}

\begin{lemma}\label{forest}
If $s>2R$ is a missing cycle length, $s\ge4$, each ball of radius
$R$ can be partitioned into at most eight classes admitting elimination
forests of height at most $s$.
\end{lemma}
\begin{proof}
Take a breadth-first search (BFS) tree from the centre of the
ball. We first show that no level of depth at most $R$ contains a
cycle of length at least $s$ with a chord. We give the branching
argument of Pikhurko~\cite[Claim~3.1]{Pik} in a form covering both
parities.

Suppose $F$ consists of such a cycle and one chord. If $s$ is
even and $F$ is bipartite, let $A$ be one of its colour classes.
In every other case put $A=V(F)$. In either case $|A|\ge2$.
Let $u$ be the lowest common ancestor of $A$ in the BFS tree,
say $j$ levels above $A$, with $1\le j\le R$. Let $A'$ consist
of the vertices of $A$ in one occupied child branch of $u$.
By the choice of $u$, we have $\varnothing\ne A'\subsetneq A$.

Since $1\le s-2j<|F|$, Verstra\"ete's chord lemma~\cite[Lemma~2]{V}
gives a path in $F$ of length $s-2j$ from $A'$ to
$V(F)\setminus A'$, unless this partition is a bipartition.
For even $s$ the exception is impossible. Indeed, if $F$ is
bipartite we have split one colour class of the connected graph
$F$. For odd $s$, in the exceptional case any $s-2j$ consecutive
edges of the cycle give a crossing path.

The other end of the path lies in $A\setminus A'$. This is
immediate if $A=V(F)$, and otherwise follows from the even
length of the path in the bipartite graph $F$. Thus its ends
lie in distinct child branches of $u$. The tree path between
them has length exactly $2j$ and all its internal vertices lie
in earlier levels. The two paths form a forbidden cycle of length $s$.

Split the levels by parity. Every remaining edge lies within a
level. In each level take a depth-first search (DFS) forest, with
depths starting at zero. Edges join comparable vertices. At each
vertex there is at most one edge to an ancestor at distance at
least $s-1$ in the tree. Indeed, with two such edges the longer
one would close a cycle of length at least $s$ with the shorter one
as a chord. These edges form a forest, as a deepest vertex on a cycle
of them would have two such ancestors. Split by a proper two-colouring
of this forest.

Finally split by the parity of $\lfloor j/s\rfloor$ at DFS depth $j$.
Surviving edges have span less than $s-1$ and therefore stay in one
band of $s$ depths. In each band take nearest retained ancestors as
parents. This gives the required forests after three binary splits.
\end{proof}

Here is the consequence of Lemmas~\ref{depth} and~\ref{forest}
used to terminate the recursion. For any fixed $0<\gamma<1$,
suppose $H$ has no cycle of length $m\ge4$ and $Q\subseteq H$
has all nonisolated vertices in an $H$-ball of radius
$\lfloor m/3\rfloor$. If $\go(Q)\ge m^\gamma$, then
$\chi(Q)=O_\gamma(1)$. Discard the isolates, partition the ball by
Lemma~\ref{forest}, and restrict the resulting forests to $Q$.
For all sufficiently large $m$, apply Lemma~\ref{depth} to each class with ambient graph $G=Q$,
$B=\lfloor m^{\gamma/4}\rfloor$ and $k=\lceil6/\gamma\rceil$.
Then $B\ge2$, $B^k\ge m$ and
$R'=O_\gamma(m^{\gamma/2}\log m)$. Every such ball in $Q$ is
bipartite since an edge within a breadth-first level would give
an odd cycle of length at most $2R'+1<m^\gamma$.
For bounded $m$, colouring by depth uses at most $8m$ colours.

\section{One choice across all scales}\label{sec:global}

\begin{theorem}\label{global}
Let $H$ satisfy the hypotheses of Section~\ref{sec:oddlocal}, including
\eqref{twocaps}. Then $E(H)$ is the disjoint
union of a graph of bounded degeneracy and a graph of bounded
chromatic number. Both bounds depend only on $P,A,x_0,C_1$.
\end{theorem}

We first construct the full tree of edge partitions. For a fixed
vertex set we then place a random partition of that set at each
node. We measure how much the child partitions overlap by counting
the incidences that have to be deleted to obtain a forest. If the
expected loss is too large, we obtain many short paths, called
blocks, from the incidence graph. We will use the lengths of
longest admissible chains of blocks to find a long simple path.
The key observation is that a block approaching a prescribed
earlier vertex must follow a fixed initial segment, an event of
small probability. We close a portion of the path into an even
cycle. For an odd target, a short odd witness lets us change the
parity while keeping a long portion available for lengthening.
We then count the degrees in the squares of the leaf graphs up to
a fixed threshold. The resulting bound lets each vertex choose
one leaf while controlling the edges lost at all scales together.
Throughout this section distances without a subscript are taken
in $H$.

\subsection{A single scale for the recursion}

Form the spanning subgraph $H_{\rm o}$ consisting of the edges of
$H$ lying on an odd cycle of $H$. The remaining graph
$H-E(H_{\rm o})$ is bipartite, since every edge of any odd cycle
would belong to $H_{\rm o}$. We work separately in each connected
component of $H_{\rm o}$ containing an edge. These components are
vertex-disjoint. All distances, witnesses and short-cycle classes
continue to be computed in the original graph $H$.

On each such component we build a rooted tree of edge partitions.
A node consists of a graph $Q$ on the vertex set of the component
and a scale $s\in S$. For both parities we maintain the same
two properties in $H$.
\begin{enumerate}
\item The nonisolated vertices of $Q$ lie in one ball of radius
$\lfloor s/3\rfloor$.
\item Every edge of $Q$ lies on an odd cycle of length at most $s/40$.
\end{enumerate}
The first property controls the length of the tree paths used to
close a cycle. The second leaves room for changing its parity.

At the root take the entire component, of order $n$, and put
$s=\sigma(1000n)$. Any odd witness for a component edge lies
entirely in the component, because every edge of that witness
belongs to $H_{\rm o}$. Thus its length is at most $n$.
The component has radius at most $n-1$ in $H$, so both properties
hold. We stop at a node whenever we obtain a bounded colouring.
In particular, if $s$ is below a sufficiently large fixed cutoff
$s_0$, apply Lemma~\ref{forest} to the containing ball and colour
by depth within each of its eight classes. This uses at most
$8s_0$ colours. All scales used below are at least four.

Recall that $\beta=1/(100P)$ and $A_1=A/\beta$. At an internal node put
\[
 \mathcal M(s)=E_*\cap[(\log s)/A_1,s^{1/16}],\qquad
 r=\begin{cases}
 \lfloor w/1000\rfloor,&\mathcal M(s)\ne\varnothing,\ w\in\mathcal M(s),\\
 \lceil\log^{30}s\rceil,&\mathcal M(s)=\varnothing .
 \end{cases}
\]
Any eligible $w$ will do. The children are the nonempty restrictions
of the global $r$-classes to the edges of $Q$. Restore isolates to
make all children spanning. The ball bounds always concern only
nonisolated vertices. At this stage we keep every edge. A child that is immediately
declared terminal may retain its parent scale, for which both bounds
are inherited. Only children to be processed further need a new scale.
Let $g$ be the odd girth of the child being tested, with $g=\infty$
allowed.

\paragraph{If a mark $w$ is available.}
Since $s\le\exp(A_1w)$, a parent edge in the child has an odd
witness of length at most $\exp(A_1w)$. Apply
Lemma~\ref{stretch}(2) at $w$ to its global $r$-class. This
puts the child in a ball of radius $\lfloor w/3\rfloor$.
If $g\ge w^\beta$, stop by the terminal colouring bound at the
end of Section~\ref{sec:oddlocal}. Otherwise a shortest odd
cycle of the child has length $g<w^\beta\le w/1000$ for large
$w$. Since $r\le w/1000$, Lemma~\ref{stretch}(1) at $w$ gives
odd witnesses of length at most $w/40$ for all edges of the
child. We can therefore continue with $s'=w$.

\paragraph{If there is no such mark.}
Stop if $g\ge s^\beta$, using the parent ball of radius at most
$\lfloor s/3\rfloor$ and the terminal colouring bound.
Otherwise put $x=1000(g+r)$ and $m=\sigma(x)$. Since
$\beta<1/16$ and $r=\lceil\log^{30}s\rceil$, we have
$x_0\le x<s^{1/16}$ for sufficiently large $s$.
Here $m>x$, so both $g$ and $r$ are less than $m/1000$.
A shortest odd cycle of the child lies in its global $r$-class.
Lemma~\ref{stretch}(1) at $m$ thus gives a ball of radius
$\lfloor m/3\rfloor$ and odd witnesses of length at most $m/40$.
These are the two required properties at $s'=m$, irrespective
of the parity of $m$. Stop if $g\ge m^\beta$, using the terminal
colouring bound at this scale.
Otherwise $x=1000(g+r)\le2000\max\{m^\beta,r\}$. The term
$(2000m^\beta)^P=2000^P m^{1/100}$ is strictly less than $m$
for large $s$, since $m>x\ge1000r$. Hence this term cannot
account for the upper bound on $m=\sigma(x)$ in \eqref{exceptions}.
We obtain
\[
 m\le\max\{(2000r)^P,\exp(Ae_*(x))\}\le s^\beta.
\]
Indeed $(2000r)^P$ is a fixed power of $\log s$ up to a constant
factor, and $e_*(x)<(\log s)/A_1$ since no mark was available
and $x<s^{1/16}$. Thus $\exp(Ae_*(x))\le s^\beta$.
In particular $s'=m<s$. In the marked case we had
$s'=w\le s^{1/16}<s$. The scales strictly decrease whenever
we continue, so the recursion terminates.

\paragraph{Decrease of the thresholds.}
Whenever the child is split again, its threshold satisfies
\begin{equation}\label{grand}
                            r'\le r^{1/8}.
\end{equation}
For the marked parent we have
$r'\le w^{1/16}\le r^{1/8}$ since $r=\lfloor w/1000\rfloor$
and $w$ is sufficiently large. For an unmarked parent we have
$s'=m\le s^\beta$. Any mark available to the child is at most
$m^{1/16}\le s^{1/16}$, so it is below $(\log s)/A_1$ by the
absence of an available mark at the parent. In this case
$r'\le\log s\le r^{1/8}$.

Finally, if neither node has an available mark, then
\[
                m\le\max\{(2000r)^P,(\log s)^{16}\}.
\]
Otherwise the preceding bound for $m$ forces
$m\le\exp(Ae_*(x))$. Thus $e_*(x)$ is a positive mark with
\[
        (\log m)/A_1\le(\log m)/A\le e_*(x)
                <\log s<m^{1/16},
\]
which would be available to the child. The displayed upper bound
on $m$ gives $\log m=O_P(\log r)$, so
$r'=\lceil\log^{30}m\rceil\le r^{1/8}$ for large $r$.

At every split we also have, with $C_{\rm lev}=2000A_1$,
\begin{equation}\label{settings}
       \log s\le C_{\rm lev} r,\qquad r\le s^{1/16},\qquad
       a+5\le r^{1/3}.
\end{equation}
For the first two bounds use the definition of $r$, noting that
$w\le2000r$ when a mark is used. The last bound holds for the
chosen supports on edges of $Q$ and also on edges lying with a
$Q$-edge on a cycle of length at most $r$. In fact each such edge
has an odd witness of length at most
\[
                              s/40+r .
\]
For an edge outside $Q$ take the union of the short cycle and an
odd witness for the shared $Q$-edge. The union is $2$-connected
and nonbipartite, so each edge lies on an odd cycle in this union.
If a mark was chosen, $s/40+r\le\exp(A_1w)+w$, so the second
bound of \eqref{twocaps} gives $a+5\le C_1\log^7(2w)\le r^{1/3}$
for large $w$. Otherwise the first bound gives
$a+5\le C_1\log^7(2s)\le r^{1/3}$ since $r\ge\log^{30}s$.

\subsection{Random partitions and incidences}

Fix
\[
 q=\exp(-10^5(1+C_{\rm lev})),\qquad \xi=\alpha=1/100,
 \qquad M_0=\lceil q^{-4}\rceil .
\]
Put $p=1/M_0$ and $T_*=\lceil 2/(\alpha p)\rceil$.
Choose a minimum threshold $r_{\min}$ so large that
$2T_*\sum_{j\ge0} r_{\min}^{-\xi 8^j}\le1/10$ and the estimates
below hold. Take $s_0$ large enough that every split
has $r\ge r_{\min}$ by \eqref{settings}.
For a fixed nonempty vertex set $X$ in the root,
a random partition at $Q$ will have the following properties.
\begin{enumerate}
\item Two vertices in one part can be joined in $Q$, possibly
outside $X$, by a path of length at most $D_Q$.
\item For any prescribed pairs $(x_i,y_i)$ of distinct vertices,
\begin{equation}\label{certificate}
 \Pr\bigl(x_i,y_i\text{ in one part for each }i,\
          \text{these parts all distinct}\bigr)
            \le q^{\sum_i\dist_H(x_i,y_i)} .
\end{equation}
\end{enumerate}
Here $q^\infty=0$ for pairs in different components of $H$.
The rank of a partition is $|X|$ minus its number of parts.
At leaves take $D_Q=4$. At an internal node set
\[
 d_Q=\max_{B\ {\rm child}}D_B,\qquad
 D_Q=2(\lceil r^\xi\rceil+1)d_Q .
\]
By \eqref{grand}, $D_Q\le r^{1/10}$ for every internal node.
In fact each multiplier is at most $r^{2\xi}$, and on a branch
the sum of the logarithms of the thresholds starting at $r$
is at most $(1-1/8)^{-1}\log r$. This absorbs also the leaf
factor four. Likewise, uniformly over branches,
\begin{equation}\label{sumsmall}
            \sum_{Q\ {\rm internal\ on\ branch}} r_Q^{-\xi}
               \le \sum_{j\ge0} r_{\min}^{-\xi 8^j}=o(1)
\end{equation}
as the minimum allowed threshold $r_{\min}$ increases.

Take independent child partitions. Make a bipartite incidence
graph $I$ with one side $X$ and one node for each nonsingleton
part of each child partition, joined to its members. Label such a
node by its child, identified with the unique global $r$-class
whose nonempty restriction to $Q$ defines that child. At a vertex
of $X$ the incident labels are distinct, since the parts of any
one child partition are disjoint. Put
\[
           Z=e(I)-|I|+\#\{\text{components of }I\}.
\]
Thus $Z$ is the number of incidences to be removed to obtain a
spanning forest. If $L$ is the sum of the child ranks, then
$Z=L-|X|+\#\{\text{components of }I\}$.

\paragraph{Realising steps in the original graph.}
Fix an internal node $Q$ and independent child partitions of $X$
satisfying the path and probability bounds above. We will first
prove an observation valid for every such choice, regardless of
the surplus. Root a breadth-first search tree at the centre of
the containing ball for $Q$ in $H$. Its
levels are distances in the component of the centre. Any vertex
of $X$ incident with $I$ lies in this component, by the child path
condition. Isolated vertices elsewhere can be ignored.
Before sampling the partitions, fix one shortest path in $H$ for
every unordered pair of distinct vertices in this component.
Call a passage $x,U,y$ through a part node a step if $x\ne y$.
Give the step length $\dist_H(x,y)\le d_Q$ and realise it by the
fixed path from $x$ to $y$, oriented in that direction. Thus the
realisation depends only on the ordered pair, even across outcomes.
The realisation lies in the same global $r$-class as the step,
even on edges outside $Q$. Indeed there is a path of length
at most $d_Q$ in the child with the same ends. Split the shortest
path at all its visits to this child path. A segment containing a
new edge together with the intervening portion of the child path
forms a simple cycle of length at most $2d_Q\le r$ containing a
child edge. In particular \eqref{settings} applies to every edge used.

\paragraph{Switches on short paths.}\phantomsection\label{par:labelswitch}
Label the edges of $H$ by their global $r$-classes. A \emph{switch}
on a path is an internal vertex at which the two successive edge
labels differ. Every cycle of length at most $r$ has only one
label by the definition of the classes.

Consider any subgraph $Y$ of $H$ with at most $r$ edges. At any
vertex $y$ of $Y$, all edges from $y$ into the same component of
$Y-y$ have the same label. Otherwise a path in that component
between two neighbours with different labels at $y$ would close
a cycle with two labels.

It follows that all simple paths in $Y$ between the same ordered
pair of distinct vertices have the same switches, in the same
order, with the same labels between them. To see this, consider
a switch $y$ on one path. The portions before and after $y$ lie
in different components of $Y-y$, by the preceding paragraph.
Every competing path passes through $y$ and uses the same labels
to enter and leave it. Each earlier switch lies in the component
of the initial vertex and hence precedes $y$ on every competing
path. Interchanging the paths rules out additional switches.
At an endpoint the component containing the other endpoint fixes
the incident label by the same argument. This also covers paths
with no switch.

Put $R=\lfloor r/100\rfloor$. Consider a sequence of realised
steps with different labels at successive steps. Any contiguous
segment of positive length at most $r$ is simple. Indeed, a
shortest nonempty return to a vertex cannot be an immediate
reversal, since each step is simple and successive steps have
different labels. A longer shortest return would be a simple
cycle. It would have to cross a join, since no single step can
contain a return, and so would contain two labels.

Every segment of length at most $8R$ is in fact geodesic in $H$.
Truncate the first and last steps as necessary, dropping empty
portions. Each remaining portion is geodesic. A shorter path
together with the segment would use at most $16R\le r$ edges.
In this union it would have to visit the same switches in order,
so its length would be at least the sum of the lengths of the
portions. This proves the assertion, also for every subsegment.

\paragraph{A probability bound for short paths.}\phantomsection\label{par:shortprob}
Fix ordered pairs $(x_i,y_i)$ of distinct vertices of $X$.
Consider the event that the incidence graph contains, for each
pair, a sequence of steps joining its ends with a change of label
at every join and total length at most $8R$. Require that no part
node occur twice in the entire collection of sequences. We claim
that the probability of this event is at most
\[
                    q^{\sum_i\dist_H(x_i,y_i)} .
\]
For each ordered pair separately, compare any two possible
realisations, even from different outcomes. Their union has at
most $16R$ edges. By the \hyperref[par:labelswitch]{switch argument}
the switches and labels agree. As every join is a switch and
each individual step has one label, this fixes the ordered step
endpoints and their child labels before sampling. The random
part containing two such endpoints need not be fixed. We never
need to bound the size of the union over different pairs.

For each child, the pairs belonging to its steps must be joined
in distinct parts of its partition. Apply \eqref{certificate}
to those fixed pairs and multiply over the independent children.
The sum of the step lengths for a pair is at least the ambient
distance between its ends. This proves the claim. The argument
bounds an event in the original incidence graph, so it also
applies when the sequences are found after pruning or cutting.

\begin{lemma}\label{randsurplus}
Let $Q$ be an internal node with threshold $r$ and let $X$ be a
nonempty subset of the vertex set of its root. Suppose the child
partitions of $X$ are independent, have the stated path bounds
$D_B$ in their respective children $B$, and satisfy
\eqref{certificate}. Then the surplus $Z$ of their incidence
graph $I$ satisfies $\mathbb E Z\le r^{-\xi}|X|$.
\end{lemma}
\begin{proof}
Suppose $\mathbb E Z>r^{-\xi}|X|$. We use the BFS levels and
the fixed realisations above. We will find a path in a narrow
range of levels, with no short routes between distant portions
of the path. We will then close part of it into a cycle and
adjust its parity and length to obtain $C_s$.
\paragraph{Tours in a band.}
Put $t=\lceil r^{1/2}\rceil$. Delete all part nodes meeting one
residue of the BFS levels modulo $t$, together with those straddling
such a level, meaning that their minimum and maximum levels enclose
it. Their level ranges have width at most $d_Q$. A part of size
$k\ge2$ contributes $k$ incidences and rank $k-1$, so
$e(I)\le 2L\le 2(|X|+Z)$. Conditional on any outcome, at most
$d_Q+1$ residues delete a given part. Averaging first over the
residue and then over the outcomes loses in expectation at most
$2(d_Q+1)(|X|+\mathbb E Z)/t$ incidences. Deleting an incidence
decreases the surplus by at most one, and deleting a part node
after its incidences are gone has no effect on the surplus. Since
$|X|<r^\xi\mathbb E Z$ and $d_Q\le r^{1/10}$, the expected loss
divided by $\mathbb E Z$ is at most
\[
                2(d_Q+1)(1+r^\xi)/t=o(1).
\]
Hence we can fix one residue for which the expected surplus
remaining is at least $r^{-\xi}|X|/2$.
The residue is chosen by averaging over residues before exposing
any partitions. We do not condition on the realised surplus.
Prune vertices of degree zero or one repeatedly, which preserves
the surplus because each deleted edge is then a bridge. In the
remaining graph every nonempty component has minimum degree at
least two. The levels of its vertices on the $X$-side lie strictly
between the same two consecutive integers of the deleted residue.
Indeed this holds within each surviving part, and two parts
sharing a vertex use the same interval. Its width is at most $t$.

At each remaining node choose a permutation of its neighbours
without fixed points, for instance a cyclic permutation. Send a
directed incidence entering from one neighbour out to its image.
This is a permutation of the directed incidences, which therefore
split into tours without immediate reversal. Read each tour
from a vertex of $X$ as a cyclic sequence of steps. The length
of a tour or a block is the sum of its step lengths in $H$.
Consecutive step labels differ,
including at the join, since two distinct parts incident at the
same vertex come from different children. A tour of length at most
$r/4$ would be a nonempty closed sequence of realised steps,
contradicting simplicity in the \hyperref[par:labelswitch]{switch
argument}. Thus every tour has length greater than $r/4$. Cut each tour
into blocks of whole steps of lengths in $[R,3R]$, greedily
stopping when the length reaches $R$ and appending a final short
remainder to the preceding block. Each completed block before
this last operation has length at most $R+d_Q$, and $d_Q=o(R)$.
Since a tour has length greater than $r/4$, a completed block
always exists. Use fixed rules for all these choices.

\paragraph{Weights of directed blocks.}
A block is specified by the ordered endpoints and label of each of its
steps. Its realisation in $H$ is fixed by these data. Give a block $B$
weight $\omega(B)$ equal to its expected number of appearances in
the cut tours. There are finitely many tuples of child partitions.
We take as outcomes the tuples of positive probability, so each
block in any of their tours has positive weight. We use only these
blocks, counting a block with the same step data just once in the
index set, regardless of how many outcomes contain it. Write
$m=\sum_B\omega(B)$. In each outcome the number of steps equals
the number of surviving undirected incidences. Indeed each incidence
directed from a vertex of $X$ to a part begins exactly one step.
This number is at least the surviving surplus and each block has at
most $3R$ steps. Taking expectations gives
\[
                       m\ge\frac{r^{-\xi}|X|}{6R}.
\]

Let $N=s^3$. We will join $N$ blocks, possibly from different
outcomes. The lower bound on $m$ gives
\begin{equation}\label{room}
            2N(1+3RN)q^{R/8}|X|<m .
\end{equation}
Indeed $N\le\exp(3C_{\rm lev}r)$ by \eqref{settings}, while
$R\ge r/101$ for large $r$ gives
$q^{R/8}\le\exp(-10^5(1+C_{\rm lev})r/808)$.
Thus after division by $|X|$ the left side is smaller than any
fixed inverse power of $r$ for all sufficiently large $r$.

\paragraph{Avoiding old vertices.}
No part node can occur twice in a block. Otherwise the two
corresponding steps would be nonconsecutive, since their labels
agree. Their starting vertices are distinct by simplicity, and
the segment between them contains a switch at the end of the
first step. Membership in the same part gives a path between
these starting vertices in its child of length at most $d_Q$.
All edges of this path have one label. The union with the
segment uses at most $3R+d_Q\le r$ edges, contradicting the
agreement of the switches.

It follows that the weight of blocks beginning with a prescribed
nonempty prefix of whole steps of total length $l$ is at most
$q^l$. In fact, the extreme vertices of the prefix have distance
$l$ by isometry. The \hyperref[par:shortprob]{short path bound}
for this one pair bounds the probability that the prefix occurs.
In any outcome its starting vertex and first child label specify
the first directed incidence, since a vertex belongs to a unique
part of that child. Such an incidence begins at most one block.
Hence the probability bound also bounds the expected count.

Fix $v\in X$ and a vertex $z$ of $H$ with $\dist_H(v,z)>R/2$.
We claim that the blocks starting at $v$ and containing some vertex
$w$ with
\begin{equation}\label{eq:approach}
                 \dist_H(w,z)\le \tfrac12\dist_H(v,w)
\end{equation}
have total weight at most $q^{R/8}$. Here a block includes all the
vertices of the geodesics realising its steps.

If no block satisfies \eqref{eq:approach} there is nothing to prove.
Otherwise $v,z$ are in the same component of $H$. Fix a shortest
$v,z$-path $P$ in $H$ before choosing a block or a witness $w$.
Now consider any such block and witness $w$, and set
$\ell=\dist_H(v,w)$. The block is geodesic and
$R/2<\dist_H(v,z)\le3\ell/2$, so $R/3<\ell\le3R$.
Let $Y$ be the union of $P$, the segment of the block from $v$
to $w$, and a shortest $w,z$-path. By \eqref{eq:approach},
\[
 e(Y)\le\dist_H(v,z)+\ell+\dist_H(w,z)\le3\ell\le9R\le r .
\]

Let $y$ be the first whole-step endpoint at accumulated length
at least $R/8$ on the block. Since each step has length at most
$d_Q=o(R)$, we have
\[
       R/8\le\dist_H(v,y)\le R/8+d_Q<R/6<\ell/2.
\]
Thus $y$ is a switch strictly before $w$, so $v$ and $w$ belong
to different components of $Y-y$. The shortest $w,z$-path avoids
$y$ because
\[
       \dist_H(w,y)=\ell-\dist_H(v,y)>\ell/2\ge\dist_H(w,z).
\]
Consequently $z$ lies in the component of $w$. The path $P$
must pass through $y$, with the same two incident labels as the
block there. In particular it switches at $y$.

Apply the switch argument to the two prefixes from $v$ to $y$.
Their switches and intervening labels agree. Both prefixes are
geodesic, so their corresponding switches occur at the same
distances from $v$. Hence $y$ is the first switch of the fixed
path $P$ at distance at least $R/8$ from $v$. This determines
the ordered step endpoints and labels through $y$ independently
of the block and $w$. The fixed realisation for each step now
determines the entire prefix. The prefix bound gives the claimed
weight $q^{R/8}$.

\paragraph{Joining the blocks.}
Call two blocks compatible if the first ends where the second starts
and the labels change there. A chain is a sequence of blocks in
which successive blocks are compatible. A chain is good if for
every block starting at $v$ and every vertex $w$ of this block,
\[
                  \dist_H(w,z)>\tfrac12\dist_H(v,w)
\]
for every vertex $z$ on an earlier block other than the immediate
predecessor. In particular every chain of one or two blocks is
good. The blocks in a chain may come from different outcomes.

Suppose a good chain of $j$ blocks ends at $v$. For any vertex $z$
on one of its first $j-1$ blocks we have $\dist_H(v,z)>R/2$.
For $j=1$ there is no such $z$. For $j\ge2$ the last two blocks
have combined length at most $6R$, so their concatenation is
geodesic by the \hyperref[par:labelswitch]{switch argument}.
The last block has length at least $R$. This gives the assertion
for $z$ on the penultimate block. For $z$ on any earlier block, use
goodness at the final vertex of the last block. Thus the preceding
claim applies to every vertex that must be avoided when appending a
new block at $v$.

\paragraph{Longest chains and cyclic tours.}
We claim that there is a good chain of $N$ blocks. Otherwise
every good chain has fewer than $N$ blocks, since any initial
segment of a good chain is good. For each block $B$ let $h(B)$
be the largest number of blocks in a good chain ending with $B$.
Then $1\le h(B)<N$. This number depends on the set of all possible
blocks, so it is fixed across outcomes.

For each $v\in X$ choose a longest good chain ending at $v$,
if one exists. If possible, choose a second one, longest among
those ending at $v$ whose final label differs from that of the
first chain. These two choices suffice for every possible next
block. Indeed, if a block $B$ starting at $v$ is compatible with
some predecessor, it is compatible with a chosen chain of
maximum length among all chains that can precede it as far as
the labels are concerned. Use the first chain unless its final
label is the first label of $B$, in which case use the second.

Call $B$ exceptional if there exists a chosen chain at its
start with which it is compatible but which it fails to extend
to a good chain. For a fixed chosen chain the only possible failure is an approach
as in \eqref{eq:approach} to a vertex on a block preceding the
last. There are at most $1+3RN$ such vertices, each at distance
greater than $R/2$ from $v$. The approach estimate and the at
most two choices per vertex give
\[
              \sum_{B\ {\rm exceptional}}\omega(B)
              \le 2(1+3RN)q^{R/8}|X|.
\]

Now fix an outcome and two consecutive block occurrences $A,B$
on a cyclic tour. Their labels are compatible. If $B$ is not
exceptional, the chosen compatible chain has at least $h(A)$
blocks, since a longest chain ending with $A$ is one candidate.
Appending $B$ therefore gives $h(B)\ge h(A)+1$.
If $B$ is exceptional we still know $h(B)\ge1$ and $h(A)<N$.
Consequently in either case
\[
       h(B)-h(A)\ge 1-N\mathbf1_{\{B\ {\rm exceptional}\}} .
\]
Sum over the consecutive pairs on the tour, including the pair
from the last occurrence back to the first. The heights cancel
because every occurrence appears once in each role. Thus a tour
with $\ell$ occurrences has at least $\ell/N$ exceptional ones.
This counts occurrences with their multiplicities and applies
also to tours with fewer than $N$ blocks.

Summing over the tours and taking expectations gives
\[
          m/N\le\sum_{B\ {\rm exceptional}}\omega(B)
               \le 2(1+3RN)q^{R/8}|X|,
\]
contrary to \eqref{room}. This proves the claim.

\paragraph{Separation along the path.}
Fix a good chain of $N$ blocks. If
$v,w,z$ are as in the definition of goodness and
$\ell=\dist_H(v,w)$, then
\[
        \dist_H(w,z)>\max\{\ell/2,R/2-\ell\}\ge R/6
\]
by goodness and the bound on $\dist_H(v,z)$ at the preceding
chain end. Nonconsecutive blocks are therefore separated by more
than $R/6$. Consecutive blocks together have length at most $6R$
and form a geodesic. Their full concatenation is a simple path
$P$ of length
at least $s^3R$. Since the deleted residue was fixed, blocks
sharing an endpoint stay in the same band of levels at their
step endpoints. Each geodesic deviates by at most $d_Q$ levels.
Thus $P$ lies in a band of width $t+2d_Q=o(R)$, and
\begin{equation}\label{far}
  \dist_H(x,y)>R/20\quad
       \text{if }x,y\in P\text{ are more than }6R\text{ edges apart on }P.
\end{equation}

Each segment of $P$ of length at most $8R$ is geodesic by the
\hyperref[par:labelswitch]{switch argument}, even across block
boundaries. Together with \eqref{far} this gives
\begin{equation}\label{eq:nearpath}
 x,y\in V(P),\quad \dist_H(x,y)\le R/20
       \quad\Longrightarrow\quad \dist_P(x,y)=\dist_H(x,y).
\end{equation}
Indeed, the subpath has length at most $6R$ by \eqref{far}.

\paragraph{An even cycle for both parities.}
Orient $P$ in the order of the blocks and number its vertices by
position, starting at zero. Write $M=d_Q$. All step endpoints
that occur on the tours belong to nonsingleton child parts, so
they are nonisolated in $Q$. Their BFS levels are at most
$\lfloor s/3\rfloor$. Thus every vertex of $P$ has level at most
$s/3+M$, and all its levels are in a band of width at most
$t+2M=o(R)$.

Take three vertices of $P$ spaced $\lfloor s/14\rfloor$ positions
apart. Follow the BFS tree path from the root to each, stopping
at the first contact with the whole of $P$. Each contact has
tree distance at most $t+2M$ from its designated vertex, by the
band bound. Hence by \eqref{eq:nearpath} each contact lies within $t+2M$
positions of its designated vertex on $P$. The three contacts
are distinct for large $s$.
None is an ancestor of another, since a path to a descendant
would have stopped at the ancestor.

Among the three contacts choose two for which the sum of position and level has
the same parity. Let $J_0$ be the segment of $P$ between them
and let $T_0$ be the tree path joining them. The interior of
$T_0$ misses $P$ by first contact. Its length has the parity of
the sum of the two levels, so $C_0=J_0\cup T_0$ is a simple even
cycle. The spacing of the three designated vertices and
$t+2M=o(s)$ give
\[
 s/20\le\len(J_0)\le s/5,\qquad
 |C_0|\le s/5+2s/3+2M .
\]

Discard the first and last $10R$ edge positions of $J_0$.
At least $s/21$ positions remain since $R=o(s)$. Their initial
vertices have distance greater than $r^{1/3}$ from $T_0$. To
see this, suppose a remaining initial vertex $x$ is within
$r^{1/3}$ of a vertex $u$ of $T_0$. Let $c$ be an end of $T_0$ whose
tree path to the root contains $u$. The level of $u$ is at least
the level of $x$ minus $r^{1/3}$, since levels change by at most
one per edge. Hence the tree distance from $u$ to $c$ is at most
$t+2M+r^{1/3}$. This gives
$\dist_H(x,c)\le t+2M+2r^{1/3}<R/20$, contrary to
\eqref{eq:nearpath} and the trimming at $c$.

\paragraph{Changing parity if needed.}
If $s$ is even we keep $C_0$ and the remaining positions of $J_0$.
Suppose $s$ is odd. Choose an edge of $J_0$. By the realisation
of the steps and the observation following \eqref{settings},
it has an odd witness of length at most $s/40+r$. This witness
meets $C_0$ at least at the two ends of the edge. Apply the
\hyperref[par:oddpiece]{odd cycle observation} of
Section~\ref{sec:oddtools} with the even cycle $C_0$ as the
bipartite graph. We obtain a path $P_*$ of length $L_*\le s/40+r$
between two distinct vertices of $C_0$, internally disjoint from
$C_0$, whose length has parity opposite to that of both arcs of
$C_0$ between its ends. Thus either arc together with $P_*$ gives a
simple odd cycle. We choose the arc after accounting for possible
contacts with $P_*$.

Discard any remaining position whose initial vertex lies within
$r^{1/3}$ of $P_*$ in $H$. We show that this costs at most $L_*+o(s)$
positions. Split $P_*$ into consecutive pieces of length at most
$\lfloor R/100\rfloor$, all but possibly the last of this length.
For a piece of length $b$, two initial vertices within $r^{1/3}$
of the piece have distance at most $b+2r^{1/3}<R/20$ in $H$.
By \eqref{eq:nearpath} their positions on $P$ differ by at most
$b+2r^{1/3}$. Thus this piece rules out at most $b+2r^{1/3}+1$
positions. The number of pieces is $O(1+L_*/R)$, so their total
cost is at most
\[
            L_*+O\big((1+L_*/R)(r^{1/3}+1)\big)=L_*+o(s),
\]
since $R=\lfloor r/100\rfloor$, $r\to\infty$, $r\le s^{1/16}$
and $L_*=O(s)$. At least
\[
                 s/21-s/40-r-o(s)\ge s/50
\]
positions remain. Cutting $J_0$ at the ends of $P_*$ that lie on
it gives at most three subpaths. One contains at least $s/150$
remaining positions. Its edges all belong to a single arc of
$C_0$ between the ends of $P_*$. Use this arc and $P_*$, retaining
only the positions on that subpath.

\paragraph{Lengthening the cycle.}
In both cases we now have a simple cycle of length $h$ with
$h\equiv s\pmod 2$ and
\[
       h\le s/5+2s/3+2M+s/40+r<9s/10
\]
for large $s$, since $1/5+2/3+1/40=107/120<9/10$ and $M+r=o(s)$.
At least $s/150$ retained positions lie on one oriented subpath of this
cycle in $P$. Their initial vertices have distance greater than
$r^{1/3}$ from the tree return and, in the odd case, from $P_*$.

For each such position $i$, apply the replacement observation of
Section~\ref{sec:oddlocal} with $B$ empty and $J$ the portion of
$P$ within $R$ positions of $i$. This path is isometric and
contains the edge at $i$. By \eqref{settings} the resulting radii
satisfy $R_i\le r^{1/3}$ and we obtain all even increases from
$c_i\le R_i$ to $K_* R_i$. Every replacement interior misses $J$.
If it met $P$ elsewhere, that vertex would be at distance at most
$R_i$ from the initial vertex, and hence in $J$ by
\eqref{eq:nearpath}. The distance exclusions also keep it off
the rest of the cycle.

If two replacement interiors could meet, the distance in $H$ of
their initial vertices would be at most $R_i+R_j\le 2r^{1/3}<R/20$.
By \eqref{eq:nearpath} we have $|i-j|\le R_i+R_j$. Thus the
disjointness condition of Lemma~\ref{replacementpacking} holds.
The increment $s-h$ is even and exceeds $s/10$. Since
$K_*=10^6$, we have $s/150\ge5(s-h)/K_*$, and
$R_i\le r^{1/3}=o(s)$ gives $R_i\le(s-h)/2$. The lemma now
lengthens the cycle to exactly $s$, contrary to avoidance of
$S$. This proves the surplus bound.
\end{proof}

\subsection{Passing the partitions to the root}

\begin{proof}[Proof of Theorem~\ref{global}]
Fix $X$ and begin at the leaves. For each leaf $F$, let $F^2[X]$
be the graph on $X$ in which two distinct vertices are adjacent
if they are at distance at most two in $F$. The intermediate vertex
may be outside $X$.

Independently for each leaf, give each vertex of $X$ a number
chosen uniformly from $\{1,\ldots,M_0\}$ and mark it with probability
$\alpha$. All numbers and marks are independent. Attach each
unmarked vertex to the first marked neighbour in $F^2[X]$ with
the same number, using a fixed order. An unmarked vertex without
such a neighbour stays alone. The resulting stars and singletons
have diameter at most four in $F$.

All vertices of a part have the same number. The event in
\eqref{certificate} is impossible if the pairs overlap or if
one pair has ambient distance greater than four. Otherwise the
equalities of the numbers required for different pairs are independent.
For each pair the probability of equality is
$p\le q^4\le q^{\dist_H(x_i,y_i)}$, which proves \eqref{certificate}.

Work up the tree using independent randomness in disjoint
subtrees. At an internal node $Q$, take $X_Q$ to be the set
of vertices having positive degree in $F^2[X]$ for at least one
descendant leaf $F$, and put $n=|X_Q|$. This set depends only on
$X$ and the leaf graphs, so restricting to it does not condition
on any of the random choices. If $n=0$ take the partition into
singletons. Otherwise vertices outside $X_Q$ are singletons in
every child partition by induction. Removing these isolated nodes
preserves all child ranks and the surplus, since both the order and
the component count decrease by the same amount. The restrictions
of the child partitions to the deterministic set $X_Q$ are still
independent. They retain their path bounds, since paths may leave
$X_Q$, and retain \eqref{certificate}, since parts distinct after
restriction were distinct before restriction. Thus we may apply
Lemma~\ref{randsurplus} on $X_Q$, keeping the omitted vertices as
singletons in the final partition. For the incidence graph on
$X_Q$ the number of components is $Z-L+n$. Its components
therefore induce a partition of rank $L-Z$ on $X_Q$, since
every component contains an original vertex. Restoring the
omitted singletons does not change this rank.

Take a spanning forest of the incidence graph, preserving these
components. Remove part nodes of degree at most one, which do not affect
connectivity on $X$. Root each remaining tree at an original
vertex. Put $k=\lceil r^\xi\rceil$ and remove the edge to the
parent of every part node in one residue class modulo $k$ of its
generation, counting only part nodes. The lightest residue costs
at most $n/k$ edges, since there are at most $n$ remaining part
nodes by counting forest edges. The components induce a partition
$\Pi_Q$ of diameter at most $2(k+1)d_Q=D_Q$ in $Q$. Indeed, from
the highest remaining node of a component to any descendant one
passes through at most $k+1$ part nodes, by the spacing of the cuts.
A path between two vertices uses at most $2(k+1)$ such nodes, with
distance at most $d_Q$ contributed by each. Each cut decreases the rank
by at most one, so Lemma~\ref{randsurplus} gives
\[
 \mathbb E\rank(\Pi_Q)\ge
 \sum_{B\ {\rm child}}\mathbb E\rank(\Pi_B)-2r^{-\xi}n .
\]
We verify \eqref{certificate} using the
\hyperref[par:shortprob]{short path bound}. If the prescribed
pairs finish in distinct parts, take the unique forest path
between the ends of each pair after the cuts. Its consecutive
part nodes have different labels, since a vertex belongs to
only one part of any child partition. Its total step length is
at most $2(k+1)d_Q=D_Q\le r^{1/10}\le8R$.
No part node occurs twice on a forest path, and the paths for
different pairs are in different components. Thus the event
requires precisely the type of collection covered by the bound.
This proves \eqref{certificate} at $Q$ without conditioning on
which forest or residue was selected.

For a vertex $v\in X$ and a leaf $F$ put
\[
 d_{F,X}(v)=d_{F^2[X]}(v),\qquad
 f(t)=(1-\alpha)\big(1-(1-\alpha p)^t\big)\quad(t\ge0).
\]
The rank at a leaf is exactly the number of attachments.
Conditional on $v$ being unmarked and on its number, each
neighbour independently has probability $\alpha p$ of being
marked with the same number. Thus the probability that $v$ is
attached is $f(d_{F,X}(v))$.

\paragraph{Counting degrees up to a threshold.}
We want to allow one leaf to account for arbitrarily many
neighbours of a vertex, while bounding the total degree from
all other leaves. To this end put
\[
 w(v,F)=\min\{d_{F,X}(v)/T_*,1\},\qquad
 W_Q=\sum_{F\ {\rm leaf\ below}\ Q}\ \sum_{v\in X} w(v,F),
\]
including $Q$ itself in the sum when it is a leaf. Since $f$ is
increasing and concave with $f(0)=0$, we have
\[
 f(t)\ge f(T_*)\min\{t/T_*,1\},\qquad
 f(T_*)\ge(1-\alpha)(1-e^{-2})>4/5.
\]
In particular $\mathbb E\rank(\Pi_F)\ge(4/5)W_F$ at every leaf.

For a node $Q$ let $\eta_Q$ be the maximum, over paths from $Q$
down to a leaf, of the sum of $2T_* r_B^{-\xi}$ over the internal
nodes $B$ of the decomposition on the path, counting $Q$ if it
is internal. At a leaf $\eta_Q=0$. We claim that
\[
             \mathbb E\rank(\Pi_Q)\ge(4/5-\eta_Q)W_Q .
\]
We have proved this at the leaves. At an internal node each
vertex of $X_Q$ has a positive integer degree in at least one
leaf square restricted to $X$, so it contributes at least $1/T_*$
to $W_Q$. Thus $|X_Q|\le T_* W_Q$. Using the rank inequality at
$Q$ and induction over its children $B$, we obtain
\[
 \begin{aligned}
 \mathbb E\rank(\Pi_Q)
 &\ge\sum_{B\ {\rm child}}(4/5-\eta_B)W_B
                        -2T_* r_Q^{-\xi}W_Q\\
 &\ge (4/5-\eta_Q)W_Q ,
 \end{aligned}
\]
because $W_Q=\sum_B W_B$ and
$\eta_Q=2T_* r_Q^{-\xi}+\max_B\eta_B$. This proves the claim.

At the root, \eqref{sumsmall} and the choice of $r_{\min}$ give
$\eta_Q\le1/10$. A partition of $X$ has rank at most $|X|$.
Consequently
\[
                   \sum_{v\in X}\sum_F w(v,F)\le(10/7)|X|.
\]

\paragraph{Choosing one leaf at each vertex.}
Start with the full vertex set of the root. For each nonempty
current set $X$, choose a vertex $v\in X$ with
$\sum_F w(v,F)\le10/7<2$. At most one leaf has
$d_{F,X}(v)\ge T_*$, since each such leaf contributes one. Choose
$F_v$ maximising $d_{F,X}(v)$, breaking ties arbitrarily. Every
other leaf has degree below $T_*$, so
\[
 \sum_{F\ne F_v} d_{F,X}(v)
     =T_*\sum_{F\ne F_v}w(v,F)<2T_*=:K .
\]
Remove $v$ and repeat. The inequality for each $X$ is deterministic.
No coupling of the random partitions across deletion steps is needed.

Each edge belongs to a unique leaf. Keep it if both ends choose
that leaf. When $v$ is removed, at most $K$ of its later
neighbours are joined to it by edges outside $F_v$. Let $Y$ be
the set of its later neighbours in $F_v$ that do not choose $F_v$.
If $Y$ is nonempty, let $w$ be its first vertex in the deletion
order. At the removal of $w$ all of $Y$ is still present and is a
clique in the restricted square of $F_v$, via $v$. Here it is
essential that we take the square before restricting the vertex
set. Since $F_w\ne F_v$, the degree bound at the removal of $w$ gives
$|Y|-1\le K$. Thus the discarded edges form a
$D'$-degenerate graph with $D'=2K+1$.

The edges kept by both ends form a vertex-disjoint union of
subgraphs of terminal leaves. They therefore have a bounded
colouring. Since the root components of $H_{\rm o}$ are
vertex-disjoint, we can use the same colours in all of them and
the discarded edges together are still $D'$-degenerate. Finally
take the product of the retained colouring with a two-colouring of
$H-E(H_{\rm o})$, giving a bounded colouring of the union. Vertices
outside the root components may be assigned any first colour.
\end{proof}

\begin{proof}[Proof of Theorem~\ref{main}]
\leavevmode\phantomsection\label{pf:main}%
Take $E_*=\varnothing$ and $A=1$. Apply Lemma~\ref{peel} with
one family, no order restriction, $b=1000$ and $M=16D$. The
family consists of all admissible supports.
Lemma~\ref{cap} gives \eqref{twocaps} for the resulting $H$,
since the second inequality is vacuous. Apply Theorem~\ref{global}.
Colour the two bounded-degeneracy graphs
greedily and take the product of these colourings with the
colouring of the retained graph.
\end{proof}

\section{Proof of the mixed criterion}\label{sec:uniform}

We now verify the two bounds in \eqref{twocaps} for arbitrary
sets of marks. Recall the fixed integers $d,D$ from
Section~\ref{sec:oddtools}, used respectively for the subdivision
and the expansion condition. We keep $\beta=1/(100P)$ and
$A_1=A/\beta$ throughout this section.

\subsection{Using the supergraph theorem}

We apply Theorem~\ref{th:ambient} to a subgraph $J$ of the original
graph $G$. The even interval in $J$ restricts the positions of the
marks. For odd lengths the relevant cycles may use edges and
vertices of $G$ outside $J$. The same value of $Z$ controls both
conclusions of that theorem. For each odd target the
graph $H_s$ is chosen before the supergraph. In the application, the
supergraph is always the fixed original graph $G$. We first
define a family of supports relative to $G$. During the deletions
in Lemma~\ref{peel} we test whether a member of this fixed family
is still present, without changing the family.

\subsection{Bounds on the orders of supports}

Fix an infinite $S$ and $E_*$ as in \eqref{exceptions}. For an
admissible support $F\subseteq G$ of the second type, consider every
odd cycle of length $u$ in $G$ meeting $F$ in at least two vertices.
Call $F$ \emph{acceptable in $G$} if, for every such cycle,
\begin{equation}\label{supportorder}
 \begin{aligned}
 |F|^{4\beta}&\le u,\\
 |F|^{4\beta}&\le e_i
       &&\text{for every mark $e_i$ with }u\le \exp(A_1 e_i)+e_i .
 \end{aligned}
\end{equation}
Equivalently the order of $F$ is at most the $25P$-th power of
each quantity tested, since $4\beta=1/(25P)$. If no odd cycle
meets $F$ twice these conditions are vacuous. We also declare
every copy of $\Tsub_{d/2}$ acceptable. A subgraph $J\subseteq G$
contains an acceptable support if some $F\subseteq J$ is acceptable
in $G$.

\begin{theorem}\label{acceptable}
Let $S$ be an infinite set of lengths satisfying \eqref{exceptions}
with a set $E_*\subseteq S$ of even marks. If $G$ avoids $S$ and
a nonempty subgraph $J\subseteq G$ has no acceptable support,
then the average degree of $J$ is bounded in terms of $P,A,x_0$.
\end{theorem}

\begin{proof}
\leavevmode\phantomsection\label{pf:acceptable}%
Suppose $J$ has no acceptable support. In particular $J$ is
$\Tsub_{d/2}$-free. Put $B_0=A_1/\beta$. For sufficiently large
$d(J)$ apply Theorem~\ref{th:ambient} to $J$ with parameters
$B_0,d/2,16D$ in place of $A,k,d$, respectively. Here $d$ is
the fixed even integer from Section~\ref{sec:oddtools} and $D$
is the degree threshold for the second type of support. Both
are absolute. We choose $Z_0$ large enough in terms of $P,A,x_0$
for all the inequalities below, and write $Z\ge Z_0$ for the
common scale in that theorem.

\paragraph{What failure of acceptability implies.}
By Theorem~\ref{th:ambient}(1), $J$ contains all even lengths in
$[(\log Z)/B_0,Z^{1/20}]$. Since $J\subseteq G$ and $G$ avoids
$S$, each mark $e_i\le Z^{1/20}$ must satisfy
$e_i<(\log Z)/B_0$. As $A_1/B_0=\beta$, every such mark satisfies
\begin{equation}\label{eq:smallmark}
       \exp(A_1e_i)+e_i\le Z^\beta+(\log Z)/B_0<Z^{4\beta}.
\end{equation}

Let $F\subseteq J$ be any admissible support of the second type
with $|F|\le Z$. We claim that some odd cycle in the original
graph $G$ meets $F$ in at least two vertices and has length
less than $Z^{4\beta}$. Indeed $F$ is not acceptable, so there
is an odd cycle meeting it twice for which one of the inequalities
in \eqref{supportorder} fails. If the first fails, the length
$u$ of the cycle satisfies $u<|F|^{4\beta}\le Z^{4\beta}$.
If the second fails, there is a mark
$e_i<|F|^{4\beta}\le Z^{4\beta}\le Z^{1/20}$ with
$u\le\exp(A_1e_i)+e_i$. Now \eqref{eq:smallmark} yields the same
conclusion. Thus both reasons for failure give a short odd cycle.

\paragraph{An interval of consecutive lengths.}
We show that $G$ contains every integer length in
\[
                         [Z^{5\beta},Z^{1/20}].
\]
Here $5\beta=1/(20P)<1/20$, and for sufficiently large $Z$ we have
\[
       Z^{5\beta}>100Z^{4\beta}>(\log Z)^7>(\log Z)/B_0.
\]
The even lengths are already present in $J$. For any odd integer
$s$ in the interval take the bipartite graph $H_s\subseteq J$
from Theorem~\ref{th:ambient}(2). It has order at most $Z$ and
minimum degree at least $16D$. Lemma~\ref{expand} gives inside
$H_s$ a bipartite subgraph $F$ of minimum degree at least $D$
satisfying \eqref{strong}. As $J$ is $\Tsub_{d/2}$-free, $F$ is
an admissible support of the second type. In particular the path
interval holds by Lemma~\ref{windows} with no vertices deleted
and \eqref{LMpaths}.

By the claim, an odd cycle of length less than $Z^{4\beta}<s/100$
in $G$ meets $F$ and hence $H_s$ in at least two vertices.
Applying the implication in Theorem~\ref{th:ambient}(2) to this
same $G$ gives a cycle of length $s$. This proves the interval
assertion. In particular we did not need the short odd cycle to
lie in $J$.

Finally set $x=\lfloor Z^{5\beta}\rfloor\ge x_0$. Every mark at
most $x$ is below $(\log Z)/B_0$. Thus $\exp(Ae_*(x))\le Z^\beta$
since $A\le A_1$, also when $e_*(x)=0$. By integrality and
\eqref{exceptions},
\[
 Z^{5\beta}<\sigma(x)
          \le\max\{x^P,\exp(Ae_*(x))\}
          \le Z^{1/20},
\]
where $5\beta P=1/20$. We have found a length of $S$ in the
interval just proved to occur in $G$, a contradiction. All
thresholds were chosen independently of $S$ and $E_*$.
\end{proof}

\begin{proof}[Proof of Theorem~\ref{finitejump}]
\leavevmode\phantomsection\label{pf:finitejump}%
Apply Lemma~\ref{peel} without an order restriction, with $b=1000$,
with $M$ the bound of
Theorem~\ref{acceptable}, and with the fixed family of all supports
acceptable in $G$. This gives a bounded-degeneracy discarded graph
and a remaining graph $H$. For every edge of $H$ and every prescribed
set of at most $1000$ other vertices, there is an acceptable support
$F\subseteq H$ through the edge and avoiding that set.

Every odd witness of length $u$ for this edge in $H$ is an odd cycle
in $G$ meeting $F$ at the ends of the edge. For the second type of
support $a+5\le\log^7 |F|+6$. Both bounds in \eqref{supportorder}
have the form $\log|F|\le25P\log t$, with $t=u$ or $t=e_i$ when
the condition on that mark holds. Since $t\ge3$, we get both
inequalities in \eqref{twocaps} with $C_1=7(25P)^7$. This constant
also covers the first type since $a+5=11$ there. The same support
works for all witnesses and all marks.
Apply Theorem~\ref{global}. If the two discarded graphs have
degeneracies at most $d_1,d_2$, colour each greedily in the
reverse of its own deletion order. Combining these two colours
with a $c$-colouring of the retained graph gives at most
$(d_1+1)(d_2+1)c$ colours. Each edge has differently coloured
ends in at least one coordinate, which proves the assertion.
\end{proof}

\subsection{The characterisation and the common interval}

For the converse we require control of both girth and odd girth.
Write $g(G)$ for the length of a shortest cycle in $G$, taking
$g(G)=\infty$ for a forest. Recall that $\go(G)$ denotes the odd girth.
For the upper bound we combine the lattice graph from
Corollary~\ref{pure} with the sparse blow-up theorem of Mohar and
Wu~\cite{MW}. See also~\cite{KM,Kun} for related constructions.
We give both bounds to show the dependence on the two girths.

\begin{proof}[Proof of Theorem~\ref{lift}]
\leavevmode\phantomsection\label{pf:lift}%
For the upper bound take the cube-boundary lattice graph $J$ in
the proof of Corollary~\ref{pure}, in dimension $r$ with parameter
$L$. Counting faces gives $|J|\le2r(2L+1)^{r-1}$. Each neighbour of
$x$ differs from $-x$ by at most one in each coordinate, so
$\Delta(J)\le3^r$. We have $\chi(J)>r$ and every odd closed walk
in $J$ has length at least $2L$.

We apply Mohar and Wu~\cite[Theorem~2.1]{MW} with target graph $K_r$.
An $m$-fold blow-up replaces each vertex by an independent set of
size $m$ and each edge by a complete bipartite graph between the
corresponding sets. Set
\[
 g=\max\{a,3\},\qquad \Delta=3^{12r},\qquad
 m=r(r\Delta)^{2g},\qquad s=m/r .
\]
Here $\Delta$ is an upper bound on $\Delta(J)$ and $s$ is the
parameter in the proof of the cited theorem. Its hypotheses hold,
since $m>r(r\Delta)^{2g-4}$ and
\[
 (r\Delta)^{(g-2)/(2g)}\ge3^{2r}>4(1+\log r),
 \qquad \log(r\Delta)>18\ge 10/s+8 .
\]
As $J$ has no homomorphism to $K_r$, the theorem gives a subgraph
$G$ of its $m$-fold blow-up with $g(G)>g$ and $\chi(G)>r$.
Projection onto $J$ sends an odd cycle to an odd closed walk of
the same length, so $\go(G)\ge2L>L$. Finally
$|G|\le2rm(2L+1)^{r-1}$ and $\log(2rm)=O(ra)$, as required.

For the lower bound take any such graph and pass to a vertex-minimal
subgraph of chromatic number
greater than $r$, so its minimum degree is at least $r$. Choose a
maximal collection of centres at pairwise distance greater than $a$.
Their disjoint balls of radius $\lfloor a/2\rfloor$ each contain at
least $(r-1)^{\lfloor a/2\rfloor}$ vertices. Indeed, non-backtracking
walks of length $\lfloor a/2\rfloor$ from the centre are simple and
have distinct ends by the girth condition. There are at least
$r(r-1)^{\lfloor a/2\rfloor-1}$ such walks.
This suffices if $L\le2a+1$.

Otherwise assign each vertex to a centre at distance at most $a$
and identify vertices assigned to the same centre at distances of the
same parity. Each class is independent, since an internal edge would
close an odd walk of length at most $2a+1$. The resulting simple graph
has at most twice as many vertices as centres and still has chromatic
number greater than $r$. Each odd cycle of length $j$ in it lifts to an
odd closed walk of length at most $(2a+1)j$, using even walks through
the centres between successive representative edges. Hence its odd
girth exceeds $L/(2a+1)$, since an odd closed walk contains an odd
cycle. Write $q$ for the order of the quotient. By Kierstead,
Szemer\'edi and Trotter~\cite[Theorem~1]{KST}, with $c=2$ and $k=r-1$,
it has a nonbipartite ball of radius at most
$2(r-1)\lceil q^{1/(r-1)}\rceil$. An edge joining vertices on the
same BFS level in this ball gives an odd cycle. Hence
\[
 L/(2a+1)<4(r-1)\lceil q^{1/(r-1)}\rceil+1
 \le9(r-1)q^{1/(r-1)} .
\]
There are at least $q/2$ centres. Multiplying by the lower bound for
each ball proves the assertion.
\end{proof}

We record the finite consequence of Theorem~\ref{lift} that is
common to the necessity argument and the applications. It gives
both an order bound and the two girth bounds at the same cutoff.

\begin{lemma}\label{lem:cutoff}
For every set $S\subseteq\{3,4,\ldots\}$ and every integer
$b\ge4$ there is a nonempty graph $H$ avoiding $S$ such that
\[
 |H|\le\sqrt b,\qquad g(H)>u_b,\qquad \go(H)>v_b,\qquad
 \chi(H)\ge c\,\frac{\log b}{u_b+\log v_b}
\]
for an absolute constant $c>0$.
\end{lemma}
\begin{proof}
Among graphs of order at most $\sqrt b$ with girth greater than
$u_b$ and odd girth greater than $v_b$, let $H$ have largest
chromatic number $k$. The single vertex is eligible, so $k\ge1$.
Every such graph avoids $S$. Indeed, the two girth bounds exclude
the forbidden lengths below $b$, and the order bound excludes all
lengths at least $b$.

Set $r=\max\{3,k\}$. By maximality, a graph with the same girth
bounds and chromatic number greater than $r$ must have more than
$\sqrt b$ vertices. Apply the upper bound of Theorem~\ref{lift}
and take logarithms. Since $v_b\ge3$ and $r\le3k$, we obtain
\[
 \tfrac12\log b < \log N_r(u_b,v_b)
       \le C_1r(u_b+\log v_b)\le 3C_1k(u_b+\log v_b)
\]
for an absolute $C_1$. Rearrangement proves the assertion with
$c=1/(6C_1)$, including when $k$ is one or two.
\end{proof}

\begin{proof}[Proof of Theorem~\ref{full}]
\leavevmode\phantomsection\label{pf:full}%
Lemma~\ref{reduce} and Theorem~\ref{finitejump} prove the finite
assertion, since adjoining lengths above $n$ does not affect
the graph. Taking $D$ at least one and at least the supremum
in the theorem proves sufficiency.

Conversely, if the supremum is infinite, choose cutoffs $b$
along which the ratio tends to infinity. The corresponding graphs
from Lemma~\ref{lem:cutoff} all avoid the same set $S$ and have
unbounded chromatic number.
\end{proof}

\begin{proof}[Proof of Corollary~\ref{joint}]
\leavevmode\phantomsection\label{pf:joint}%
If it fails for a graph $G$, take $S$ to consist of all its
missing lengths at least three. For every sufficiently large
$b\le |G|+1$, depending only on the displayed parameters, either
$v_b\ge b^{1/P}$ or $u_b\ge(\log b)/A$. This implies
\eqref{mixedcondition} with $n=|G|$ after increasing $D$ to
handle bounded $b$. Apply Theorem~\ref{full}. Graphs of order
less than three are immaterial.
\end{proof}

\section{Logarithmic density and prime lengths}\label{sec:logdensity}

For a graph $G$, possibly infinite, we count each length in
$\Cyc(G)$ or $\OddCyc(G)$ only once, regardless of the number of
cycles realising it. For $U\subseteq\{3,4,\ldots\}$ put
\[
 H_U(x)=\sum_{\substack{\ell\in U\\\ell<x}}\frac1\ell,\qquad
 \overline\delta_{\log}(U)=\limsup_{x\to\infty}\frac{H_U(x)}{\log x}.
\]
By the de Bruijn--Erd\H os theorem~\cite{dBE}, a graph of infinite
chromatic number has finite subgraphs of arbitrarily large chromatic
number. Conversely a sequence of finite graphs of unbounded chromatic
number has a countable disjoint union of infinite chromatic number.
Both operations respect avoidance of a fixed set of lengths.
Thus the chromatic numbers of the finite graphs avoiding $S$ are
bounded if and only if every graph of infinite chromatic number
has a cycle of length in $S$. Theorem~\ref{full} characterises
these sets, answering the question of Erd\H os and Mih\'ok
recorded in~\cite[Problem~16.11]{JT}.
In the terminology of Liu and Montgomery~\cite{LM}, this is
unavoidability with high chromatic number. It can hold even for
sequences with no even terms.

\begin{proof}[Proof of Corollary~\ref{cor:test}]
\leavevmode\phantomsection\label{pf:cor:test}%
For the powers of two starting at four, consecutive terms satisfy
$\sigma_{i+1}=2\sigma_i\le\sigma_i^2$. Theorem~\ref{th:criteria}(2)
therefore bounds the chromatic numbers of all finite graphs
avoiding this sequence. By compactness the same bound holds
for infinite graphs. The reciprocal series converges.

Conversely, set $a_1=4$, $a_{i+1}=2^{a_i^2}$ and take the odd
integers in the intervals $[a_i,2a_i]$. Each interval contains
$a_i/2$ terms, each with reciprocal at least $1/(2a_i)$.
Thus the reciprocal series diverges. Yet $2a_i-1$ and
$a_{i+1}+1$ are consecutive terms and
\[
 \frac{\log(a_{i+1}+1)}{\log(2a_i-1)}
 \ge\frac{a_i^2\log 2}{\log(2a_i)}\longrightarrow\infty .
\]
Since all terms are odd, this violates \eqref{eq:successor}
for every fixed $A$. By Theorem~\ref{th:criteria}(2), for each
positive integer $k$ there is a finite graph of chromatic
number at least $k$ avoiding the sequence. Their disjoint
union has infinite chromatic number and still avoids the
sequence, since each cycle lies in a single component.
\end{proof}

The results below on logarithmic density and sums over odd
lengths require only the polynomial intervals obtained from
Sections~\ref{sec:oddintro}--\ref{sec:global}.

\subsection{Upper logarithmic density of cycle lengths}

Erd\H os~\cite[Section~9, p.~65]{E95} discussed upper logarithmic
density in connection with ordinary upper density. The intervals
of Liu and Montgomery~\cite[Theorem~1.4 and Corollary~1.5]{LM}
already give upper natural density $1/2$ for the odd cycle lengths
of a graph of infinite chromatic number. Indeed, at the right endpoint of an odd
interval of ratio $R$ the proportion is at least
$(1-1/R)/2-o(1)$ as $R\to\infty$. For logarithmic density one needs control
of the logarithms of the endpoints. An interval $[L,LR]$ has
logarithmic width $\log R$, which can be small compared with
$\log(LR)$ even for large $R$.

\begin{proof}[Proof of Theorem~\ref{densityE}]
\leavevmode\phantomsection\label{pf:densityE}%
Start with $b_1=4$. At step $j\ge2$ put
$B_j=\max\{b_{j-1}+1,\lceil\exp(j^2)\rceil\}$.
Choose a finite subgraph of chromatic number above the threshold
in Corollary~\ref{interval} for $p=j$ and $b_0=B_j$, and
let $b_j$ be the endpoint it supplies. In particular $b_j\to\infty$ and no
choice is made in terms of $U$.
Thus $[b_j^{1/j},b_j)\cap\mathbb Z\subseteq\Cyc(G)$, so simultaneously
for all $U$,
\[
 0\le H_U(b_j)-H_{U\cap\Cyc(G)}(b_j)
 \le \sum_{1\le t<b_j^{1/j}}\frac1t
 \le 1+j^{-1}\log b_j .
\]
After division by $\log b_j$ the error tends to zero. If the
normalised sum for $U$ tends to $\delta$, then that for the
intersection tends to $\delta$ along these same endpoints. Its
limsup over all endpoints is at most $\delta$ by inclusion.
For the odd integers the harmonic sum is $\frac12\log x+O(1)$.
\end{proof}

The use of the limsup in both assertions is essential. For $j\ge3$
choose an increasing sequence of integers $L_j$ and graphs $G_j$
recursively. Take $L_j$ large enough that
\[
 \sum_{3\le i<j}\ \sum_{\ell\in\Cyc(G_i)}1/\ell
       \le j^{-1}\log L_j .
\]
Choose $G_j$ of girth greater than $L_j$ and chromatic number
greater than $j$ by Erd\H os's theorem~\cite{E59}. Their disjoint
union has infinite chromatic number. At the cutoff $L_j$ only
earlier components can contribute. Hence the lower logarithmic
density of all cycle lengths, and therefore also of the odd cycle
lengths, is zero.

\subsection{Weights on odd lengths and two sparse sums}

We give a common criterion for divergence and for the construction
of counterexamples. Weights are summed over distinct lengths, so a
length realised by several components contributes only once.

\begin{proof}[Proof of Theorem~\ref{oddweights}]
\leavevmode\phantomsection\label{pf:oddweights}%
The first assertion implies the second by compactness, since any
graph of infinite chromatic number contains finite subgraphs of
arbitrarily large chromatic number.

Suppose the third assertion fails. At stage $j\ge3$ set $P=2j$.
Nonnegativity gives arbitrarily large integers $b$ for which the
weight of the odd integers in $[b^{1/(2j)},b)$ is less than $2^{-j}$.
Use the lattice graph in dimension $j$ with
$L=\lceil b^{1/(2j)}\rceil$. For $b$ sufficiently large in terms of
$j$, its order is $O_j(L^{j-1})<b$, its chromatic number exceeds $j$
and its odd girth is at least $2L$. Thus every odd cycle length
lies in this interval. The countable disjoint union over $j$ has
infinite chromatic number, and the weight of its odd lengths is at
most $\sum_{j\ge3}2^{-j}$. This contradicts the second assertion.

Suppose the third assertion holds with interval weight at least
$\delta>0$ for all sufficiently large integral $b$. For a prescribed
positive integer $h$ apply Corollary~\ref{interval} with exponent $P^h$.
Put $b_0'=b$ and $b_{i+1}'=\lceil (b_i')^{1/P}\rceil$.
By requiring $b$ sufficiently large in advance, all $h$ intervals
$[b_{i+1}',b_i')$, $0\le i<h$, have odd weight at least $\delta$.
Indeed, for integral $\ell$, the inequality $\ell\ge (b_i')^{1/P}$
is equivalent to $\ell\ge b_{i+1}'$. The intervals are disjoint
and lie in $[b^{1/P^h},b)$, since
$b_h'\ge b^{1/P^h}$. This gives the first assertion.
\end{proof}

\begin{proof}[Proof of Corollary~\ref{prime}]
\leavevmode\phantomsection\label{pf:prime}%
Every prime cycle length is odd. On odd $\ell\ge3$ define
$w_\ell=1/(\ell\log\ell)$, and let $v_\ell$ be $1/\ell$ if $\ell$
is prime and congruent to $a$ modulo $m$, and zero otherwise.
Fix $P\ge2$. On $[b^{1/P},b)$ the sums over all eligible integers
are respectively
\[
         \tfrac12\log P+o(1),\qquad
         \frac{\log P}{\varphi(m)}+o(1)\qquad(b\to\infty).
\]
Here $\varphi(m)$ denotes Euler's totient function, the number of
integers in $[1,m]$ relatively prime to $m$.
The first estimate follows by integral comparison on the odd integers.
For the second use Mertens' theorem for arithmetic progressions
\cite{Williams}, taking logarithms of the product and subtracting
the convergent contribution of prime powers of exponent at least two.
In particular $P=2$ verifies condition (3) of Theorem~\ref{oddweights}
for each weight separately. This gives both divergence statements.

For the converse apply the same theorem to the single weight
$f_1(\ell)w_\ell+f_2(\ell)v_\ell$. For every fixed $P$ the two
unmodified interval sums are bounded, and the suprema of the two
multipliers on $[b^{1/P},b)$ tend to zero. Thus the interval sum of
the combined weight tends to zero for every $P$. The countable union
in the proof of the theorem has finite combined weight, so each of
the two modified sums is finite there.
\end{proof}

\section{A linear ratio for odd cycle intervals}\label{sec:harmonic}

The proof in this section is independent of the preceding
characterisation. We use the path and expansion results of Liu and
Montgomery~\cite{LM} and a one-vertex sampling argument in the
spirit of dependent random choice~\cite{FS}. All graphs in this
section are finite. Define
\[
 \tau(G)=\min_{B\subseteq G,\ B\ {\rm bipartite}}\,
              \max_{\varnothing\ne Y\subseteq G-E(B)}d(Y).
\]
We consider nonempty graphs, with all vertices retained on deleting
edges. The remainder for a minimising $B$ is
$\lfloor\tau(G)\rfloor$-degenerate. A product colouring gives
$\chi(G)\le 2(\lfloor\tau(G)\rfloor+1)$. The observation that
one may work with such a parameter is due to Liu and Montgomery
\cite[remark after Corollary 1.6]{LM}.

We prove Theorem~\ref{th:odd}, which answers the finite question
of Sudakov and Verstra\"ete~\cite{SV11}. The interval in
\cite[Theorem 1.4]{LM} has ratio $k^{1-\varepsilon}$ for fixed
$\varepsilon>0$. Passing to the additive error above requires a
constant independent of $k$. See also Montgomery's survey
\cite[Section~5]{ICM}. The sharp density theorem of
Milojevi\'c, Montgomery, Pokrovskiy and Sudakov~\cite{MM} concerns
the sum over \emph{all} cycle lengths. A bound for that sum under
an edge hypothesis alone gives no positive bound for its odd part,
as complete bipartite graphs show. The only range in the extraction of
bipartite subgraphs where the logarithmic losses matter is when
their order is close to the degree. We treat it first.

For this section, call a bipartite graph $F$ \emph{flexible} on
$[a,b]$ if, for any distinct $u,v\in V(F)$, there is a $u,v$-path of
every integer length $\ell\in[a,b]$ with
$\ell\equiv\pi(u,v,F)\pmod 2$. This is the path property of a
support, with the interval specified separately.

\begin{lemma}\label{lem:dense}
For every sufficiently large integer $d$, any bipartite graph
on at most $d^{4/3}/100$ vertices with minimum degree at least $d$
has a subgraph with an edge that is flexible on $[10,d/2]$.
\end{lemma}
\begin{proof}
Write $X,Y$ for the sides and $n$ for the order.
Reserve an arbitrary set $Y_0\subseteq Y$ of $\lfloor d/2\rfloor$
vertices, and put $Y_1=Y\setminus Y_0$. A pair in $X$ is bad
if it has fewer than $d^{1/3}$ common neighbours in $Y_0$.
Otherwise its vertices are good partners.
Choose $y$ uniformly from $Y_0$ and put $U=N(y)$. Always
$|U|\ge d$. Each bad ordered pair belongs to $U^2$ with probability
at most $d^{1/3}/|Y_0|$, since both vertices must be adjacent to
the sampled vertex. Hence the expected number of such pairs is
at most
\[
 \frac{|X|^2 d^{1/3}}{|Y_0|}
 \le 3n^2 d^{-2/3}\le\frac{3d^2}{10^4}<\frac{d^2}{100}.
\]
Fix a choice for which there are at most $d^2/100\le |U|^2/100$
bad ordered pairs.
Discard the vertices of $U$ with more than $|U|/10$ bad partners
in $U$. The remaining set $A$ has size at least $9|U|/10$. Take the
graph induced by $A$ and the vertices of $Y$ having at least two
neighbours in $A$. It contains every two-edge path between distinct
vertices of $A$, and has an edge since every vertex of $A$ has a
distinct good partner there.

Given two distinct ends in this graph, reach two distinct
vertices $a,b$ of $A$ in zero or one step from each end. Reserve
an end already in $A$ first. Exclude the at most two used
vertices of $Y$ from all subsequent choices. After subtracting
the access lengths the required length is an even integer
$N\in[8,d/2]$.

Starting at $a$, extend a simple path by two edges at a time,
saving $b$ for the end. While more than four edges remain, go
to a fresh vertex of $A\setminus\{b\}$ through an unused vertex
of $Y_1$ whenever possible. If this fails, go to a fresh good
partner through $Y_0$. When four edges remain, choose a fresh
vertex of $A$ that is a good partner of both the current tip
and $b$, and join the two pairs through distinct fresh vertices
of $Y_0$. At most $d/4+3$ vertices of $A$ are used or reserved and at most
$2|U|/10$ are excluded as bad partners. Thus the number of choices
in $A$ is at least $7|U|/10-d/4-3>0$ for large $d$.

To verify that the reserve suffices, at each failed attempt
the tip has at least $d/2-d/4-2\ge d/5$ unused neighbours in
$Y_1$ in the original graph. None of them sees an available
next vertex of $A$. These sets of neighbours at different
failures are disjoint, since each later tip was available
at the earlier failure. Thus there are at most $5n/d$ failures
in any partial construction. Even including the endpoints and
the last two joins we use at most $5n/d+4<d^{1/3}$ vertices of
$Y_0$. Every good pair therefore admits the required choice.
\end{proof}

\begin{lemma}\label{lem:flex}
For every sufficiently large even integer $d$, a graph of average degree at
least $8d$ contains a bipartite subgraph $H$ with $e(H)>0$ that is flexible on
$[a,ad/20]$ for some integer $a\ge10$.
\end{lemma}
\begin{proof}
Use Corollary 2.5 and Theorem 2.7 of \cite{LM} with the common expansion
constant as in their Corollary 5.1, and with $\varepsilon_2=1/10$.
Let $H$ be the resulting bipartite expander of minimum degree at least $d$,
and $n=|H|$. If $n\le d^{4/3}/100$ apply Lemma~\ref{lem:dense} with $a=10$.
If $H$ contains $\Tsub_{d/2}$, take the subdivision and put $a=10$.
Indeed, the routing argument for the first type of support in
Section~\ref{sec:oddtools} gives all prescribed lengths in $[6,d-8]$
for every sufficiently large even $d$, and $[10,d/2]\subseteq[6,d-8]$.
In the remaining case take $a=\lceil(\log n)^7\rceil$.
The expander is free of a once-subdivided $K_{d/2}$, so
\cite[Theorem 2.7]{LM} supplies all compatible lengths from $a$
to $n/(\log n)^{12}$. This upper endpoint exceeds $ad/20$
uniformly for $n>d^{4/3}/100$, since $x/(\log x)^{19}$ is eventually
increasing and $d^{1/3}/(\log d)^{19}\to\infty$.
\end{proof}

\begin{proof}[Proof of Theorem~\ref{th:odd}]
\leavevmode\phantomsection\label{pf:th:odd}%
Put $R=d/20$, taking $d$ sufficiently large that $R\ge200$.
Take a maximal collection of
edge-disjoint bipartite subgraphs $H_i$ with an edge, each flexible on
$[a_i,Ra_i]$ for an integer $a_i\ge10$. By Lemma~\ref{lem:flex},
every subgraph of the remaining
graph has average degree less than $8d$. If the union of the $H_i$
were bipartite, this would contradict $\tau(G)\ge8d$.

Choose an inclusion-minimal subfamily whose union $U$ is
nonbipartite. Denote its members by $F_i$ and retain their parameters
$a_i$. Each $F_i$ is connected since $[a_i,Ra_i]$ contains an
integer of each parity and flexibility applies to every pair of
distinct vertices. Every odd closed walk in $U$ uses an edge of
each $F_i$ by minimality.

\paragraph{Selecting disjoint subgraphs.}
Fix one member $F_1$. The union $U'$ of the remaining members is
bipartite. An odd cycle in $U$ uses an edge of $F_1$ and therefore
meets $F_1$ at least twice. By the
\hyperref[par:oddpiece]{parity observation in Section~\ref*{sec:oddtools}},
one of the arcs between consecutive visits to $F_1$ has parity
opposite to that of a path in $F_1$ between its ends $x,y$.
This arc lies in $U'$ since it has no internal vertex in $F_1$
and cannot be an edge of $F_1$. As $U'$ is bipartite, every
$x,y$-walk in $U'$ has the same parity as the arc.

Among the remaining members take a shortest chain from one
containing $x$ to one containing $y$, with consecutive members
meeting in a vertex. Such a chain exists by connectivity of the
component. Choose one vertex at each consecutive intersection
and join successive vertices, starting at $x$ and ending at $y$,
by paths in the corresponding members, allowing a path of length
zero when the two vertices coincide. Close this walk by a
$y,x$-path in $F_1$. The resulting closed walk is odd by the
parity comparison. Hence every member other than
$F_1$ occurs in the chain. No member repeats and no nonconsecutive
members of the chain meet, as either would shorten it.

Give $F_i$ weight $w_i=a_i+1$. Colour the chain alternately with
two colours and give $F_1$ a third colour. Each colour class consists
of vertex-disjoint subgraphs. For a class $I$ of largest weight,
\[
            S=\sum_{i\in I}w_i\ge\tfrac13\sum_i w_i .
\]
This also covers a chain consisting of a single member.

\paragraph{One odd cycle for all the replacements.}
Write $F=\bigcup_{i\in I}F_i$. Among the odd cycles in $U$, take
one, $C$, with the fewest edges outside $F$. We show that this
single choice controls both the number of edges that must remain
fixed and all the points at which $C$ meets the selected members.

Fix any $i$, selected or otherwise. By minimality of the family,
$C$ uses an edge of $F_i$. Thus it visits at least two distinct
vertices of $F_i$. By the parity observation, some arc $P_i$
between consecutive visits has parity opposite to that of a return
path in $F_i$. Its interior misses $F_i$ and it contains no edge of
$F_i$, since a single such edge would have the wrong parity for
$P_i$. Denote the complementary arc by $D_i$. Let $Q_i$ be a
shortest path in $F_i$ joining its ends. It has length at most
$w_i$, since one of $a_i,a_i+1$ has the required parity and both
are in $[a_i,Ra_i]$. The union of $P_i$ and $Q_i$ is a simple odd
cycle. Comparing it with $C$ and cancelling the common arc gives
\[
 |E(D_i)\setminus E(F)|
 \le |E(Q_i)\setminus E(F)|
 \le
 \begin{cases}
  0 & \text{if }i\in I,\\
  w_i & \text{if }i\notin I .
 \end{cases}
\]

If $i\notin I$, every edge of $C$ in $F_i$ lies on $D_i$ and
outside $F$, since the members are edge-disjoint. Summing over
these indices gives at most $\sum_{i\notin I}w_i\le2S$ fixed edges.
If $i\in I$, the entire arc $D_i$ lies in $F$. It starts in $F_i$
and the selected members are vertex-disjoint, so it lies wholly in
$F_i$. The interior of $P_i$ misses $F_i$. In particular, $C$
meets $F_i$ in exactly the path $D_i$, with no further contacts.

We may now replace the arcs $D_i$ for $i\in I$ independently.
Each replacement lies inside its own member and meets the rest of
the cycle only at its ends, so the cycle stays simple. Use all
integer lengths in $[a_i,Ra_i]$ of the parity of $D_i$. The least
of these is at most $w_i$, and the largest is at least
$Ra_i-2\ge(9/10)Rw_i$ since $a_i\ge10$ and $R\ge200$.
With the fixed edges included, the shortest resulting cycle has
length at most $3S$ and the longest has length at least $(9/10)RS$.
All intervening odd lengths occur, since sums of integer intervals
of step two have step two. Taking $L=3S$ gives the ratio
$3R/10=3d/200$.

For $k$ large take $d=2\lfloor(k-2)/32\rfloor$. Then $d\ge k/18$
and $8d\le k/2-1\le\tau(G)$. In particular $3d/200\ge k/1200$.
Summing reciprocals over the odd integers in $[L,kL/1200]$ gives
$\tfrac12\log k-O(1)$ by integral comparison, uniformly in $L$.
Enlarging the absolute error handles bounded $k$.

For the last assertion choose $C$ large enough that the interval
$[L,kL/1200]$ is available when $k\ge C\max\{s_1,K\}$, and take
$C\ge1200$. If $s_1\ge L$, then $s_1\le k/C\le kL/1200$.
Otherwise the first term at least $L$ has a predecessor less than
$L$, and so is at most $KL\le kL/1200$. In either case the selected
term is odd, hence occurs as a cycle length.
\end{proof}

This gives linear dependence on both the first term and the bound
on successive ratios in the setting of \cite[Corollary~1.6]{LM}.

\subsection{A uniform bound for all moduli}

For the residue class problem of Erd\H os~\cite{E84},
Liu and Montgomery~\cite[Corollary~1.5]{LM} obtained the leading
constant for fixed $b$. We now keep all estimates uniform in $b$.
Recall that $\log^+ t=\max\{0,\log t\}$.

\begin{proof}[Proof of Corollary~\ref{moduli}]
\leavevmode\phantomsection\label{pf:moduli}%
Assume $k$ is large. A subgraph minimal with chromatic number at
least $k$ has minimum degree at least $k-1$. Apply
Lemma~\ref{lem:flex} with $d=2\lfloor(k-1)/16\rfloor$.
Between the ends of any edge of the resulting bipartite graph take
odd paths from its interval of lengths, whose lower end in the
proof is at least ten. Such a simple path cannot use that edge.
Closing through it gives every even length in
$[a+1,ad/20+1]$, whose endpoint ratio is at least $d/40$.
Apply Theorem~\ref{th:odd} to $G$ with its actual chromatic number
$k'=\chi(G)\ge k$. The resulting odd interval has ratio at least
$k'/1200\ge k/1200$. Thus for each parity separately some
$[x,y]$, $x\ge1$, $y/x\ge c_0 k$ with $c_0>0$ absolute, contains
all lengths of that parity as cycle lengths.

For any residue modulo $m$ the reciprocal sum on $[x,y]$ is at
least $m^{-1}\log(y/(x+m))$. Indeed the first term at least $x$
is below $x+m$, and the integral of $1/t$ from a term $u$ to
$u+m$ is at most $m/u$. If there is no term the bound is trivial.
For even $b$ use the interval of the required parity with $m=b$.
For odd $b$ split the residue into its two parity classes modulo
$2b$ and add the two estimates, using the corresponding intervals.
As $x+m\le x(1+m)$ this gives a lower bound of
$b^{-1}(\log(k/b)-O(1))$ in every residue. Nonnegativity handles
$k<b$, and increasing the absolute error covers bounded $k$.

For the reverse inequality take $K_k$ and the zero residue.
Even including lengths one and two gives at most
$b^{-1}\sum_{j\le k/b}1/j\le b^{-1}(\log^+(k/b)+1)$.
\end{proof}

\section{Weighted cycle lengths of both parities}\label{sec:weights}

The two inputs for this section are Corollary~\ref{joint}
and Lemma~\ref{lem:cutoff}. Let $\mathcal L=\{3,4,\ldots\}$ and, for
integers $D\ge2$ and $b\ge4$, put
\[
 W_D(b)=\{\ell\in\mathcal L:\ell<b,\ \ell\text{ even},\
             \ell\ge (\log b)/D\}
   \ \cup\
       \{\ell\in\mathcal L:\ell<b,\ \ell\text{ odd},\
             \ell\ge b^{1/D}\}.
\]

\begin{lemma}\label{sandwich}
For fixed $D$ and $b_0$ all graphs of sufficiently large chromatic
number have $\Cyc(G)\supseteq W_D(b)$ for some $b\ge b_0$.
Conversely for each $k\ge3$ there exists $D_k$ such that for
\emph{every} sufficiently large $b$ some finite graph $G$ satisfies
$\chi(G)>k$ and $\Cyc(G)\subseteq W_{D_k}(b)$.
\end{lemma}
\begin{proof}
The first assertion is Corollary~\ref{joint} with $P=A=D$,
using compactness for infinite graphs. For the converse, take an
integer $D_k>2k/c$ with $c$ from Lemma~\ref{lem:cutoff}, and set
$S=\mathcal L\setminus W_{D_k}(b)$. For all sufficiently large
$b$ both lower endpoints of the window exceed the corresponding
defaults $2$ and $3$. By definition of the complement,
\[
 u_b<(\log b)/D_k,\qquad v_b<b^{1/D_k}.
\]
Thus $c\log b/(u_b+\log v_b)>cD_k/2>k$.
Lemma~\ref{lem:cutoff} gives the required graph for each such
$b$, since avoiding $S$ means that every cycle length is in
$W_{D_k}(b)$.
\end{proof}

\begin{proof}[Proof of Corollary~\ref{spectrum}]
\leavevmode\phantomsection\label{pf:spectrum}%
Necessity is the first part of Lemma~\ref{sandwich}. For sufficiency
apply the second part for each $k$ with $b$ chosen from the
hypothesis for $D_k$. Take the disjoint union and add a disjoint
copy of $C_t$ for each $t\in T$ still missing. These additions
introduce exactly the intended lengths.
\end{proof}

\subsection{An exact formula}

For a nonnegative increasing set function $\Phi$ on the finite
subsets of $\mathcal L$ (increasing means monotone under inclusion),
write
\[
 M_k(\Phi)=\inf_{\substack{G\ {\rm finite}\\\chi(G)\ge k}}\Phi(\Cyc(G)),
 \qquad
 \Lambda(\Phi)=\sup_{D\ge2}\liminf_{b\to\infty}\Phi(W_D(b)).
\]
We identify a sequence of finite weights $w_\ell\ge0$ with the
additive function $w(U)=\sum_{\ell\in U}w_\ell$, also defined
for infinite $U$. All limits below are over integers and may
be infinite.

\begin{proof}[Proof of Theorem~\ref{weighted}]
\leavevmode\phantomsection\label{pf:weighted}%
By monotonicity and Lemma~\ref{sandwich}, for each fixed $D,b_0$
we have
\[
 M_k(\Phi)\ge\inf_{b\ge b_0}\Phi(W_D(b))
 \qquad\text{for all sufficiently large } k.
\]
First let $k$ and then $b_0$ tend to infinity and take the
supremum over $D$. For the reverse bound fix $k\ge3$.
The second half of the lemma works for every sufficiently large
$b$ with the same $D_k$. Thus
\[
 M_k(\Phi)\le\liminf_{b\to\infty}\Phi(W_{D_k}(b))\le\Lambda(\Phi).
\]
Now let $k$ tend to infinity. The limit exists by monotonicity
in $k$.

For the assertion about infinite graphs we use additivity.
If $\Lambda(w)>0$, choose one fixed $D$ for which all sufficiently
large $W_D(b)$ have weight at least some $\delta>0$. A graph of
infinite chromatic number contains all lengths in infinitely many
pairwise disjoint such sets. Indeed after any finite selection both
lower endpoints eventually exceed every previously chosen length,
so apply the first part of the lemma again. If $\Lambda(w)=0$,
then every $M_k(w)$ is zero. Choose finite graphs of chromatic
number at least $k$ and weight below $2^{-k}$. Their disjoint union
has weight at most $\sum_{k\ge3}2^{-k}$ and infinite chromatic number.
\end{proof}

For $w=\mathbf 1_S$ the limit gives the number of distinct members of
$S$ forced at arbitrarily high finite chromatic number. More precisely,
for a positive integer $h$, sufficiently large chromatic number forces
at least $h$ distinct lengths from $S$ exactly when some fixed $D$
gives $|S\cap W_D(b)|\ge h$ for every sufficiently large $b$.
Indeed each $M_k$ and each finite lower limit on the right is
integer-valued. A supremum of integers is at least the integer $h$
only if one of those integers is at least $h$, and a lower limit of
integer counts is at least $h$ exactly when they are eventually
at least $h$.

\begin{proof}[Proof of Proposition~\ref{separation}]
\leavevmode\phantomsection\label{pf:separation}%
We alternate between one group of even integers and several groups
of odd integers. The even group allows a jump to an exponential
scale. The odd groups then cover successive polynomial scales up to
the next even group.

For finite $m$ put $m_i=m$ and choose a fixed integer $P$ with
$P^{1/m}>K$. For $m=\infty$ put $m_i=i$ and $P=2$. Start with a
sufficiently large even integer $e_1$. At stage $i$ put
\[
 z_{i,0}=2^{e_i},\qquad z_{i,j+1}=z_{i,j}^P\quad(0\le j<e_i),
 \qquad e_{i+1}=z_{i,e_i}.
\]
Use the base $e_i$ for an even group and the bases $z_{i,j}$
with $0\le j<e_i$ for odd groups. For each such base $u$, round
each of the $m_i$ numbers
\[
                 u^{P^{t/m_i}}\qquad(0\le t<m_i)
\]
up to the least integer of the required parity at least that large.
Take all the resulting integers, in order, to form $S$.

\paragraph{Spacing.}
After the last unrounded term of a group insert $u^P$ temporarily
for comparison. Each step within this extended list raises the
preceding number to the power $P^{1/m_i}$. The next base is at
least $u^P$, since $2^{e_i}>e_i^P$. Rounding adds less than two.
For finite $m$ we have $v^{P^{1/m}}\ge(v+2)^K$ for all $v\ge e_1$
by taking $e_1$ large. For $m=\infty$ the ratio of the next number
to the rounded current one is at least
\[
 \frac{v^{2^{1/i}}}{v+2}\ge
       \tfrac12 e_i^{(\log 2)/i}\longrightarrow\infty ,
\]
since $e_{i+1}\ge 2^{e_i}$. By increasing $e_1$ this is greater
than one for every $i$, as $e_i\ge e_1^{2^{i-1}}$. These bounds
hold also for the final comparison with $u^P$. In particular each
group consists of $m_i$ distinct terms in $[u,u^P)$, and the
groups are disjoint.

\paragraph{The lower bound.}
Fix $D=P^2$ and take $e_i^P<b\le e_{i+1}^P$. If $b\le z_{i,0}^P$,
then $(\log b)/D\le e_i(\log 2)/P<e_i$, so $W_D(b)$ contains
the entire even group. Otherwise choose the last odd base
$z=z_{i,j}$ with $z^P<b$. We have $b\le z^{P^2}$, by maximality
if another odd base follows and by $b\le e_{i+1}^P$ at the last
one. Thus $b^{1/D}\le z$ and the entire odd group lies in $W_D(b)$.
This proves the required lower bound for $\Lambda(\mathbf 1_S)$
in both cases.

\paragraph{Matching upper bounds.}
For every fixed $D\ge2$ and all large $i$, the intersection of
$W_D(2^{e_i})$ with $S$ consists precisely of the current even
group. Earlier even terms are below $e_{i-1}^P=o(e_i)$, earlier
odd terms are below $e_i$, and the current odd groups start above
the upper endpoint. This proves equality for finite $m$ and gives
value zero for the odd part for all $m$. At $b=e_{i+1}$ the even
part contributes nothing, since
\[
        \frac{\log e_{i+1}}{D}=\frac{e_iP^{e_i}\log 2}{D}>e_i^P
\]
for all large $i$. For finite $m$ the nondecreasing integers
$M_k(\mathbf 1_S)$ converge to $m$ by Theorem~\ref{weighted}, so
they eventually equal $m$. Each infimum is attained because the
counts are integers. For infinite chromatic number the weight
is infinite by the second assertion of that theorem, as $m>0$.
\end{proof}

\subsection{Rates of divergence of forced sums}

For a set $T$ of lengths, consider the growth of its weight up to
a variable cutoff. More generally let $\Phi$ be a finite-valued,
nonnegative increasing function of finite subsets of $\mathcal L$,
with $\Phi(\varnothing)=0$ and
$\Phi(U\cup V)\le\Phi(U)+\Phi(V)$. Besides sums of weights this
includes, for example, the maximum of finitely many such sums.
Let $h(x)>0$ be nondecreasing on integers $x\ge4$ and tend to
infinity. Put
\[
  D_h(T)=\limsup_{x\to\infty}\frac{\Phi(T\cap[3,x))}{h(x)},\qquad
  B_D(b)=\max_{4\le x\le b}
          \frac{\Phi(W_D(b)\cap[3,x))}{h(x)} .
\]
Here $x$ is integral. The maximum includes intermediate cutoffs
because most of the weight may occur well before $b$.

\begin{proof}[Proof of Theorem~\ref{profiles}]
\leavevmode\phantomsection\label{pf:profiles}%
Write $M$ for the right side. By Corollary~\ref{spectrum}, for
each fixed $D$ the spectrum of every graph in the minimum contains
$W_D(b)$ for arbitrarily large $b$. If $\liminf_b B_D(b)>0$,
a maximising cutoff for each such large $b$ exceeds $\min W_D(b)$,
so these cutoffs tend to infinity. Monotonicity gives
$D_h(\Cyc(G))\ge\liminf_b B_D(b)$. For a zero lower limit
use nonnegativity. Take the supremum over $D$. This also settles
the case $M=\infty$, with the countable complete graph as a minimiser.

Let $M<\infty$. Starting with $b_2=4$, choose successively for
$j\ge3$ an integer $b_j$ such that, writing $W_j^*=W_j(b_j)$
and $a_j=\min W_j^*$, we have
\[
 B_j(b_j)\le M+1/j,\qquad a_j>b_{j-1},\qquad
 h(a_j)\ge j\left(1+\Phi\left(\bigcup_{3\le i<j} W_i^*\right)\right).
\]
The first condition holds for arbitrarily large $b_j$ and the
others for all sufficiently large $b_j$. Put $T=\bigcup_{j\ge3} W_j^*$.
For every fixed $D$ we have $W_D(b_j)\subseteq W_j^*$ whenever
$j\ge D$. Hence Corollary~\ref{spectrum} realises $T$ exactly
as the spectrum of a countable graph of infinite chromatic number.
For $a_j<x\le a_{j+1}$ only the first $j$ sets contribute.
Subadditivity and monotonicity of $h$ give
\[
 \frac{\Phi(T\cap[3,x))}{h(x)}
 \le \frac{\Phi(\bigcup_{3\le i<j}W_i^*)}{h(a_j)}
       +B_j(b_j)\le M+\frac{2}{j},
\]
using the cutoff $\min\{x,b_j\}$ in the second term. This proves
attainment.

For the odd-only assertion use the odd parts of the windows.
Corollary~\ref{interval} gives the lower bound. For the upper
bound, fix $k\ge3$ and choose $j\ge2k$ sufficiently large.
The lattice graph of Corollary~\ref{pure} in dimension $k$ with
$L=\lceil b_j^{1/(2k)}\rceil$ has order below $b_j$ and odd girth
at least $2L>b_j^{1/j}$. All its odd lengths belong to $W_j^*$.
Taking the disjoint union over $k$ gives an odd spectrum contained
in the prescribed union, which suffices by monotonicity.
\end{proof}

In particular, given \emph{any} such $h$, there is a countable
graph of infinite chromatic number in which both sums in
Corollary~\ref{prime}, truncated at $x$, tend to infinity but are
$o(h(x))$. Use the sum of the two weights. For each fixed $D$ the
weight of the odd part of $W_D(b)$ stays bounded by the estimates
in that corollary, while $h(\lceil b^{1/D}\rceil)\to\infty$.
Thus $B_D(b)\to0$ for each $D$.

\subsection{Several prescribed lengths in the same graph}

Let $\mathcal P$ be a nonempty family of nonempty finite subsets
of $\mathcal L$. Say that $G$ realises a pattern if some
$P\in\mathcal P$ is contained in $\Cyc(G)$. No disjointness
condition is imposed on the witnessing cycles. For singletons the
finite and infinite questions are equivalent by disjoint unions
and compactness. We prove the two criteria for general patterns.

\begin{proof}[Proof of Corollary~\ref{mixedpatterns}]
\leavevmode\phantomsection\label{pf:mixedpatterns}%
For (1) apply Theorem~\ref{weighted} to the increasing function
that is one on sets containing a pattern and zero otherwise.
Its extremal values are zero or one. Thus the limit is one precisely
when for some fixed $D$ the function is one on every sufficiently
large $W_D(b)$.

For (2), any graph of infinite chromatic number contains such a
union in its spectrum. Indeed, apply Lemma~\ref{sandwich} for each
$j$, choosing $b_j\ge\max\{4,j\}$. Conversely, any union displayed
in (2) is itself the spectrum of a countable graph of infinite
chromatic number by Corollary~\ref{spectrum}. For each fixed $D$ it
contains $W_D(b_j)$ for every $j\ge D$, since both lower endpoints
decrease as the parameter increases.
\end{proof}

For example, let the patterns be all pairs $\{a,t\}$ of integers
with $a\ge3$ and $t>\exp(a^2)$. Every graph of infinite chromatic
number realises such a pair since its cycle lengths are unbounded.
Yet for fixed $D$ every length in $W_D(b)$ is at least
$(\log b)/D$ for all large $b$. Thus for any such $a$ we have
$\exp(a^2)>b$ once $\log b>D^2$. No single such set contains a
pattern. Part (1) gives finite graphs of arbitrarily large chromatic
number realising none.

\section{Quantitative bounds and pairs of forbidden lengths}\label{sec:mixed}

Write $\alpha(G)$ for the maximum size of an independent set in $G$.
The list chromatic number, or choice number, is the least integer
$q$ such that from every assignment of lists of $q$ colours to the
vertices one can choose a proper colouring, using a colour from the
list at each vertex.

Let $S=(s_i)_{i\ge1}$ be a strictly increasing sequence of integers
with $s_1\ge3$, and let $E$ be the set of its even terms.
For arbitrary $S$, bounded list chromatic number of the avoiding
graphs is equivalent to bounded average degree. One direction is greedy
colouring. For the other, prune to minimum degree at least half the
average and apply Alon's lower bound for the choice number~\cite{Alon}.
For ordinary colouring, some restriction is essential. For instance,
by Liu and Montgomery \cite[Corollary~1.6]{LM}, the powers of three
bound the chromatic number but miss every bipartite graph.

\begin{proof}[Proof of Theorem~\ref{th:mixed}]
\leavevmode\phantomsection\label{pf:th:mixed}%
The equivalence of (1) and (2) follows from
Theorem~\ref{th:criteria}(1). Greedy colouring gives (2) $\Rightarrow$ (3).

To prove the converse, observe first that $E$ is infinite. Otherwise
$\log o\le Ke$ would bound all but finitely many odd terms of $S$.
If (1) fails, there are consecutive terms $a<b$ of $E$ with
$(\log b)/a\to\infty$. We use the same gap for the two conclusions
about avoiding graphs. Take $a$ larger than all exceptional odd terms.

No odd term of $S$ lies in $(\exp(Ka),b^{1/K})$. Such a term $o$
would have a partner $e$ with $a<K^{-1}\log o\le e\le o^K<b$.
Set $t=\lceil b^{1/K}\rceil$. For sufficiently large gaps we
have $a<t\le b$, so $u_t=a$. Every odd integer strictly below $t$
is strictly below $b^{1/K}$, hence $v_t\le\exp(Ka)$.
It follows that
\[
 \frac{\log t}{u_t+\log v_t}\ge
 \frac{\log b}{K(1+K)a}\longrightarrow\infty .
\]
Lemma~\ref{lem:cutoff} at $t$ now gives graphs avoiding $S$
whose girth exceeds $a$ and whose chromatic number tends to
infinity. This proves the contrapositive of (3) $\Rightarrow$ (1)
and the assertion about girth.

If we also have $e\ge o/K$, the entire interval $(Ka,b^{1/K})$
is disjoint from $S$. Indeed it contains no even term, and an odd
term there would again have a partner strictly between $a$ and $b$.
Put
\[
 a'=\lceil Ka\rceil,\qquad N=\lceil b^{1/K}\rceil-1,\qquad
 D=N^{1/a'}/4 .
\]
Since $(\log N)/a'\to\infty$, we have $D\to\infty$. The girth
estimate in Corollary~\ref{cor:chrom} gives a graph $H$ of order
at most $N$, girth greater than $a'$ and
$|H|/\alpha(H)\ge D/(10\log D)$. All its cycle lengths lie in
$(Ka,b^{1/K})$, so it avoids $S$. The ratio tends to infinity,
and $\chi(H)\ge |H|/\alpha(H)$.
\end{proof}

Under the stronger partner condition one can also test consecutive
terms of the full sequence. Condition (1) is equivalent to
$\sup_i(\log s_{i+1})/s_i<\infty$. Indeed, for consecutive terms
$s<t$ with $s$ at least the first even term, let $a$ be the last
even term at most $s$ and $b$ the next even term. Then $t\le b$,
so $(\log t)/s\le(\log b)/a$. Conversely, if (1) fails, take the
gaps above and let $s$ be the last term at most $Ka$, with successor
$t$. Since $(Ka,b^{1/K})$ is disjoint from $S$, we have $t\ge b^{1/K}$.
Hence $(\log t)/s\ge(\log b)/(K^2a)$, which is unbounded.

The case of consecutive pairs can be stated without a partner parameter.

\begin{proof}[Proof of Corollary~\ref{paired}]
\leavevmode\phantomsection\label{pf:paired}%
Each odd length has an even partner at distance one. Thus the
hypothesis of Theorem~\ref{th:mixed} holds, for instance with $K=2$,
and the conclusion is the stated equivalence. The argument also
allows a single unpaired initial term. It can create at most one
exceptional odd length or add a single even term at the beginning.
\end{proof}

\subsection{A bound for arbitrary sequences of integers}\label{sec:general}

Theorem~\ref{full} gives a bound independent of the order for a
fixed bound on the ratio in \eqref{mixedcondition}. We give an
additional estimate explicit in that ratio and the order.
Recall that $u_b,v_b$ are the last even and odd forbidden lengths
strictly below $b$, with defaults $2,3$ respectively. In this subsection put
\[
 A=\max_{4\le b\le n+1}\frac{\log b}{u_b+\log v_b},\qquad
 X_S(n)=\max\{\chi(G):1\le |G|\le n,\ \Cyc(G)\cap S=\varnothing\},
\]
where $b$ ranges over integers.

\begin{proof}[Proof of Theorem~\ref{th:arbitrary}]
\leavevmode\phantomsection\label{pf:th:arbitrary}%
Take an integer $b$ attaining $A$. Lemma~\ref{lem:cutoff} gives
an $S$-avoiding graph of chromatic number at least $cA$ and order
less than $b\le n+1$. This proves the lower bound.

\paragraph{Localising to a single level.}
Suppose a graph misses $C_v$ for an odd $v\ge5$. By the proof
of Lemma~\ref{forest}, each BFS level of depth $i<v/2$ contains no
cycle of length at least $v$ with a chord.

Suppose further that every nonempty subgraph of order at most $v$
has average degree at most $D$. For any nonempty subgraph $Q$ of the
level, apply the chorded cycle estimate in Lemma~\ref{lem:local}(1).
Its local density parameter is at most $D/2$, since the parameter
counts edges per vertex. Thus $e(Q)\le 2D|Q|$. Every such $Q$ has a
vertex of degree at most $4D$, so each level is colourable with at
most $\lfloor4D\rfloor+1$ colours.

\paragraph{Using the even lengths.}
Fix an integer $R\ge2$. Let $b_0$ be the first forbidden odd length
greater than $2R$ and at most $n$, or $n+1$ if none exists.
For $4\le b\le b_0$ we have
\begin{equation}\label{eq:truncatedmixed}
           \log b\le A(u_b+\log(2R)).
\end{equation}
Choose a fixed even $h\ge\max\{12,B\}$, where $B$ and $C_0$ are
the constants in Theorem~\ref{th:seq}. If $b_0<h$, every nonempty
graph of order at most $b_0$ has average degree less than $h$.
Suppose now that $b_0\ge h$. Take all forbidden even lengths in
$[h,b_0)$ and append every even integer strictly greater than $b_0$.
The first term is at least $h$, even if the interval contributes
no term. Every $S$-avoiding graph of order at most $b_0$ avoids
this list. Its first term is at most $4\exp(Ah)(2R)^A$. Indeed, apply
\eqref{eq:truncatedmixed} at the first retained term if there is one,
and otherwise at $b_0$, where $u_{b_0}<h$.
For a retained term $a$ and its successor $a'$ in the list,
\[
 \log a'\le\log4+A(a+\log(2R)).
\]
Use \eqref{eq:truncatedmixed} at $a'$ if retained, and at $b_0$
if $a'$ is the first appended term. The growth parameter can therefore
be taken to be $1+A+A\log(2R)/h$, including the appended tail.
Applying Theorem~\ref{th:seq} in this case and including the
elementary bound when $b_0<h$, we obtain $d(G)\le D$ for every
nonempty $S$-avoiding graph $G$ of order at most $b_0$, where
\[
 D=\max\{h,\,4C_0\exp(Ah)(2R)^A,\,
      \exp(B(1+A+A\log(2R)/h))\}\le C_2(C_2R)^A .
\]
If $b_0=n+1$, this bound applies to every subgraph of the given graph,
so greedy colouring suffices. Otherwise apply the level argument with
$v=b_0>2R$. Alternating two palettes on the levels up to $R$ gives
the claimed ball bound, since an edge joins levels differing by at most one.

\paragraph{From balls to the whole graph.}
Take $k=\lceil\log n\rceil$ and $R=2k\lceil n^{1/k}\rceil\le6k$.
If the graph has order $n'\le n$, then
$2k\lceil(n')^{1/k}\rceil\le R$. Every subgraph of radius at most
$R$ measured in the ambient graph lies in one of the balls just
considered, hence is $q$-colourable for $q=\lceil C(CR)^A\rceil$.
By Kierstead, Szemer\'edi and Trotter~\cite[Theorem~1]{KST}, the
whole graph has chromatic number at most $k(q-1)+1$. Enlarging the
absolute constant gives the result.
\end{proof}

\subsection{Sparse tests for the interval condition}\label{sec:reduction}

Fix any set $E$ of even lengths at least four, possibly empty.
For a set $O$ of odd lengths at least three put
\[
 A(E,O)=\sup_{b\ge4}\frac{\log b}{u_b+\log v_b},
\]
where $b$ ranges over integers and $u_b,v_b$ are computed from
$E,O$, respectively.
Corollary~\ref{joint} already gives the interval in part~(3) of
Theorem~\ref{th:reduction}. We now prove the equivalences independently
of the sufficiency argument for the mixed criterion.

\begin{proof}[Proof of Theorem~\ref{th:reduction}]
\leavevmode\phantomsection\label{pf:th:reduction}%
Clearly (2) implies (1), which implies (4). To deduce (2) from (3),
take $K\ge2D$ integral. If the interval in (3) occurs in a graph
avoiding $E\cup O$, then $v_b<b^{1/K}$, since even the default
$3$ is less than $\exp(u_b)<b^{1/K}$. Consequently
$\log b\le D(u_b+\log v_b)<(2D/K)\log b$, a contradiction.

\paragraph{Thinning the odd lengths.}
We show that (4) implies (1). Given $A(E,O)\le D$ with $D\ge1$,
discard every $o\in O$ having an even partner in $E$ between
$(\log o)/M$ and $o^M$, inclusive. From the remaining set keep its
least element, if any, and after keeping $w$ take the least element
strictly greater than $w^M$, stopping if none exists. Write $O'$ for
the retained set. Every undiscarded $o$ has a retained $w\le o$ with
$o\le w^M$. We claim
\[
                         A(E,O')\le 2DM^2.
\]
Only integers $b$ with $\log b>2DM^2u_b$ need attention.
Put $t=\lceil b^{1/M}\rceil$. Then $4\le t\le b$ and
\[
 \log v_t\ge(\log t)/D-u_t
       >(\log t)/(2D)>M u_b .
\]
In particular $o=v_t$ is an actual member of $O$. Integrality and
$o<\lceil b^{1/M}\rceil$ give $o<b^{1/M}$. Thus $o^M<b$, and every
member of $E$ at most $o^M$ is at most
$u_b<(\log o)/M$. Thus $o$ was not discarded. The corresponding
$w\in O'$ is less than $b$ and satisfies
$\log w\ge(\log o)/M>(\log b)/(2DM^2)$, as required.
Every graph avoiding $E\cup O$ avoids $E\cup O'$, proving (1).

\paragraph{One forbidden set for an entire sequence of graphs.}
Suppose (3) fails for some $K$. There are finite graphs of arbitrarily large
chromatic number avoiding $E$ and missing an odd length in
$[b^{1/K},b)$ for every $b$ with $\log b>K u_b$. Both properties
pass to subgraphs. By Steiner's odd-girth theorem
\cite[Theorem~1.3]{Ste}, for every fixed odd $g\ge5$ and every
positive integer $k$, a graph of sufficiently large chromatic number
has a subgraph of odd girth at least $g$ and chromatic number at
least $k$. Indeed, fix the auxiliary parameter in that theorem to
be one and, if necessary, increase the requested $k$ to an integer
above its threshold for this $g$.

Start with $m_0=3$. Given $m_{i-1}$, use this theorem with
$g=m_{i-1}+2$ to obtain a graph $H_i$ with both properties,
$\go(H_i)>m_{i-1}$ and $\chi(H_i)\ge i+3$.
Choose an odd $m_i>\max\{m_{i-1},|H_i|\}$. Include $3$ in $O$ and
on each interval $(m_{i-1},m_i]$ include precisely the odd lengths
missing from $H_i$. In particular every $m_i$ belongs to $O$.
Each $H_i$ avoids the entire set $E\cup O$, by its odd girth for
earlier intervals and its order for later ones.

For $m_{i-1}<b\le m_i$ with $\log b>K u_b$, let $o$ be an odd length
missing from $H_i$ in $[b^{1/K},b)$. If $o>m_{i-1}$ then $o\in O$.
Otherwise $m_{i-1}\in O$ is itself in that interval. In either case
$v_b\ge b^{1/K}$. For all other $b$ we have $\log b\le K u_b$.
Hence $A(E,O)\le K$, contradicting (1). This proves (1) implies (3).
\end{proof}

\clearpage
\part{Tur\'an numbers of growing even cycles}\label{part:turan}
\section{A single forbidden even length}\label{sec:turanintro}

Theorem~\ref{th:gaps} with $S=\{2k\}$ gives the order of the
transition in Theorem~\ref{cor:turan}, with an unspecified constant
in place of $2$ in the exponent. We give a direct proof of the
upper bound with exponent $2/k$ and extend the analysis to
bipartite graphs with unequal part sizes.

The even cycle theorem of Bondy and
Simonovits~\cite{BS} gives $\ex(n,C_{2k})=O(kn^{1+1/k})$. Following
work of Verstra\"ete~\cite{V}, Pikhurko \cite[Theorem~1.1]{Pik} proved
that for every $k\ge2$ and $n\ge1$,
\[
             \ex(n,C_{2k})\le (k-1)n^{1+1/k}+16(k-1)n.
\]
For fixed $k$, Bukh and Jiang~\cite{BJ} reduced the dependence of the
leading coefficient on $k$ to $O(\sqrt{k}\log k)$. Zhiyang He~\cite{He} obtained
$(16\sqrt{5k\log k}+o(1))n^{1+1/k}$, with the hypothesis
$n\ge(20k)^{4k^3+2k^2}$ in his explicit bound. A recent preprint of
Korsky \cite[Theorem~1.2]{K} gives
$\frac12\sqrt{k-1}\,n^{1+1/k}+O_k(n)$ for fixed $k\ge17$.
For growing $k$, the restriction on $n$ and the dependence of the error
term on $k$ become important.

For $2\le k\le n/2$, comparison with the disjoint union of
cliques gives the correct order $\Theta(kn)$ as soon as $k\ge\log n$
by Pikhurko's bound. Recall that $f_0(x)=\thresh$ for $x>\mathrm e$.
If $k\sim D f_0(n)$ for any fixed $D>0$, the factor $n^{1/k}$ in
that bound is still $(\log n)^{1/D+o(1)}$. We show that this factor
can be removed altogether for sufficiently large $D$.

Theorem~\ref{cor:turan} locates this transition to within
an absolute factor in $k$. The implicit constants in $\Theta$
are absolute. Only the lower threshold for $n$ depends on
$\varepsilon$. The assertion about the lower range means that
\[
 \lim_{n\to\infty}\ \min_{2\le k\le f_0(n)}
                    \frac{\ex(n,C_{2k})}{kn}=\infty .
\]
The proof gives a lower bound of order $\sqrt{\log\log n}$ for this
minimum. The sufficient condition $k\log k\ge2\log n$ for the
linear upper bound follows directly from $n^{2/k}\le k$ in that
range. The theorem leaves a constant-factor gap in the threshold.
For fixed $k$ the classical estimates give a better exponent of $n$
in the upper bound.

\paragraph{Unequal part sizes.}
For integers $2\le k\le m\le n$ let $z(m,n,C_{2k})$ be the maximum
number of edges in a bipartite graph with parts of sizes $m,n$
and no $C_{2k}$. In this notation $n$ is the size of the larger
part. The graph $K_{k-1,n}$ together with isolated vertices gives
$z(m,n,C_{2k})\ge(k-1)n$. The scale at which this bound gives
the right order depends on the ratio of the part sizes.
Put $\rho=n/m$ and, for $n>e$, let
\[
 h(m,n)=\frac{\log n}{\log(\rho\log n)} .
\]

\begin{theorem}\label{th:rect}
There are absolute constants $c,C>0$ such that for
$2\le k\le m\le n$ and $\rho=n/m$,
\[
 \begin{aligned}
 c\max\left\{1,\left(\frac{n^{1/k}}{k\rho}\right)^{k/(2k-1)}\right\}
 &\le \frac{z(m,n,C_{2k})}{kn}\\
 &\le C\max\left\{1,\min\left\{\frac{n^{2/k}}{k},
                              \frac{n^{1/k}}{\sqrt{\rho}}\right\}\right\}.
 \end{aligned}
\]
For every fixed $\varepsilon>0$ and all sufficiently large $n$
depending on $\varepsilon$, uniformly in $m$ and $k$ in this range,
\[
 \begin{aligned}
  k\ge (4+\varepsilon)h(m,n)&\quad\Longrightarrow\quad z(m,n,C_{2k})=\Theta(kn),\\
  k\le h(m,n)&\quad\Longrightarrow\quad
     \frac{z(m,n,C_{2k})}{kn}\ge c\sqrt{\log(\rho\log n)} .
 \end{aligned}
\]
\end{theorem}

When $m=n$ the scale is exactly $f_0(n)$. If
$n/m\sim\exp(\sqrt{\log n})$, the scale is asymptotic to
$\sqrt{\log n}$. The second implication applies to integers
$2\le k\le\min\{m,h(m,n)\}$. This range can be empty when the two
parts have very different sizes.

The two upper bounds inside the minimum come from
Theorem~\ref{cor:turan} and the bipartite bound of Naor and
Verstra\"ete~\cite[Corollary~2]{NV}, respectively. For instance,
either $k\log k\ge2\log n$ or $k\log\rho\ge2\log n$ suffices
for the linear bound. Multiplying the first term by the square of
the second also gives the single estimate
\[
 \frac{z(m,n,C_{2k})}{kn}
 \le C\max\left\{1,\left(\frac{n^{4/k}}{k\rho}\right)^{1/3}\right\}.
\]
This displays the same product $k\rho$ as in the lower bound.
The colouring in Lemma~\ref{lem:duplication} underlies the lower
bounds for both the ordinary and the bipartite extremal numbers.

\paragraph{The proof.}
A maximum cut reduces the upper bound to the following assertion.
A bipartite graph of sufficiently large average degree $D$ contains
$C_s$ whenever $s\ge4$ is even, $D\ge C_{\ast}s$ and its order is
at most $(D/10^4)^{s/4}$. Here $C_{\ast}$ is an absolute constant.
The order bound enters the argument twice.

First, we discard edges for which we cannot find suitable alternative
paths between their ends. There are two requirements. A cycle of
length four allows us to increase the length of a path by two. A
longer cycle, contained in a subgraph of bounded diameter, allows
a much larger increase at the cost of the same separation between
successive replacements. For each requirement the discarded edges
have density $O(\sqrt s)$ on at most $s$ vertices. The factor
$n^{2/s}$ in \eqref{eq:local} is at most $\sqrt D$, so the total
loss in average degree is $O(\sqrt{sD})$.

Second, we partition the remaining edges into $s$-classes. If $C_s$
is absent, the two kinds of replacements force each class to have
small diameter. A maximum degree bound then gives a bound on the
order of the class and hence, by \eqref{eq:local}, on its degeneracy.
We count the edges of all classes together using breadth-first trees.
The extra term in this count has order $n^{4/s}$ per vertex, which
explains the exponent $2/k$ when $s=2k$.

\section{Short and long detours}\label{sec:local}

Throughout this section and Section~\ref{sec:finish} put
\[
                   p=2\lfloor s^{1/4}\rfloor,\qquad b_0=256(8+1)=2304.
\]
We use diameter measured in the subgraph under consideration.
In particular, a bound on that diameter supplies paths that stay
in the subgraph even when vertices outside it are forbidden.

\begin{lemma}\label{lem:longcycles}
Let $Q$ be a bipartite graph on $v$ vertices, where $1\le v\le s$
and $s\ge4$. If $e(Q)>16\sqrt{s}\,v$, then $Q$ has a connected
subgraph $T$ with at least one edge and diameter at most eight
such that every edge of $T$ lies on a cycle in $T$ of length
between $p+2$ and $2p+6$.
\end{lemma}

\begin{proof}
We use the counting estimate \eqref{eq:weightedlayers}, which
requires no forbidden-cycle hypothesis. Take unit weights, $h=4$
and $a=2p$. If the hypothesis on all consecutive level pairs
in that estimate held, then
\[
                   e(Q)\le 4p(1+v^{1/4})v\le16\sqrt{s}\,v .
\]
Thus in some subgraph of $Q$, for some root and some $0\le i<4$,
the number of edges between BFS levels $L_i$ and $L_{i+1}$ exceeds
$2p(|L_i|+|L_{i+1}|)$. The first level pair is a star, so $i\ge1$.
Fix a BFS tree in this component before making any further deletions.

In the graph between these levels, successively delete vertices of
current degree at most $2p$. If all vertices were deleted, the
number of edges removed would be at most $2p(|L_i|+|L_{i+1}|)$.
From a remaining vertex of $L_i$ we can therefore grow a simple
path $P$ of length $2p$, extending at each step to an unused
neighbour. Let $x_0,\ldots,x_p$ be its vertices in $L_i$, in order.
The distance along $P$ from $x_j$ to $x_{j'}$ is $2|j-j'|$.

Take the minimal subtree $S$ of the fixed BFS tree containing all
the $x_j$. They lie at the same depth, so they are precisely the
leaves of $S$. All its other vertices lie at depth less than $i$.
Consequently $S$ meets $P$ exactly in the $x_j$, and the tree path
between any two of them has length between two and $2i\le6$ and
is internally disjoint from $P$. The tree has diameter at most six.
Every vertex of $P$ outside $S$ is adjacent on $P$ to a leaf of $S$.
Hence $T=S\cup P$ has diameter at most eight.

The union of $P$ and the tree path from $x_p$ to $x_0$ gives the
required cycle for each edge of $P$. For an edge of $S$, delete it
from the tree and consider the two components. Each contains a leaf
of $S$ by minimality. If $x_0$ and $x_p$ are separated, the same
cycle works. Otherwise choose a leaf $x_j$ in the other component
and take the farther of $x_0,x_p$ along $P$ from $x_j$. Their
distance on $P$ is at least $p$. The corresponding subpath of $P$
and the tree path joining its ends form a simple cycle through the
chosen tree edge. Its length lies in $[p+2,2p+6]$, as required.
\end{proof}

We will use the following consequence of Naor and
Verstra\"ete~\cite[Corollary~2]{NV}. For integers $h\ge2$ and $1\le u\le v$,
\begin{equation}\label{eq:rectangular}
 z(u,v,C_{2h})\le 2h\left(2v+\sqrt{uv}\,v^{1/h}\right).
\end{equation}
Here we allow $u<h$, when the inequality follows from the trivial
bound $uv$. Otherwise their bound is $(2h-3)(u+v+\Psi)$, where
$\Psi=(uv)^{(h+1)/(2h)}$ for odd $h$ and
$\Psi=u^{1/2+1/h}v^{1/2}$ for even $h$. In both cases
$\Psi\le\sqrt{uv}\,v^{1/h}$. We shall use this estimate with
$h=s/2$ and with $h=2$.

\begin{lemma}\label{lem:cut}
There are absolute constants $D_0,C_{\ast}$ with the following
property. Let $G$ be a bipartite $C_s$-free graph of order $n$ and
average degree $D$, where $s\ge4$ is even and
\begin{equation}\label{eq:sizehyp}
 D\ge D_0,\qquad D\ge C_{\ast}s,\qquad n\le(D/10^4)^{s/4}.
\end{equation}
Then $D\le1024s^2$ and $G$ has a spanning subgraph $H$ with
\[
                   e(H)\ge Dn/8,\qquad \Delta(H)\le D^2.
\]
For every $uv\in E(H)$ and every $X\subseteq V(H)\setminus\{u,v\}$
with $|X|\le b_0$, the graph $H-X$ contains both of the following.
\begin{enumerate}
\item A cycle of length four through $uv$.
\item A connected subgraph of diameter at most eight containing
a cycle through $uv$ of length between $p+2$ and $2p+6$.
\end{enumerate}
\end{lemma}

\begin{proof}
Take $D_0\ge10^4$. We have $n^{2/s}\le\sqrt D$ and $D_s(G)\le s$.
By \eqref{eq:local},
\[
                  D\le16(1+n^{2/s})s\le32\sqrt D\,s .
\]
This gives the asserted bound on $D$. In particular, by increasing
$D_0$ we can require $s$ to exceed any fixed absolute constant.

\paragraph{Vertices of high degree.}
Fewer than $n/D$ vertices have degree greater than $D^2$, by
summing the degrees. Take the $u$ such vertices in one side of
the bipartition. If $u>0$, pad the opposite side with isolated
vertices to size $n$. The number of edges incident with these
$u$ vertices is at most
\[
 s\big(2n+\sqrt{un}\,n^{2/s}\big)
       \le sn\big(2+D^{-1/2}n^{2/s}\big)\le3sn
\]
by \eqref{eq:rectangular}. Discard the edges incident with the
high-degree vertices on either side. This leaves at least
$Dn/2-6sn\ge Dn/4$ edges for $C_{\ast}\ge24$.

\paragraph{Enforcing the two requirements simultaneously.}
Apply Lemma~\ref{peel} to the spanning graph left after the
high-degree edges have been discarded. Use $b=b_0$ and two
families with $n_1=n_2=s$. Take all four-cycles for the first
family. For the second take all connected subgraphs $T$ with
at least one edge and diameter at most eight in which every edge
lies on a cycle in $T$ of length between $p+2$ and $2p+6$.

To check the hypotheses consider a subgraph on $v$ vertices,
$1\le v\le s$. If it contains no four-cycle, padding both sides
to size $v$ and applying \eqref{eq:rectangular} at $h=2$ gives
at most $4(2v+v^{3/2})\le12\sqrt{s}\,v$ edges. If it contains
no member of the second family, Lemma~\ref{lem:longcycles}
gives at most $16\sqrt{s}\,v$ edges. We can therefore use
$M_1=M_2=32\sqrt{s}$.

Write $\alpha=1/(2b_0)$ for the sampling probability in
Lemma~\ref{peel}. Since $(1-\alpha)^{b_0}\ge1/2$, the two
discarded graphs satisfy
\begin{equation}\label{eq:discarddensity}
 D_s(J_i)\le\frac{16\sqrt{s}}{\alpha(1-\alpha)^{b_0}}
          \le A\sqrt{s}\qquad (i=1,2),\qquad A=32/\alpha .
\end{equation}
The retained graph satisfies both requirements. In the second
family it matters that \emph{every} edge of $T$ lies on a cycle of
the prescribed length range in $T$. The lemma supplies a copy of
$T$ through the given edge, which could be one of the tree edges
in the construction of Lemma~\ref{lem:longcycles}.

Both $J_i$ are bipartite and $C_s$-free. Applying \eqref{eq:local}
separately gives
\[
             d(J_i)\le16(1+n^{2/s})A\sqrt{s}
                     \le32A\sqrt{Ds}\le D/16
\]
if $C_{\ast}\ge(512A)^2$. Thus the two graphs together account
for at most $Dn/16$ edges. The spanning graph $H$ at termination
has at least $Dn/4-Dn/16\ge Dn/8$ edges, retains the degree bound
and satisfies both requirements.
\end{proof}

\section{Counting edges in short-cycle classes}\label{sec:classes}

A vertex may belong to many classes. To count edges we orient each
class separately and distribute one unit of weight per vertex
over targets according to their distances. For a fixed target,
each oriented edge with a nearby tail can be counted at its tail or at its head. The first step towards
the target determines which endpoint to use.

\begin{lemma}\label{lem:classcount}
Let $F$ be a graph on $m\ge1$ vertices, and let $r\ge1$ and $d\ge0$
be integers. Suppose that the edges of $F$ are partitioned into
parts $B$, each viewed as a graph on its endpoints. If every cycle
of length at most $2r$ lies in a single part and each part is
$d$-degenerate, then
\[
                    e(F)\le 2m\big(d+(2m)^{2/r}\big).
\]
\end{lemma}

\begin{proof}
In each part repeatedly remove a vertex of degree at most $d$,
orienting its remaining incident edges outwards. This is possible
by degeneracy. Thus at each vertex there are at most $d$ outgoing
edges in any one part.

For each target $t$ choose a BFS tree of its component rooted at
$t$. For this target all vertices use the same tree, irrespective
of the part under consideration. Put $q=(2m)^{-1/r}$ and define
\[
 S_v=\sum_{t\in V(F)}q^{\dist_F(v,t)},\qquad
 \pi_v(t)=\frac{q^{\dist_F(v,t)}}{S_v},
\]
where $q^\infty=0$. We have $S_v\ge1$ from the term $t=v$.
For each directed edge $u\to v$ and each target $t$ with
$\dist_F(u,t)<r$, we assign weight $\pi_u(t)$ to one end of
the edge. Every edge contributes total weight at least
\begin{equation}\label{eq:firststep}
             \sum_{t:\,\dist_F(u,t)<r}\pi_u(t)
                    \ge1-mq^r=\tfrac12 .
\end{equation}
Indeed, the targets at distance at least $r$ have combined
weight at most $mq^r/S_u$.

Fix a target $t$ and consider an edge $u\to v$ of part $B$ that
contributes to this target. If $u\ne t$ and the parent edge of
$u$ towards $t$ belongs to $B$, assign the weight to $u$.
All weights assigned to a vertex $u$ as a tail for this target
then come from a single part, namely the part containing its
parent edge. Their sum is at most $d\pi_u(t)$.

In every other case assign the weight to $v$. We claim that
then $u$ is the parent of $v$. This is immediate if $u=t$.
Otherwise the parent edge of $u$ lies outside $B$, so the
parent of $u$ cannot be $v$. If $uv$ is a tree edge this proves
the claim. If it is not, neither endpoint is an ancestor of the
other, since the depths of adjacent vertices differ by at most
one. Thus the tree path from $u$ to $v$ begins with the parent
edge of $u$. Together with $uv$ this path forms a cycle of length
at most
\[
                \dist_F(u,t)+\dist_F(v,t)+1\le(r-1)+r+1=2r.
\]
It uses both $uv$ and an edge outside $B$, a contradiction.

For this target a vertex $v$ can therefore receive weight as
a head only from its unique parent $u$. Since
$\dist_F(v,t)=\dist_F(u,t)+1$ and $S_u\ge qS_v$ by the triangle
inequality applied term by term, we have
\[
               \pi_v(t)=q\frac{S_u}{S_v}\pi_u(t)\ge q^2\pi_u(t).
\]
Thus the weight assigned to $v$ as a head is at most
$q^{-2}\pi_v(t)$. These bounds include the root, which has no
parent, and vertices outside the component, which receive no
weight for this target.

Combining the two bounds and summing over all targets, each
vertex $v$ receives at most
$(d+q^{-2})\sum_t\pi_v(t)=d+q^{-2}$. By \eqref{eq:firststep}
we obtain $e(F)/2\le m(d+q^{-2})$, as desired.
\end{proof}

\section{Finding the prescribed cycle}\label{sec:finish}

Recall that the $s$-classes are the equivalence classes of edges
generated by putting two edges together whenever they lie on a
common cycle of length at most $s$. Each class is viewed as a graph
on the endpoints of its edges. We show that under the two detour
conditions each such graph has small diameter. In the proof we
use the diameter bound on the subgraph containing a long cycle.
The distance needed to separate replacements along an arm is
therefore independent of the length gained by a replacement.

\begin{lemma}\label{lem:pad}
Let $s$ be sufficiently large and even. Let $H$ be a bipartite
$C_s$-free graph satisfying (1) and (2) of Lemma~\ref{lem:cut}
for every edge and every allowed set $X$. Then each $s$-class of
$H$ has diameter at most $a=\lceil s^{7/8}\rceil$, measured
within the class.
\end{lemma}

\begin{proof}
First we exclude a shortest cycle $C$ through two specified
distinct edges $e,f$ whose length $c$ satisfies $a\le c\le s$.
Suppose that such a cycle exists and put
\[
                        R=\lfloor s^{7/8}/3\rfloor .
\]
One arm of $C-\{e,f\}$ has length at least $(c-2)/2\ge R$.
For large $s$ we have $R\ge10^4\cdot8^2$. Apply the \hyperref[par:armcontacts]{claim on first contacts}
in Section~\ref{sec:geometry} with $r=8$
and no special edges. In the notation of that claim we obtain
an arm $A=a_0\ldots a_m$ and at least $R/4$ edges
$uv=a_i a_{i+1}$ of $A[0,R]$ for which
$W=V(C)\setminus\{u,v\}$ satisfies \eqref{eq:contact} in $H$.

\paragraph{Avoiding the rest of the cycle.}
For each such edge take
\[
                     X=\fc_H(u,W,8).
\]
This set misses $u,v$ and has size at most $256(8+1)=b_0$.
In $H-X$ choose the four-cycle from (1) and the connected
subgraph from (2), with its specified cycle. Both chosen
subgraphs contain $u$ and have diameter at most eight.
Neither meets $W$. Indeed, a path of length at most eight from
$u$ to a vertex of $W$ within either subgraph would have a first
vertex of $W$, which by definition belongs to $X$. Consequently
each subgraph meets $C$ exactly at $u,v$.

Write $B$ for the other arm. All vertices in the two subgraphs
at index $i$ are at distance at most eight from $a_i$ in
$H-V(B)$. Since $A$ is a geodesic there, subgraphs from indices
$i,j$ with $|i-j|\ge17$ are disjoint. Otherwise $a_i$ and $a_j$
could be joined in $H-V(B)$ in at most sixteen steps. Take the
least available index and discard it and the next sixteen
positions, repeating until none remain. Each selection accounts
for at most seventeen available indices. We obtain $M\ge R/68$
indices, in increasing order, with the stated separation.

\paragraph{All even increases from zero.}
At each selected edge we may keep the edge or replace it by
the rest of either chosen cycle. These choices can be made
independently, since the replacement interiors miss $C$ and
different positions use disjoint subgraphs. The two alternatives
at one position may intersect, as only one will be used. A
replacement using a cycle of length $\ell$ increases the length
by $\ell-2$. Thus the four-cycle gives an increase of two, and
the longer cycle gives an even increase in $[p,2p+4]$.

For large $s$ we have $M>p+2$. Use the first $p+2$ positions
only for increases of zero or two. This gives every even integer
from zero to $2p+4$. At each later position allow zero or the
increase $b$ from the longer cycle. If all even increases from
zero to $w$ are available, then $w\ge2p+4\ge b$, so these
increases together with their translates by $b$ give all even
integers from zero to $w+b$. At the end the upper endpoint is
at least
\[
                 2p+4+(R/68-p-2)p>s
\]
for all sufficiently large $s$, since $R$ has order $s^{7/8}$
and $p$ has order $s^{1/4}$. In particular we can realize the
even increase $s-c$. The resulting cycle is simple and has
length $s$, a contradiction.

\paragraph{From pairs of edges to a whole class.}
Relate two edges of $H$ if they coincide or lie on a common cycle
of length less than $a$. This relation is transitive. Indeed, for
three distinct edges $e,g,f$ with $e$ related to $g$ and $g$ to
$f$, the \hyperref[par:chain]{two-edge argument} of
Section~\ref{sec:geometry} gives
\[
 \ell_H(e,f)\le\ell_H(e,g)+\ell_H(g,f)-2<2a\le s
\]
for all sufficiently large $s$. The exclusion just proved forces
$\ell_H(e,f)<a$. Cases of repeated edges are immediate.

The equivalence classes are exactly the $s$-classes. Every pair
on a cycle of length at most $s$ is related by the same exclusion,
and conversely each defining cycle of the relation has length
less than $a\le s$. Thus any two distinct edges of an $s$-class
lie on a common cycle of length less than $a$.
All its edges belong to their $s$-class. Any two nonadjacent
vertices of the class are incident with distinct edges of the
class, so the shorter arc of such a cycle joins them within the
class in fewer than $a/2$ steps. Adjacent vertices are at
distance one, which also covers a single-edge class.
\end{proof}

\begin{proposition}\label{prop:upper}
There are absolute constants $C_{\ast}$ and $D_0$ such that
every bipartite graph of order $n$ and average degree $D$
satisfying \eqref{eq:sizehyp} for an even integer $s\ge4$
contains $C_s$.
\end{proposition}

\begin{proof}
\leavevmode\phantomsection\label{pf:upper}%
Take $C_{\ast}$ at least $10^6$ and at least the constant in
Lemma~\ref{lem:cut}. Suppose that $C_s$ is absent. That lemma
gives the graph $H$ and $D\le1024s^2$. We may therefore take
$D_0$ large enough to ensure that $s$ satisfies all the absolute
lower bounds used below, including the one in Lemma~\ref{lem:pad}.

Each $s$-class $B$ has diameter at most $a=\lceil s^{7/8}\rceil$
and maximum degree at most $D^2$. Counting vertices from any
one vertex of $B$ gives
\[
              |B|\le\sum_{j=0}^{a}D^{2j}\le(2D^2)^a\le\mathrm e^s.
\]
The last inequality holds uniformly since
$a\log(2D^2)=O(s^{7/8}\log s)=o(s)$. Every subgraph $J$ of
$B$ with at least one vertex is bipartite and $C_s$-free.
By \eqref{eq:local} and $D_s(J)\le s$,
\[
               d(J)\le16(1+|J|^{2/s})s\le16(1+\mathrm e^2)s<140s .
\]
In particular every such $J$ has a vertex of degree at most
$140s$, so $B$ is $140s$-degenerate.

Every cycle of $H$ of length at most $s$ lies in one $s$-class.
Apply Lemma~\ref{lem:classcount} with $m=n$ and $r=s/2$.
Since $n^{4/s}\le D/10^4$ and $2^{4/s}\le2$, we get
\[
 \frac{Dn}{8}\le e(H)
       \le2n\big(140s+(2n)^{4/s}\big)
       \le2n\big(140s+2D/10^4\big)<\frac{Dn}{8}.
\]
The strict inequality follows from $D\ge10^6s$. This contradiction
proves the proposition.
\end{proof}

\section{The two transition scales}\label{sec:transitions}

\begin{lemma}\label{lem:lowerrect}
For $2\le k\le m\le n$ and $\rho=n/m$,
\[
  z(m,n,C_{2k})\ge
  ckn\max\left\{1,\left(\frac{n}{(k\rho)^k}\right)^{1/(2k-1)}\right\}
\]
for an absolute constant $c>0$.
\end{lemma}
\begin{proof}
The graph $K_{k-1,n}$ with isolated vertices added on the smaller
side gives $(k-1)n\ge kn/2$ edges. For the second bound use
Lemma~\ref{lem:duplication} with $a=m$, $u=n$ and $h=k$. Put
$b=\lceil n/(k-1)\rceil\le 4n/k$ and $\theta=(k-1)/(2k-1)$.
There are at most $\lceil 3(mb)^\theta\rceil\le4(mb)^\theta$
colours, and every colour class avoids $C_{2k}$. The largest has
at least
\[
 \frac{mn}{4(mb)^\theta}
 \ \ge\ \frac18(mn)^{1-\theta}k^\theta
 \ =\ \frac{kn}{8}
        \left(\frac{n}{(k\rho)^k}\right)^{1/(2k-1)}
\]
edges. Here we used $4^\theta\le2$ and $m=n/\rho$. The same
argument covers $k=2$.
\end{proof}

\begin{proof}[Proof of Theorem~\ref{cor:turan}]
\leavevmode\phantomsection\label{pf:turan}%
For an $n$-vertex $C_{2k}$-free graph with an edge, take a maximum
cut, of average degree $D$ on the original $n$ vertices. If the original
graph has $E$ edges, then $D\ge E/n$. With $s=2k\ge4$,
Proposition~\ref{prop:upper} implies
\[
 D\le\max\{D_0,C_{\ast}s,10^4 n^{4/s}\}
    =\max\{D_0,2C_{\ast}k,10^4 n^{2/k}\}
\]
for an absolute $D_0$. The factor $10^4$ comes from the order
hypothesis in Proposition~\ref{prop:upper} and is absorbed in
the absolute constant $C$. This proves the upper bound,
including the case of bounded $k$.

For the lower bound apply Lemma~\ref{lem:lowerrect} with
$a=\lfloor n/2\rfloor$ and $b=\lceil n/2\rceil$ as the two part
sizes. Here $k\le a$, $b\ge n/2$ and $\rho=b/a\le2$. Consequently
\[
 \left(\frac{b}{(k\rho)^k}\right)^{1/(2k-1)}
 \ge 2^{-(k+1)/(2k-1)}\left(\frac{n}{k^k}\right)^{1/(2k-1)}
 \ge\frac12\left(\frac{n}{k^k}\right)^{1/(2k-1)} .
\]
Since $\ex(n,C_{2k})\ge z(a,b,C_{2k})$, the asserted lower bound
follows after adjusting the absolute constant.

Fix $\varepsilon>0$. If $k\ge(2+\varepsilon)f_0(n)$, then
\[
 n^{2/k}\le (\log n)^{2/(2+\varepsilon)}
             =o(\log n/\log\log n)
\]
as $n$ tends to infinity. Hence $n^{2/k}\le k$ throughout this
range for all sufficiently large $n$.
For $k\le f_0(n)$, one has $n^{1/k}/k\ge\log\log n$.
Raising this to the power $k/(2k-1)$ gives a factor at least
$\sqrt{\log\log n}$. This determines the order of the threshold,
leaving a constant-factor gap.
\end{proof}

\begin{proof}[Proof of Theorem~\ref{th:rect}]
\leavevmode\phantomsection\label{pf:rect}%
Put $t=k\rho$ and $Z=z(m,n,C_{2k})/(kn)$. Lemma~\ref{lem:lowerrect}
gives the lower bound, since
\[
 \left(\frac{n}{t^k}\right)^{1/(2k-1)}
 =\left(\frac{n^{1/k}}{t}\right)^{k/(2k-1)} .
\]

For the upper bound add $n-m$ isolated vertices. The resulting
$C_{2k}$-free graph has order $2n$, so Theorem~\ref{cor:turan} gives
\[
 Z\le C_1\max\{1,X\},\qquad X=n^{2/k}/k .
\]
Here $k\le m\le n$, as required for the graph of order $2n$.
The factor $2^{2/k}\le2$ is absorbed in the absolute constant.
On the original bipartite graph \eqref{eq:rectangular} gives
\[
 Z\le C_2\max\{1,Y\},\qquad Y=n^{1/k}/\sqrt{\rho}.
\]
With $C=\max\{C_1,C_2\}$, taking the better bound gives
\[
 Z\le C\max\{1,\min\{X,Y\}\}.
\]
In particular, if $X\le1$ or $Y\le1$, then $Z\le C$. To put the
two sides of the theorem in the same variables, observe that
\[
                \min\{X,Y\}^3\le XY^2=\frac{n^{4/k}}{t}.
\]
This proves the additional estimate following Theorem~\ref{th:rect}.

Put $u=\rho\log n$ and fix $\varepsilon>0$. If
$k\ge(4+\varepsilon)h(m,n)$, then
\[
 n^{4/k}\le u^{4/(4+\varepsilon)},\qquad
 t=k\rho\ge (4+\varepsilon)u/\log u .
\]
The former bound is smaller than the latter for all sufficiently
large $u$, uniformly in the part sizes since $u\ge\log n$.
Thus $Z\le C$ and $Z\ge(k-1)/k\ge1/2$, proving the first implication.
If $k\le h(m,n)$, we have $n^{1/k}\ge u$ and
\[
 \frac{n^{1/k}}{t}\ge\frac{\log n}{k}\ge\log u .
\]
The lower bound therefore gives $Z\ge c\sqrt{\log u}$ for all
large $n$, as asserted.
\end{proof}

\section*{Declaration on the use of generative AI}
We used AI tools to discuss proof strategies, check proofs, and polish the exposition of this paper.
We have reviewed and revised the manuscript and verified all mathematical arguments and results. We take full responsibility for its content.
We continue to refine the exposition, in particular by providing more detail in several proofs.

\clearpage
\phantomsection

\end{document}